\documentclass[11pt]{article}
\usepackage[T1]{fontenc}
\usepackage{lmodern}

\usepackage{amsmath,amsthm,amssymb}
\usepackage[dvipsnames]{xcolor}
\usepackage{enumerate}
\usepackage{graphicx}
\usepackage{cite}
\usepackage{comment}
\usepackage{oands}
\usepackage{tikz}
\usepackage{changepage}
\usepackage{bbm}
\usepackage{mathtools}
\usepackage[margin=1in]{geometry}
\usepackage{enumitem}
\usepackage{dsfont}
\usepackage{todonotes}
\usepackage{accents}
\usepackage{array}
\usepackage{longtable}
\usepackage{caption}

\usepackage[pdftitle={SDP and LDP exponent for bipolar-oriented maps},
  pdfauthor={Jacopo Borga},
colorlinks=true,linkcolor=NavyBlue,urlcolor=RoyalBlue,citecolor=PineGreen,bookmarks=true,bookmarksopen=true,bookmarksopenlevel=2,unicode=true,linktocpage]{hyperref}

\theoremstyle{plain}
\newtheorem{thm}{Theorem}[section]
\newtheorem{cor}[thm]{Corollary}
\newtheorem{lem}[thm]{Lemma}
\newtheorem{prop}[thm]{Proposition}

\newtheorem{conj}[thm]{Conjecture}

\def\@rst #1 #2other{#1}
\newcommand\MR[1]{\relax\ifhmode\unskip\spacefactor3000 \space\fi
  \MRhref{\expandafter\@rst #1 other}{#1}}
\newcommand{\MRhref}[2]{\href{http://www.ams.org/mathscinet-getitem?mr=#1}{MR#2}}

\theoremstyle{definition}
\newtheorem{defn}[thm]{Definition}
\newtheorem{remark}[thm]{Remark}

\numberwithin{equation}{section}

\def\alb#1\ale{\begin{align*}#1\end{align*}}
\def\allb#1\alle{\begin{align}#1\end{align}}
\newcommand{\eqb}{\begin{equation}}
\newcommand{\eqe}{\end{equation}}
\newcommand{\eqbn}{\begin{equation*}}
\newcommand{\eqen}{\end{equation*}}

\newcommand{\BB}{\mathbbm}

\newcommand{\op}{\operatorname}

\newcommand{\im}{\operatorname{Im}}
\newcommand{\re}{\operatorname{Re}}
\newcommand{\frk}{\mathfrak}
\newcommand{\eqD}{\overset{d}{=}}
\newcommand{\eps}{\varepsilon}

\newcommand{\wt}{\widetilde}
\newcommand{\wh}{\widehat}
\newcommand{\mcl}{\mathcal}

\newcommand{\el}{\ell}

\newcommand{\sgn}{\operatorname{sgn}}
\newcommand{\Log}{\operatorname{Log}}
\newcommand{\Logeps}{\operatorname{L\eps}}
\newcommand{\Logepss}{\operatorname{L\epsilon}}

\newcommand{\XDP}{{\operatorname{XDP}}}

\newcommand{\rad}{r_0}
\newcommand{\cl}{c_{\ell}}
\newcommand{\cs}{c_{s}}

\newcommand{\1}{\mathbbm{1}}
\newcommand{\EE}{\mathbb{E}}
\newcommand{\PP}{\mathbb{P}}

\newcommand{\skwL}{\mathsf{sk}_{\mathrm{L}}}
\newcommand{\skwS}{\mathsf{sk}_{\mathrm{S}}}
\newcommand{\dimL}{d_{\mathrm{L}}}
\newcommand{\dimS}{d_{\mathrm{S}}}
\newcommand{\Logdel}{\operatorname{L\delta}}
\newcommand{\Logzeta}{\operatorname{L\zeta}}
\newcommand{\ep}{\varepsilon}
\newcommand{\epbar}{\overline{\varepsilon}}
\newcommand{\deltabar}{\overline{\delta}}
\newcommand{\ranvar}{X}

\let\originalleft\left
\let\originalright\right
\renewcommand{\left}{\mathopen{}\mathclose\bgroup\originalleft}
\renewcommand{\right}{\aftergroup\egroup\originalright}

\usepackage[capitalise,noabbrev]{cleveref}

\newcounter{problem}
\renewcommand{\theproblem}{\Alph{problem}}

\title{Universality of directed distances in bipolar-oriented planar maps}
\date{ }
\author{
\begin{tabular}{c} Jacopo Borga\footnote{jborga@mit.edu} \\[-3pt]\small MIT \end{tabular} 
\begin{tabular}{c} Ewain Gwynne\footnote{ewain@uchicago.edu} \\[-3pt]\small University of Chicago \end{tabular}
\begin{tabular}{c}
Yuanzheng Wang\footnote{yuanz210@mit.edu}\\[-3pt]\small MIT \end{tabular} 
}
 
\begin{document}

\maketitle

\begin{abstract}
    We study infinite bipolar-oriented planar maps $M_{-\infty,\infty}$ with Boltzmann weights depending on the left and right boundary lengths of their faces. Such maps can be encoded by a two-dimensional random walk via the KMSW bijection, and belong to the $\gamma$-Liouville quantum gravity (LQG) universality class for any $\gamma\in(0, \sqrt{2})$.
    We allow for completely general weights, provided that the two coordinates of the encoding walk are centered and have finite $(2+\eta)$-moments for some $\eta>0$.

    For these maps, we constructed in a companion paper the Busemann function, which measures ``directed distances to infinity'' along a natural interface in $M_{-\infty,\infty}$. Here we show that in the case of longest (resp.\ shortest) directed paths, this Busemann function converges in the scaling limit to a $(1-\gamma^2/4)$-stable Lévy process (resp.\ a $(1+\gamma^2/4)$-stable Lévy process).
    
    We also prove up-to-constants bounds for directed distances in certain random finite bipolar-oriented maps in the $\gamma$-LQG universality class for $\gamma\in(0, \sqrt{2})$. 
    Roughly speaking, for maps with $n$ edges, the longest directed paths have lengths comparable to $n^{2/(4-\gamma^2)}$ up to constants, while the shortest directed paths have lengths comparable to  $n^{2/(4+\gamma^2)}$ up to constants. 

    In a previous paper by the first two authors, we treated the special case of uniform bipolar-oriented triangulations ($\gamma = \sqrt{4/3}$). Substantial new ideas are required to treat the general case, in part due to a lack of certain symmetries for the general $\gamma\in(0, \sqrt{2})$ case.
\end{abstract}

\tableofcontents

\bigskip

\noindent\textbf{Acknowledgments.} 
Part of this project was discussed during the workshops \emph{New Interactions between Probability and Geometry} at IPAM in January 2026 and \emph{Random Geometry in Math and Physics} at the Simons institute in April 2026. We thank the organizers of both workshops, IPAM and the Simons Institute, for their hospitality.
We thank Jeonghyun Ahn for some helpful discussions.
J.B.\ was partially supported by NSF grant DMS-2441646 and an Alfred P.\ Sloan Research Fellowship.
E.G.\ was partially supported by NSF grants DMS-2441646 and DMS-2550535.  

\bigskip

\noindent\textbf{AI usage statement.} An AI tool was used for literature search and during the revision of this manuscript to check for possible errors, typographical mistakes, and language issues. It was not used to develop the mathematical ideas, results, proofs, or to write this manuscript.  All suggested changes were reviewed by the authors, who take full responsibility for the final content of the paper.
\medskip

\noindent\textbf{Lean formalization.} A Lean formalization of this paper is available at~\url{https://github.com/ewaingwynne/bipolar-universality}. The repository includes the supporting results needed for the proofs in the paper and a detailed correspondence between the paper and the formal statements, documenting any differences in formulation. The Lean formalization has also been published on Palomar at~\url{https://palomar-registry.org/entry?id=PALOMAR-2026-12-19-000202&version=1}.

\section{Introduction}

One major achievement in the study of distances in planar maps -- planar graphs embedded in the complex plane $\mathbb C$, considered modulo orientation-preserving homeomorphisms of $\mathbb C$ -- is the work of Le Gall~\cite{legall-uniqueness} and Miermont~\cite{miermont-brownian-map}. They proved that if one considers a uniform triangulation (or, more generally, a uniform $p$-angulation for even $p \ge 4$) with $n$ edges and rescales graph distances by $n^{-1/4}$, then the resulting random metric space converges in distribution, as $n$ tends to $\infty$, with respect to the Gromov--Hausdorff topology, to a universal limiting object known as the \emph{Brownian map}.

The scaling exponent $n^{-1/4}$ is crucial; it reflects the fact that typical graph distances in large uniform planar maps with $n$ edges are of order $n^{1/4}$. This is related to the fact that the Brownian map is almost surely a four-dimensional metric space, in the sense that its Hausdorff dimension is equal to $4$ (but topologically it is a sphere~\cite{legall-paulin-tbm, miermont-sphere}). 

Subsequent works have shown that the Brownian map is \emph{universal}, in the sense that it is the scaling limit of many different random planar map models; see for instance \cite{bjm-uniform, aa-odd-angulation, marzouk-degree-sequence}.  This universality is remarkable: many continuum models in probability are expected to be universal, but in a lot of cases scaling limits are only known for a handful of models with special integrability properties. 

By contrast, for \emph{non-uniform} models of planar maps, often called \emph{decorated} planar maps, analogous results remain largely out of reach. Such models with $n$ edges are conjectured to converge, after rescaling distances by $n^{-1/d_\gamma}$, to $\gamma$-\emph{Liouville quantum gravity} (LQG), a one-parameter family of random fractal surfaces indexed by $\gamma \in (0,2]$. Here $d_\gamma$ denotes the a.s.\ constant Hausdorff dimension of the $\gamma$-LQG metric space (see \cite{dg-lqg-dim} and \cite[Corollary 1.7]{gp-kpz}). However, the value of $d_\gamma$ is known only in the case $\gamma = \sqrt{8/3}$, where $d_{\sqrt{8/3}} = 4$ because $\sqrt{8/3}$-LQG has been proved to be isometric to the Brownian map~\cite{lqg-tbm1,lqg-tbm2}. Determining $d_\gamma$ for any other value of $\gamma$ remains one of the central open problems in the theory of LQG.
More modestly, even for a single non-uniform planar map model conjectured to lie in the $\gamma$-LQG universality class for $\gamma \neq \sqrt{8/3}$, it is still open to prove that graph distances scale as $n^{\beta + o(1)}$ for some explicit exponent $\beta$. Such an exponent, if established, should satisfy $\beta = 1/d_\gamma$.

\medskip

In \cite{bg-bipolar-directed}, we initiated the study of \emph{directed} distances on planar maps in the $\gamma$-LQG universality class.

\begin{defn} \label{def-bipolar}
A \textbf{directed planar map} is a planar map together with an orientation on its edges. The orientation is \textbf{acyclic} if there are no directed cycles. The orientation is \textbf{bipolar} if it is acyclic and has at most one \textbf{source} (vertex with only outgoing edges) and  at most one \textbf{sink} (vertex with only incoming edges).\footnote{For a finite planar map, an acyclic orientation always has at least one source and at least one sink, but for an infinite planar map, the source, the sink, or both can be ``at $\infty$''.}
See the maps in Figure~\ref{fig-bipolar} for an illustration.
\end{defn}

For a planar map $\frk m$, the \textbf{external face} is the unbounded complementary connected component of the union of the edges of $\frk m$.
For a finite bipolar-oriented planar map with exactly one source and one sink, we always assume that both the sink and the source are on the boundary of the external face.

\begin{defn} \label{def-ldp} 
For a directed planar map $\frk m$ and vertices $x,y\in \frk m$, we write $\op{LDP}_{\frk m}(x,y)$ 
(resp.\ $\op{SDP}_{\frk m}(x,y)$) for the \textbf{length of the longest} (resp.\ \textbf{shortest}) \textbf{directed path} in $\frk m$ from $x$ to $y$, if at least one such path exists. 
If there is no directed path from $x$ to $y$, we instead write $\op{LDP}_{\frk m}(x,y) = -\infty$ and $\op{SDP}_{\frk m}(x,y) = \infty$. 
Many of our theorem statements and proofs are the same for both longest and shortest directed paths. To express this concisely, we write $\XDP \in \{\op{LDP} , \op{SDP}\}$ to refer to either shortest or longest directed paths.  
\end{defn}

In~\cite{bg-bipolar-directed}, we studied the uniform infinite bipolar-oriented triangulation (UIBOT), which lies in the $\gamma$-LQG universality class for $\gamma=\sqrt{4/3}$~\cite{kmsw-bipolar}. We constructed the Busemann function, measuring distances to infinity along a natural interface of the UIBOT, and showed that in the case of longest (resp.\ shortest) directed paths, this Busemann function converges in the scaling limit to a $2/3$-stable Lévy process (resp.\ a $4/3$-stable Lévy process).  Moreover, for certain random bipolar-oriented triangulations with $n$ edges in  the $\sqrt{4/3}$-LQG universality class, we showed that longest directed distances are of order $n^{3/4}$ up to multiplicative constants, while shortest directed distances are of order $n^{3/8}$ up to multiplicative constants. Precise statements are given below. 

A natural question is whether uniform bipolar-oriented triangulations are somehow special. That is, whether their additional symmetries lead to extra integrability, or whether the results of~\cite{bg-bipolar-directed} extend to bipolar-oriented planar maps in other $\gamma$-LQG universality classes.

In this paper, we study bipolar-oriented planar maps with Boltzmann weights depending on the left and right boundary lengths of their faces. These models can lie in the $\gamma$-Liouville quantum gravity universality class for any $\gamma\in(0,\sqrt{2})$. We show that, for essentially arbitrary Boltzmann weights satisfying a mild moment condition, directed distances retain the same kind of integrable structure found for uniform bipolar-oriented triangulations.
In particular, we extend all the results in \cite{bg-bipolar-directed} to the case of  $\gamma \in (0,\sqrt{2})$, finding the general formula for the exponents. Some parts of the proofs -- such as the construction of the Busemann function --
are (non-trivial) generalizations of those in~\cite{bg-bipolar-directed} and have been carried out in our companion paper~\cite{bgw-bipolar-busemann}.  
However, substantial new ideas are required to treat the general weighted setting and to derive the corresponding expressions for the exponents, due to the absence of symmetries that are available in the special case considered in~\cite{bg-bipolar-directed}.
This paper is devoted primarily to the new ideas required in the general $\gamma\in(0,\sqrt{2})$ setting.

We now introduce the model of random planar maps we study in this paper (Section~\ref{sect:orient}) and then state our main results for the Busemann function (Section~\ref{sect:main-res}) and for directed distances in finite random bipolar-oriented maps 
(Section~\ref{sec-finite-intro}). 
Section~\ref{sect:examples} presents some standard examples covered by our framework, while Section~\ref{sec-cell-gammazero-intro} states our main results for directed distances in bipolar-oriented maps where each face has equally many left and right boundary edges, a case not covered by the general framework.
We conclude by discussing in Section~\ref{sect:directed-LQG} the implications of our results for the behavior of the conjectural directed $\gamma$-LQG metric. Then, in Section~\ref{Sect:proof-techniques}, we describe our proof techniques, emphasizing what the main new ideas are in this paper.

\subsection{Weighted bipolar-oriented planar maps and Busemann functions}\label{sect:orient}

Whenever we speak about \emph{left} and \emph{right}, we always refer to left and right with respect to the orientation of the map (and not with respect to how we draw the map on the plane).
For each face $f$ of a planar map with a bipolar-orientation, 
the boundary of $f$ contains a unique source $s_f$ and a unique sink $t_f$. 
The boundary of $f$ can then be decomposed into two directed paths from $s_f$ to $t_f$: 
a left boundary path and a right boundary path; i.e.\ the left (resp.\ right) boundary path is the one which lies to the left (resp.\ right) if we stand at the source $s_f$ and look toward the sink $t_f$. 
We say that a face $f$ is of \textbf{type} $(a,b)$ if the left boundary path has $a$ edges 
and the right boundary path has $b$ edges.

\begin{defn}[Random $\Omega$-weighted bipolar-oriented planar maps]\label{defn:doub-or-map-1}
    Fix $n,\el,r\in \BB Z_{\geq 1}$.
	Let $\mcl{M}_{n,\ell,r}$ denote the set of planar maps with a bipolar-orientation having $n$ total edges, $\el $ left boundary edges, and $r $ right boundary edges. Assume that $\mcl{M}_{n,\ell,r}$ is not empty \footnote{See \cite[Theorem 6]{kmsw-bipolar} and \cite[Lemma A.1]{bgw-bipolar-busemann} for some conditions.}.
    Fix also the weights
    \begin{equation}\label{eq:defn-weights}
        \omega_{a,b}\ge 0
    \qquad \text{ for all } (a,b)\in\BB Z^2_{\geq 1},
    \end{equation}
    and let $\Omega=(\omega_{a,b})_{a,b\geq 1}$.

  	The \textbf{random $\Omega$-weighted bipolar-oriented planar map} $M_n$ of size $n$  (and with $\el $ left boundary edges and $r $ right boundary edges) 
    is the random directed map with distribution
	\begin{equation}\label{eq:distr-stbilized}
		\BB P(M_n = \frk{m}) = 
		\begin{cases}
			\frac{\prod_{a,b\geq 1} (\omega_{a,b})^{f_{a,b}(\frk{m})}}{C_{n,\el,r}},\qquad \text{if $\frk{m}\in\mcl{M}_{n,\ell,r}$,}\\[4pt]
			0,\qquad\qquad\qquad\qquad\quad\,\,\,\,\,\,\text{otherwise,}
		\end{cases}
	\end{equation}
    where $f_{a,b}(\frk{m})$ denotes the number of non-external faces of type $(a,b)$ and $C_{n,\el,r}>0$ is a normalizing constant.\footnote{We are implicitly assuming that the weights are so that $\prod_{a,b\geq 1} (\omega_{a,b})^{f_{a,b}(\frk{m})}>0$ for at least one $\frk{m}\in\mcl{M}_{n,\ell,r}$.}
\end{defn}

For the rest of the paper, we fix a choice of weights $\Omega=(\omega_{a,b})_{a,b\geq 1}$ such that there exists $\eta\in(0,1)$ such that
    \begin{equation}\label{eq:ass-weights-1}
        \sum_{a,b\geq 1}
    \bigl(a^{2+\eta}+b^{2+\eta}\bigr)\,
    \omega_{a,b}
    <\infty,
    \end{equation}
    and
    \begin{equation}\label{eq:ass-weights-2}
    \sum_{a,b\geq 1}
    (a-1)\,\omega_{a,b}
    =
    \sum_{a,b\geq 1}
    (b-1)\,\omega_{a,b}
    =
    1.
    \end{equation}
The constant $\eta>0$ in \eqref{eq:ass-weights-1} is also fixed in the remainder of this paper. We also require that there exists $a\neq b$ such that
\begin{equation}\label{eq:ass-weights-3}
    \omega_{a,b}\neq 0.
\end{equation}
(See Section~\ref{sec-cell-gammazero-intro} for a discussion of the case when \eqref{eq:ass-weights-3} does not hold.)
We provide various concrete examples covered by our framework in Section~\ref{sect:examples}.
The two assumptions \eqref{eq:ass-weights-1}-\eqref{eq:ass-weights-2} ensure that there exists a centered probability distribution
$\nu=\big(\nu(-x,y)\big)_{x,y\geq 0\text{ or }x=y=-1}$ with marginals having finite $(2+\eta)$-moments on the set
\[
\mathcal I=\{(1,-1)\}\cup \{(-x,y):x,y\in \mathbb Z_{\ge 0}\}
\] 
defined as follows:
\begin{equation}\label{eq:nu-distrib}
    \nu(-x,y)=
    \begin{cases}
    c\cdot\omega_{y+1,x+1}, &\text{if } x,y\geq 0, \\
    c, &\text{if } x=y=-1.
    \end{cases}
\end{equation}
where
$c=
\left(1+\sum_{a,b\geq 1}
\omega_{a,b}
\right)^{-1}<\infty$. (In particular, thanks to Lemma~\ref{lem:walk-encoding} below, the probability measure in \eqref{eq:distr-stbilized} is well-defined.)
Hence, setting $(L,R)\sim \nu$, we have that
\begin{equation}\label{eq:exp-var-coord}
    \BB{E}[L]=\BB{E}[R]=0,
\qquad
0<\sqrt{\BB{V}ar(L)}=:\sigma_L<\infty,
\qquad
0<\sqrt{\BB{V}ar(R)}=:\sigma_R<\infty,
\end{equation}
and 
\begin{equation}\label{eq:moment-assumption}
\BB{E}[|L|^{2+\eta}]<\infty\quad\text{ and }\quad\BB{E}[|R|^{2+\eta}]<\infty.
\end{equation}
Moreover, thanks to the assumption in \eqref{eq:ass-weights-3},
\begin{equation}\label{eq:defn-corr}
    \op{Cov}(L,R)=\rho\,\sigma_L\sigma_R,
\qquad \text{for some } \quad \rho=\rho(\Omega)\in(-1,0).
\end{equation}
(The trivial case  $\rho=-1$, i.e.\ $\omega_{a,b}>0$ only if $a=b$, will be discussed in Section~\ref{sec-cell-gammazero-intro}.)
For the rest of the paper, we also fix $\gamma\in(0,\sqrt{2})$ so that
\begin{equation}\label{eq:rho-corr}
	\rho=-\cos(\gamma^2\pi/4)\in (-1,0).
\end{equation}

The map $M_n$ in \eqref{eq:distr-stbilized} can be encoded via the KMSW bijection of Kenyon, Miller, Sheffield, and Wilson~\cite{kmsw-bipolar} by a (conditioned) walk with i.i.d.\ steps in $\mcl I$
distributed as $(L,R)$; see Definition~\ref{def-kmsw} and Lemma~\ref{lem:walk-encoding}. This encoding will be a fundamental tool for our results.
It is possible to argue, using the KMSW encoding and  the mating-of-trees theory~\cite{wedges}, that the random $\Omega$-weighted bipolar-oriented planar map of size $n$ should be in the universality class of $\gamma$-LQG. More precisely, the results in \cite{ghs-map-dist, dg-lqg-dim} show that the metric ball (w.r.t.\ undirected distances) of radius $r$ in the local limit of a random weighted bipolar-oriented planar map\footnote{The results in~\cite{ghs-map-dist, dg-lqg-dim} hold only under the assumption that the encoding KMSW walk has coordinates with  finite exponential moments.} has a volume of order $r^{d_\gamma + o(1)}$ as $r \to \infty$, where $d_\gamma$ is the aforementioned a.s.\ constant Hausdorff dimension of a $\gamma$-LQG surface.

The \textbf{infinite $\Omega$-weighted bipolar-oriented planar map}  is an infinite bipolar-oriented planar map $(M_{-\infty,\infty},\lambda_0 )$, equipped with a directed root edge $\lambda_0$, with no source or sink (the source is at $-\infty$ and the sink is at $\infty$). It is the (directed) Benjamini--Schramm~\cite{Benjamini-Schramm-topology} local limit of random $\Omega$-weighted bipolar-oriented planar maps of size $n$, along with a fixed number of left and right boundary edges, rooted at a uniformly chosen edge; see \cite[Proposition 2.11]{bgw-bipolar-busemann}.

\begin{figure}[ht!]
\begin{center}
\includegraphics[width=0.52\textwidth]{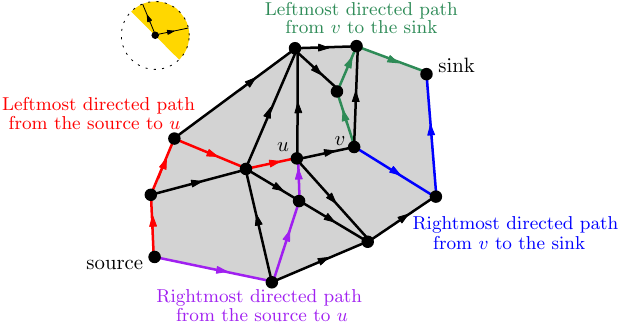}  
\includegraphics[width=0.47\textwidth]{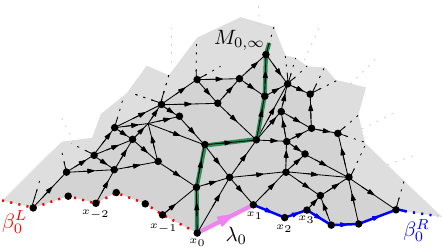}  
\caption{\label{fig-bipolar} 
\textbf{Left:}  A bipolar-oriented planar map, drawn so that edges are directed from south-west to north-east (i.e., edges can point in the direction highlighted in yellow in the top-left circle).
The four colored directed paths denote the leftmost/rightmost paths introduced just before Definition~\ref{defn-future-map}.
\textbf{Right:} A portion of the infinite rooted submap $(M_{0,\infty},\lambda_0)$ of the infinite weighted bipolar-oriented planar map $(M_{-\infty,\infty},\lambda_0 )$ introduced in Definition~\ref{defn-future-map}. Edges on the boundary of $M_{0,\infty}$ lying to the west of 
the root edge $\lambda_0$ are not considered to be part of $M_{0,\infty}$ (in the sense that they are missing edges). The green path is the leftmost directed path from $x_0$ to $\infty$.}
\end{center}
\end{figure}

We now introduce some definitions that are exactly parallel to those in \cite[Section 1.2]{bg-bipolar-directed}. As explained in~\cite[Section 1.2]{kmsw-bipolar}, for each vertex $v$ of $M_{-\infty,\infty}$, the edges of $M_{-\infty,\infty}$ incident to $v$ in cyclic order consist of a single group of incoming edges followed by a single group of outgoing edges. Hence, there is a unique outgoing edge from $v$ that is leftmost in the sense that the edge immediately to its left is directed toward $v$. 
By traversing the leftmost outgoing edge from $v$, then the leftmost outgoing edge from the terminal vertex of this edge, and so forth, we obtain the \textbf{leftmost directed path} $\beta$ from $v$ to $\infty$. The path $\beta$ has the property that each edge traversed by $\beta$ is the leftmost outgoing edge from its initial vertex. The leftmost directed path is called the ``northwest path'' in~\cite{kmsw-bipolar}. Since our convention is that edges go from south-west to north-east, instead of from south to north as in~\cite{kmsw-bipolar}, the leftmost directed path travels in the north direction in our setting. See the green path on the left-hand side of Figure~\ref{fig-bipolar} for an example (in the finite setting).

Similarly, we can define the \textbf{rightmost directed path} from $v$ to $\infty$, which travels in the east direction; see the blue path on the left-hand side of Figure~\ref{fig-bipolar} for an example. By performing the above procedure with the orientations of the edges reversed, then reversing the resulting path, we can also define the \textbf{leftmost} and \textbf{rightmost} directed paths from $-\infty$ to $v$. The time reversals of these paths travel in the west and south directions, respectively. See the red and purple paths on the left-hand side of Figure~\ref{fig-bipolar} for an example.

Let $\beta_0^R$ be the rightmost directed path from the terminal vertex of the root edge $\lambda_0$ to $\infty$. 
Let $\beta_0^L$ be the leftmost directed path from $-\infty$ to the initial vertex of $\lambda_0$. Because $M_{-\infty,\infty}$ is equipped with an acyclic orientation, the directed edges in $\beta_{0}^{L}\cup\{\lambda_{0}\}\cup\beta_{0}^{R}$ form an infinite directed simple path on $\BB{C}$, and it makes sense to talk about the left and right sides of this simple path on $\BB{C}$.

\begin{defn}\label{defn-future-map}
    Let $(M_{0,\infty},\lambda_0)$ be the rooted submap of $(M_{-\infty,\infty},\lambda_0)$ consisting of the vertices, edges, and faces of $M_{-\infty,\infty}$ that lie to the left of $\beta_0^R \cup \{\lambda_0\} \cup \beta_0^L$. We consider all of the vertices lying on $\beta_0^R \cup \{\lambda_0\} \cup \beta_0^L$, the edge $\lambda_0$, and the edges on $\beta_0^R$ to be part of $M_{0,\infty}$, but not the edges on $\beta_0^L$. 
    This means that $M_{0,\infty}$ is an infinite acyclically oriented map with some missing\footnote{See Definition~\ref{defn:planar-map-with-missing-edges} for a precise definition of a planar map with missing edges.} boundary edges. 
\end{defn}

The reason why $M_{0,\infty}$ is natural is that $M_{0,\infty}$ is exactly the submap of $M_{-\infty,\infty}$ explored by the KMSW procedure after time 0; see \cite[Lemma 2.13]{bgw-bipolar-busemann}.
See the right-hand side of Figure~\ref{fig-bipolar} for an illustration of $M_{0,\infty}$.

We point out that if the encoding KMSW walk is allowed to have steps of size $(-x, y)$ with $x \geq  2$, then not all of the vertices along the left boundary $\beta_0^L$ have an outgoing edge; see the right-hand side of Figure~\ref{fig-bipolar} for an example and the definition of the KMSW procedure in Section~\ref{sect:KMSW} for more explanations.
 
Let $\{x_k\}_{k\in\BB Z}$ be the vertices on the boundary of $M_{0,\infty}$ that have an outgoing edge, enumerated in directed order (i.e., from west to east) so that $\lambda_0$ points from $x_{0}$ to $x_{1}$. 
In particular, there is always a directed path starting from each boundary vertex $x_k$.
As explained in~\cite[below Theorem 1.6]{bgw-bipolar-busemann}, arguments similar to the ones used for the proof of~\cite[Theorem 1.4]{bg-bipolar-directed} can be used to establish the existence (and uniqueness) of the Busemann function for longest (and shortest) directed paths from the boundary vertices $\{x_k\}_{k\in\mathbb{Z}}$ of $M_{0,\infty}$ to $\infty$. 
Heuristically speaking, we want the Busemann function to be the function $\mcl X : \BB Z\to\BB Z$ defined by 
\eqb  \label{eqn-busemann-heuristic} 
\mcl X(k) = \XDP_{M_{0,\infty}} (x_k,\infty) -  \XDP_{M_{0,\infty}} (x_0 , \infty),
\eqe  
where we recall that $\XDP \in \{\op{LDP} , \op{SDP}\}$ (Definition~\ref{def-ldp}).
This definition does not make literal sense since $\XDP_{M_{0,\infty}} (x_k,\infty)=\infty$. But we can make sense of~\eqref{eqn-busemann-heuristic} by, roughly speaking, taking a limit of $ \XDP_{M_{0,\infty}} (x_k,w) - \XDP_{M_{0,\infty}} (x_0,w)$ as $w\to\infty$.

\begin{prop}[{\cite[Theorem 1.6]{bgw-bipolar-busemann}}]\label{prop-busemann}
Let $\XDP \in \{\op{LDP} , \op{SDP}\}$. 
Let $\{x_k\}_{k\in\BB Z}$ be the boundary vertices of $M_{0,\infty}$ that have an outgoing edge, as explained above.
Almost surely, there exists a unique function 
\[\mcl X :  \BB Z \to \BB Z,\] 
called the \textbf{Busemann function}, such that $\mcl X(0) = 0$ and the following is true. Let $k,k' \in \BB Z$ and let
$\{w_j\}_{j\in\BB Z_{\geq 1}}$ be any sequence\footnote{The existence of at least one such sequence is ensured by \cite[Lemma 2.15]{bgw-bipolar-busemann}: the rightmost directed paths in $M_{0,\infty}$ started from $x_k$ and $x_{k'}$ coalesce into each other, so we can take $\{w_j\}$ to be a sequence of points hit by both of these rightmost directed paths.} of distinct vertices of $M_{0,\infty}$ such that, for each $j\in\BB Z_{\geq 1}$, each of $x_k$ and $x_{k'}$ can be joined to $w_j$ by a directed path in $M_{0,\infty}$. 
Then
\eqb \label{eqn-busemann-lim}
\mcl X(k') -\mcl X(k) = \XDP_{M_{0,\infty}}(x_{k'} , w_j) - \XDP_{M_{0,\infty}}(x_{k } , w_j) ,\quad \text{for each sufficiently large $j\in\BB Z_{\geq 1}$.}
\eqe 
\end{prop}

\subsection{Universality for the scaling limit of the Busemann function}\label{sect:main-res}

The main new contribution of this paper is the following result.

\begin{thm}[Universality of the Busemann function] \label{thm-busemann-conv}
Recall the parameters $\gamma\in(0,\sqrt{2})$ and $\rho\in(-1,0)$ from \eqref{eq:defn-corr} and \eqref{eq:rho-corr}.
Set\footnote{We decided to parametrize all our exponents in terms of $\dimL$ and $\dimS$, since these quantities should be the scaling dimensions of discretizations of the conjectural longest and shortest directed $\gamma$-LQG metrics; see Corollary~\ref{cor-cell-ldp} and Section~\ref{sect:directed-LQG} for more explanations. In other words, $\dimL(\gamma)$ and $\dimS(\gamma)$ are the directed versions of the exponent $d_{\gamma}$ for the undirected $\gamma$-LQG metric.}
\begin{align}\label{eq:alpha-beta-parameters}
    &\dimL=\dimL(\gamma):=2-\frac{\gamma^2}{2},\qquad\,\,\,\,
    \dimS=\dimS(\gamma):=2+\frac{\gamma^2}{2},\\[0.5em]
    &\skwL=\skwL(\gamma):=\frac{1+2\rho}{1-2\rho},\qquad
    \skwS=\skwS(\gamma):=-\frac{1+2\rho}{1-2\rho}.\notag
\end{align}
The following two scaling limit results for the Busemann function $\mcl X$ introduced in Proposition~\ref{prop-busemann} hold with respect to the local Skorokhod topology on $\BB R$ (here, all stable processes are strictly stable):
\begin{itemize}[leftmargin=*]
\item
In the LDP case, as $k\to\infty$, the re-scaled Busemann function $\{k^{-2/\dimL}\, \mcl X( \lfloor k t \rfloor)\}_{t\in\BB R}$ converges in law  to a process $X : \BB R\to\BB R$ such that $-X|_{[0,\infty)}$ is a $\dimL/2$-stable subordinator; and $X(-\cdot)|_{[0,\infty)}$ is a $\dimL/2$-stable Lévy process with skewness\footnote{We recall that one interpretation of the skewness parameter $\beta\in(-1,1)$ of a Lévy process is as follows: if $N^+_u(t)$ (resp.\ $N^-_u(t)$) denotes the number of jumps of size $>u$ (resp.\ $<-u$) up to time $t$, then $\frac{\BB E[N^+_u(t)]}{\BB E[N^+_u(t)+N^-_u(t)]}=\frac{1+\beta}{2}$.} parameter $-\skwL$ independent of $X|_{[0,\infty)}$. 
\item  
In the SDP case, as $k\to\infty$, the re-scaled Busemann function $\{k^{-2/\dimS} \mcl X(\lfloor k t \rfloor)\}_{t\in\BB R}$ converges in law  to a process $X : \BB R\to\BB R$ such that $X|_{[0,\infty)}$ is a $\dimS/2$-stable Lévy process with only upward jumps; and $X(-\cdot)|_{[0,\infty)}$ is a $\dimS/2$-stable Lévy process with skewness parameter $-\skwS$  independent of $  X|_{[0,\infty)}$.
\end{itemize} 
\end{thm}

We emphasize that $\dimL, \dimS, \skwL, \skwS$ in \eqref{eq:alpha-beta-parameters} depend only on the universality class of the map $M_{0,\infty}$, i.e., only on the parameter $\gamma$.
Note that when $\omega_{1,2}=\omega_{2,1}=1$ and $\omega_{a,b}=0$ for all other $a,b$, the map $M_{0,\infty}$ is exactly the uniform infinite bipolar-oriented triangulation studied in~\cite{bg-bipolar-directed}. Therefore, in that special case, Theorem~\ref{thm-busemann-conv} is exactly~\cite[Theorem 1.6]{bg-bipolar-directed}.

To prove Theorem~\ref{thm-busemann-conv}, we need five properties of the Busemann function; then the theorem follows by applying the heavy-tailed functional central limit theorem. The first four properties have been established in \cite{bgw-bipolar-busemann}, building on the proof strategies in~\cite{bg-bipolar-directed}.

\begin{prop}[{\cite[Theorem 1.7]{bgw-bipolar-busemann}}] \label{prop-busemann-property}
Let $\XDP \in \{\op{LDP} , \op{SDP}\}$ and let $\mcl X$ be the Busemann function as in Proposition~\ref{prop-busemann}. The following properties hold:
\begin{enumerate}[label=(\roman*),ref=(\roman*)]
\item \label{item-busemann-ind} \textbf{Independent increments.} The increments $\{\mcl X(k) - \mcl X(k-1)\}_{k\in\BB Z}$ are independent.
\item \label{item-busemann-stationary} \textbf{Stationary increments.} The increments $\{\mcl X(k) - \mcl X(k-1)\}_{k \geq 1}$ all have the same distribution, and the increments $\{\mcl X(k) - \mcl X(k-1)\}_{k \leq 0}$ all have the same distribution.
\item \label{item-busemann-pos} \textbf{Bounds on the increments for $k\geq 1$.} In the LDP case, for $k\geq 1$ we have the bound $\mcl X(k) - \mcl X(k-1)  \leq -1$ . In the SDP case, for $k\geq 1$, we have the bound $\mcl X(k) - \mcl X(k-1) \geq -1$. \item \label{item-busemann-sup} \textbf{Non-trivial support.} The support of $\mcl X(1)$ is not a singleton.
\end{enumerate} 
\end{prop}

\begin{remark}\label{rmk:sim-not}
    In \cite[Theorem 1.7]{bg-bipolar-directed}, which is the counterpart of the above proposition, we had the following additional symmetry property, which is true \emph{only} for certain special bipolar-orientations in the $\sqrt{4/3}$-LQG universality class, including uniform bipolar-oriented triangulations: For $k\leq 0$, 
    \[\mcl X(k)-\mcl X(k-1) \eqD \mcl X(k-1) - \mcl X(k).\] 
    When $\gamma \neq \sqrt{4/3}$ this property fails. This is a substantial difference, which forces us to develop a completely new technique to obtain the proof of the next result (Theorem~\ref{thm-busemann-tail}) and so of Theorem~\ref{thm-busemann-conv}. See  Section~\ref{Sect:proof-techniques} for more explanations.
\end{remark}

The fifth property, which is one of the main novelties of this paper, provides the following tail estimates for the increments of the Busemann function.

\begin{thm} \label{thm-busemann-tail}
Let $\XDP \in \{\op{LDP} , \op{SDP}\}$ and let $\mcl X$ be the Busemann function, as in Proposition~\ref{prop-busemann}. 
\begin{enumerate}[label=(v\alph*),ref=(v\alph*)]
 \item\label{item-busemann-tail-LDP} If $\XDP = \op{LDP}$, then there is a constant $c_{\mathrm{L}} > 0$ such that as $k\to\infty$, 
\begin{align}
    &\mathbb{P}(\mcl X(1) - \mcl X(0)<-k)
  = c_{\mathrm{L}}\, k^{-\dimL/2}
    + o\big(k^{-\dimL/2}\big),\label{eq:tail-LDP-1}\\
  &\PP(\mcl X(0) - \mcl X(-1)>k)
  = c_{\mathrm{L}}^+\,k^{-\dimL/2} + o(k^{-\dimL/2}),\label{eq:tail-LDP-2}\\
  &\PP(\mcl X(0) - \mcl X(-1)<-k)
  = c_{\mathrm{L}}^-\,k^{-\dimL/2} + o(k^{-\dimL/2}),\label{eq:tail-LDP-3}
\end{align}
where $\dimL$ is as in \eqref{eq:alpha-beta-parameters} and
\begin{equation}\label{eq:cost-LDP-asympt-case}
    c_{\mathrm{L}}^+ = c_{\mathrm{L}} \, \frac{ \sigma_L\sigma_R}{2\,\nu(1,-1)},
    \qquad
    c_{\mathrm{L}}^- = c_{\mathrm{L}} \, \frac{-\rho \sigma_L \sigma_R}{\nu(1,-1)}.
\end{equation}

 \item\label{item-busemann-tail-SDP} If $\XDP = \op{SDP}$, then there is a constant $c_{\mathrm{S}} > 0$ such that as $k\to\infty$,
\begin{align}
    &\mathbb{P}(\mcl X(1) - \mcl X(0)>k)
  = c_{\mathrm{S}}\,k^{-\dimS/2}
    + o\big(k^{-\dimS/2}\big),\label{eq:asympt-SDP-1}\\
  &\PP(\mcl X(0) - \mcl X(-1)>k)
  = c_{\mathrm{S}}^+\,k^{-\dimS/2} + o(k^{-\dimS/2}),\label{eq:asympt-SDP-2}\\
  &\PP(\mcl X(0) - \mcl X(-1)<-k)
  = c_{\mathrm{S}}^-\,k^{-\dimS/2} + o(k^{-\dimS/2}),\label{eq:asympt-SDP-3}
\end{align}
where $\dimS$ is as in \eqref{eq:alpha-beta-parameters} and
\begin{equation}\label{eq:wefbiugevofhqwepf}
     c_{\mathrm{S}}^+ = c_{\mathrm{S}} \, \frac{-\rho \sigma_L \sigma_R}{\nu(1,-1)},
      \qquad
      c_{\mathrm{S}}^- = c_{\mathrm{S}} \,\frac{\sigma_L\sigma_R}{2\nu(1,-1)}.
\end{equation}
Moreover, in this case $\BB E[\mcl X(0) - \mcl X(-1)]=\BB E[\mcl X(1) - \mcl X(0)] = 0$. 
\end{enumerate} 
\end{thm}

Theorem~\ref{thm-busemann-conv} immediately follows from Proposition~\ref{prop-busemann-property}~and~Theorem~\ref{thm-busemann-tail}.

\begin{proof}[Proof of Theorem~\ref{thm-busemann-conv}]
    This is immediate from Proposition~\ref{prop-busemann-property}~and~Theorem~\ref{thm-busemann-tail} and the heavy-tailed functional central limit theorem (see e.g.~\cite[Theorems 4.5.1-4.5.3]{Whi02}), where the skewness parameters $\mathsf{sk}_*$, for $*\in\{\mathrm{L}, \mathrm{S}\}$, have been computed via the formula $\mathsf{sk}_*=\frac{c^+_* \,-\, c^-_*}{c^+_* \,+\, c^-_*}$.
\end{proof}

\subsection{Directed distances in finite random weighted bipolar-oriented planar maps}\label{sec-finite-intro}

From the existence and scaling limit of the Busemann function on $M_{0,\infty}$, one can deduce using the same proofs in~\cite[Section 7]{bg-bipolar-directed} up-to-constants estimates for directed distances in various types of finite random weighted bipolar-oriented planar maps. 

For the sake of brevity, the laws on finite random weighted bipolar-oriented planar maps that we consider in this section are chosen so that our statements immediately follow from Theorem~\ref{thm-busemann-conv} and the techniques developed in \cite{bg-bipolar-directed}. In particular, we do not repeat those proofs in this work, but only point out necessary (minor) adaptations; see Section~\ref{sec:finite} for details.

\subsubsection{Directed distances in Boltzmann random weighted bipolar-oriented planar maps}\label{subsubsec:cor 1.11} 
\label{sec-boltzmann-intro}
Given a bipolar-oriented map $\frk m$, we denote by $s(\frk m)$ the size of $\frk m$ (i.e., its number of edges), by $f_{a,b}(\frk m)$ the number of non-external faces of type $(a,b)$ in $\frk m$, and by $\ell(\frk m)$ the number of edges on the left-boundary of $\frk m$.

\begin{defn}\label{def-boltzmann-right}
Fix $r\in\mathbb{Z}_{\geq 1}$. Let $\mcl{M}_{r}$ be the set of finite bipolar-oriented planar maps with $r$ right boundary edges. The \textbf{left-tilted random $\Omega$-weighted bipolar oriented planar map} $\widetilde{M}(r)$ (with right boundary length $r$) is the random bipolar-oriented planar map with distribution
\begin{equation}\label{eqn-boltzmann-right-marked}
\widetilde{\BB{P}}[\widetilde{M}(r) = \frk{m}] = 
\begin{cases}
\dfrac{\ell(\frk{m})+1}{\widetilde{C}_{r}}c^{s(\frk{m})}\displaystyle\prod_{a,b\geq 1}(\omega_{a,b})^{f_{a,b}(\frk m)},\quad &\text{if $\frk m\in\mcl{M}_{r}$,}\\
0,&\text{otherwise},
\end{cases}
\end{equation}
where $c=\Big(1+\sum_{a,b\geq 1}\omega_{a,b}\Big)^{-1}<\infty$ and $\widetilde{C}_{r}>0$ is the normalizing constant\footnote{Again, we are implicitly assuming that the weights are such that $\prod_{a,b\geq 1} (\omega_{a,b})^{f_{a,b}(\frk m)}>0$ for at least one $\frk m\in\mcl{M}_{r}$.}.
\end{defn}

The distribution in Definition~\ref{def-boltzmann-right} is well-defined, in the sense that $\widetilde{C}_{r}$, the total unnormalized mass, is finite; see Lemma~\ref{lem-boltzmann-finite}. The above definition is the counterpart of \cite[Definition 1.10]{bg-bipolar-directed}.

Our main result for directed distances in the above random bipolar-oriented planar map is as follows (this is a generalization of \cite[Theorem 1.11]{bg-bipolar-directed}). 

\begin{cor}\label{cor-boltzmann-ldp}
Recall the definitions of $\dimL$ and $\dimS$ from \eqref{eq:alpha-beta-parameters}.
For every $r\in\BB Z_{\geq 1}$, let $\widetilde{M}(r)$ be a left-tilted $\Omega$-weighted bipolar-oriented planar map with right boundary length $r$ (Definition~\ref{def-boltzmann-right}). 
Let $\op{\widetilde{S}ource}(r)$ and $\op{\widetilde{S}ink}(r)$ denote the source and sink vertices of $\widetilde{M}(r)$. 
For each $\delta \in (0,1)$, there exists $\widetilde{C} = \widetilde{C}(\delta)  > 1$ such that for each $r\in \BB Z_{\geq 1}$, it holds with probability at least $1-\delta$ that the following is true.  
\begin{itemize}[leftmargin=*]
\item $\widetilde{C}^{-1} r^{2/\dimL} \leq  \op{LDP}_{\widetilde{M}(r)} \left(  \op{\widetilde{S}ource}(r)  , \op{\widetilde{S}ink}(r)  \right) \leq \widetilde{C} r^{2/\dimL}$. 
\item $ \op{SDP}_{\widetilde{M}(r)} \left(  \op{\widetilde{S}ource}(r)  , \op{\widetilde{S}ink}(r)  \right) \leq \widetilde{C} r^{2/\dimS}$.
\item There exists a vertex $y$ on the right boundary of $\widetilde{M}(r)$ such that 
\eqbn
\op{SDP}_{\widetilde{M}(r)} \left(  \op{\widetilde{S}ource}(r)  , y \right) \geq \widetilde{C}^{-1} r^{2/\dimS} .
\eqen
\end{itemize}
\end{cor}

Using the same proof of~\cite[Lemma 7.9]{bg-bipolar-directed}, one can show that by possibly increasing $\widetilde{C}$, with probability at least $1-\delta$,
\begin{equation*}
    \widetilde{C}^{-1}r^{2} \leq \#\mcl E( \widetilde{M}(r)) \leq \widetilde{C}r^2 
\end{equation*}
where $\mcl E(\widetilde{M}(r))$ is the set of edges of $\widetilde{M}(r)$.
Therefore, Corollary~\ref{cor-boltzmann-ldp} implies that LDP distances in $\widetilde{M}(r)$ (resp.\ SDP distances in $\widetilde{M}(r)$) are typically comparable to $s( \widetilde{M}(r))^{1/\dimL}$ (resp.\ $s( \widetilde{M}(r))^{1/\dimS}$), where we recall that $s(\cdot)$ denotes the size (i.e., the number of edges) of a map.

\subsubsection{Directed distances in size-$n$ KMSW cells} 
\label{sec-cell-intro}
 
For $n\in\BB Z_{\geq 1}$, let $M_{0,n}$ be the submap\footnote{To be precise, this is a map with some missing edges on the boundary following our Definition~\ref{defn:planar-map-with-missing-edges}. See the precise  definition of the KMSW procedure in Definition~\ref{def-kmsw} for more details.} of $(M_{-\infty,\infty},\lambda_0 )$ explored by the KMSW procedure between time 0 and time $n$. In other words, $M_{0,n}$ is the directed map obtained by applying the KMSW procedure of Definition~\ref{def-kmsw} to the walk $\mcl Z|_{[0,n]}$, where $\mcl Z$ is the same walk on $\BB Z^2$ encoding the infinite bipolar-oriented map $M_{-\infty,\infty}$. In particular, $\mcl Z$ has i.i.d.\ increments in 
\[
\mathcal I=\{(1,-1)\}\cup \{(-x,y):x,y\in \mathbb Z_{\ge 0}\}
\] 
with distribution as in \eqref{eq:nu-distrib}; see \cite[Proposition 2.11]{bgw-bipolar-busemann}. The map $M_{0,n}$ need not be bipolar-oriented since, for a vertex on the boundary of $M_{0,n}$, it could be that all of the incoming (or outgoing) edges for this vertex are not contained in $M_{0,n}$; see, for instance, the map $\frk{m}_6$ in Figure~\ref{fig-kmsw}. However, $M_{0,n}$ is believed to exhibit the same behavior in the bulk as an $\Omega$-weighted bipolar-oriented planar map of size $n$. In terms of LQG, the map $M_{0,n}$ is the discrete analog of a unit-size mated-CRT map cell. 

Our results for $M_{0,n}$ are as follows. 

\begin{cor}\label{cor-cell-ldp}
Recall the definition of $\dimL$ from \eqref{eq:alpha-beta-parameters}.
For each $\delta \in (0,1)$, there exists $C = C(\delta) >1$ such that for each $n\in\BB Z_{\geq 1}$, it holds with probability at least $1-\delta$ that 
\eqb  \label{eqn-cell-ldp}
 C^{-1} n^{1/\dimL} \leq \sup\left\{ \op{LDP}_{M_{0,n}}(x,y)  : x,y\in\mcl V(M_{0,n}) \right\} \leq C n^{1/\dimL} ,   
\eqe 
where here we recall that $\op{LDP}_{M_{0,n}}(x,y) = -\infty$ if there is no directed path in $M_{0,n}$ from $x$ to $y$. 
\end{cor}

The map $M_{0,n}$ has a \textbf{lower boundary}, defined as its intersection with the boundary of $M_{0,\infty}$, and an \textbf{upper boundary} defined as the intersection of its boundary with the submap $M_{n,\infty}$ of $M_{0,\infty}$ explored by the KMSW procedure after time $n$. See Definition~\ref{defn:bound-edges} for an alternative definition. 
  
\begin{cor}\label{cor-cell-sdp}
Recall the definition of $\dimS$ from \eqref{eq:alpha-beta-parameters}. For each $\delta \in (0,1)$, there exists $C = C(\delta) > 1$ 
such that for each $n\in\BB Z_{\geq 1}$,
it holds with probability at least $1-\delta$ that the following is true. 
\begin{itemize}[leftmargin=*]
\item For every vertex $x$ on the lower boundary of $M_{0,n}$ with an outgoing non-missing edge, there exists a vertex $y$ on the upper boundary of $M_{0,n}$ such that $\op{SDP}_{M_{0,n}}(x , y) \leq C  \, n^{1/\dimS}$.
\item For every vertex $y$ on the upper boundary of $M_{0,n}$ with an incoming non-missing edge, there exists a vertex $x$ on the lower boundary of $M_{0,n}$ such that $\op{SDP}_{M_{0,n}}(x , y) \leq C \, n^{1/\dimS}$. 
\item There exists a vertex $y$ on the lower boundary of $M_{0,n}$, lying weakly to the right of the root edge $\lambda_0$ from $x_{0}$ to $x_{1}$, such that $\op{SDP}_{M_{0,n}}(x_0 , y) \geq C^{-1} \, n^{1/\dimS} $. 
\end{itemize}
\end{cor}

\subsection{Some examples covered by our framework}\label{sect:examples}

\noindent\textbf{\emph{Uniform bipolar-oriented triangulations.}}
    When the weights in \eqref{eq:defn-weights} are  $\omega_{1,2}=\omega_{2,1}=1$ and $\omega_{a,b}=0$ for all other $a,b$, the map $M_n$ in \eqref{eq:distr-stbilized} is just a uniform bipolar-oriented triangulation with $n$ edges. For this choice of weights, the corresponding step distribution $\nu$ in \eqref{eq:nu-distrib} for the increments of the encoding KMSW walk is
    \[
        \nu(1,-1)=\nu(-1,0)=\nu(0,1)=\frac13.
    \]
    In this case, the parameters $\rho$ and $\gamma$ from \eqref{eq:defn-corr} and \eqref{eq:rho-corr} are $\rho=-1/2$ and $\gamma=\sqrt{4/3}$. This was the setting of~\cite{bg-bipolar-directed}.

     \medskip

    \noindent \textbf{\emph{Uniform bipolar-oriented maps and Baxter permutations.}}  The uniform measure on bipolar-oriented maps with a fixed number of edges and fixed left and right boundary lengths is obtained by taking
    \[
      \omega_{a,b}=2^{-(a+b)},\qquad a,b\ge 1.
    \]
    Indeed, $\prod_f 2^{-(a_f+b_f)}$ is constant when the number of edges and the
    boundary lengths are fixed. In this case 
    \[
      \nu(1,-1)=\frac12,\qquad
      \nu(-x,y)=2^{-x-y-3},\qquad x,y\ge 0.
    \]
    In particular, $\rho=-1/2$ and $\gamma=\sqrt{4/3}$.
    This is the increment distribution appearing in~\cite[Remark 3]{kmsw-bipolar}.

    Bipolar-oriented maps are known to be in bijection with Baxter permutations~\cite{bbf-bipolar-bijection}, a well-studied family of pattern-avoiding permutations~\cite{baxter-permutation, dokos-pak-bipolar-permuton, bm-baxter-permutation, bhsy-baxter-permuton} (Baxter permutations avoid the vincular patterns $2\underline{41}3$ and $3\underline{14}2$). Such a bijection has several remarkable properties; the most relevant for us is the following: the bijection maps longest directed paths from the source to the sink of a bipolar-oriented map to longest increasing subsequences of the corresponding Baxter permutation. In a forthcoming paper by the first two authors of this paper and Oriol Solé Pi~\cite[Theorem 1.13]{bgsp-Tightness-directed}, we will build on the results of this paper to show that the length of the longest increasing subsequence of a uniform Baxter permutation of size $n$ grows as $n^{3/4+o(1)}$ because $\frac{1}{\dimL(\sqrt{4/3})}\stackrel{\eqref{eq:alpha-beta-parameters}}{=}3/4$.

    \medskip

\noindent \textbf{\emph{Bipolar-oriented $k$-angulations.}} Fix $k\ge 3$. The uniform measure on
bipolar-oriented maps with fixed size and boundary length whose internal faces all have degree $k$ is obtained by
taking
\[
  \omega_{a,b}=\frac{2}{(k-1)(k-2)}\,\mathbf 1_{\{a+b=k\}}.
\]
Then the encoding walk has an increment distribution
\[
  \nu(1,-1)=\frac{k-2}{k},\qquad
  \nu(-x,y)=\frac{2}{k(k-1)}\,\mathbf 1_{\{x+y=k-2\}},\qquad x,y\ge 0.
\]
In particular, $\rho=-1/2$ and $\gamma=\sqrt{4/3}$.

 \medskip

\noindent \textbf{\emph{Schnyder-wood decorated map and permutations}.} Schnyder-wood decorated triangulations are a family of triangulations decorated by a triplet of spanning trees satisfying the so-called Schnyder rule; see for instance~\cite{schnyder-poset, schnyder-embedding}. Schnyder-wood decorated triangulations have been studied in several works~\cite{fps-counting-bipolar, ghs-map-dist, lsw-schnyder-wood, bl-higher-permuton} and are known to be in the $1$-LQG universality class~\cite[Theorem 1.5]{lsw-schnyder-wood}. Taking the weights
\begin{equation}\label{eq:sch-wei}
    \omega_{a,b}=2^{-a}\mathbf{1}_{\{b=2\}},\qquad a,b\ge 1,
\end{equation}
the corresponding measure $\nu$ is
\[
  \nu(1,-1)=\frac12,\qquad
  \nu(-1,y)=2^{-y-2},\qquad y\ge 0.
\]
In particular, $\rho=-\frac{1}{\sqrt 2}$ and $\gamma=1$. As explained in \cite[Section 3.3.4]{ghs-map-dist}, if $\mcl Z$ is a bi-infinite random walk with i.i.d.\ steps with distribution $\nu$ and $M_{-\infty,\infty}$ is the associated infinite map via the KMSW procedure (see \cref{sect:KMSW} for more details), then one can recover the underlying triangulation of the Benjamini--Schramm limit of a uniform Schnyder-wood decorated triangulation with $n$ inner vertices as $n\to\infty$ from $M_{-\infty,\infty}$ as follows: connect all pairs of vertices in $M_{-\infty,\infty}$ that lie on opposite sides of a face and are different from its source and sink. For this reason, the choice of weights in \eqref{eq:sch-wei} gives a model of random bipolar-oriented maps closely related to Schnyder-wood decorated triangulations.

Schnyder-wood decorated triangulations with $n$ inner vertices are in bijection with 3-dimensional Schnyder wood permutations of size $n$, obtained by comparing the clockwise depth-first orderings of the three trees; see~\cite[Definition 1.7 and Proposition 4.1]{bl-higher-permuton}. Writing such a permutation as $\sigma_n=(\sigma_n^g,\sigma_n^r)$, its three two-dimensional marginals are $\sigma_n^g$, $\sigma_n^r$, and $\sigma_n^r\circ(\sigma_n^g)^{-1}$. In the aforementioned forthcoming paper~\cite[Theorem 1.17]{bgsp-Tightness-directed}, we will show that the length of the longest increasing subsequence of each of these marginals of a uniform Schnyder wood permutation of size $n$ grows as $n^{2/3+o(1)}$ in probability, since $\frac{1}{\dimL(1)}\stackrel{\eqref{eq:alpha-beta-parameters}}{=}2/3$.

 \medskip

\noindent \textbf{\emph{Bipolar-oriented maps corresponding to strong Baxter permutations.}}  
Recall the bijection between bipolar-oriented maps and Baxter permutations mentioned above. One can see that this bijection, restricted to the family of bipolar-oriented maps with faces of type $(1,b)$ or $(a,1)$, with $a,b\geq 1$, gives a new bijection with strong Baxter permutations, a family of pattern-avoiding permutations studied, for instance, in~\cite{bouvel2018semi, borga-strong-baxter} (strong Baxter permutations avoid the vincular patterns $2\underline{41}3$, $3\underline{14}2$, and $3\underline{41}2$). 
Hence, random bipolar-oriented maps corresponding to the weights
\[
  \omega_{a,b}=q^{a+b}\mathbf{1}_{\{a= 1\}\cup\{ b= 1\}},
\]
where $q\in(0,1)$ is the unique solution of $q^3=(1-q)^2$,
are of particular importance also for the study of strong-Baxter permutations (and their longest increasing subsequence). In this case
\begin{equation*}
\nu(1,-1)=c, \qquad
    \nu(0,0)=c q^2,\qquad
\nu(-x,0)=c q^{x+2},\quad x\ge 1,\qquad
\nu(0,y)=c q^{y+2},\quad y\ge 1,
\end{equation*}
where $c=\frac{1-q}{1-q+q^2+q^3}.$
In particular, we obtain $\rho=-\frac{1-q}{2}\approx -0.215$
and
$\gamma
=
\left(
\frac{4}{\pi}\arccos\left(\frac{1-q}{2}\right)
\right)^{1/2} \approx 1.313.$ In the aforementioned forthcoming paper~\cite[Theorem 1.14]{bgsp-Tightness-directed}, we will show that the length of the longest increasing subsequence of a uniform strong-Baxter permutation of size $n$ grows as $n^{\alpha+o(1)}$ with $\alpha=\frac{1}{\dimL\left(\left(
\frac{4}{\pi}\arccos\left(\frac{1-q}{2}\right)
\right)^{1/2}\right)}\stackrel{\eqref{eq:alpha-beta-parameters}}{=}\frac{1}{2-\frac{2}{\pi}\arccos\left(\frac{1-q}{2}\right)}
\approx 0.879$.

\medskip

\noindent \textbf{\emph{Plane bipolar posets and plane permutations.}}
A plane bipolar poset is a bipolar-oriented planar map with no \emph{transitive edge}.\footnote{A transitive edge in a directed graph is an edge $e=(u,v)$, oriented from $u$ to $v$, such that there exists another directed path from $u$ to $v$ that does not use $e$.} As observed in~\cite{fusy2024enumeration}, this is equivalent to requiring that the left and right boundary paths of every internal face both have at least two edges. Equivalently, under the KMSW bijection, the only allowed steps are
\[
    (1,-1)\qquad\text{and}\qquad(-x,y),\quad x,y\geq 1.
\]
There are two natural notions of size for plane bipolar posets: the number of edges and the number of vertices. Surprisingly, they lead to different critical KMSW step distributions and hence to different directed-distance exponents.

\smallskip

\noindent\emph{Plane bipolar posets counted by edges.}
Let $q_{\mathrm e}$ be the unique solution in $(0,1)$ of $q_{\mathrm e}^4=(1-q_{\mathrm e})^3$, and set $\Omega^{\mathrm e}:=\{\omega^{\mathrm e}_{a,b}\}$ with
\[
    \omega^{\mathrm e}_{a,b}
    =
    q_{\mathrm e}^{a+b} \mathbf{1}_{\{a\geq 2,\ b\geq 2\}}.
\]
For fixed numbers of edges and fixed left and right boundary lengths, the resulting $\Omega^{\mathrm e}$-weighted measure is precisely the uniform measure on plane bipolar posets. Indeed, if the map has $n$ edges and left and right boundary lengths $\ell$ and $r$, respectively, then $\prod_f q_{\mathrm e}^{a_f+b_f}=q_{\mathrm e}^{2n-\ell-r}$, which is constant over all such maps. Moreover, the normalization condition~\eqref{eq:ass-weights-2} is satisfied thanks to our definition of $q_{\mathrm e}$.
The corresponding KMSW step distribution is
\[
    \nu_{\mathrm e}(1,-1)=c_{\mathrm e}, \qquad \nu_{\mathrm e}(-x,y)
    =
    c_{\mathrm e}q_{\mathrm e}^{x+y+2}, \quad x,y\geq 1,
\]
where $c_{\mathrm e}=\frac{1}{2-q_{\mathrm e}}$. Hence, $\rho_{\mathrm e}=-\frac{2-q_{\mathrm e}}{2}\approx -0.725$ and $\gamma_{\mathrm e}=\left(\frac{4}{\pi}\arccos\left(\frac{2-q_{\mathrm e}}{2}\right)\right)^{1/2}\approx 0.983$. 
In the aforementioned forthcoming paper~\cite[Theorem 1.15]{bgsp-Tightness-directed}, we prove that the $\mathrm{LDP}$-diameter of a uniform plane bipolar poset with $n$ edges grows as $n^{\alpha_{\mathrm e}+o(1)}$ in probability, where
\[
    \alpha_{\mathrm e}=\frac{1}{\dimL(\gamma_{\mathrm e})}=\frac{1}{2-\frac{2}{\pi}\arccos\left(\frac{2-q_{\mathrm e}}{2}\right)}\approx 0.659.
\]

\smallskip

\noindent\emph{Plane bipolar posets counted by vertices and plane permutations.}
The uniform measure on plane bipolar posets with a fixed number of vertices is not literally one of the fixed-edge measures introduced above, since the number of edges is allowed to vary. Nevertheless, it has an exact KMSW description associated with another admissible choice of weights. Let $q_{\mathrm v}:=\frac{3-\sqrt 5}{2}$ and set
\[
    \omega^{\mathrm v}_{a,b}
    =
    \frac{q_{\mathrm v}^{a+b-2}}{1-q_{\mathrm v}} \mathbf{1}_{\{a\geq 2,\ b\geq 2\}}.
\]
Then the associated step distribution is
\[
    \nu_{\mathrm v}(1,-1)=1-q_{\mathrm v},
    \qquad
    \nu_{\mathrm v}(-x,y)=q_{\mathrm v}^{x+y}, \quad x,y\geq 1.
\]
To see the connection with the uniform fixed-vertex model, we use the fact that under the KMSW bijection every vertex different from the source and the sink corresponds to a $(1,-1)$ step. Consider a walk with $N$ such steps and fixed endpoint corresponding to left and right boundary lengths $\ell$ and $r$ (i.e.\ starting at $(0,r-1)$ and ending at $(\ell-1,0)$). If its face-steps are $(-x_j,y_j)_{j\in\mcl{J}}$, then the endpoint condition gives
\[
    \sum_{j\in\mcl{J}} x_j=N-\ell+1,
    \qquad
    \sum_{j\in\mcl{J}} y_j=N-r+1,
\]
and therefore $\sum_{j\in\mcl{J}}(x_j+y_j)=2N-\ell-r+2$. The probability of such a walk under $\nu_{\mathrm v}$ is consequently
\[
    (1-q_{\mathrm v})^N q_{\mathrm v}^{\sum_{j\in\mcl{J}}(x_j+y_j)}
    =
    (1-q_{\mathrm v})^N q_{\mathrm v}^{2N-\ell-r+2},
\]
which depends only on $N$, $\ell$, and $r$. Thus, conditionally on the number of $(1,-1)$ steps and the boundary data, the associated map is a uniform plane bipolar poset with a fixed number of vertices.

The finite conditioning here is by the number of $(1,-1)$ steps rather than by the total number of KMSW steps, so it is not directly one of the finite-size conditionings considered in our results. However, the associated critical infinite map is a model in our framework. For this model, we have $\rho_{\mathrm v}=-\frac{2-q_{\mathrm v}}{2}=-\frac{1+\sqrt 5}{4}=-\cos\left(\frac{\pi}{5}\right)$ and $\gamma_{\mathrm v}=\frac{2}{\sqrt 5}$. Hence, $\frac{1}{\dimL(\gamma_{\mathrm v})}\stackrel{\eqref{eq:alpha-beta-parameters}}{=}\frac{1}{2-\frac{1}{2}\left(\frac{2}{\sqrt 5}\right)^2}=\frac{5}{8}$.
As shown in~\cite{fusy2024enumeration}, plane permutations of size $n$ are in bijection with plane bipolar posets with $n+2$ vertices. Here, a plane permutation is a permutation that avoids the vincular pattern $2\underline{14}3$. 

In the aforementioned forthcoming paper~\cite[Theorem 1.16]{bgsp-Tightness-directed}, we prove that both the $\mathrm{LDP}$-diameter of a uniform plane bipolar poset with $n$ vertices and the length of the longest increasing subsequence of a uniform plane permutation of size $n$ grow as $n^{5/8+o(1)}$ in probability. Thus, the exponent $5/8=0.625$ for uniform posets with a fixed number of vertices is strictly smaller than the exponent $\alpha_{\mathrm e}\approx0.659$ for uniform posets with a fixed number of edges.

\subsection{Directed distances in size-\texorpdfstring{$n$}{n} KMSW cells
  for \texorpdfstring{$\gamma=0$}{gamma = 0} and causal maps} 
\label{sec-cell-gammazero-intro}

This section considers the case when the assumption in~\eqref{eq:ass-weights-3} does not hold (but we still assume \eqref{eq:ass-weights-1} and \eqref{eq:ass-weights-2}). That is, in this section, we fix a collection of weights $\Omega^{0}=(\omega^{0}_{a,b})_{a,b\geq 1}$  such that if $\omega^{0}_{a,b}\neq 0$, then $a=b$. 

Then, the distribution in \eqref{eq:nu-distrib} becomes
\begin{equation}\label{eq:nu-distrib-deg}
    \nu^{0}(x,y)=
    \begin{cases}
    c \, \omega^{0}_{h+1,h+1}, & \text{if } (x,y)=(-h,h) \text{ with $h\geq 0$ }, \\
    c, & \text{if } (x,y)=(1,-1).
    \end{cases}
\end{equation}
where
$c=\left(1+\sum_{h\geq 1}\omega^{0}_{h,h}\right)^{-1}<\infty$. But in this case $\rho\stackrel{\eqref{eq:rho-corr}}{=}-1$ and $\gamma=0$. For convenience, we denote by $\mcl H$ the set of $h\geq 1$ such that $\omega^{0}_{h,h}>0$.

Hence, the random walk $\mcl Z^{0}=(\mcl L^{0}, \mcl R^{0}) : \BB Z\to\BB Z^2$ with i.i.d.\ increments distributed as  in \eqref{eq:nu-distrib-deg}, is just a pair of centered random walks with $\mcl L^{0}=-\mcl R^{0}$. The corresponding infinite $\Omega^{0}$-weighted bipolar-oriented planar map $M^{0}_{-\infty,\infty}$ produced by the KMSW procedure has only $(h,h)$-faces with $h\in\mcl H$. These maps are closely related to the causal maps studied, for instance, in \cite{chn-causal, ambjorn1998non}; see Remark~\ref{rmk:causal} for additional details.

Directed distances in finite cells of $M^{0}_{-\infty,\infty}$ are of order $n^{1/2}$ for both shortest and longest directed distances, as shown by the next result.

\begin{prop}\label{prop:gammazero-cell}
    Let $M^{0}_{0,n}$ be the directed map (with missing edges) obtained by applying the KMSW procedure of Definition~\ref{def-kmsw} to the walk $\mcl Z^{0}|_{[0,n]}$, i.e., $M^{0}_{0,n}$ is the $\gamma=0$ version of the size-$n$ KMSW cells studied in Section~\ref{sec-cell-intro}. 
    Set
    \begin{align*}
        \op{diam}_{\mathrm{L}}(M^{0}_{0,n})
        &:=
        \sup_{x,y\in \mcl V(M^{0}_{0,n})}
        \Big\{
        \op{LDP}_{M^{0}_{0,n}}(x,y)
        \Big\},\\
        \op{diam}_{\mathrm{S}}(M^{0}_{0,n})
        &:=
        \sup_{\substack{x,y\in \mcl V(M^{0}_{0,n}):\\
        \op{SDP}_{M^{0}_{0,n}}(x,y)<\infty}}
        \Big\{
        \op{SDP}_{M^{0}_{0,n}}(x,y)
        \Big\},
    \end{align*}
    where we recall that
    $\op{LDP}_{M^{0}_{0,n}}(x,y)=-\infty$ and $\op{SDP}_{M^{0}_{0,n}}(x,y)=\infty$ if there is no directed path
    in $M^{0}_{0,n}$ from $x$ to $y$.
    Then
    \begin{equation}\label{eq:scaling-donsk}
        \frac{\op{diam}_{\mathrm{L}}(M^{0}_{0,n})}{n^{1/2}}
        =
        \frac{\op{diam}_{\mathrm{S}}(M^{0}_{0,n})}{n^{1/2}}
        \xlongrightarrow[]{\mathrm{d}}
        \sigma_L^{0}
        \sup_{t\in[0,1]}
        \left(
            B_t-\inf_{s\in[0,t]}B_s
        \right),
    \end{equation}
    where $B$ is a standard Brownian motion and $\sigma_L^{0}$ is computed from $\nu^{0}$ as in \eqref{eq:exp-var-coord}.
\end{prop}

\subsection{The directed \texorpdfstring{$\gamma$}{gamma}-LQG metric}
\label{sect:directed-LQG}

In \cite[Section 2.3]{bg-bipolar-directed} we proposed the following conjecture for a continuum notion of directed $\gamma$-LQG metric.

\begin{figure}[ht!]
\begin{center}
\includegraphics[width=0.4\textwidth]{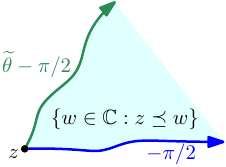}  
\includegraphics[width=0.55\textwidth]{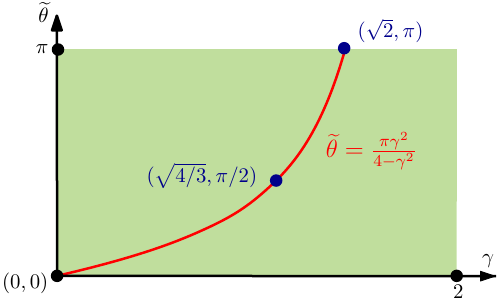}  
\caption{
\textbf{Left:} The blue region is the set of points reachable by directed paths started from $z$ for the hypothetical directed LQG metric. The colored curves are flow lines (in the sense of Imaginary Geometry~\cite{ig4}) of a whole-plane GFF, with angles $-\pi/2$ and $\wt\theta-\pi/2$.
\textbf{Right:} Graph of the possible parameter values for the directed LQG metrics. 
The curve $\wt \theta=\frac{\pi \gamma^2}{4-\gamma^2}$ should correspond to the scaling limit of directed distances in random weighted bipolar-oriented planar maps (i.e., the setting considered in this paper). \label{fig-directed-lqg-graph}}  
\end{center}
\end{figure}

Let $\gamma \in (0,2)$ and $\wt\theta \in (0,\pi]$. We say that a path $P : [a,b] \to\BB C$ is $(\gamma,\wt\theta)$-\textbf{directed} if $P(s) \preceq P(t)$ for each $s,t\in [a,b]$ with $s < t$, where $\preceq$ is defined as follows. Let $\Psi$ be a whole-plane Gaussian free field (GFF).  For every $z,w\in \BB C$, we say that $z\preceq w$ if $w$ is contained in the region bounded by two $\gamma^2$-flow lines\footnote{They are each SLE$_{\gamma^2}(2-\gamma^2)$ curves.} of $\Psi$ started from $z$ of angles $-\pi/2$ and $\wt\theta - \pi/2$, respectively (in the sense of Imaginary Geometry~\cite{ig4}); see the left-hand side of Figure~\ref{fig-directed-lqg-graph}.
We note that, in general, $\preceq$ is not a partial order on $\BB C$ since there can exist pairs of distinct points $z,w\in \BB C$ such that $z\preceq w$ and $w\preceq z$.

Let $\Phi$ be the field of a $\gamma$-quantum cone, sampled independently of $\Psi$. For fixed $\gamma$ and $\wt\theta$, the metrics in the following conjecture are expected to be measurable functions of $(\Phi,\Psi)$: the field $\Phi$ and the parameter $\gamma$ determine the LQG geometry, while $\Psi$ determines which paths are $(\gamma,\wt\theta)$-directed. 

\begin{conj}[{\cite[Conjecture 2.2]{bg-bipolar-directed}}]\label{conj-directed}
For each $\gamma \in (0,2)$ and $\wt\theta \in (0,\pi)$, there exist two distinct random functions $\frk L_\Phi^{\op{LDP}}$ and $\frk L_\Phi^{\op{SDP}}$, called the \textbf{longest-path and shortest-path directed LQG metrics}, where for each $z,w\in \BB C$, the distance $\frk L_\Phi^{\op{LDP}}(z,w)$ (resp.\ $\frk L_\Phi^{\op{SDP}}(z,w)$) is a limit of regularized versions of the longest (resp.\ shortest) $\gamma$-LQG length of a $(\gamma,\wt\theta)$-directed path from $z$ to $w$. 
In the case when $\gamma=\sqrt{4/3}$ and $\wt \theta=\pi/2$, these directed LQG metrics describe the scaling limits of longest and shortest directed paths, respectively, in uniform bipolar-oriented triangulations.
\end{conj}

Directed LQG metrics should have additional ``solvability'' properties in the special case when
\eqb  \label{eqn-special-theta}
\wt\theta = \wt\theta_*(\gamma) := \frac{\pi \gamma^2}{4-\gamma^2} .
\eqe  
See \cite[Remark 2.3]{bg-bipolar-directed} for more explanations. That remark also explains why we expect the following.  

\begin{conj}
    After suitable scalings, the longest and shortest directed distances in the infinite $\Omega$-weighted bipolar-oriented planar map with parameter $\gamma$ (the ones studied in this paper) converge to the longest-path and shortest-path directed LQG metrics of Conjecture~\ref{conj-directed} with parameters $(\gamma,\wt\theta_*(\gamma))$.
\end{conj}

The results in Section~\ref{sec-finite-intro} also provide clear evidence that the exponents $\dimL(\gamma)$ and $\dimS(\gamma)$ in \eqref{eq:alpha-beta-parameters} should be the scaling dimensions of discretizations of the conjectural longest and shortest directed $\gamma$-LQG metrics for $\gamma\in(0, \sqrt{2})$ and $\wt\theta=\wt\theta_*(\gamma)$. 

Moreover, in~\cite{bgw-directed-spanning}, we studied shortest directed distances in planar maps decorated by a spanning tree, which are known to be in the $\gamma$-LQG universality class with $\gamma = \sqrt 2$. In that work, we showed that the analogous results of the current paper hold with $\dimS:=2+\frac{\gamma^2}{2}=3$.

\begin{conj}\label{conj:up-to-sqrt2}
Let $\wt\dimL(\gamma)$, for $\gamma \in (0,\sqrt{2})$,  and $\wt\dimS(\gamma)$, for $\gamma \in (0,\sqrt{2}]$, denote the scaling dimensions of discretizations of the conjectural longest and shortest directed $\gamma$-LQG metrics with $\wt\theta = \wt\theta_*(\gamma)$ as in \eqref{eqn-special-theta}, defined so that scaling LQG area by a factor $C$ scales longest directed path distances by $C^{1/\wt\dimL(\gamma)}$ and shortest directed path distances by $C^{1/\wt\dimS(\gamma)}$. Then
\begin{equation*}
    \wt\dimL(\gamma)=\dimL(\gamma)=2-\frac{\gamma^2}{2}
    \qquad\text{and}\qquad
    \wt\dimS(\gamma)=\dimS(\gamma)=2+\frac{\gamma^2}{2}.
\end{equation*}
\end{conj}

\section{Proof techniques}\label{Sect:proof-techniques}

As we have already emphasized, the central new input in this paper is Theorem~\ref{thm-busemann-tail}, which has a proof substantially different from that of the analogous statement in \cite[Theorem 1.8]{bg-bipolar-directed} and requires new ideas. The earlier arguments rely in an essential way on certain features that are no longer available in our more general setting. Concretely:

\begin{itemize}
\item The uniform bipolar-oriented triangulations considered in \cite{bg-bipolar-directed} satisfy a symmetry property~\cite[Proposition 5.9]{bg-bipolar-directed} that is indispensable for identifying the critical exponents in that setting (see Problem~\ref{item:probA} for additional explanations). This symmetry is absent in the general model studied here, and the previous strategy breaks down without it.
\item The techniques developed in \cite[Section 6]{bg-bipolar-directed} can only lead to rational exponents (see Problem~\ref{item:probB} for additional explanations). In contrast, our results yield irrational exponents whenever $\gamma^2$ is irrational, which cannot be accessed by the earlier method.
\end{itemize}

We now describe the new approach that allows us to obtain the tail estimates appearing in Theorem~\ref{thm-busemann-tail}. The proofs for the $\op{LDP}$ and $\op{SDP}$ cases are similar (even though the $\op{SDP}$ case has some additional technical difficulties that we will mention later), so we will present them in parallel. Whenever we give a double reference for a certain result, the first reference is for the $\op{LDP}$ case and the second reference is for the $\op{SDP}$ case.  

\medskip

Our first new idea is to consider an additional Busemann function 
\[\mathcal Y : \mathbb Z_{\geq 0} \to \mathbb Z\] 
defined along the
leftmost directed path from the boundary vertex $x_0$ of $M_{0,\infty}$
(see the green path on the right-hand side of  Figure~\ref{fig-bipolar}). This new Busemann function $\mathcal Y$ enjoys similar properties to the Busemann function $\mathcal X$; in particular, it has i.i.d.\ increments (see Proposition~\ref{prop-busem-vert} for more details). We will clarify in a moment why it is necessary to consider $\mathcal Y$  (see the solution to Problem~\ref{item:probA} below).

Thanks to a standard Tauberian-type result (see Lemmas~\ref{lem:laplace-to-tail}~and~\ref{lem:laplace-to-tail-2}), the claims in \eqref{eq:tail-LDP-1} and \eqref{eq:asympt-SDP-1} of Theorem~\ref{thm-busemann-tail} immediately follow from the asymptotic expansions for the Laplace transforms in Propositions~\ref{prop:main-LDP}~and~\ref{prop:main-SDP}, which we now state. (The remaining claims in Theorem~\ref{thm-busemann-tail} are simple to establish once \eqref{eq:tail-LDP-1} and \eqref{eq:asympt-SDP-1} are settled, so we omit these explanations for brevity.)

\subsection{Laplace transform expansions for the LDP case}\label{sect:LDP-main-res}

Thanks to Item~\ref{item-busemann-pos}~of~Proposition~\ref{prop-busemann-property} and Proposition~\ref{prop-busem-vert}, we know that both $\mcl X(1)=\mcl X(1) - \mcl X(0)$ and $\mcl Y(1)=\mcl Y(1) - \mcl Y(0)$ are supported on $\mathbb{Z}_{\le -1}$. 
We introduce the characteristic functions
\begin{align}
G(t):=\BB E[e^{-it \mcl X(1)}]\quad\text{and}\quad H(t):=\BB E[e^{-it \mcl Y(1)}],\qquad t\in\mathbb{R},\notag
\end{align}
and the Laplace transforms
\begin{align}\label{eq:laplace-g-LDP}
    \Psi(y):=G(iy)\quad\text{and}\quad
    \Phi(y):=H(iy), \qquad y\in\mathbb{R}_{\geq 0}.
\end{align}
We prove the following two asymptotic expansions.

\begin{prop}[Laplace expansions for the LDP case]\label{prop:main-LDP}
There exists a constant $\cl\in\mathbb{R}_{>0}$ such that  
\begin{align}
   &\Psi(y) = 1-\cl\,y^{\dimL/2}\,(1+o(1))
  \quad\text{as }y\downarrow 0,\label{eq:power-asymptotic}\\
  &\Phi(y) = 1-\frac{\sigma_R}{\sigma_L}\cl\,y^{\dimL/2}\,(1+o(1))
  \quad\text{as }y\downarrow 0,\label{eq:power-asymptotic-2}
\end{align}
where $\dimL$ is as in \eqref{eq:alpha-beta-parameters} and $\sigma_L$ and $\sigma_R$ are as in \eqref{eq:exp-var-coord}.
\end{prop}

\begin{remark}\label{rmk:rel-cl-CL}
    As we will see in Section~\ref{sect:tails-LDP}, the constant $\cl$ in Proposition~\ref{prop:main-LDP} is related to the constant $c_{\mathrm{L}}=c_{\mathrm{L}}(\Omega)$ in Item~\ref{item-busemann-tail-LDP} of Theorem~\ref{thm-busemann-tail} by the relation $c_{\mathrm{L}} = \frac{\cl}{\Gamma(1-\dimL/2)}$.
\end{remark}

The asymptotic behavior of these Laplace transforms is the key input to derive all the tail estimates in Item~\ref{item-busemann-tail-LDP} of Theorem~\ref{thm-busemann-tail}; see Section~\ref{sect:tails-LDP}.

\subsection{Laplace transform expansions for the SDP case}\label{sect:SDP-main-res}

Thanks to Item~\ref{item-busemann-pos}~of~Proposition~\ref{prop-busemann-property} and Proposition~\ref{prop-busem-vert}, we know that both $\mcl X(1)=\mcl X(1) - \mcl X(0)$ and $\mcl Y(1)=\mcl Y(1) - \mcl Y(0)$ are supported\footnote{Note that the support of $\mcl X(1)$ and $\mcl Y(1)$ differs in the LDP and SDP cases. In particular, in the SDP case, the support of $\mcl X(1)$ and $\mcl Y(1)$ contains both negative and positive values, which makes parts of the proof in Section~\ref{sect-sdp-case} more technically involved.} on $\mathbb{Z}_{\ge -1}$.
We introduce the following characteristic functions
\begin{align}
G(t)   := \BB E [e^{it \mcl X(1)}]\quad\text{and}\quad H(t)   := \BB E [e^{it \mcl Y(1)}], \qquad t\in\BB R,
\end{align}
and the Laplace transforms
\begin{align}\label{eq:laplace-g-SDP}
    \Psi(y):=G(iy)\quad\text{and}\quad 
    \Phi(y):=H(iy), \qquad y\in\BB R_{\geq 0}.
\end{align}
We prove the following asymptotic expansions.

\begin{prop}[Laplace expansions for the SDP case]\label{prop:main-SDP}
There exists a constant $\cs\in\mathbb{R}_{>0}$ such that  
\begin{align}
   &\Psi(y) = 1+\cs\,y^{\dimS/2}+ o(y^{\dimS/2})
  \quad\text{as }y\downarrow 0,\label{eq:power-asymptotic-SDP}\\
  &\Phi(y) = 1+\frac{\sigma_R}{\sigma_L}\cs\,y^{\dimS/2}+ o(y^{\dimS/2})
  \quad\text{as }y\downarrow 0,\label{eq:power-asymptotic-SDP-2}
\end{align}
where $\dimS$ is as in \eqref{eq:alpha-beta-parameters} and $\sigma_L$ and $\sigma_R$ are as in \eqref{eq:exp-var-coord}.
\end{prop}

\begin{remark}\label{rmk:rel-cs-CS}
    As we will see in Section~\ref{sect:tails-sdp}, the constant $\cs$ in Proposition~\ref{prop:main-SDP} is related to the constant $c_{\mathrm{S}}=c_{\mathrm{S}}(\Omega)$ in Item~\ref{item-busemann-tail-SDP} of Theorem~\ref{thm-busemann-tail} by the relation $c_{\mathrm{S}} = \cs\,\frac{(\dimS/2-1)}{\Gamma(2-\dimS/2)}$
\end{remark}

As before, the asymptotic behavior of these Laplace transforms is the key input to derive all the tail estimates in Item~\ref{item-busemann-tail-SDP} of Theorem~\ref{thm-busemann-tail}; see Section~\ref{sect:tails-sdp}.

\subsection{A new Busemann function and a complex analysis result}\label{sect:proof-tecn-a-b}

We now explain how we obtain Propositions~\ref{prop:main-LDP}~and~\ref{prop:main-SDP}. There are two main difficulties in extending the approach of \cite{bg-bipolar-directed} to our general setting.

\refstepcounter{problem}
\paragraph{Problem \theproblem: the loss of a symmetry.}\label{item:probA}
In~\cite{bg-bipolar-directed}, we considered the distribution
\[
    g(k)
    :=
    \BB P\left(\mathcal X(1)-\mathcal X(0)=k\right)
\]
together with
\[
    f(k)
    :=
    \BB P\left(\mathcal X(0)-\mathcal X(-1)=k\right),
\]
i.e.\ the distribution of the increments of the Busemann function $\mathcal X$ along the boundary to the west of the edge $\lambda_0$. An additional symmetry available in that setting (recall Remark~\ref{rmk:sim-not}) made it possible to derive a system of equations for the characteristic functions $G$, $F_+$, and $F_-$, where after normalizing the total mass into $1$, $F_+$ and $F_-$ are the characteristic functions associated with $(f(k))_{k\geq 0}$ and $(f(k))_{k<0}$, respectively. This symmetry is not available in our general setting, and the system of equations used in~\cite{bg-bipolar-directed} does not appear to admit a simple generalization.

\paragraph{Solution to Problem~\ref{item:probA}: a new Busemann function.}
Our first key new idea is to introduce the Busemann function $\mathcal Y$ along the leftmost directed path from the boundary vertex $x_0$ of $M_{0,\infty}$; see the green path on the right-hand side of Figure~\ref{fig-bipolar}. We use $\mathcal Y$ to derive, in Section~\ref{sect:equations}, a new functional equation which replaces the system of equations used in~\cite{bg-bipolar-directed}.

We briefly explain the main idea of the derivation. Let $M_{1,\infty}$ be the submap of $M_{0,\infty}$ explored by the KMSW procedure after time $1$. Since
\[
    (M_{1,\infty},\lambda_{1}) \eqD (M_{0,\infty},\lambda_{0}),
\]
the Busemann functions $\mathcal X^1$ and $\mathcal Y^1$ associated with $M_{1,\infty}$ have the same laws as $\mathcal X$ and $\mathcal Y$, respectively. We consider
\[
    \mathcal X(1)-\mathcal Y(1)
    =
    \bigl(\mathcal X(1)-\mathcal X(0)\bigr)
    -
    \bigl(\mathcal Y(1)-\mathcal Y(0)\bigr).
\]
By Proposition~\ref{prop-busem-vert}, the two increments on the right-hand side are independent. We then compute the law of $\mathcal X(1)-\mathcal Y(1)$ in a second way, by conditioning on the first step of the KMSW encoding walk.

The main input for this computation is a careful decomposition of certain submaps of $M_{0,\infty}$ into independent pieces; see Proposition~\ref{prop:red-line-decomposition} and Figure~\ref{fig-geo-slice-2}. This decomposition allows us, conditionally on the geometry revealed by the KMSW walk, to express the relevant Busemann differences in terms of independent increments of copies of $\mathcal X$ and $\mathcal Y$. Combining the different possibilities for the first KMSW step yields a single recursive relation involving
\[
    g(k)
    :=
    \BB P\left(\mathcal X(1)-\mathcal X(0)=k\right)
    \quad\text{ and }
    \quad
    h(k)
    :=
    \BB P\left(\mathcal Y(1)-\mathcal Y(0)=k\right).
\]
Remarkably, the contributions associated with the different possible first steps combine into a particularly simple relation. Multiplying this recursive relation by $e^{-itk}$ in the LDP case or by $e^{itk}$ in the SDP case and summing over $k$ gives the functional equation of Proposition~\ref{prop:funct-equations}, we obtain that for any $t\in\BB{R}$ sufficiently close to $0$,
\begin{align}\label{eq:fun-eq}
    \BB E\left[\overline G(t)^{R} H(t)^{-L}\right]=1,\text{ for the LDP case},\quad\text{and}\quad
    \BB E\left[ G(t)^{R} \overline H(t)^{-L}\right]=1,\text{ for the SDP case,}
\end{align}
where we recall that $(L,R)\sim\nu$. The derivation of this functional equation is substantially different from the argument in~\cite{bg-bipolar-directed} and is one of the main new ideas of the present paper.

\refstepcounter{problem}
\paragraph{Problem \theproblem: identifying the critical exponents.}\label{item:probB}
Even after obtaining a functional equation, two difficulties remain. First, in each of the LDP and SDP cases, we have only a \emph{single} functional equation~\eqref{eq:fun-eq} relating the two unknown functions $G(t)$ and $H(t)$, so it is not a priori clear that this equation contains enough information to determine their asymptotic behavior. Second, the asymptotic analysis from~\cite[Section 6]{bg-bipolar-directed} cannot be used in our general setting. Indeed, the equations considered there involve only integer powers of $F_-$, $F_+$, and $G$, together with analytic functions of $t$, which can be expanded in integer powers of $t$. Comparing leading-order terms therefore leads to relations of the form
\[
    n\alpha=m,
    \qquad n,m\in\BB Z_{\geq 1},
\]
where $\alpha$ is the exponent to be determined. Such an approach can only produce rational values of $\alpha$, whereas the exponents appearing in our general setting need not be rational. 

\paragraph{Solution to Problem~\ref{item:probB}: a complex-analytic approach.}
We now explain how we overcome Problem~\ref{item:probB}; the strategy explained here is made rigorous in Section~\ref{sect-ldp-case} for the $\op{LDP}$ case and in Section~\ref{sect-sdp-case} for the $\op{SDP}$ case. 
Writing
\begin{equation*}
    \epbar(t):=1-\overline G(t)=1- G(-t)
\quad\text{and}\quad
\delta(t):=1-H(t),
\end{equation*}
an asymptotic analysis of the functional equation~\eqref{eq:fun-eq} involving $G(t)$ and $H(t)$ shows that (Propositions~\ref{prop:asympt-ratio-LDP}~and~\ref{prop:asympt-ratio-SDP})
\[
\frac{\epbar(t)}{\delta(t)}\to
\begin{cases}
		\lambda & \text{as } t\downarrow 0,\\[4pt]
        \overline{\lambda}  & \text{as } t\uparrow 0,
	\end{cases}
\]
where $\lambda=\lambda(\Omega)$ is one of the two solutions to the polynomial equation
\begin{equation}\label{eq:wieufgvbweuofhpqweijf}
    \frac{\sigma_R^2}{2}\lambda^2-\rho\,\sigma_L\sigma_R\lambda+\frac{\sigma_L^2}{2}=0.
\end{equation}
(The asymptotics shown here are the ones for the LDP case; the SDP case is only slightly different; see Proposition~\ref{prop:asympt-ratio-SDP}.)
This implies (see \eqref{eq:defn-arg} below for our convention for $\arg$):
\begin{equation}\label{eq:bnd-beah-clean}
\arg\left(\frac{\epbar(t)}{\delta(t)}\right)\to
\begin{cases}
\arg(\lambda)\quad &\text{as } t\downarrow 0,\\[3pt]
-\arg(\lambda)\quad &\text{as } t\uparrow 0,
\end{cases}
\end{equation}
and
\begin{equation}\label{eq:bnd-beah-clean-2}
\frac{|\epbar(t)|}{|\delta(t)|}
\to
\frac{\sigma_L}{\sigma_R}
\qquad \text{as } t\to 0.
\end{equation}
To go from \eqref{eq:bnd-beah-clean} and \eqref{eq:bnd-beah-clean-2} to the asymptotic expansion for the Laplace transforms $\Psi(y)$ and $\Phi(y)$ in Propositions~\ref{prop:main-LDP} and~\ref{prop:main-SDP}, we use a complex-analytic approach.

\medskip

\noindent\emph{Step 1: Holomorphic extensions in the upper half-plane.} Since $\mcl X(1)$ and $\mcl Y(1)$ are supported on $\mathbb{Z}_{\le -1}$ in the LDP case and on $\mathbb{Z}_{\ge -1}$ in the SDP case (Item~\ref{item-busemann-pos}~of~Proposition~\ref{prop-busemann-property} and Proposition~\ref{prop-busem-vert}),
one can show that 
\[
\epbar(z):=1-\overline G(z)
 \quad\text{and}\quad 
\delta(z):=1-H(z)
\]
are actually both well-defined and are respectively antiholomorphic and holomorphic in the upper half-plane $\BB{H}^+$ (Lemma~\ref{lem:extension-strip}). In particular, for $y>0$, 
\[\Psi(y)=G(iy)=1-\varepsilon(iy)\quad\text{and}\quad \Phi(y)=H(iy)=1-\delta(iy).\]
Holomorphicity will help us to extract the asymptotic behavior of $\epbar(iy)$ and $\delta(iy)$ as $y\downarrow 0$ from the boundary information in \eqref{eq:bnd-beah-clean} and \eqref{eq:bnd-beah-clean-2}. One difficulty is that the functional equation~\eqref{eq:fun-eq} we have for $G(t)$ and $H(t)$ (equivalently, for $\epbar(t)$ and $\delta(t)$) holds \emph{only} on the real line, even though $\epbar(z)$ and $\delta(z)$ are well-defined on the upper-half plane $\BB{H}^{+}$.

\smallskip

\noindent\emph{Step 2: Logarithmic reduction.} Fix a branch of the logarithm, denoted by $\Log$, so that
$\varepsilon(z)$ and $\delta(z)$ do not cross the branch cut near $0$.\footnote{This is the point where the $\op{LDP}$ and $\op{SDP}$ proofs differ the most. Indeed, it is quite simple to show that $\varepsilon(z)$ and $\delta(z)$ do not cross a well-chosen branch cut of the logarithm near $0$ in the $\op{LDP}$ case, but this is not the case for the $\op{SDP}$ case. In the latter case, we actually have to consider abstract logarithms $\Logeps$ and $\Logdel$; see Section~\ref{sect:log-choices} for more details.}
Let $D^+:=\{z\in \overline{\BB H}^+:0<|z|<\rad\}$ and define
\begin{align*}
  &T_1(z) := \Log \ep(z)+\Log \delta(z) - 2\alpha\Log(-iz),\quad z\in D^+,\\
  &T_2(z) := \Log \ep(z)-\Log \delta(z) - \log\left(R\right),\qquad\quad\,\,\,\, z\in D^+,\label{eq:defn-T2-LDP}
\end{align*}
with $\alpha\in\BB R$ and $R>0$ to be determined soon. We explain why these two functions are of interest.
One can show that $T_1$ and $T_2$ are holomorphic in a neighborhood of zero in $\mathbb H^+$ and continuous up to the boundary away from the origin.
Write
\[
T_1(z)=U_1(z)+i\,V_1(z),\quad\text{and}\quad T_2(z)=U_2(z)+i\,V_2(z),
\]
with $U_j,V_j$ harmonic conjugates. A direct computation gives
\begin{equation*}
  U_1(iy)
  = \re T_1(iy)
  = \log (|\ep(iy)\delta(iy)|) - 2\alpha\log y,
\end{equation*}
and
\begin{equation*}
  U_2(iy)
  = \re T_2(iy)
  =
  \log (|\ep(iy)|/ |\delta(iy)|)-\log\left(R\right).
\end{equation*}
Hence, if we manage to show that $U_1(iy)$ converges to a constant as $y\downarrow 0$ and $U_2(iy)$ converges to zero as $y\downarrow 0$,
then exponentiation yields
\[
|\varepsilon(iy)\delta(iy)|=c''\,y^{2\alpha}(1+o(1))
\qquad\text{and}\qquad
\frac{|\varepsilon(iy)|}{
|\delta(iy)|}=R (1+o(1)).
\]
Since $\varepsilon(iy)$ and $\delta(iy)$ are real, this would immediately imply, after arguing that $\varepsilon(iy)$ and $\delta(iy)$ have the same sign for small $y$, that there exist constants $c,c'\in\mathbb{R}$ (with $\frac{c}{c'}=R$) such that
\[
\varepsilon(iy) = (c+o(1))\, y^\alpha
\quad\text{and}\quad
\delta(iy) = (c'+o(1))\, y^\alpha,
\]
which is our main goal. In particular, after this, it is not hard to determine which solution $\lambda$ to the polynomial~\eqref{eq:wieufgvbweuofhpqweijf} that \eqref{eq:bnd-beah-clean} holds.

\smallskip 

So, what is left to do is to determine the values of $\alpha$ and $R$ and to show that $U_1(iy)$ converges to a constant as $y\downarrow 0$ and $U_2(iy)$ converges to zero as $y\downarrow 0$; and this should be done using the information in~\eqref{eq:bnd-beah-clean} and \eqref{eq:bnd-beah-clean-2}.

\smallskip

\noindent\emph{Step 3: Boundary control and the correct values of $\alpha$ and $R$.} 
Note that the conditions in~\eqref{eq:bnd-beah-clean} and \eqref{eq:bnd-beah-clean-2} should give us information on $V_1$ and $U_2$. Indeed, on the real axis
\begin{align*}
  V_1(t)
  &= \arg \ep(t) + \arg \delta(t)+\pi\alpha\sgn(t),\\
  U_2(t)
  &= \log (|\ep(t)| / |\delta(t)|)  - \log\left(R\right).
\end{align*}
Recall that we are trying to show that $U_1(i y)$ has a limit as $y \downarrow 0$. Since $U_1$ and $V_1$ are harmonic conjugates, it is natural to guess that the continuity of $U_1$ at the origin is, in some sense, related to the continuity of $V_1$ at the origin.  
Noting that $\arg \varepsilon(t) + \arg \delta(t)\equiv -\arg(\frac{\overline{\varepsilon}(t)}{\delta(t)})\mod 2\pi$, we can deduce from \eqref{eq:bnd-beah-clean} that  $V_1(t)$ has a limit (equal to zero) as $t\to0$ only if
\[
 \alpha = \frac{\arg(\lambda)}{\pi}+ n,\qquad\text{for some $n\in\BB Z$,}
 \]
Since we can also a priori argue that $\alpha\in(0,1)$ in the $\op{LDP}$ case (and $\alpha\in(1,2)$ in the $\op{SDP}$ case), for every one of the two solutions $\lambda$ to the polynomial in \eqref{eq:wieufgvbweuofhpqweijf}, there is only one possible choice of $n$ such that this condition holds.
 
Similarly, we can deduce from \eqref{eq:bnd-beah-clean-2} that $U_2(t)\to 0$ as $t\to0$  only if 
\[
 R=\frac{\sigma_L}{\sigma_R}.
\]
Therefore, we have determined the values of  $\alpha$ and $R$, and we have also proved that $U_2(t) \to 0$ as $t\to0$ and that $V_1(t) \to 0$, but our goal is to prove that $U_1(iy)$ converges to a constant as $y\downarrow 0$ and $U_2(iy)$ converges to zero as $y\downarrow 0$.

\smallskip

\noindent\emph{Step 4: Harmonic extension and a bound on the gradient of $V_1$.}
Some geometric arguments (Lemma~\ref{lem:bound-on-eps})
give the quantitative estimate
\begin{equation}\label{eq:weobnfwebnfiopew}
    |V_1(t)| \le C |t|^{\eta/2}
\qquad \text{for all } t\in(-r_{0},r_{0}).
\end{equation}
where $r_{0}$ is some positive constant. Since $V_1$ is harmonic and not too large in a neighborhood of zero in $\mathbb H^+$, we can approximate it using the Poisson integral representation (see the proof of Proposition~\ref{prop:gradV-general} for more precise assumptions and statements)
\[
V_1(x+iy)
\approx
\frac{1}{\pi}
\int_{\mathbb R}
\frac{y}{(x-t)^2+y^2} \, V_1(t)\, dt.
\]
The boundary estimate~\eqref{eq:weobnfwebnfiopew} then implies
(Propositions~\ref{prop:grad-bound-V1-LDP}
and \ref{prop:grad-bound-V1-SDP})
\[
|\nabla V_1(iy)| \le C y^{\eta/2-1}
\qquad \text{as } y\downarrow0,
\]
where $\eta>0$ is as in \eqref{eq:ass-weights-1}.

\smallskip

\noindent\emph{Step 5: Convergence.}
By the Cauchy--Riemann equations, we have
$|\nabla U_1(z)|=|\nabla V_1(z)|$ for every $z\in\BB H^+$.
Hence
\[
|U_1(iy_2)-U_1(iy_1)|
\le
C\int_{y_1}^{y_2} |\nabla U_1(iy)|\,dy=
C\int_{y_1}^{y_2} |\nabla V_1(iy)|\,dy\le
C\int_{y_1}^{y_2} y^{\eta/2-1}\,dy.
\]
Since $\int_0^1 y^{\eta/2-1}\,dy<\infty$, we conclude that 
$\{U_1(iy)\}_y$ is a Cauchy sequence in $y$, and so it converges as $y\downarrow0$. Another similar argument guarantees that $U_2(iy)\to 0$ as $y\downarrow0$. Hence, we obtain the two limits necessary to complete the proof (recall the end of Step 2).

\section{Notation and preliminary results}

This section sets notation and conventions (Section~\ref{sect:not}) and  
recalls the KMSW procedure and its finite, one-sided infinite, and bi-infinite versions (Section~\ref{sect:KMSW}).

\subsection{Notation and conventions}\label{sect:not}

We set $\BB{H}^+:=\{z\in\BB{C} : \im z > 0\}$ and $\overline{\BB{H}}^+:=\{z\in\BB{C} : \im z \ge 0\}$. We fix the following conventions for the rest of the paper.

\begin{itemize}
    \item The square root function
    $\sqrt{\cdot}:\BB{C}\to\overline{\BB{H}}^+$ is defined by
    \begin{equation}\label{eq:defn-sqrt}
        \sqrt 0 = 0,\qquad
        \sqrt z = \sqrt{r}e^{i\theta/2} \quad\text{whenever } z = re^{i\theta}
        \text{ with } \theta\in[0,2\pi),\ z\neq 0,
    \end{equation}
    so that when restricted to the slit
    plane $\BB{C}\setminus[0,\infty)$, it is holomorphic.

    \item  The argument function
    $\arg:\BB{C}\setminus\{0\}\to(-\pi,\pi]$ is defined by
    \begin{equation}\label{eq:defn-arg}
        \arg z = \theta \quad\text{whenever } z = |z|e^{i\theta}
        \text{ with } \theta\in(-\pi,\pi],\ z\neq 0,
    \end{equation}
    so that it is continuous on the slit
    plane $\BB{C}\setminus(-\infty,0]$.

    \item The (principal) complex logarithm
    $\Log:\BB{C}\setminus\{0\}\to\BB{C}$ is defined by
    \begin{equation}\label{eq:defn-log-princ}
        \Log z := \log|z| + i\,\arg z \quad\text{for } z\neq 0,
    \end{equation}
    where $\log$ denotes the real natural logarithm and $\arg$ is as in the
    previous item. Restricted to $\BB{C}\setminus(-\infty,0]$ the map
    $\Log$ is holomorphic.
\end{itemize}

\subsection{The KMSW procedure}\label{sect:KMSW}

The exposition in this section follows closely~\cite[Section 3.1]{bg-bipolar-directed}, except that we consider general bipolar-oriented maps rather than only triangulations.
Recall that we assume all planar maps in this paper are equipped with an acyclic orientation of their edges and are drawn in the plane with the edges oriented from south-west to north-east. 
 
We write $\mcl V(\frk m)$, $\mcl E(\frk m)$, and $\mcl F(\frk m)$ for the sets of vertices, edges, and non-external faces of $\frk m$, respectively. 
  
\begin{figure}[t]
\begin{center}
\includegraphics[width=1\textwidth]{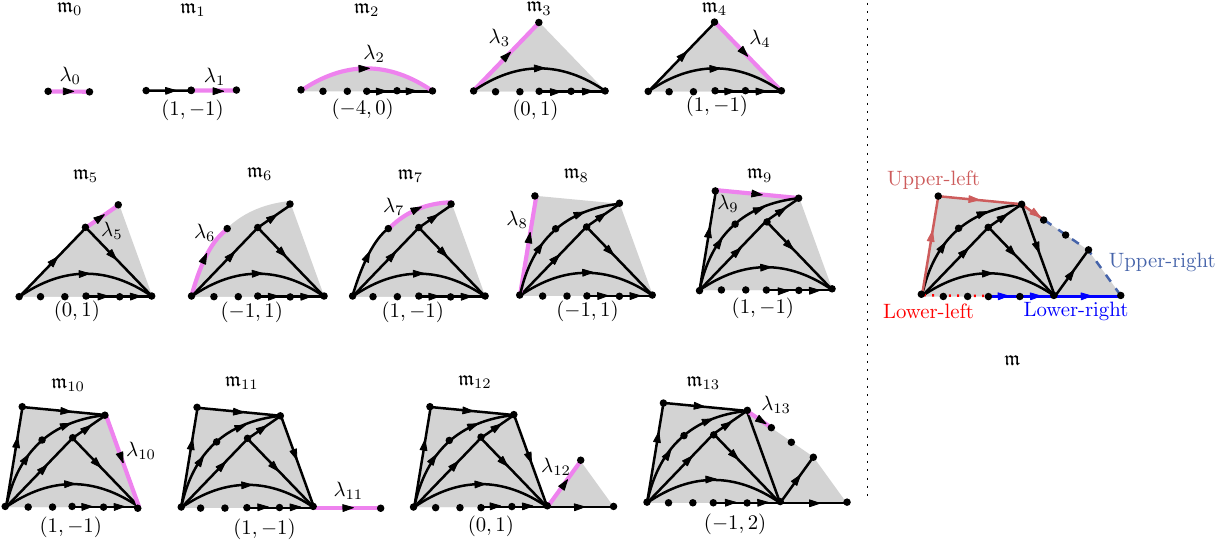}  
\caption{\label{fig-kmsw}  
\textbf{Left:} The directed maps with missing edges $\frk{m}_0,\dots, \frk{m}_{13}$ built from the KMSW procedure for a walk with 13 steps. For convenience, the lower boundary edges are drawn along a horizontal line. The steps of the walk are shown underneath the maps. The active edges $\lambda_{j}$ are shown in violet. All edges are oriented from west to east.
\textbf{Right:} The final map $\frk{m} = \frk{m}_{13}$ with its four special boundary segments shown in different colors. Note that edges along the upper-left and lower-right boundary belong to $\frk{m}$, but edges along the lower-left and upper-right boundary do not.} 
\end{center}
\end{figure}

\begin{defn}\label{defn:planar-map-with-missing-edges}
    A \textbf{planar map with missing edges} is a planar map $\frk m$ with two types of edges: \textbf{missing} and \textbf{non-missing} edges (we often refer to non-missing edges simply as edges). The missing edges are always on the boundary of the external face of $\frk m$ and are \emph{not} considered to be part of $\mcl E(\frk m)$. 
    A \textbf{directed planar map with missing edges}  is a planar map $\frk m$ with missing edges equipped with an orientation of the edges in $\mcl E(\frk m)$ that is acyclic. In particular, missing edges are \emph{not} oriented.
    See the right-hand side of Figure~\ref{fig-kmsw} for an example.
\end{defn}

The planar maps $\frk m$ with missing edges considered in this paper will always have the boundary of their external face consisting of four (possibly empty)  sets of consecutive all missing or all non-missing edges. When the four sets are all non-empty, they alternate between missing and non-missing types. See again the map on the right-hand side of Figure~\ref{fig-kmsw} for an example.

\begin{defn}\label{defn:bound-edges}
    Given an oriented planar map $\frk m$ with missing edges, make the following definitions (see the map on the right-hand side of Figure~\ref{fig-kmsw}). 
\begin{itemize}
    \item The \textbf{upper-left} (resp.\ \textbf{lower-right}) \textbf{boundary} of $\frk m$ is defined to be the set of edges $e\in\mcl E(\frk m)$ lying on the boundary of the external face of $\frk m$  which are oriented so that the external face of $\frk m$ is  immediately to the left (resp.\ right) of $e$. For all of the maps we consider, the upper-left and lower-right boundaries of $\frk m$ will be (possibly empty) simple directed paths.
    \item The \textbf{upper-right} (resp.\ \textbf{lower-left}) \textbf{boundary} of $\frk m$ is defined to be the set of consecutive \emph{missing} edges $e\notin\mcl E(\frk m)$ between the terminal (resp.\ initial) vertex of the upper-left boundary and the terminal (resp.\ initial) vertex of the lower-right boundary.  
\end{itemize}
When the orientation of  $\frk m$ is bipolar and there are no missing edges, we simply call the upper-left boundary \textbf{left} boundary and the lower-right boundary \textbf{right} boundary.
\end{defn}
Our oriented planar maps (with possibly missing edges) will often have a single distinguished edge on the upper-left boundary of the map, called the \textbf{active edge} of the map. Note that, in particular, the active edge is in $\mcl E(\frk m)$.

\medskip
  
A key tool in the study of bipolar-oriented planar maps is the \textbf{Kenyon-Miller-Sheffield-Wilson (KMSW)} bijection~\cite{kmsw-bipolar}, which encodes a bipolar-oriented planar map by means of a walk on $\BB Z^2$. 
The encoding walk has increments in\footnote{The map obtained via the KMSW procedure in our setting is reflected so that the left and right boundaries are swapped as compared to the map in~\cite{kmsw-bipolar}. 
This is to make it so that the first (resp.\ second) coordinate of the encoding walk corresponds to the left (resp.\ right) boundary length, as in the continuum setting of~\cite{wedges}. Moreover, in this paper, we decided to draw all the maps with the orientation going from west to east (instead of from south to north as in~\cite{kmsw-bipolar}) in order to have horizontal (instead of vertical) boundaries in the figures.
} 
\begin{equation}\label{eq:set-steps}
    \mcl I=\left\{(1,-1)\right\}\cup \left\{(-x,y) : x,y\in \BB Z_{\geq 0} \right\}.
\end{equation}
The following definition explains how to construct a map from a walk. 

\begin{defn}[KMSW procedure] \label{def-kmsw}
Let $\frk Z : [0,n]\cap\BB Z \to\BB Z^2$ be a two-dimensional walk with increments 
\[\frk Z(j) -\frk Z(j-1) \in \mcl I.\] 
The \textbf{KMSW procedure} builds a map $\frk m = \frk m_n$ (possibly with some missing edges), equipped with an acyclic orientation, from $\frk Z$ through the following inductive procedure. See Figure~\ref{fig-kmsw} for an illustration. 

Let $(\frk m_0,\lambda_0)$ be the map consisting of a single directed active edge $\lambda_0$. The only non-empty boundaries of this map are the upper-left and lower-right boundaries (which coincide). We assume that this single edge is drawn in the plane so that it is oriented from west to east. 

Inductively, suppose $j\in [1,n]\cap\BB Z$ and a directed map $(\frk m_{j-1},\lambda_{j-1})$ with an active edge $\lambda_{j-1} \in \mcl E(\frk m_{j-1})$ (and possibly missing edges) have been defined and drawn in the plane so that all its edges are oriented from south-west to north-east. 
We let $(\frk m_j,\lambda_{j})$ be the directed map with an active edge (and possibly missing edges) obtained from $(\frk m_{j-1},\lambda_{j-1})$ as follows:
\begin{itemize}
\item If $\frk Z(j) - \frk Z(j-1) = (1,-1)$, we construct $(\frk m_j,\lambda_{j})$ in the following way:
\begin{itemize}
    \item If the upper-right boundary of $\frk m_{j-1}$ is not empty, we consider the missing edge of the upper-right boundary of $\frk m_{j-1}$ immediately to the east of $\lambda_{j-1}$ and construct $(\frk m_j,\lambda_{j})$ by adding this edge  to the set of edges of $\frk m_{j-1}$, orienting this edge from west to east and setting $\lambda_{j}$ equal to this new edge. See, for instance, how the map $\frk m_4$ is obtained from the map $\frk m_3$ in \cref{fig-kmsw}.
    
    \item Otherwise, we construct $(\frk m_j,\lambda_{j})$ by adding to the set of edges of $\frk m_{j-1}$ a new active edge $\lambda_{j}$ oriented from west to east, whose initial vertex coincides with the terminal vertex of $\lambda_{j-1}$. Note that $\lambda_{j}$ does not lie on the boundary of any non-external face of $\frk m_{j}$. See, for instance, how the map $\frk m_{11}$ is obtained from the map $\frk m_{10}$ in \cref{fig-kmsw}.
\end{itemize}

\item If $\frk Z(j) - \frk Z(j-1)= (-x,y)$ for some $x,y\in\BB Z_{\geq 0}$, we construct $(\frk m_j,\lambda_j)$ by adding to $\frk m_{j-1}$ a new face $f_j$ of type $(y+1,x+1)$ as follows:
\begin{itemize}
    \item If the upper-left boundary of $\frk m_{j-1}$, excluding $\lambda_{j-1}$, contains at least $x$ edges, the path formed by $\lambda_{j-1}$ together with the $x$ edges immediately to the west of $\lambda_{j-1}$ forms the right boundary of $f_j$; while the left boundary of $f_j$ is formed by a new path of $y+1$ edges, with the first edge being $\lambda_{j}$ and the remaining $y$ edges being all new missing edges. See, for instance, how the map $\frk m_6$ is obtained from the map $\frk m_5$ or how the map $\frk m_{13}$ is obtained from the map $\frk m_{12}$  in \cref{fig-kmsw}.
    \item Otherwise, if the upper-left boundary of $\frk m_{j-1}$, excluding $\lambda_{j-1}$, contains $s<x$ edges, the path formed by $\lambda_{j-1}$ together with the $s$ edges immediately to the west of $\lambda_{j-1}$ and $x-s$ new missing edges forms the right boundary of $f_j$; while the left boundary of $f_j$ is formed by a new path of $y+1$ edges, with the first edge being $\lambda_{j}$ and the remaining $y$ edges being all new missing edges. See, for instance, how the map $\frk m_2$ is obtained from the map $\frk m_1$ in \cref{fig-kmsw}. 
\end{itemize}
\end{itemize}
We finally set $\frk m = \frk m_n$. 
\end{defn}

The map $\frk m$ produced by the KMSW procedure depends only on the increments of $\frk Z$, so it is unchanged if we replace $\frk Z$ by $\frk Z  + z$ for any $z\in\BB Z^2$.

\begin{remark} \label{remark-kmsw-infinite} 
Let $n\in\BB Z$. The KMSW procedure can still be defined for $\frk Z : \BB Z_{\geq n} \to \BB Z^2$  with increments 
 in $\mcl I$. In this case, we take $\frk{m}_{n,\infty}$ to be the increasing union of the maps $(\frk{m}_j)_{j\in\BB Z_{\geq n}}$ built during the KMSW procedure of Definition~\ref{def-kmsw}, where the maps are labeled so that $(\frk{m}_n,\lambda_n)$ denotes the initial map consisting of a single active oriented edge $\lambda_n$. Moreover, we set the edge in $\frk{m}_{n,\infty}$ corresponding to the initial active edge $\lambda_n$ to be the root edge of $\frk{m}_{n,\infty}$. The boundary of $\frk{m}_{n,\infty}$ is divided into four (possibly infinite or possibly empty) intervals of consecutive edges: the upper-left (resp.\ lower-left, lower-right, upper-right) boundary of $\frk m_{n,\infty}$ is the set of edges that belong to the upper-left (resp.\ lower-left, lower-right, upper-right) boundary of $\frk m_j$ for infinitely many $j$.

The KMSW procedure can also be defined for bi-infinite walks $\frk Z : \BB Z \to \BB Z^2$ with increments 
 in  $\mcl I$. In this case, we take  $\frk{m}_{-\infty,\infty}$ to be the union of the maps $(\frk{m}_{n,\infty})_{n\in\BB Z}$ -- note that these maps increase when $n$ decreases -- where the maps $\frk{m}_{n,\infty}$ are obtained from $\frk Z |_{[n,\infty)}$ using the KMSW procedure described in the previous paragraph. 
 Moreover, we set the edge in $\frk{m}_{-\infty,\infty}$ corresponding to the active edge $\lambda_0$ to be the root edge of $\frk{m}_{-\infty,\infty}$. 
 The boundary of $\frk{m}_{-\infty,\infty}$ is divided into four (possibly infinite and possibly empty) intervals of consecutive edges: the upper-left (resp.\ lower-left, lower-right, upper-right) boundary of $\frk m_{-\infty,\infty}$ is the set of edges that belong to the upper-left (resp.\ lower-left, lower-right, upper-right) boundary of $\frk{m}_{n,\infty}$ for infinitely many $n$.  Note that it is possible for all four boundary intervals of $\frk{m}_{-\infty,\infty}$ to be empty; in this case, $\frk{m}_{-\infty,\infty}$ has no boundary.
 \end{remark}

\begin{lem}[{\cite[Theorem 2]{kmsw-bipolar},\cite[Theorem 2.5 and Corollary 2.6]{bgw-bipolar-busemann}}]
\label{lem:walk-encoding}
    Let $\mcl J$ be a subset of $\mcl I$ containing the step $(1,-1)$,
    and let $\el,r,n\in\BB Z_{\geq 1}$. The KMSW procedure restricts to a
    bijection between the following two sets.
    \begin{itemize}
        \item Walks with increments in $\mcl J$ that start at $(0,0)$,
        end at $(\el-1,-r+1)$, have $n-1$ total steps, and stay in
        $[0,\infty)\times[-r+1,\infty)$.
        
        \item Bipolar-oriented maps\footnote{We stress that these maps
        have no missing edges.} with $n$ total edges, having only non-external faces
        of type $(y+1,-x+1)$ with
        $(x,y)\in\mcl J\setminus\{(1,-1)\}$, $\el$ left boundary edges,
        and $r$ right boundary edges.
    \end{itemize}
    
    Moreover, let
    $\mcl Z:[0,n-1]\cap\BB{Z}\to\BB Z^2$ be a random walk started at $(0,0)$
    with i.i.d.\ increments distributed according to $\nu$ as in
    \eqref{eq:nu-distrib}, conditioned to have all its increments in
    $\mcl J$, to end at $(\el-1,-r+1)$, and to stay in
    $[0,\infty)\times[-r+1,\infty)$. Assume that the aforementioned conditioning event has positive propability. Then the image $M_n$ of $\mcl Z$
    under the KMSW procedure is distributed according to
    \begin{equation}\label{eq:finite distrib}
        \BB P(M_n=\frk{m}_{n-1})
        =
        \frac{1}{C_{n,\el,r}^{\mcl J}}
        \prod_{(x,y)\in\mcl J\setminus\{(1,-1)\}}
        \left(\omega_{y+1,-x+1}\right)^{
        f_{y+1,-x+1}(\frk{m}_{n-1})}
    \end{equation}
    for every map $\frk{m}_{n-1}$ satisfying the requirements in the second item above, where $C_{n,\el,r}^{\mcl J}>0$ is a normalizing constant and
    $f_{a,b}(\frk{m}_{n-1})$ denotes the number of non-external faces of type $(a,b)$
    in $\frk{m}_{n-1}$. That is, $M_n$ is a random $\Omega$-weighted
    bipolar-oriented planar map of size $n$, with $\el$ left boundary
    edges and $r$ right boundary edges, conditioned to have only face
    types corresponding to steps in $\mcl J$
    (recall Definition~\ref{defn:doub-or-map-1}).
\end{lem}

\section{Functional equations for increments of the Busemann functions}\label{sect:equations}

We fix $\XDP\in\{\op{LDP},\op{SDP}\}$. The results in this section work equally well for both choices.

The main goal of this section is to establish the functional equation for the characteristic functions $G$ and $H$; recall the explanations from Section~\ref{sect:proof-tecn-a-b} and that in the LDP case 
\begin{align}\label{eq:cf-LDP-defn}
G(s):=\sum_{k\le -1} g(k)e^{-isk}\quad\text{and}\quad
H(t):=\sum_{k\le -1} h(k)e^{-itk},
\end{align}
and in the SDP case 
\begin{align}\label{eq:cf-SDP-defn}
G(s):=\sum_{k\ge -1} g(k)e^{isk}\quad\text{and}\quad
H(t):=\sum_{k\ge -1} h(k)e^{itk}.
\end{align}
As already explained, we first need to introduce some additional Busemann functions.

\subsection{An additional Busemann function}

\begin{defn}\label{defn-busemann-geo} 
Fix any $\XDP\in\{\op{LDP},\op{SDP}\}$. Let $M$ be an infinite random planar map equipped with an acyclic orientation. Let $\{u_k\}_{k\in\mcl{K}}$ be a collection of vertices in $M$ where $\mcl{K}$ is a sub-interval of $\BB Z$ containing $0$. We say that the \textbf{Busemann function of $M$ along $\{u_k\}_{k\in\mcl{K}}$} exists if the following is true almost surely. 
\begin{enumerate}[leftmargin=*,label=(\arabic*)]
\item\label{condition:existence of w} First, there exists a sequence of distinct vertices $\{w_{j}\}_{j\in\BB{Z}_{\geq 1}}$ in $M$ such that for each $k\in\mcl{K}$, $0<\op{XDP}_{M}(u_{k},w_{j})<\infty$ for all sufficiently large $j\in\BB{Z}_{\geq 1}$.
\item\label{condition:Busemann function} Second, there exists a unique function 
\begin{equation}\label{eq:Busemann Y}
\mcl U :  \mcl{K} \to \BB Z,    
\end{equation}
called the Busemann function of $M$ along $\{u_{k}\}_{k\in\mcl{K}}$, such that $\mcl U(0) = 0$, and for any $k,k' \in \mcl{K}$ and any sequence $\{w_j\}_{j\in\BB Z_{\geq 1}}$ satisfying the condition in \ref{condition:existence of w}, we have 
\begin{equation}\label{eqn-busemann-lim-2}
\mcl U(k') -\mcl U(k) = \XDP_{M}(u_{k'} , w_j) - \XDP_{M}(u_{k } , w_j) ,\quad \text{for all sufficiently large }j\geq 1.
\end{equation}   
\end{enumerate}
\end{defn}

\begin{figure}[ht!]
\begin{center}
\includegraphics[width=0.7\textwidth]{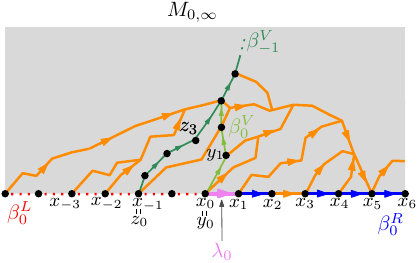}  
\caption{\label{fig-geo-slice}   The light green (resp.\ dark green) path is the leftmost directed path $\beta_{0}^{V}$ (resp.\ $\beta_{-1}^{V}$) from the \emph{starting} vertex of the root edge $\lambda_0$ (resp.\  from the vertex $x_{-1}$)  to $\infty$. Some directed $\XDP$ geodesics are plotted in orange. }
\end{center}
\end{figure}

Recall that $\beta_0^R$ is the rightmost directed path from the terminal vertex of the root edge $\lambda_0$ to $\infty$ in $(M_{-\infty,\infty},  \lambda_0 )$, and $\beta_0^L$ is the leftmost directed path from $-\infty$ to the initial vertex of $\lambda_0$; see~Figure~\ref{fig-geo-slice}. Recall also  that $\{x_k\}_{k\in\BB Z}$ is a labeling of the vertices on the boundary of $M_{0,\infty}$ having an outgoing edge, enumerated in directed order (i.e., from west to east) so that $\lambda_0$ points from $x_{0}$ to $x_{1}$. From Proposition~\ref{prop-busemann} we know that $\mcl X$ is the Busemann function along $\{x_k\}_{k\in\BB Z}$ rooted at the starting vertex of $\lambda_0$ (Definition~\ref{defn-busemann-geo}).

In particular, $\mcl X|_{\BB Z_{\geq 0}}$ is the Busemann function along the vertices of $\lambda_0\cup\beta_0^R$ (rooted at the starting vertex of the root edge $\lambda_0$).

Let $\beta_{0}^{V}$ be the leftmost directed path from the \emph{starting} vertex of the root edge $\lambda_0$ to $\infty$; see the light green path in Figure~\ref{fig-geo-slice}. We label the vertices along $\beta_{0}^{V}$ in directed order (i.e.~from south to north) by $\{y_k\}_{k\in\BB Z_{\geq 0}}$ so that $y_0=x_0$.  Similarly, let $\beta_{-1}^{V}$ be the leftmost directed path from $x_{-1}$ to $\infty$; see the dark green path in Figure~\ref{fig-geo-slice}. We label the vertices in directed order (i.e.~from south to north) along $\beta_{-1}^{V}$  by $\{z_k\}_{k\in\BB Z_{\geq 0}}$ so that $z_0=x_{-1}$.

\begin{prop}[{\cite[Proposition 1.8]{bgw-bipolar-busemann}}]\label{prop-busem-vert}
Let $\XDP \in \{\op{LDP},\op{SDP}\}$, and let $\{y_{k}\}_{k\in\BB{Z}_{\geq 0}}$ be as above. Then the Busemann function $\mcl Y : \BB Z_{\geq 0} \to \BB Z$ of ${M}_{0,\infty}$ along $\{y_{k}\}_{k\in\BB{Z}_{\geq 0}}$ almost surely exists in the sense of Definition~\ref{defn-busemann-geo}, and the following properties hold. 
\begin{enumerate}[leftmargin=*,label=(\roman*)]
\item\label{Y:independent} The increments $\big\{\mcl{Y}(k)-\mcl{Y}(k-1)\big\}_{k\geq 1}$ are independent.
\item\label{Y:stationary} The increments $\big\{\mcl{Y}(k)-\mcl{Y}(k-1)\big\}_{k\geq 1}$ all have the same distribution.
\item\label{Y:bound} In the $\rm{LDP}$ case, $\mcl{Y}(k) - \mcl{Y}(k-1)  \leq -1$ for all $k\geq 1$. In the $\rm{SDP}$ case, $\mcl{Y}(k) - \mcl{Y}(k-1) \geq -1$ for all $k\geq 1$. 
\item\label{Y:support} The support of $\mcl Y(1)$ is not a singleton.
\item\label{Y:independent of X} The Busemann function $\mcl Y$ is independent of the Busemann function $\mcl X|_{[0,\infty)}$ in Proposition~\ref{prop-busemann}. 
\end{enumerate}

\noindent Similarly, let $\{z_{k}\}_{k\in\BB{Z}_{\geq 0}}$ be as above. Then the Busemann function $\mcl Y_{-1} : \BB Z_{\geq 0} \to \BB Z$ of ${M}_{0,\infty}$ along $\{z_{k}\}_{k\in\BB{Z}_{\geq 0}}$ almost surely exists in the sense of Definition~\ref{defn-busemann-geo}. Furthermore, $\mcl Y_{-1}\stackrel{d}{=}\mcl Y$.
\end{prop}

\subsection{The functional equation}

Recall from Section~\ref{sect:proof-tecn-a-b} that $H(t)$ is the characteristic function of the increment $\mcl Y(1)-\mcl Y(0)$. More precisely, when $\XDP=\op{LDP}$,
\begin{equation*}
    H(t):=\sum_{k\leq -1}h(k)e^{-itk}=\sum_{k\geq 1}h(-k)e^{itk}.
\end{equation*}
while, when $\XDP=\op{SDP}$,
\begin{equation*}
    H(t):=\sum_{k\geq -1}h(k)e^{itk},
\end{equation*}
where $h(k):=\BB{P}(\mcl Y(1)-\mcl Y(0)=k)$.
We can now state the main result of this section.

\begin{prop}\label{prop:funct-equations}
Recall the measure $\nu$ from~\eqref{eq:nu-distrib}. There exists $r>0$ such that the following two equations hold for $t\in (-r,r)$.
\begin{itemize}
    \item If $\XDP=\op{LDP}$, then
    \begin{align}\label{eq:master-functional-eq-ldp}
     \sum_{(i,j)\in\mcl I}\nu(i,j)\overline G(t)^{j} H(t)^{\,-i}=1.
 \end{align}
\item If $\XDP=\op{SDP}$, then
    \begin{align}\label{eq:master-functional-eq-sdp}
         \sum_{(i,j)\in\mcl I}\nu(i,j)G(t)^{j}\overline H(t)^{\,-i}=1.
    \end{align} 
\end{itemize}
\end{prop}

\begin{remark}
    We note that, in \cite[Section 6]{bg-bipolar-directed}, the distinction between the LDP and SDP equations is more substantial. The reason is that, in deriving those equations (see in particular \cite[Lemma 6.4]{bg-bipolar-directed} and \cite[Lemma 6.10]{bg-bipolar-directed}), one has to determine which of two candidate directed paths is longer or shorter. This comparison gives rise to the $\max$ and $\min$ terms appearing in the respective equations. By contrast, in the present setting, as will become clear in the proof of Proposition~\ref{prop:funct-equations}, no such comparison between competing path lengths is needed. As a result, the functional equations for the LDP and SDP cases take essentially the same form.
    For the same reason, the functional equations derived here also hold if one uses leftmost directed \emph{paths} in place of leftmost directed XDP \emph{geodesics}; see Remark~\ref{rmk:path-vs-geo} for further discussion.
\end{remark}

\subsection{Preliminary results for the proof of the functional equation}

\begin{figure}[t!]
\begin{center}
\includegraphics[width=0.99\textwidth]{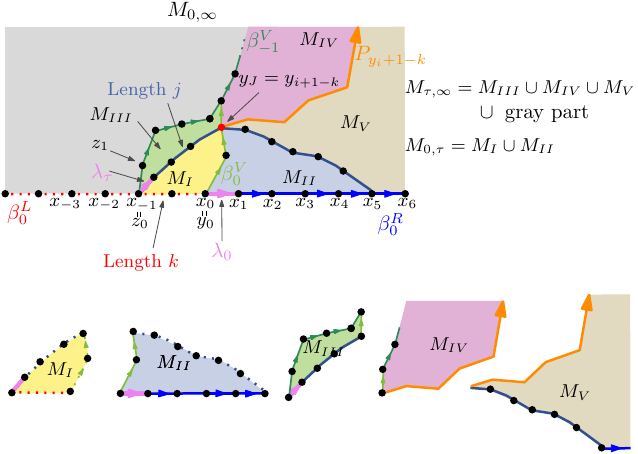}  
\caption{\label{fig-geo-slice-2} \textbf{Top:}  An illustration of the event $E_{ij}^{k}$ introduced in \eqref{eq:event-Eijk}. By definition of the KMSW procedure (Definition~\ref{def-kmsw}) the time $\tau$ introduced in \eqref{eq-stp-time-tau} is the time when the KMSW procedure adds the yellow face incident to the boundary edge to the west of $x_0$. On the event $E_{ij}^{k}$, the yellow face has type $(j+1,i+1)$. The right boundary of the yellow face has $k$ edges along $\beta_0^L$ and $i+1-k$ edges along $\beta_{0}^{V}$. The leftmost directed $\XDP$ geodesic from $y_{i+1-k}$ to $\infty$ is shown in orange.
The random variables $I_{x_0,y_{i+1-k}}$, $I_{y_{i+1-k},x_{-1}}$, and $I_{z_0,z_1}$, introduced in~\eqref{eq:gaps-var}, are equal to the difference in length of the leftmost $\XDP$ geodesics to $\infty$, up to a common coalescence vertex, started from $x_0$ and $y_{i+1-k}$; $y_{i+1-k}$ and $x_{-1}$; and $z_0$ and $z_1$, respectively.
\textbf{Bottom:} The submaps $M_{I},M_{II},M_{III},M_{IV},M_{V}$ introduced at the beginning of the proof of Proposition~\ref{prop:red-line-decomposition}.}
\end{center}
\end{figure}

To prove Proposition~\ref{prop:funct-equations}, we need some preliminary results. Let $\mcl Z=(\mcl L,\mcl R) : \BB Z_{\geq 0} \to \BB Z^2$ be the KMSW encoding walk of $(M_{0,\infty},\lambda_{0})$ normalized by $\mcl{Z}(0)=(0,0)$. Then $\mcl{Z}$ is a random walk with i.i.d.\ increments with law $\nu$ as in~\eqref{eq:nu-distrib}. Define the stopping time
\begin{equation}\label{eq-stp-time-tau}
     \tau:=\inf\{n\ge 1:\mcl{L}(n)<0\}.
\end{equation}
For all $i\ge k\ge 1$ and $j\ge 0$, define the event (see~\cref{fig-geo-slice-2})
\begin{equation}\label{eq:event-Eijk}
     E_{ij}^{k}
  :=\left\{\mcl{L}(\tau)=-k \text{ and } \mcl Z(\tau)-\mcl Z(\tau-1)=(-i,j)\right\}.
\end{equation}

\begin{prop}\label{prop:main-comp}
For all $i\ge k\ge 1$ and $j\ge 0$,
\[
  \BB{P}(E_{ij}^{k})=\frac{\nu(-i,j)}{\nu(1,-1)}.
\]
\end{prop}

\begin{proof} We divide the proof into 5 steps.

\smallskip

\noindent\textbf{Step 1: Decomposing according to the last jump.}
For each $n\ge 0$, let $\mathcal W^k_{i}(n)$ be the set of walks $\frk{Z}=(\frk{L},\frk{R}):[0,n]\cap\BB{Z}\to\BB{Z}^2$ starting at $(0,0)$, with increments in $\mcl{I}$, ending at $(i-k,y)$ for some $y\in \BB{Z}$, and such that the first coordinate $\frk{L}$ is non-negative on $[0,n]$. Then
\begin{align*}
  \BB{P}(E_{ij}^{k})
  &=\sum_{n=0}^{\infty}
    \BB{P}\left(\tau=n+1,\ \mcl Z|_{[0,n]}\in \mathcal W^k_{i}(n),\ \mcl Z(n+1)- \mcl Z(n)=(-i,j)\right)\\
  &=\nu(-i,j)\sum_{n=0}^{\infty}
    \BB{P}\left(\mcl Z|_{[0,n]}\in \mathcal W^k_{i}(n)\right).
\end{align*}

\smallskip

\noindent\textbf{Step 2: Time-space reversal.}
For each $n\ge 0$ and $\frk{Z}\in W^k_{i}(n)$, let $\overline{\frk{Z}}$ be the time-space reversal of $\frk{Z}$, that is
\[
  \overline{\frk{Z}}(m)=\frk{Z}(n)-\frk{Z}(n-m),\qquad 0\le m\le n.
\]
Note that the increments of $\overline{\frk{Z}}$ are
\[
  \overline{\frk{Z}}(m)-\overline{\frk{Z}}(m-1)=\frk{Z}(n-m+1)-\frk{Z}(n-m),\qquad 1\le m\le n.
\]
Write $\overline{\mcl{W}}^k_{i}(n)=\left\{\overline{\frk{Z}}:\frk{Z}\in \mcl{W}^k_{i}(n)\right\}$.
Then $\overline{\mcl{W}}^k_{i}(n)$ is the set of walks $\frk{Z}=(\frk{L},\frk{R}):[0,n]\cap\BB{Z}\to\BB{Z}^2$ starting at $(0,0)$, with increments in $\mcl{I}$, ending at $(i-k,y)$ for some $y\in\BB{Z}$, and such that the first coordinate $\frk{L}$ is always weakly below $i-k$. Therefore
\[
  \BB{P}(E_{ij}^{k})
  =\nu(-i,j)\sum_{n=0}^{\infty}
    \BB{P}\left(\overline{\mcl{Z}}|_{[0,n]}\in \overline{\mcl{W}}^k_{i}(n)\right)=\nu(-i,j)\sum_{n=0}^{\infty}
    \BB{P}\left(\mcl{Z}|_{[0,n]}\in \overline{\mcl{W}}^k_{i}(n)\right),
\]
since $\overline{\mcl{Z}}\eqD \mcl{Z}$.
Denote the sum by
\[
  S_{i-k}\coloneqq \sum_{n=0}^{\infty}
    \BB{P}\left(\mcl{Z}|_{[0,n]}\in \overline{\mcl{W}}^k_{i}(n)\right).
\]

\smallskip

\noindent\textbf{Step 3: Reinterpreting $S_{i-k}$.} Let $\tau_{0}=0$ and for every $\ell\ge 1$, define the hitting time
\[
  \tau_{\ell}=\inf\{n\ge 1:\mcl{L}(n)=\ell\}.
\]
Then
\begin{align*}
  S_{i-k}=\sum_{n=0}^{\infty}
    \BB{P}\left(\mcl{Z}|_{[0,n]}\in \overline{\mcl{W}}^k_{i}(n)\right)=\sum_{n=0}^{\infty}
    \BB{P}\bigl(\mcl{L}(n)=i-k,\ n<\tau_{i-k+1}\bigr)=\BB{E}\left[\sum_{n=0}^{\infty}
    \1_{\{\mcl{L}(n)=i-k,\ n<\tau_{i-k+1}\}}\right].
\end{align*}
Thus $S_{i-k}$ is equal to the expected number of visits of $\mcl{L}$ at $i-k$ before $\tau_{i-k+1}$.

\medskip

\noindent\textbf{Step 4: Using upward-skip-freeness.}
Now $i-k\ge 0$. We claim that $S_{i-k}$ is independent of $i-k$. This is because the walk is upward skip-free: to reach $i-k+1$, the walk must first hit $i-k$. Therefore, by the strong Markov property at time $\tau_{i-k}$,
\[
  S_{i-k}
  =\BB E\bigl[\text{Number of visits of }L\text{ at }0\text{ before time }\tau_1\bigr]
  = S_0,
  \qquad i\ge k\ge 1.
\]
Consequently,
\[
  \BB{P}(E_{ij}^{k})=\nu(-i,j)\,S_0,
  \qquad i\ge k\ge 1,
  \quad j\ge 0.
\]

\medskip

\noindent\textbf{Step 5: Determining the constant.}
Since $\tau<\infty$ almost surely,
\[
  \sum_{i\ge k\ge 1}\sum_{j\ge 0} \BB{P}(E_{ij}^{k})=1.
\]
Using the formula above,
\[
  1
  =S_0\sum_{i\ge k\ge 1}\sum_{j\ge 0}\nu(-i,j)=S_0\sum_{i\ge 1}\sum_{j\ge 0}i\,\nu(-i,j).
\]
Since $\BB E [L]=0$ (recall~\eqref{eq:exp-var-coord}), we have $\sum_{i\ge 1}\sum_{j\ge 0} i\nu(-i,j)=\nu(1,-1)$.
Therefore
$
  S_0=\frac{1}{\nu(1,-1)},
$
and hence
\[
  \BB{P}(E_{ij}^{k})=\frac{\nu(-i,j)}{\nu(1,-1)},
\]
as claimed.
\end{proof}

We also need the next preliminary result. (Recall that we label the vertices along $\beta_{-1}^{V}$  by $\{z_k\}_{k\in\BB Z_{\geq 0}}$ so that $z_0=x_{-1}$.)

\begin{prop}\label{prop:red-line-decomposition}
    Suppose $\nu(-i,j)>0$ so that $\BB{P}(E_{ij}^{k})>0$. Conditioning on the event $E_{ij}^{k}$ defined in \eqref{eq:event-Eijk}, the three random variables (see also~\cref{fig-geo-slice-2})
    \begin{align}\label{eq:gaps-var}
      I_{x_0,y_{i+1-k}}:=\mcl{Y}(0)-\mcl{Y}(i+1-k),\quad
      I_{y_{i+1-k},x_{-1}}:=\mcl{Y}(i+1-k)-\mcl{X}(-1),\quad
      I_{z_0,z_1}:=\mcl{Y}_{-1}(0)-\mcl{Y}_{-1}(1)
    \end{align}
    are jointly independent. Moreover,
    \begin{align*}
      \left(I_{x_0,y_{i+1-k}}\mid E_{ij}^{k}\right)&\overset{d}{=} \mcl{Y}'(0)-\mcl{Y}'(i+1-k),\\
      \left(I_{y_{i+1-k},x_{-1}}\mid E_{ij}^{k}\right)&\overset{d}{=} \mcl{X}'(j+1)-\mcl{X}'(0),\\
      \left(I_{z_0,z_1} \mid E_{ij}^{k}\right)&\overset{d}{=} \mcl{Y}''(0)-\mcl{Y}''(1),
\end{align*}
    where $\mcl{Y}'$ and $\mcl{Y}''$ are independent copies of $\mcl{Y}$ and $\mcl{X}'$ is an independent copy of $\mcl{X}$, all independent of all events $E_{ij}^{k}$.
\end{prop}

In the proof of Proposition~\ref{prop:red-line-decomposition}, we will use the following result from our companion paper~\cite{bgw-bipolar-busemann}.

\begin{prop}[{\cite[Proposition 3.7 and Lemma 4.5]{bgw-bipolar-busemann}}]\label{prop-thin-ind-gen}
For every $k\in\BB{Z}$, the following holds. Let $P_{x_{k}}$ be the leftmost $\op{XDP}$ geodesic in $M_{0,\infty}$ from $x_{k}$ to $\infty$. Let $\mathring{M}_{x_{k},\infty}^{L}$ and $\mathring{M}_{x_{k,\infty}}^{R}$ be the submaps of $M_{0,\infty}$ lying respectively to the left and right of $P_{x_{k}}$ (including the vertices and edges that lie on $P_{x_{k}}$). Then $\mathring{M}_{x_{k},\infty}^{L}$ and $\mathring{M}_{x_{k,\infty}}^{R}$ are independent.
\end{prop}

\begin{proof}[Proof of Proposition~\ref{prop:red-line-decomposition}]

Define the (random) index $J$ such that $y_J$ is the vertex where $\beta_{0}^{V}$ exits $M_{0,\tau}$. 
Note that on the event 
\[
E_{ij}^{k}
  =\left\{\mcl{L}(\tau)=-k \text{ and } \mcl Z(\tau)-\mcl Z(\tau-1)=(-i,j)\right\},
\]
we have $J=i+1-k$, so that $y_J=y_{i+1-k}$; see the red vertex in~\cref{fig-geo-slice-2}.

Let $P_{y_{J}}$ be the leftmost directed $\XDP$ geodesic from $y_{J}$ to $\infty$ in the map $M_{0,\infty}$ (see the orange path in Figure~\ref{fig-geo-slice-2}). We introduce five submaps of $M_{0,\infty}$:
\begin{enumerate}
    \item $M_{I}$ is the submap of $M_{0,\tau}$ formed by the single face added at time $\tau$ by the KMSW bijection (see the yellow face in~\cref{fig-geo-slice-2}). The edges on the boundary of this face are all missing edges but the edge corresponding to $\lambda_{\tau}$;
    \item $M_{II}$ is the submap of $M_{0,\tau}$ obtained from $M_{0,\tau}$ by removing the (single-face) map  $M_{I}$ (see the blue map in~\cref{fig-geo-slice-2}). In particular, the edges on the boundary of $M_{II}$ lying on the upper-right boundary of $M_{0,\tau}$ are missing edges (see the blue dotted edges of $M_{II}$ in~\cref{fig-geo-slice-2}).
    \item $M_{III}$ is the submap of $M_{\tau,\infty}$ formed by all the vertices and edges lying within $\beta_{-1}^{V}$ and $\beta_{0}^{V}$ (see the green map in~\cref{fig-geo-slice-2}). All the edges on the boundary of $M_{III}$ are included in the map as normal edges;
    \item $M_{IV}$ is the submap of $M_{\tau,\infty}$ formed by all the vertices and edges lying within $\beta_{0}^{V}$ and $P_{y_{J}}$ (see the pink map in~\cref{fig-geo-slice-2}). All the edges on the boundary of $M_{IV}$ are included in the map as normal edges;
    \item $M_{V}$ is the submap of $M_{\tau,\infty}$ formed by all the vertices and edges to the east of $P_{y_{J}}$ (see the brown map in~\cref{fig-geo-slice-2}). All the edges on the boundary of $M_{V}$ are included in the map as normal edges;
\end{enumerate}
Note that, 
\begin{equation}\label{eq:measur-maps}
    (M_{I},M_{II})\in \sigma(\mcl Z|_{[0,\tau]}),
  \qquad
  (M_{III},M_{IV},M_{V})\in \sigma((\mcl Z(\cdot+\tau)-\mcl Z(\tau))|_{[0,\infty)},J).
\end{equation}
By the strong Markov property at $\tau$, the walk $\left(\mcl Z(\tau+\cdot)-\mcl Z(\tau)\right)\big|_{[0,\infty)}$ is independent of $\mathcal F_\tau:=\sigma\left(\mcl Z\big|_{[0,\tau]}\right)$. Since $E_{ij}^k\in\mathcal F_\tau$, the same independence holds under the conditional law given $E_{ij}^k$. Moreover, on $E_{ij}^k$ we have $J=i+1-k$, so $J$ is deterministic under this conditional law. Hence,
it follows from \eqref{eq:measur-maps} that
\[
  (M_{I},M_{II})\perp_{E_{ij}^{k}} (M_{III},M_{IV},M_{V}).
\]
In addition, $(\mcl Z(\cdot+\tau)-\mcl Z(\tau))|_{[\tau,\infty)}\stackrel{d}{=}\mcl Z$, and so, applying Proposition~\ref{prop-thin-ind-gen} to $M_{\tau,\infty}$ with $k=j+1$ under $E_{ij}^{k}$, we have that the following collections of maps are conditionally independent given $E_{ij}^{k}$:
\[
  (M_{III},M_{IV}) \perp_{E_{ij}^{k}} M_{V}. 
\]
From the last two displayed facts, we obtain that the following collections of maps are  conditionally  jointly independent given $E_{ij}^{k}$:
\begin{equation}\label{eq:joint-indep}
    (M_{I},M_{II}) \perp_{E_{ij}^{k}}(M_{III},M_{IV})\perp_{E_{ij}^{k}} M_{V}   .
\end{equation}
Now, note that
\begin{itemize}
    \item the leftmost infinite $\XDP$ geodesic from $x_0$ to $\infty$ in $M_{0,\infty}$ must be contained in $M_{II}\cup M_{V}$ because $\beta_{0}^{V}$ is the leftmost directed path started from $x_0$ and leftmost XDP geodesics cannot cross each other.
    \item The leftmost infinite $\XDP$ geodesic from $x_{-1}=z_0$ to $\infty$ in $M_{0,\infty}$ must be contained in $M_{III}\cup M_{IV}$ because 
    (i) the boundary of $M_{0,\tau}=M_{I}\cup M_{II}$ to the east of $\lambda_{\tau}$ (see the dark blue path on the right-hand side of~\cref{fig-geo-slice-2}) is the rightmost path started from 
    $x_{-1}$ (this follows, for instance, from the fact that $M_{\tau,\infty}\stackrel{d}{=}M_{0,\infty}$ and we know that $\beta_0^R$ is the rightmost path started from $x_{1}$ in $M_{-\infty,\infty}$), (ii) $\beta_{-1}^{V}$ is the leftmost directed path from $x_{-1}$, and (iii) leftmost XDP geodesics do not cross each other.
    \item The leftmost infinite $\XDP$ geodesic from $z_1$ to $\infty$ in $M_{0,\infty}$ must be contained in $M_{III}\cup M_{IV}$ for the same reasons as in the previous item.
\end{itemize}
Hence, on the event $E_{ij}^{k}$,
\begin{align*}
      I_{x_0,y_{i+1-k}}\in\sigma(M_{II},M_{V}),\quad
      I_{y_{i+1-k},x_{-1}}\in\sigma(M_{III},M_{IV}),\quad
      I_{z_0,z_1}\in\sigma(M_{III},M_{IV})
    \end{align*}
Thus, recalling \eqref{eq:joint-indep}, we get that the following are conditionally independent given $E_{ij}^{k}$:
\begin{equation}\label{eq:indep-one}
    I_{x_0,y_{i+1-k}}\perp_{E_{ij}^{k}} (I_{y_{i+1-k},x_{-1}}, I_{z_0,z_1}).
\end{equation}
Using the strong Markov property once again, we have that $M_{\tau,\infty}\stackrel{d}{=}M_{0,\infty}$, and so (recall that $M_{III}\cup M_{IV}\cup M_{V}\subseteq M_{\tau,\infty}$)
\[
  \left(I_{y_{i+1-k}\, , \, x_{-1}},I_{z_0,z_1}\mid E_{ij}^{k} \right)\overset{d}{=} \left(\mcl{X}'(j+1)-\mcl{X}'(0) \, , \, \mcl{Y}''(0)-\mcl{Y}''(1)\right),
\]
where for the first coordinate we used that there are $j+1$ edges on the left boundary of the (single-face) map $M_{I}$. Since in addition $\mcl Y''$ is independent of $\mcl X'|_{\BB Z_{\geq 0}}$ thanks to Proposition~\ref{prop-busem-vert}, we can deduce that the following are conditionally independent given $E_{ij}^{k}$: 
\begin{equation}\label{eq:indep-two}
  I_{y_{i+1-k},x_{-1}}\perp_{E_{ij}^{k}} I_{z_0,z_1}.
\end{equation}
Hence, combining~\eqref{eq:indep-one}~and~\eqref{eq:indep-two}, we obtain that $(I_{x_0,y_{i+1-k}},I_{y_{i+1-k},x_{-1}}, I_{z_0,z_1})$ are conditionally jointly independent given $E_{ij}^{k}$.

The remaining input is the following corollary of~\cite[Proposition~4.1]{bgw-bipolar-busemann}: The map $M_{II} \cup M_{IV} \cup M_{V}$ is independent of $E_{ij}^{k}$. Indeed, let $\wh{M}_{0,\infty}$ (resp.\ $\wh{M}'_{0,\infty}$) be the submap of $M_{0,\infty}$ whose vertex set and edge set are respectively the restrictions of $\mcl{V}(M_{0,\infty})$ and $\mcl{E}(M_{0,\infty})$ to the right (resp.\ left) of $\beta_{0}^{L}\cup\beta_{0}^{V}$, including the vertices and edges on $\beta_{0}^{V}$ (resp.\ $\beta_{0}^{L}\cup\beta_{0}^{V}$). Then \cite[Proposition~4.1]{bgw-bipolar-busemann} says that $\wh{M}_{0,\infty}$ and $\wh{M}_{0,\infty}'$ are independent. Now, $\wh{M}_{0,\infty}$ is exactly equal to $M_{II} \cup M_{IV} \cup M_{V}$, while $E_{ij}^{k}$ is measurable to $\sigma(\wh{M}_{0,\infty}')$ because it denotes the event that the face $M_{I}\subseteq \wh{M}_{0,\infty}'$ has type $(j+1,i+1)$ and has $k$ missing edges along $\beta_{0}^{L}$ and $i+1-k$ non-missing edges along $\beta_{0}^{V}$; see Figure~\ref{fig-geo-slice-2} for an illustration. As a consequence:
\[
  \left(I_{x_0,y_{i+1-k}}\mid E_{ij}^{k} \right)\overset{d}{=} \mcl{Y}'(0)-\mcl{Y}'(i+1-k).
\]
This completes the proof of Proposition~\ref{prop:red-line-decomposition}.
\end{proof}

\subsection{Proof of the functional equation}

We are now ready to prove the main result of this section, i.e.\ Proposition~\ref{prop:funct-equations}.

\begin{figure}[t!]
\begin{center}
\includegraphics[width=0.99\textwidth]{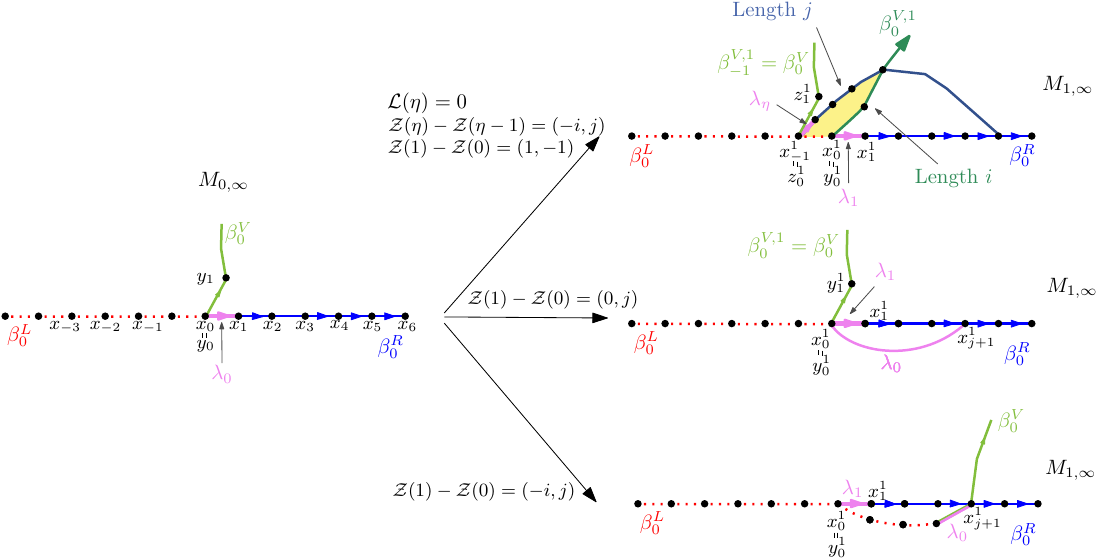}  
\caption{\label{fig-funct-equation}\textbf{Left:} The map $M_{0,\infty}$. \textbf{Right:} The maps $M_{1,\infty}$ according to the different possibilities for the value of first step $\mcl Z(1)-\mcl Z(0)$ of the KMSW encoding walk. The maps are plotted so that their boundary is a horizontal line, and we show some parts of $M_{0,\infty}$ below that line.}
\end{center}
\end{figure}

For $n\in\{0,1\}$, recall that $(M_{n,\infty},\lambda_n)$ denotes the infinite rooted $\Omega$-weighted bipolar-oriented map (with missing edges) obtained by applying the KMSW procedure to $\mcl Z|_{[n,\infty)}$, where $\lambda_n$ is the starting edge of the KMSW procedure. 
By the stationarity of $\mcl Z$, we have that 
\begin{equation}\label{eq:stationarity-rel}
    (M_{1,\infty},\lambda_{1}) \eqD (M_{0,\infty},\lambda_{0}).
\end{equation}
We label the boundary vertices of $M_{1,\infty}$ that have an outgoing edge from left to right by $\{x^1_k\}_{k\in\BB Z}$ so that $\lambda_1$ points from $x_0^1$ to $x_1^1$. We denote by $\beta^{V,1}_{-1}$ (resp.\ $\beta^{V,1}_{0}$) the leftmost directed path from $x^1_{-1}$ (resp.\ $x^1_{0}$) to $\infty$. Moreover, we label the vertices along $\beta^{V,1}_{-1}$ (resp.\ $\beta^{V,1}_{0}$) in directed order by $\{z^1_k\}_{k\in\BB Z_{\geq 0}}$ (resp.\ $\{y^1_k\}_{k\in\BB Z_{\geq 0}}$) so that $z^1_0=x^1_{-1}$ (resp.\ $y^1_0=x^1_{0}$); see the right-hand side of Figure~\ref{fig-funct-equation}.

To prove Proposition~\ref{prop:funct-equations}, we will express the Busemann functions $\mcl X$, $\mcl Y$ and $\mcl Y_{-1}$ of $(M_{0,\infty},\lambda_0)$ in terms of the Busemann functions $\mcl X^1$, $\mcl Y^1$ and $\mcl Y^1_{-1}$ of $(M_{1,\infty},\lambda_1)$, where $\mcl X^1$, $\mcl Y^1$, and $\mcl Y^1_{-1}$ are defined exactly as $\mcl X$, $\mcl Y$, and $\mcl Y_{-1}$ but with $(M_{1,\infty},\lambda_1)$ in place of $(M_{0,\infty},\lambda_0)$. Note that, thanks to \eqref{eq:stationarity-rel}, the Busemann functions $\mcl X^1$, $\mcl Y^1$, and $\mcl Y^1_{-1}$ associated with $M_{1,\infty}$ have the same law as $\mcl X$, $\mcl Y$, and $\mcl Y_{-1}$.

\begin{proof}[Proof of Proposition~\ref{prop:funct-equations}]
Fix $\XDP=\op{SDP}$. The proof for $\XDP=\op{LDP}$ is identical; the only difference comes from the fact that we have $e^{-it k}$ in \eqref{eq:cf-LDP-defn} and $e^{i t k}$ in \eqref{eq:cf-SDP-defn}. We look at the random variable
\[
  \mcl X(1)-\mcl Y(1)=(\mcl X(1)-\mcl X(0))-(\mcl Y(1)-\mcl Y(0)).
\]
Thanks to Proposition~\ref{prop-busem-vert}, $\mcl X(1)-\mcl X(0)$ and $\mcl Y(1)-\mcl Y(0)$ are independent and so the characteristic function of $\mcl X(1)-\mcl Y(1)$ is
\begin{equation}\label{eq:D-characteristic}
  \EE[e^{it (\mcl X(1)-\mcl Y(1))}]=G(t)\overline H(t),
\end{equation}
where we recall that $H(t)$ is the characteristic function of $\mcl Y(1)-\mcl Y(0)$ and $G(t)$ is the characteristic function of $\mcl X(1)-\mcl X(0)$.
We now recompute the above characteristic function by conditioning on the first increment $\mcl Z(1)-\mcl Z(0)$ of the KMSW encoding walk, obtaining in this way the desired functional equation.

Fix $k\in\BB{Z}$. Since the possible increments in $\mcl I$ are $(-i,j)$ with $i,j\ge 0$ and $(1,-1)$, we have
\begin{equation}\label{eq:condition-on-first-step}
  \PP(\mcl X(1)-\mcl Y(1)=k)
  =
  \sum_{\substack{i,j\ge 0\\ \text{or }i=j=-1}}
  \nu(-i,j)\,\PP(\mcl X(1)-\mcl Y(1)=k\mid \mcl Z(1)-\mcl Z(0)=(-i,j)).
\end{equation}
We analyze three different cases.

\smallskip

\noindent\textbf{Case 1: The first step is $(1,-1)$.}
Condition on $\mcl Z(1)-\mcl Z(0)=(1,-1)$. Define the stopping time
\[
  \eta:=\inf\{n\ge 1:\mcl{L}(n)\le 0\}.
\]
Conditionally on $\mcl Z(1)-\mcl Z(0)=(1,-1)$, 
\[
  \eta=1+\tau^1,
\]
where $\tau^1$ is defined as in~\eqref{eq-stp-time-tau} but for the walk $(\mcl Z(t+1)-\mcl Z(1))_{t\geq 0}$.
We introduce the events
\begin{align*}
      &\widetilde{E}_{ij}^{0}:=\left\{\mcl{L}(\eta)=0,\ \mcl{Z}(\eta)-\mcl{Z}(\eta-1)=(-i,j)\right\},
  \qquad i\ge 1,
  \quad j\ge 0,\\
  &\widetilde{E}^{<0}:=\left\{\mcl{L}(\eta)<0\right\}.
\end{align*}
By Proposition \ref{prop:main-comp}, applied to the walk $(\mcl Z(t)-\mcl Z(1))_{t\geq 1}$ and with $k=1$ (note that conditioning on $\mcl Z(1)-\mcl Z(0)=(1,-1)$, we have that $\widetilde{E}_{ij}^{0}=\left\{\mcl{L}({1+\tau^1})-\mcl{L}(1)=-1,\ \mcl{Z}(1+\tau^1)-\mcl{Z}(\tau^1)=(-i,j)\right\}$),
\begin{equation}\label{eq:Eijeta-probability}
  \PP(\widetilde{E}_{ij}^{0}\mid \mcl Z(1)-\mcl Z(0)=(1,-1))
  =\frac{\nu(-i,j)}{\nu(1,-1)}.
\end{equation}
Moreover, conditioning on $\widetilde{E}_{ij}^{0}\cap\{\mcl Z(1)-\mcl Z(0)=(1,-1)\}$, we have that (see the top-right side of \cref{fig-funct-equation}):
\begin{equation}\label{eq:wefvbibwebufiop}
\begin{split}
  \mcl X(1)-\mcl Y(1)
  & =  \mcl X^1(0)-\mcl{X}^{1}(-1)-\mcl Y^1_{-1}(1) \\
  & =
  \bigl(\mcl Y^1(0)-\mcl Y^1(i)\bigr)
  +\bigl(\mcl Y^1(i)-\mcl X^1(-1)\bigr)
  +\bigl(\mcl Y^1_{-1}(0)-\mcl Y^1_{-1}(1)\bigr),
\end{split}
\end{equation}
where in the first equality we used that $x_1=x^1_0$ and $y_1=z^1_1$, while in the second equality we used that $x^1_{0}=y^1_0$ and that $x^1_{-1}=z^1_0$.
Thanks to Proposition~\ref{prop:red-line-decomposition}, conditioning on $\widetilde{E}_{ij}^{0}\cap\{\mcl Z(1)-\mcl Z(0)=(1,-1)\}$, we have that the three summands in~\eqref{eq:wefvbibwebufiop} are independent, and 
\begin{align*}
  \mcl Y^1(i)-\mcl X^1(-1)\stackrel{d}{=} \mcl X^1(j+1)-\mcl X^1(0)\qquad\text{and}\qquad
  \mcl Y^1_{-1}(0)-\mcl Y^1_{-1}(1)\stackrel{d}{=} \mcl Y^1(0)-\mcl Y^1(1).
\end{align*}
 Since the Busemann function $\mcl Y^1$ has independent increments, we conclude that conditioning on $\widetilde{E}_{ij}^{0}\cap\{\mcl Z(1)-\mcl Z(0)=(1,-1)\}$,
\begin{align*}
  \mcl X(1)-\mcl Y(1)
  \stackrel{d}{=}\mcl X^1(j+1)-\mcl Y^1(i+1).
\end{align*}
Consequently (recall \eqref{eq:Eijeta-probability}),
\begin{align}\label{eq:wejibufgewouibnfwope}
\PP(\mcl X(1)-\mcl Y(1)=k, \widetilde E_{ij}^{0}\mid \mcl{Z}(1)-\mcl{Z}(0)=(1,-1)) 
=
\frac{\nu(-i,j)}{\nu(1,-1)}
\PP\bigl(\mcl X^1(j+1)-\mcl Y^1(i+1)=k\bigr).
\end{align}
On the other hand, conditioning on $\widetilde E^{<0}\cap\{ \mcl{Z}(1)-\mcl{Z}(0)=(1,-1)\}$, we have, by the definition of the KMSW bijection, that the edges on the boundary of $M_{0,\infty}$ from $x_{-1}$ to $x_0$ and from $x_0$ to $x_1$ must lie on the boundary of the same face (the one added at time $1+ \tau^1$) and so the edge on the boundary of $M_{0,\infty}$ from $x_0$ to $x_1$ must be the leftmost outgoing edge from $x_0$. As a consequence, we have that $x_1=y_1$ and so
\begin{align*}
 \mcl X(1)-\mcl Y(1)=0.
\end{align*}
Since $\widetilde E^{<0}$ is the complement of $\bigcup_{i\geq 1,j\geq 0} \widetilde E_{ij}^0$, we obtain from the conclusion above and \eqref{eq:Eijeta-probability}-\eqref{eq:wejibufgewouibnfwope} that
\begin{align}\label{eq:first-step-plus-return}
\PP(\mcl X(1)-\mcl Y(1)=k \mid \mcl{Z}(1)-\mcl{Z}(0)=(1,-1)) 
=&
\sum_{j\geq 0}\sum_{i\geq 1}\frac{\nu(-i,j)}{\nu(1,-1)}
\PP\bigl(\mcl X^1(j+1)-\mcl Y^1(i+1)=k\bigr)\notag\\
&+\mathbf{1}_{\{k=0\}}\left(1-\sum_{j\geq 0}\sum_{i\geq 1}\frac{\nu(-i,j)}{\nu(1,-1)}\right).
\end{align}

\noindent\textbf{Case 2: The first step is $(0,j)$.}
Conditioning on $\mcl{Z}(1)-\mcl{Z}(0)=(0,j)$ with $j\ge 0$, then  (see the middle-right side of \cref{fig-funct-equation}) we have that
\begin{equation*}
  \mcl X(1)-\mcl Y(1)
  =
  \mcl X^1(j+1)-\mcl Y^1(1),
\end{equation*}
because $x_1=x^1_{j+1}$ and $y_1=y^1_{1}$.
Consequently,
\begin{align}\label{eq:first-step-plus-return-2}
\PP(\mcl X(1)-\mcl Y(1)=k\mid \mcl{Z}(1)-\mcl{Z}(0)=(0,j)) 
=
\PP\bigl(\mcl X^1(j+1)-\mcl Y^1(1)=k\bigr).
\end{align}

\noindent\textbf{Case 3: The first step is $(-i,j)$ with $i\ge 1$ and $j\ge 0$.}
Conditioning on the event that $\mcl{Z}(1)-\mcl{Z}(0)=(-i,j)$ with $i\ge 1$ and $j\ge 0$, we have that the edges on the boundary of $M_{0,\infty}$ from $x_{-1}$ to $x_0$ and from $x_0$ to $x_1$ must lie on the boundary of the same face (the one added at time 1) and so the edge on the boundary of $M_{0,\infty}$ from $x_0$ to $x_1$ must be the leftmost outgoing edge from $x_0$ (see the bottom-right side of \cref{fig-funct-equation}). As a consequence, we have that $x_1=y_1$ and so
\begin{equation}\label{eq:first-step-negative}
  \mcl X(1)-\mcl Y(1)=0.
\end{equation}

\medskip

\noindent We can now combine the three cases above. Using \eqref{eq:first-step-plus-return}, \eqref{eq:first-step-plus-return-2}, and  \eqref{eq:first-step-negative}, we have that
\begin{align*}
  \PP(\mcl X(1)-\mcl Y(1)=k)
  =&\,\nu(1,-1)\cdot\sum_{j\geq 0}\sum_{i\geq 1}\frac{\nu(-i,j)}{\nu(1,-1)}
\PP\bigl(\mcl X^1(j+1)-\mcl Y^1(i+1)=k\bigr)\notag\\
&+\nu(1,-1)\cdot\mathbf{1}_{\{k=0\}}\left(1-\sum_{j\geq 0}\sum_{i\geq 1}\frac{\nu(-i,j)}{\nu(1,-1)}\right)\notag\\
&+\sum_{j\geq 0}\nu(0,j)\PP\bigl(\mcl X^1(j+1)-\mcl Y^1(1)=k\bigr)\notag\\
&+\mathbf{1}_{\{k=0\}}\sum_{j\geq 0}\sum_{i\geq 1}\nu(-i,j)\\
=&\,\mathbf{1}_{\{k=0\}}\nu(1,-1)+\sum_{j\geq 0}\sum_{i\geq 0}\nu(-i,j)
\PP\bigl(\mcl X^1(j+1)-\mcl Y^1(i+1)=k\bigr).
\end{align*}
(We note that in the last line, we have combined some terms coming from different step types. The fact that these terms combine so nicely was unexpected for us, and we do not have an a priori conceptual explanation for it.)
Multiplying the last expression by $e^{itk}$ and summing over $k\in\BB{Z}$, gives
\begin{align*}
  \EE[e^{i t (\mcl X(1)-\mcl Y(1))}]
  &=
  \sum_{i,j\ge 0}
  \nu(-i,j)
  \EE\left[e^{it(\mcl X^1(j+1)-\mcl Y^1(i+1))}\right]
  +\nu(1,-1).
\end{align*} 
The left-hand side is equal to $G(t)\overline H(t)$ as we already explained in \eqref{eq:D-characteristic}. Now, recalling from \eqref{eq:stationarity-rel} that $\mathcal{X}\stackrel{d}{=}\mathcal{X}^1$ and  $\mathcal{Y}\stackrel{d}{=}\mathcal{Y}^1$, from Proposition~\ref{prop-busemann-property} that $\mathcal{X}(s)|_{s\geq 0}$ has i.i.d.\ increments (with characteristic function $G$), and from Proposition~\ref{prop-busem-vert} that $\mathcal{Y}$ has i.i.d.\ increments (with characteristic function $H$) and is independent of $\mathcal{X}(s)|_{s\geq 0}$, we conclude that
\[
  G(t)\overline H(t)
  =
  \sum_{i,j\ge 0}\nu(-i,j)G(t)^{j+1}\overline H(t)^{\,i+1}
  +\nu(1,-1).
\]
Since $G$ and $H$ are continuous, $G(0)=1$ and $H(0)=1$, there exists $r>0$ such that for $t\in (-r,r)$ both $G(t)$ and $H(t)$ are non-zero. Dividing by $G(t)\overline H(t)$, we get the equation in~\eqref{eq:master-functional-eq-sdp}.
\end{proof}

We also record the following useful fact that will be used in Sections~\ref{sect:tails-LDP}~and~\ref{sect:tails-sdp}.

\begin{cor}\label{cor:remaining-equation}
	Let $E_{ij}^k$ be as in \eqref{eq:event-Eijk}.
	Define the nonnegative integer-valued random variables
	\[
	A:=\sum_{i\ge 1,j\ge 0}\sum_{k=1}^{i}(i+1-k)\mathbf 1_{E_{ij}^k},
	\qquad
	B:=\sum_{i\ge 1,j\ge 0}\sum_{k=1}^{i}(j+1)\mathbf 1_{E_{ij}^k}.
	\]
	Then, conditional on all events $E_{ij}^{k}$ and the pair $(A,B)$,
	\[
	\mcl{X}(0)-\mcl{X}(-1)\eqD-\mcl{Y}'(A)+\mcl{X}'(B),
	\]
	where $\mcl{Y}'$ and $\mcl{X}'$ are mutually independent copies of $\mcl{Y}$ and $\mcl{X}$, and the pair $(\mcl{Y}',\mcl{X}')$ is independent of all events $E_{ij}^{k}$ and the pair $(A,B)$.
\end{cor}

\begin{proof}
    Conditioning on $E_{ij}^{k}$, we can write
    \begin{align}\label{eq:wefjbfweuiobfwe}
      \mcl{X}(0)-\mcl{X}(-1)&=(\mcl{Y}(0)-\mcl{Y}(i+1-k))+(\mcl{Y}(i+1-k)-\mcl{X}(-1))
    \end{align}
    because $x_0=y_0$.
    Using Proposition~\ref{prop:red-line-decomposition}, we deduce that for all $i\ge k\ge 1$ and $j\ge 0$,
    \begin{align*}
      \left(\mcl{X}(0)-\mcl{X}(-1)\mid E_{ij}^{k} \right)\stackrel{d}{=}(\mcl{Y}'(0)-\mcl{Y}'(i+1-k))+(\mcl{X}'(j+1)-\mcl{X}'(0)).
    \end{align*}
    The conclusion immediately follows, recalling that $\mcl{Y}'(0)=\mcl{X}'(0)=0$.
\end{proof}

\begin{remark}\label{rmk:path-vs-geo}
It is interesting to compare the LDP and SDP Busemann functions considered in this paper with the analogous Busemann function obtained by using leftmost directed \emph{paths} to $\infty$ (in place of leftmost directed \emph{geodesics} to $\infty$). In fact, the argument leading to the functional equation in Proposition~\ref{prop:funct-equations} has an analogous version for leftmost directed paths. In this case, the Busemann increment along the (green) leftmost directed path $\beta_{0}^{V}$ is always $-1$, so that the corresponding characteristic function is $H(t)=e^{-it}$, whereas the Busemann increment along the (blue) boundary $\beta_0^R$ has a two-sided distribution on $\mathbb Z$ with Cauchy-type tails.\footnote{The fact that the tails are Cauchy can be proved using the functional equation in Proposition~\ref{prop:funct-equations} as we are going to explain in this remark.} One then obtains exactly the same functional equation as in Proposition~\ref{prop:funct-equations}.

This comparison highlights a subtle but important role played by the fact that we consider LDP or SDP \emph{geodesics} in the remainder of the paper. Indeed, in the LDP case, the increments of both Busemann functions are supported on $\mathbb Z_{\leq -1}$, while in the SDP case, they are supported on $\mathbb Z_{\geq -1}$. Consequently, in both cases, the corresponding characteristic functions admit holomorphic extensions to the upper half-plane, which is the key input for the complex-analytic argument in the next two sections.

For leftmost directed \emph{paths}, this mechanism breaks down. The Busemann increment along the boundary has two-sided Cauchy-type tails and therefore has no non-trivial exponential moment in either direction (in particular, the main assumption for all the lemmas in Appendix~\ref{sect:prel-lem} fails). Consequently, its characteristic function $G$ does not admit a holomorphic extension to either the upper or the lower half-plane. Hence, the complex-analytic argument used in this paper cannot be applied, even though the same type of functional equation continues to hold on the real line. (Of course, in the case of leftmost directed \emph{paths}, since we know that $H(t)=e^{-it}$, it is quite simple to solve the equation explicitly, obtaining that the tails are Cauchy-type.)
\end{remark}

\section{From the equation to tail asymptotics: The LDP case}\label{sect-ldp-case}

In this section, we make rigorous the strategy outlined in Section~\ref{sect:proof-tecn-a-b} to solve Problem~\ref{item:probB} in the $\op{LDP}$ case. We invite the reader to review those explanations before reading this section.

Recall that $\nu$ is the probability measure on $\mathcal{I}=\{(-i,j): i,j\in \BB{Z}_{\ge 0}\}\cup\{(1,-1)\}$ defined in \eqref{eq:nu-distrib}.
We defined 
\begin{equation*}
	f(k) := \BB P\left( \mathcal X(0) - \mathcal X(-1) = k \right),
	\qquad
	g(k) := \BB P\left( \mathcal X(1) - \mathcal X(0) = k \right),
    \qquad
    h(k):=\BB{P}(\mcl Y(1)-\mcl Y(0)=k),
\end{equation*}
where $\mcl X$ is the Busemann function in Proposition~\ref{prop-busemann} and $\mcl Y$ is the Busemann function in Proposition~\ref{prop-busem-vert}. In particular, $f$ is a probability distribution on $\mathbb{Z}$, while $g$ and $h$ are probability distributions on $\mathbb{Z}_{\le -1}$. 
We introduced the characteristic functions:
\begin{align}\label{eq:def of g and h}
G(s):=\sum_{k\le -1} g(k)e^{-isk}\quad\text{and}\quad
H(t):=\sum_{k\le -1} h(k)e^{-itk}.
\end{align}
Set
\begin{equation}\label{eq:defn-eps-deltabar}
    \epbar(t):=1-\overline G(t)=1- G(-t),
\qquad
\delta(t):=1-H(t).
\end{equation}
Thanks to Propositions~\ref{prop-busemann-property}~and~\ref{prop-busem-vert}, the functions $G$ and $H$ are characteristic functions of random variables whose support is not a singleton; thus, thanks to Lemma~\ref{lem:lattice-compact}, there exists $r>0$ such that
\begin{equation}\label{eq:wefjbfouwebnfweb}
    \epbar(t)\neq 0,
    \qquad
    \delta(t)\neq 0
    \qquad\text{for every } t\in(-r,r)\setminus\{0\}.
\end{equation}
Thanks to Proposition~\ref{prop:funct-equations}, we have the equation
\begin{equation*}
\sum_{(i,j)\in\mcl I}\nu(i,j) \overline G(t)^{j} H(t)^{\,-i}=1.
\end{equation*}
Equivalently,
\begin{equation}\label{eq:main-identity-eps}
	\BB E\bigl[(1-\epbar(t))^{R}(1-\delta(t))^{-L}\bigr]=1, \quad\text{where $(L,R)\sim \nu$}
\end{equation}

\subsection{Asymptotics for \texorpdfstring{$\epbar(t)/\delta(t)$}{epsilon-bar(t)/delta(t)}}

\begin{lem}\label{lem:asymp-exp-gen-LDP}
The equation in \eqref{eq:main-identity-eps} implies the asymptotic relation
\begin{equation}
\frac{\sigma_R^2}{2}\,\epbar(t)^2-\rho\,\sigma_L\,\sigma_R\,\epbar(t)\,\delta(t)+\frac{\sigma_L^2}{2}\,\delta(t)^2=o\Big((|\epbar(t)|+|\delta(t)|)^{2+\eta}\Big)
\qquad \text{as }t\to 0,
\label{eq:key-asymptotic}
\end{equation}
where $\eta>0$ is as in \eqref{eq:moment-assumption}.
\end{lem}

\begin{proof}
Fix $(m,n)\in \{(-1,-1)\}\cup \BB Z_{\ge 0}^2$. For $(u,v)$ in a neighborhood of $(0,0)$, Taylor's expansion gives
\begin{align}
(1-u)^m(1-v)^n
&=
1-mu-nv+\frac{m(m-1)}{2}u^2+mn\,uv+\frac{n(n-1)}{2}v^2
+r_{m,n}(u,v),
\label{eq:pointwise-expansion}
\end{align}
where $r_{m,n}(u,v)=O((|u|+|v|)^3)$ as $(u,v)\to(0,0)$.
Moreover, when $(m,n)\neq (-1,-1)$, setting
\[
\phi(s)=\phi_{m,n,u,v}(s):=(1-su)^m(1-sv)^n,
\]
we have the integral remainder formulas
\begin{equation}\label{eq:int-rem-form}
    r_{m,n}(u,v)
=
\int_0^1 (1-s)\bigl(\phi''(s)-\phi''(0)\bigr)\,ds
=
\frac12\int_0^1 (1-s)^2\phi'''(s)\,ds.
\end{equation}

Now apply \eqref{eq:pointwise-expansion} with $(m,n)=(R,-L)$ and $(u,v)=(\epbar(t),\delta(t))$, take expectations, and use \eqref{eq:main-identity-eps}. We obtain
\[
0
=
-\BB E[R]\epbar(t)+\BB E[L]\delta(t)
+\frac12\BB E[R(R-1)] \epbar(t)^2
-\BB E[LR]\epbar(t)\delta(t)
+\frac12\BB E[L(L+1)]\delta(t)^2
+\BB{E}\left[r_{R,-L}(\epbar(t),\delta(t))\right].
\]
Since $\BB E[L]=\BB E[R]=0$, and
\[
\BB E[L(L+1)]=\BB E[L^2]+\BB E[L]=\sigma_L^2,
\qquad
\BB E[R(R-1)]=\BB E[R^2]-\BB E[R]=\sigma_R^2,
\]
while
\[
\BB E[LR]=\rho\,\sigma_L\sigma_R,
\]
to complete the proof it only remains to show that
\begin{equation}\label{eq:wfhviqeocew}
\BB E\left[r_{R,-L}(\epbar(t),\delta(t))\right]
=
o\bigl(a(t)^{2+\eta}\bigr), \qquad\text{where } a(t):=|\epbar(t)|+|\delta(t)|.
\end{equation}
Let
\[
A:=\{(L,R)\neq(1,-1)\}.
\]
Fix $\omega\in A$, and consider $\phi(s)=(1-s\epbar(t))^{R}(1-s\delta(t))^{-L}$.
On $A$, we have $R\in\BB Z_{\ge 0}$ and $-L\in\BB Z_{\ge 0}$. Also, for every $s\in[0,1]$,
\[
|1-s\epbar(t)|
=
|(1-s)+s\overline G(t)|
\le (1-s)+s|\overline G(t)|
\le 1,
\]
because $|\overline G(t)|\le 1$. Similarly,
\[
|1-s\delta(t)|\le 1.
\]
A direct computation gives
\[
|\phi''(s)|
\le
R(R-1)|\epbar(t)|^2
+2R(-L)\,|\epbar(t)\delta(t)|
+(-L)(-L-1)|\delta(t)|^2
\le (R-L)^2 a(t)^2,
\]
and another direct computation yields
\[
|\phi'''(s)|
\le
 (R-L)^3 a(t)^3.
\]
Hence, by the integral remainder formulas in \eqref{eq:int-rem-form},
\[
|r_{R,-L}(\epbar(t),\delta(t))|
\le C\min\bigl((R-L)^2a(t)^2,\,(R-L)^3a(t)^3\bigr),
\]
for some constant $C>0$.
Recall now $\eta>0$ from~\eqref{eq:ass-weights-1} and note that we can always assume that $\eta\in(0,1)$. Since $\min\{1,x\}\le x^\eta$ for every $x\ge0$, we obtain
\[
|r_{R,-L}(\epbar(t),\delta(t))|
\le
C (R-L)^2a(t)^2\min\{1,(R-L)a(t)\}
\le
C (R-L)^{2+\eta}a(t)^{2+\eta}.
\]
Therefore,
\[
\frac{|r_{R,-L}(\epbar(t),\delta(t))|}{a(t)^{2+\eta}}\mathbf 1_A
\le C(R-L)^{2+\eta}
\le C'\bigl(|R|^{2+\eta}+|L|^{2+\eta}\bigr),
\]
for some constant $C'>0$.
Moreover, for each fixed $\omega\in A$, the map
\[
(\epbar,\delta)\longmapsto (1-\epbar)^R(1-\delta)^{-L}
\]
is a polynomial in $(\epbar,\delta)$. After subtracting all terms of total degree at most $2$, the remainder is $O(a(t)^3)$. Since $\eta\in(0,1)$, this implies
\[
\frac{r_{R,-L}(\epbar(t),\delta(t))}{a(t)^{2+\eta}}\mathbf 1_A
\longrightarrow 0
\qquad\text{almost surely as }t\to0.
\]
On $A^c=\{(L,R)=(1,-1)\}$, we have
\[
(1-\epbar(t))^R(1-\delta(t))^{-L}
=
(1-\epbar(t))^{-1}(1-\delta(t))^{-1},
\]
and the standard second-order Taylor expansion of $(1-u)^{-1}(1-v)^{-1}$ at $(0,0)$ shows that
\[
\frac{r_{R,-L}(\epbar(t),\delta(t))}{a(t)^{2+\eta}}\mathbf 1_{A^c}
\longrightarrow 0
\qquad\text{almost surely as }t\to0,
\]
and that, for $t$ small enough,
\[
\frac{|r_{R,-L}(\epbar(t),\delta(t))|}{a(t)^{2+\eta}}\mathbf 1_{A^c}
\le C,
\]
for some constant $C>0$.

Combining the two parts, we obtain, for all sufficiently small $t$,
\[
\left|
\frac{r_{R,-L}(\epbar(t),\delta(t))}{a(t)^{2+\eta}}
\right|
\le
C\bigl(1+|L|^{2+\eta}+|R|^{2+\eta}\bigr),
\]
and the right-hand side is integrable by the assumption in~\eqref{eq:moment-assumption}. Therefore, dominated convergence yields \eqref{eq:wfhviqeocew}, and hence \eqref{eq:key-asymptotic}.
\end{proof}

\begin{prop}\label{prop:asympt-ratio-LDP}
Let $\rho\in(-1,0)$ be as in \eqref{eq:defn-corr}. Set
\begin{equation}\label{eq:fwebeuionfiopeqw}
    \lambda_\pm:=\frac{\sigma_L}{\sigma_R}\Bigl(\rho\pm i\sqrt{1-\rho^2}\Bigr)=\frac{\sigma_L}{\sigma_R}e^{i\theta_{\pm}},
\end{equation}
with $\theta_{\pm}=\pm\arccos(\rho)\in(-\pi,-\pi/2)\cup(\pi/2,\pi)$, i.e.\ $\lambda_\pm$ are the two solutions of
\[
\frac{\sigma_R^2}{2}\lambda^2-\rho\sigma_L\sigma_R\lambda+\frac{\sigma_L^2}{2}=0.
\]
Then there exists $\lambda\in\{\lambda_+,\lambda_-\}$ such that
\begin{equation}\label{eq:asympt-ratio-mistakes}
\frac{\epbar(t)}{\delta(t)}=
\begin{cases}
\lambda+o\bigl((|\epbar(t)|+|\delta(t)|)^\eta\bigr)\quad &\text{as } t\downarrow 0,\\[3pt]
\overline{\lambda}+o\bigl((|\epbar(t)|+|\delta(t)|)^\eta\bigr)\quad &\text{as } t\uparrow 0.
\end{cases}
\end{equation}
In particular (recall the notation introduced in Section~\ref{sect:not}),
\begin{equation}\label{eq:asympt-imratio-mistakes-LDP}
\arg\left(\frac{\epbar(t)}{\delta(t)}\right)=
\begin{cases}
\arg(\lambda)+o\bigl((|\epbar(t)|+|\delta(t)|)^\eta\bigr)\quad &\text{as } t\downarrow 0,\\[3pt]
-\arg(\lambda)+o\bigl((|\epbar(t)|+|\delta(t)|)^\eta\bigr)\quad &\text{as } t\uparrow 0,
\end{cases}
\end{equation}
and
\begin{equation}\label{eq:asympt-reratio-mistakes-LDP}
\frac{|\epbar(t)|}{|\delta(t)|}
=
\frac{\sigma_L}{\sigma_R}
+
o\bigl((|\epbar(t)|+|\delta(t)|)^\eta\bigr)
\qquad \text{as } t\to 0.
\end{equation}
\end{prop}

\begin{proof}
Set
\begin{equation}\label{eq:intro-little-q}
q(z):=\frac{\sigma_R^2}{2}z^2-\rho\sigma_L\sigma_R z+\frac{\sigma_L^2}{2}
=\frac{\sigma_R^2}{2}(z-\lambda_+)(z-\lambda_-).
\end{equation}
Recall the definition of $r$ from \eqref{eq:wefjbfouwebnfweb}. Let $(t_n)$ be any sequence of strictly positive real numbers such that $t_n\downarrow 0$ and $t_n<r$ for every $n$. Set
\[
a(t_n):=|\epbar(t_n)|+|\delta(t_n)|.
\]
By Lemma~\ref{lem:asymp-exp-gen-LDP}, there exists a sequence $(\xi_n)$ of complex numbers such that $\xi_n\to0$ and
\begin{equation}
q\left(\frac{\epbar(t_n)}{\delta(t_n)}\right)\delta(t_n)^2=\xi_n \cdot a(t_n)^{2+\eta}.
\label{eq:key-asymptotic-sequence}
\end{equation}
We first show that $(\frac{\epbar(t_n)}{\delta(t_n)})$ is bounded. Suppose, for contradiction, that $|\frac{\epbar(t_n)}{\delta(t_n)}|\to\infty$ along a subsequence. Since $\epbar(t_n)\neq 0$, dividing \eqref{eq:key-asymptotic-sequence} by $\epbar(t_n)^2$ and taking absolute values gives
\[
\left|
\frac{\sigma_R^2}{2}
-\rho\sigma_L\sigma_R\left(\frac{\epbar(t_n)}{\delta(t_n)}\right)^{-1}
+\frac{\sigma_L^2}{2}\left(\frac{\epbar(t_n)}{\delta(t_n)}\right)^{-2}
\right|
=
|\xi_n|\left(1+\left|\frac{\epbar(t_n)}{\delta(t_n)}\right|^{-1}\right)^2 a(t_n)^\eta.
\]
Along that subsequence, the right-hand side tends to $0$, while the left-hand side tends to $\sigma_R^2/2>0$, a contradiction. Hence $(\frac{\epbar(t_n)}{\delta(t_n)})$ is bounded.

Now let $(\zeta_{n_k}):=(\frac{\epbar(t_{n_k})}{\delta(t_{n_k})})$ be any convergent subsequence, say $\zeta_{n_k}\to\mu\in\BB C$. Dividing \eqref{eq:key-asymptotic-sequence} by $\delta(t_{n_k})^2$ and taking absolute values, we get 
\begin{equation}\label{eq:wfevbifvbweibnfw}
\left|q\left(\zeta_{n_k}\right)\right| = |\xi_{n_k}| \left(1+\left|\zeta_{n_k}\right|\right)^2 a(t_{n_k})^\eta. 
\end{equation}
Since $(\zeta_{n_k})$ is bounded, $\xi_{n_k}\to0$, and $a(t_{n_k})\to0$, the right-hand side tends to $0$. Passing to the limit yields $q(\mu)=0$, so $\mu\in\{\lambda_+,\lambda_-\}$.

The previous step actually shows that the function
\[
\zeta(t):=\frac{\epbar(t)}{\delta(t)},\qquad t\in(0,r),
\]
is bounded on some interval $(0,\rad)$: Otherwise we could find a sequence $t_n\downarrow0$ such that $|\zeta(t_n)|\to\infty$, contradicting the boundedness result above.
Choose two disjoint open balls $U_+$ and $U_-$ centered at $\lambda_+$ and $\lambda_-$, respectively. We claim that there exists $r'\in(0,\rad)$ such that
\[
\zeta((0,r'))\subset U_+\cup U_-.
\]
Indeed, otherwise there would exist a sequence $t_n\downarrow0$ with $\zeta(t_n)\notin U_+\cup U_-$ for all $n$. Since $\zeta$ is bounded on $(0,\rad)$, this sequence has a convergent subsequence; by the previous paragraph, its limit must lie in $\{\lambda_+,\lambda_-\}\subset U_+\cup U_-$, a contradiction.

Since $\epbar$ and $\delta$ are continuous and $\delta$ does not vanish on $(0,r)$, the map $\zeta$ is continuous on $(0,r)$. The interval $(0,r')$ is connected, hence $\zeta((0,r'))$ is connected. As $U_+$ and $U_-$ are disjoint open sets, it follows that $\zeta((0,r'))$ is entirely contained in one of them. Therefore $\zeta(t)$ has a limit $\lambda\in\{\lambda_+,\lambda_-\}$ as $t\downarrow0$.

To obtain the error term in \eqref{eq:asympt-ratio-mistakes}, set
\[
a(t):=|\epbar(t)|+|\delta(t)|.
\]
Lemma~\ref{lem:asymp-exp-gen-LDP} gives
\[
|q(\zeta(t))|
=
\frac{|q(\zeta(t))\delta(t)^2|}{|\delta(t)|^2}
=
o\left(\frac{a(t)^{2+\eta}}{|\delta(t)|^2}\right).
\]
Since $\zeta(t)$ is bounded on $(0,\rad)$ and $a(t)=\bigl(1+|\zeta(t)|\bigr)|\delta(t)|$,
we get
\[
\frac{a(t)^{2+\eta}}{|\delta(t)|^2}
=
\bigl(1+|\zeta(t)|\bigr)^2 a(t)^\eta
=
O\bigl(a(t)^\eta\bigr),
\]
and therefore
\[
q(\zeta(t))=o\bigl(a(t)^\eta\bigr)
\qquad\text{as }t\downarrow0.
\]
Let $\lambda'$ be the other root in $\{\lambda_+,\lambda_-\}\setminus\{\lambda\}$. Since $\zeta(t)\to\lambda$, we have $|\zeta(t)-\lambda'|\ge c$ for some $c>0$ and all sufficiently small $t>0$. Using the factorization of $q$ in \eqref{eq:intro-little-q}, we get
\[
|\zeta(t)-\lambda|
=
\frac{2}{\sigma_R^2}\frac{|q(\zeta(t))|}{|\zeta(t)-\lambda'|}
=
o\bigl(a(t)^\eta\bigr),
\]
which proves the first line of \eqref{eq:asympt-ratio-mistakes}.

Since $\rho\in(-1,0)$, and so $\im\lambda\neq0$, the $\arg(\cdot)$ function is $C^1$ in a neighborhood of $\lambda$. Hence
\[
\arg\left(\frac{\epbar(t)}{\delta(t)}\right)
=
\arg(\lambda)+O\left(\left|\frac{\epbar(t)}{\delta(t)}-\lambda\right|\right)
=
\arg(\lambda)+o\bigl(a(t)^\eta\bigr)
\qquad\text{as }t\downarrow0,
\]
which proves the first line of \eqref{eq:asympt-imratio-mistakes-LDP}. Also,
\[
\left|
\frac{|\epbar(t)|}{|\delta(t)|}-\frac{\sigma_L}{\sigma_R}
\right|
=
\bigl||\zeta(t)|-|\lambda|\bigr|
\le |\zeta(t)-\lambda|
=
o\bigl(a(t)^\eta\bigr),
\]
and  this proves \eqref{eq:asympt-reratio-mistakes-LDP} as $t\downarrow0$.

Finally, because the coefficients of $G$ and $H$ are real, $\epbar(-t)=\overline{\epbar(t)}$ and $\delta(-t)=\overline{\delta(t)}$,
so $\frac{\epbar(-t)}{\delta(-t)}$ is equal to the conjugate of $\frac{\epbar(t)}{\delta(t)}$.
Taking $t>0$ and replacing it by $-t$, we obtain all the remaining claims.
\end{proof}

\subsection{A bound for \texorpdfstring{$\eps(t)$}{epsilon(t)}}

We need the following bound on $\eps(t)$ to later control the boundary values of the function $T_1$ in~\eqref{eq:defn-T1-LDP}.

\begin{lem}\label{lem:bound-on-eps}
There exists a constant $C>0$ such that
  \[
    |\eps(t)| \le C\sqrt{|t|}
    \quad\text{for all }t\in \BB R.
  \]
\end{lem}

\begin{figure}[ht!]
    \begin{center}
    \includegraphics[width=0.95\textwidth]{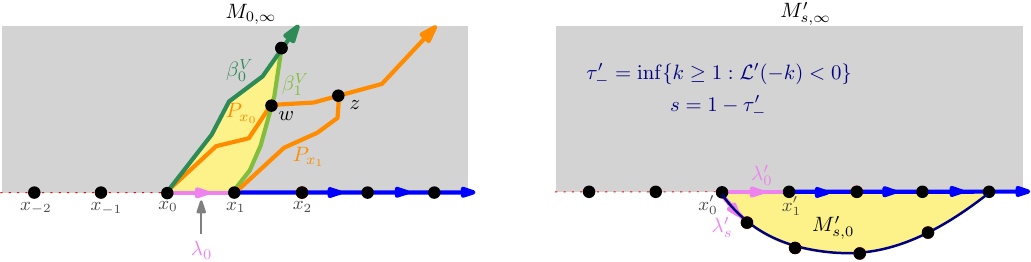}  
    \caption{\label{fig-bound-on-eps}  
    Two illustrations for the proof of Lemma~\ref{lem:bound-on-eps}. The two yellow regions (which include all their boundary edges),  have the same number of edges. 
    }
    \end{center}
\end{figure}

\begin{proof}
    It is enough to show that
    \[
    \BB P(\mcl X(1)\leq -n)\leq C'n^{-1/2}.
    \]
    Indeed, the result then follows immediately by applying Lemma~\ref{lem-upper-taub-tail} to the nonnegative integer-valued random variable $-\mcl X(1)$, whose law is
    \[
    \BB P(\mcl X(1)=-n).
    \]

    \medskip

    \noindent\emph{\textbf{Step 1: An upper bound on $|\mcl X(1)|$.}}
    Let $\beta_{0}^{V}$ (resp.\ $\beta_{1}^{V}$) be the leftmost directed path from $x_0$ (resp.\ $x_1$) to $\infty$ in $M_{0,\infty}$. Let $\mcl E_{0,1}$ be the set of edges of $M_{0,\infty}$ inside the region delimited by the root edge $\lambda_{0}$ from $x_{0}$ to $x_{1}$ and the paths $\beta_{0}^{V}$ and $\beta_{1}^{V}$ up to their coalescence point (including $\lambda_{0}$ and the edges that lie on these paths); see the yellow region on the left-hand side of Figure~\ref{fig-bound-on-eps}. The existence of such a coalescent point is ensured by~\cite[Lemma 2.15]{bgw-bipolar-busemann}.

    We claim that
    \[
    |\mcl X(1)|\leq \#\mcl E_{0,1}.
    \]
    Indeed, let $P_{x_0}$ and $P_{x_1}$ be the leftmost LDP geodesics to $\infty$ from $x_0$ and $x_1$, respectively. Denote by $z$ their coalescence vertex, whose existence is ensured by~\cite[Lemma 4.4]{bgw-bipolar-busemann}. Note that if $z$ is the starting or terminal vertex of an edge in $\mcl E_{0,1}$, then the claim is immediate. We may therefore assume that this is not the case.

    By planarity, $P_{x_{0}}$ has to intersect with $\beta_{1}^{V}$. Let $w$ be the first intersecting point of $P_{x_{0}}$ with $\beta_{1}^{V}$. Then the segment of $P_{x_{0}}$ from $x_{0}$ to $w$ has to stay on the right of $\beta_{0}^{V}$ by the leftmost property of $\beta_{0}^{V}$, and has to stay on the left of $\beta_{1}^{V}$ by the choice of $w$. Thus the segment of $P_{x_{0}}$ from $x_{0}$ to $w$ is contained in $\mcl{E}_{0,1}$. In addition, as $P_{x_{1}}$ lies on the right of $\beta_{0}^{V}$ by the leftmost property of $\beta_{1}^{V}$, the choice of $w$ ensures that it lies between $x_{0}$ and $z$ on $P_{x_{0}}$. 
    
    Let $\ell$ denote the number of edges of $\beta_{1}^{V}$ between $x_1$ and $w$. Then
    \[
    \mcl X(1)
    =
    \op{LDP}_{M_{0,\infty}}(x_1,z)
    -
    \left(
        \op{LDP}_{M_{0,\infty}}(x_0,w)
        +
        \op{LDP}_{M_{0,\infty}}(w,z)
    \right).
    \]
    Since $\mcl X(1)\leq -1$,
    \[
    |\mcl X(1)|
    =
    \op{LDP}_{M_{0,\infty}}(w,z)
    -
    \op{LDP}_{M_{0,\infty}}(x_1,z)
    +
    \op{LDP}_{M_{0,\infty}}(x_0,w).
    \]
    Moreover,
    \[
    \op{LDP}_{M_{0,\infty}}(x_1,z)
    \geq
    \ell+\op{LDP}_{M_{0,\infty}}(w,z),
    \]
    since one can concatenate the segment of $\beta_{1}^{V}$ from $x_1$ to $w$ with a longest directed path from $w$ to $z$. Hence
    \[
    |\mcl X(1)|
    \leq
    \op{LDP}_{M_{0,\infty}}(x_0,w)
    \leq
    \#\mcl E_{0,1}.
    \]

    \medskip

    \noindent\emph{\textbf{Step 2: A tail estimate for $\#\mcl E_{0,1}$.}}
    It remains to show that
    \[
    \mathbb P(\#\mcl E_{0,1}\geq n)\leq C'n^{-1/2}.
    \]

    \medskip

    \noindent\emph{Step 2a: Orientation reversal of the map.}
To this end, let $\varphi$ be an orientation-reversing homeomorphism of the plane, and let (see Figure~\ref{fig-bound-on-eps})
\[
    M'_{-\infty,\infty}:=\varphi(M_{-\infty,\infty}).
\]
We couple the two maps using this identity. Let $\lambda'_0=:=\varphi(\lambda_0)$ points from $x_{0}'$ to $x_{1}'$, and set
\[
    \mcl E'_{0,1}:=\varphi(\mcl E_{0,1}),
    \qquad
    N':=\#\mcl E'_{0,1}.
\]
Since $\varphi$ is a bijection on edges, under this coupling we have
\begin{equation}\label{eq:nfewowefipwef}
     N':=\#\mcl E'_{0,1}
    =
    \#\mcl E_{0,1}
    =:N.
\end{equation}
The map $M'_{-\infty,\infty}$ is again bipolar-oriented, so it admits a KMSW encoding, whose increment distribution satisfies
\[
    \nu'(-i,j)=\nu(-j,i).
\]
The function $\varphi$  maps leftmost directed paths to rightmost directed paths. Consequently, $\mcl E'_{0,1}$ is the set of edges in the closed region bounded by the rightmost directed path from $x'_0$ to $\infty$ and the union of the root edge from $x'_{0}$ to $x'_{1}$ with the rightmost directed path from $x'_1$ to $\infty$.

Let
\[
    \mcl Z'=(\mcl L',\mcl R'):\BB Z\longrightarrow\BB Z^2
\]
be the bi-infinite KMSW encoding walk of $M'_{-\infty,\infty}$, translated so that $\mcl Z'(0)=(0,0)$, as in~\cite[Lemma 2.14]{bgw-bipolar-busemann}. Define the backward ladder time
\[
    \tau'_-
    :=
    \inf\{k\geq 1:\mcl L'(-k)<0\},
    \qquad
    s:=1-\tau'_-.
\]
By the definition of $\tau'_-$,
\[
    \mcl L'(j)\geq 0
    \qquad
    \text{for every }j\in[s,0]\cap\BB Z.
\]
Moreover, the only positive value of the first coordinate of a KMSW increment is $1$. Since $\mcl L'(-\tau'_{-})<0$ and $\mcl L'(1-\tau'_-)\geq 0$, we necessarily have
\[
    \mcl L'(s)=\mcl L'(0)=0.
\]

Let $M'_{s,0}$ be the finite map (with missing boundary edges) obtained by applying the KMSW procedure to
\[
    \bigl(
        \mcl Z'(s+j)-\mcl Z'(s)
    \bigr)_{0\leq j\leq -s}.
\]
By construction of the KMSW procedure, the active edges $\lambda'_s$ and $\lambda'_0$ have the same initial vertex $x'_0$~\cite[Lemma 2.8]{bgw-bipolar-busemann}, and $\lambda'_s$ is the rightmost outgoing edge from $x'_0$.
Consequently, $\mcl E'_{0,1}$ consists of the non-missing edges of $M'_{s,0}$ together with the edges of $M'_{-\infty,\infty}$ corresponding to the missing edges on the upper-right boundary of $M'_{s,0}$.

The interval $[s,0]\cap\BB Z$ contains $\tau'_-$ active edges, so $M'_{s,0}$ has $\tau'_-$ non-missing edges. By the usual KMSW boundary-length formula~\cite[Lemma 2.7 (1)]{bgw-bipolar-busemann}, the number $UR_-$ of missing edges on its upper-right boundary is
\[
\begin{aligned}
    UR_-
    :=
    \bigl(\mcl R'(0)-\mcl R'(s)\bigr)
    -
    \min_{j\in[s,0]\cap\BB Z}
    \bigl(\mcl R'(j)-\mcl R'(s)\bigr) 
    =
    \mcl R'(0)
    -
    \min_{j\in[s,0]\cap\BB Z}\mcl R'(j) 
    =
    -\min_{j\in[s,0]\cap\BB Z}\mcl R'(j),
\end{aligned}
\]
where the last equality uses $\mcl R'(0)=0$. It follows that
\begin{equation}\label{eq:jbiebfoewbfwo}
    N'\leq \tau'_-+UR_-.
\end{equation}

\medskip

\noindent\emph{Step 2b: Tail estimates for $\tau'_-$ and $UR_-$.}
For $k\in\BB Z_{\geq 0}$, define the time-reversed walk
\[
    \widehat{\mcl Z}(k)=
    \bigl(\widehat{\mcl L}(k),
          \widehat{\mcl R}(k)\bigr)
    :=
    -\mcl Z'(-k).
\]
Its increments satisfy
\[
\begin{aligned}
    \widehat{\mcl Z}(k)-\widehat{\mcl Z}(k-1)
    &=
    \mcl Z'(-k+1)-\mcl Z'(-k),
\end{aligned}
\]
and hence are i.i.d.\ with law $\nu'$. In particular, under our assumption in~\eqref{eq:moment-assumption}, $\widehat{\mcl L}$ and $\widehat{\mcl R}$ are centered random walks with increments having $2+\eta$-moments. We have
\[
    \tau'_-
    =
    \inf\{k\geq 1:\widehat{\mcl L}(k)>0\}
\]
and
\[
    UR_-
    =
    \max_{0\leq k\leq \tau'_--1}
    \widehat{\mcl R}(k)
    \leq
    \max_{0\leq k\leq \tau'_-}
    |\widehat{\mcl R}(k)|.
\]
Since $-\widehat{\mcl L}$ is a non-constant centered random walk with finite variance, the standard estimate for its first strict descending ladder time \cite[Chapter XII.7, Theorem 1a]{feller-book}\footnote{We can use~\cite[Chapter XVIII.5, Theorem 1]{feller-book} to verify the assumptions of~\cite[Chapter XII.7, Theorem 1a]{feller-book}.} gives
\[
    \BB P(\tau'_-\geq n)\leq C'n^{-1/2}.
\]
Note that
\begin{align*}
    \mathbb P(\tau'_-+UR_-\geq n)
    \leq
    \mathbb P(\tau'_-\geq n/2) 
    +
    \mathbb P(UR_-\geq n/2,\ \tau'_-<n/2).
\end{align*}
The first term is $O(n^{-1/2})$. Moreover, on $\{\tau'_-<n/2\}$, we have that $ UR_-\leq\max_{0\leq k\leq \lfloor n/2\rfloor}|\widehat{\mcl R}(k)|$.
Hence, by Doob's maximal inequality,
\begin{multline*}
    \mathbb P(UR_-\geq n/2,\ \tau'_-<n/2)\leq
\mathbb P\left(
    \max_{0\leq k\leq \lfloor n/2\rfloor}
    |\widehat{\mcl R}(k)|
    \geq n/2
\right)\\
\leq
\frac{4}{n^2}
\BB E\left[
    \max_{0\leq k\leq \lfloor n/2\rfloor}
    |\widehat{\mcl R}(k)|^2
\right]\leq
\frac{16}{n^2}
\BB E\left[
    |\widehat{\mcl R}(\lfloor n/2\rfloor)|^2
\right]
\leq
\frac{C}{n}.
\end{multline*}
Combining the two estimates gives $\mathbb P(\tau'_-+UR_-\geq n)\leq C'n^{-1/2}$. Since $N\stackrel{\eqref{eq:nfewowefipwef}}{=}N'\stackrel{\eqref{eq:jbiebfoewbfwo}}{\leq} \tau'_-+UR_-$, this proves the lemma.
\end{proof}

\subsection{The main argument}\label{sect-main-arg-LDP}

Recall the notation from Section~\ref{sect:not}. In this section, we consider the extensions of $G(t)$ and $H(t)$ to the closed upper half-plane $\overline{\BB{H}}^+$:
\[
G(z):=\sum_{k\le -1} g(k)e^{-ikz},
\qquad
H(z):=\sum_{k\le -1} h(k)e^{-ikz},
\qquad z\in \overline{\BB{H}}^+,
\]
and set 
\[
\ep(z):=1-G(z)\qquad\text{and}\qquad \delta(z):=1-H(z).
\]

Thanks to Lemma~\ref{lem:extension-strip}, the functions $G$ and $H$ are holomorphic on $\BB{H}^+$
and continuous on $\overline{\BB{H}}^+$. Indeed, Lemma~\ref{lem:extension-strip} can be used with any $\xi_0>0$ because the distributions $g$ and $h$ are supported on $\BB Z_{\le -1}$.
Note that $\ep(t)\stackrel{\eqref{eq:defn-eps-deltabar}}{=}\overline{\epbar(t)}$.

We now derive from Proposition~\ref{prop:asympt-ratio-LDP} the asymptotic expansion of the Laplace transforms 
\[\Psi(y)\stackrel{\eqref{eq:laplace-g-LDP}}{=}G(iy)\stackrel{\eqref{eq:defn-eps-deltabar}}{=}1-\ep(iy)\quad\text{and}\quad \Phi(y)\stackrel{\eqref{eq:laplace-g-LDP}}{=}H(iy)\stackrel{\eqref{eq:defn-eps-deltabar}}{=}1-\delta(iy)\]
stated in Proposition~\ref{prop:main-LDP}. 

\subsubsection{Definition of the auxiliary functions $T_1$ and $T_2$}

Fix $\rad\in(0,1)$. Denote by 
\[D^\circ=\{z\in \BB H^+:0<|z|<\rad\}\] 
the interior of 
\[D^+:=\{z\in \overline{\BB H}^+:0<|z|<\rad\}.\] 
(Note that both sets do not include the origin.) Define the functions (recall from Section~\ref{sect:proof-tecn-a-b} why it is natural to consider the functions $T_1(z)$ and $T_2(z)$):
\begin{align}\label{eq:defn-T1-LDP}
  &T_1(z) := \Log \ep(z)+\Log \delta(z) - \frac{2\theta}{\pi}\Log(-iz),\quad z\in D^+,\\
  &T_2(z) := \Log \ep(z)-\Log \delta(z) - \log\left(\frac{\sigma_L}{\sigma_R}\right),\quad z\in D^+,\label{eq:defn-T2-LDP}
\end{align}
where 
\[
\text{$\theta=\arg(\lambda)$ with $\lambda\in\{\lambda_+,\lambda_-\}$ as in Proposition~\ref{prop:asympt-ratio-LDP}.}
\]
Note that the function $\Log\eps(z)$ is well-defined thanks to Lemmas~\ref{lem:lattice-compact}~and~\ref{lem:positive-real-part-upper-half-plane}, which ensure that $\eps(z)\neq 0$ on $D^+$ (possibly shrinking $r_0$). Moreover, $\Log\eps(z)$  is holomorphic on $D^\circ$ and continuous on $D^+$ thanks to Lemmas~\ref{lem:real-part-eps-real-axis}~and~\ref{lem:positive-real-part-upper-half-plane}, which ensure that $\re\eps(z)\geq 0$ on $D^+$, so that $\eps(z)$ avoids the branch cut $(-\infty,0]$ of $\Log(\cdot)$. A similar comment holds for $\Log\delta(z)$. Hence, both $T_1$ and $T_2$ are holomorphic on $D^\circ$ and  extend continuously to $D^+$.

Write
\begin{equation}\label{eq:defn-harm-LDP}
 T_1(z) = U_1(z) + iV_1(z)\quad\text{ and }\quad T_2(z) = U_2(z) + iV_2(z),
\end{equation}
where $U_i$ and $V_i$ are real-valued harmonic functions on $D^\circ$ (harmonic conjugates), and $U_1$, $V_1$, $U_2$ and $V_2$  extend continuously to $D^+$.
For $t\in(-\rad,\rad)\setminus\{0\}$, the boundary values of $T_1$ along the real axis are given by
\begin{align*}
    T_1(t) &= \Log \ep(t)+\Log \delta(t) - \frac{2\theta}{\pi}\Log(-it)\\
    &= \left(\log (|\ep(t)\delta(t)|)-\frac{2\theta}{\pi} \log|t|\right)+i\Big(\arg \ep(t) + \arg \delta(t)+\frac{2\theta}{\pi}\sgn(t)\frac{\pi}{2}\Big),
\end{align*}
since $\arg(-it)=-\sgn(t)\frac{\pi}{2}$. 
For $t\in(-\rad,\rad)\setminus\{0\}$, the boundary values of $\re T_2$ along the real axis are given by
\begin{align*}
    \re T_2(t) &= \log (|\ep(t)| / |\delta(t)|) - \log\left(\frac{\sigma_L}{\sigma_R}\right).
\end{align*}
Hence, for $t\in(-\rad,\rad)\setminus\{0\}$,
\begin{align*}
  V_1(t)
  &= \arg \ep(t) + \arg \delta(t)+\theta\sgn(t),\\
  U_2(t)
  &= \log (|\ep(t)| / |\delta(t)|)  - \log\left(\frac{\sigma_L}{\sigma_R}\right).
\end{align*}

\begin{lem}\label{lem:V-bound-LDP}
After possibly shrinking $r_{0}$, there exists a constant $C_{1}>0$ such that
\begin{equation}\label{eq:V-bound-LDP}
  |V_1(t)| \le C_{1}\,(|\eps(t)|+|\delta(t)|)^{\eta}\quad\text{and}\quad |U_2(t)| \le C_{1}\,(|\eps(t)|+|\delta(t)|)^{\eta}
  \qquad \text{for all $t\in (-\rad,\rad)\setminus\{0\}$}.
\end{equation}
In particular, 
\begin{equation}\label{eq:V-sqrt-LDP}
  |V_1(t)| \le C_{2}|t|^{\eta/2}\quad\text{and}\quad|U_2(t)| \le C_{2}|t|^{\eta/2}
  \qquad\text{for all $t\in (-\rad,\rad)\setminus\{0\}$},
\end{equation}
for some constant $C_{2}>0$.
\end{lem}

\begin{proof}
Lemma~\ref{lem:real-part-eps-real-axis} implies that for sufficiently small $t$, $\arg\varepsilon(t)$ and $\arg\delta(t)$ both lie in $[-\pi/2,\pi/2]$, and their sum belong to $[-\pi,\pi]$. Now, 
\begin{align*}
    \arg\eps(t)+\arg\delta(t)
    \equiv -(\arg\epbar(t)-\arg\delta(t))
    \equiv -\arg\Bigl(\frac{\epbar(t)}{\delta(t)}\Bigr) \mod 2\pi.
\end{align*}
Then, by \eqref{eq:asympt-imratio-mistakes-LDP} in Proposition~\ref{prop:asympt-ratio-LDP}, after possibly shrinking $\rad$ again, $-\arg\Bigl(\frac{\epbar(t)}{\delta(t)}\Bigr)$ stays in a small interval around $-\theta\sgn(t)$ with $-\theta=-\arg(\lambda)\in(-\pi,-\pi/2)\cup(\pi/2,\pi)$, so the same is true for $\arg\eps(t)+\arg\delta(t)$, and therefore the first bound in \eqref{eq:V-bound-LDP} immediately follows.
The second bound in \eqref{eq:V-bound-LDP} immediately follows from \eqref{eq:asympt-reratio-mistakes-LDP} in Proposition~\ref{prop:asympt-ratio-LDP}.  Then the bound in \eqref{eq:V-sqrt-LDP} immediately follows from  Lemma~\ref{lem:bound-on-eps}~and~\eqref{eq:asympt-reratio-mistakes-LDP}.
\end{proof}

The bounds in \eqref{eq:V-sqrt-LDP} ensure that
\begin{equation}\label{eq:V-limit-zero-LDP}
  \lim_{t\to 0} V_1(t) = 0\quad\text{and}\quad\lim_{t\to 0} U_2(t) = 0,
\end{equation}
and so $V_1(t)$ and $U_2(t)$ extend continuously\footnote{We emphasize that, at this stage, this yields a continuous extension only on the real interval $(-\rad,\rad)$, not to any neighborhood of $0$ in the upper half-plane.} to $(-\rad,\rad)$ by setting $V_1(0)=0$ and $U_2(0)=0$.  In particular, $V_1(t)$ and $U_2(t)$ are bounded continuous functions for $t\in (-\rad,\rad)$. 

Recall \eqref{eq:def of g and h} and \eqref{eq:defn-eps-deltabar}. Because the supports of $g$ and $h$ are both not a singleton by Propositions~\ref{prop-busemann-property} and~\ref{prop-busem-vert}, $\ep(iy)=1-\sum_{k\leq -1}g(k)e^{yk}$ and $\delta(iy)=1-\sum_{k\leq -1}h(k)e^{yk}$ are both strictly positive for all $y>0$. So $\arg\varepsilon(iy)$ and $\arg\delta(iy)$ are both zero for all $y>0$. As a result, on the imaginary axis, for $z=iy$ with $0<y<\rad$, we have 
\begin{align*}
    T_1(iy) = \Log \ep(iy)  
    +\Log \delta(iy) - \frac{2\theta}{\pi}\log y
    = \log (|\ep(iy)\delta(iy)|) - \frac{2\theta}{\pi}\log y.
\end{align*}
Therefore,
\begin{equation}\label{eq:U-on-im-axis-LDP}
  U_1(iy)
  = \re T_1(iy)
  = \log (|\ep(iy)\delta(iy)|) - \frac{2\theta}{\pi}\log y.
\end{equation}
Moreover,
\begin{equation}\label{eq:U-on-im-axis-2-LDP}
  U_2(iy)
  = \re T_2(iy)
  =
  \log (|\ep(iy)|/ |\delta(iy)|)-\log\left(\frac{\sigma_L}{\sigma_R}\right).
\end{equation}
Thus, the asymptotic behavior of the Laplace transform  $\Psi(y)\stackrel{\eqref{eq:laplace-g-LDP}}{=}1-\ep(iy)$ as $y\downarrow 0$ is encoded by the behavior of the harmonic functions $U_1$ and $U_2$ along the imaginary axis (see the proof of Proposition~\ref{prop:main-LDP} on page~\pageref{eq:weuifvbweiubf} for more details).

\subsubsection{Extensions and gradient estimates for harmonic functions}

\begin{prop}\label{prop:grad-bound-V1-LDP}
After possibly shrinking $\rad$, the function $V_1(z)=\im T_1(z)$ extends continuously to $D^+\cup\{0\}=\{z\in \overline{\BB H}^+:0\leq|z|<\rad\}$. Moreover, there exists a constant $C>0$  such that
\begin{equation*}
  |\nabla V_1(iy)| \le C\,y^{\eta/2-1}\quad \text{for all $0<y<\rad$}.
\end{equation*}
\end{prop}

\begin{prop}\label{prop:extension-U2-LDP}
After possibly shrinking $\rad$, the function $U_2(z)=\re T_2(z)$ extends continuously to $D^+\cup\{0\}=\{z\in \overline{\BB H}^+:0\leq|z|<\rad\}$.
\end{prop}

The two results above will immediately follow from the next general result about real-valued harmonic functions, which will also be later used in Section~\ref{sect-sdp-case} for the SDP case.

\begin{prop}\label{prop:gradV-general}
Fix $\rad>0$. Recall that $D^+=\{z\in \overline{\BB H}^+:0<|z|<\rad\}$ and $D^\circ=\{z\in \BB H^+:0<|z|<\rad\}$. 
Let $S(z)$ be a real-valued function defined on $D^+\cup\{0\}$.
Assume that: 
    \begin{enumerate}[label=(\roman*),ref=(\roman*)]
        \item\label{item;ass-grad-1} $S(z)$ is harmonic on $D^\circ$ and is continuous\footnote{Note that we do not assume that $S(z)$ is continuous at zero since $0 \notin D^+$.} on $D^+$.
        \item\label{item;ass-grad-2} $S(t)$ is a continuous bounded function on $(-\rad,\rad)$.
        \item\label{item;ass-grad-3} $S(z)=o(|z|^{-1})$ as $z\in D^+$ tends to zero.
    \end{enumerate}
Then, after possibly shrinking $\rad$, the function $S(z)$ extends continuously to $D^+\cup\{0\}=\{z\in \overline{\BB H}^+:0\leq|z|<\rad\}$. Moreover, if, in addition,
    \begin{enumerate}[label=(iv),ref=(iv)]
        \item\label{item;ass-grad-4} there exists $\xi\in(0,1)$ such that $|S(t)| \le C|t|^{\xi}$ for all $t\in (-\rad,\rad)$, 
    \end{enumerate}
then, after possibly shrinking $\rad$, there exists a constant $C>0$  such that
\begin{equation}\label{eq:gradV-gen-11}
  |\nabla S(iy)| \le C\,y^{\xi-1}\quad \text{for all $0<y<\rad$}.
\end{equation}
\end{prop}

\begin{proof}
The key step is to separate $S$ into a part represented by a Poisson integral
over the real line and a remainder that is harmonic and has a uniformly bounded
gradient in a neighborhood of the origin.
Fix $0<r_1<\rad$ and consider the open upper half-disk
\[
  D_1^+ := \{z\in\BB{H}^+ : |z|<r_1\}.
\]
The boundary of $D_1^+$ is the union of the segment $(-r_1,r_1)$ and the
semicircle $\{z:|z|=r_1,\ \im z\ge 0\}$.

\medskip

\noindent\textbf{Step 1: Poisson extension from the real line.}
Thanks to Assumption~\ref{item;ass-grad-2}, the function $S(t)$ is a continuous, bounded function on $(-r_1,r_1)$.
Choose any bounded continuous extension $\tilde S:\BB{R}\to\BB{R}$
such that
\begin{equation}\label{eq:extend-boundary}
    \tilde S(t)=S(t) \quad\text{for }|t|\le r_1 \quad\text{and}\quad\sup_{t\in\BB{R}}|\tilde S(t)|<\infty.
\end{equation}
(For example, one may set $\tilde S(t)=S(\operatorname{sgn}(t)r_1)$ for
$|t|>r_1$.)
Define the Poisson integral of $\tilde S$ in the upper half-plane by
\begin{equation}\label{defn:H}
      \mathrm{H}(x+iy)
  := \frac{1}{\pi}\int_{\BB{R}}
      \frac{y}{(x-t)^2+y^2}\,\tilde S(t)\,dt,
  \qquad y > 0.
\end{equation}
Then $\mathrm{H}$ is harmonic in $\BB{H}^+$, continuous on the closed upper half-plane,
and since $\tilde S$ is continuous,
\begin{equation}\label{eq:eobfeqbfopeq23}
    \lim_{\substack{z\to t\\ \im z>0}} \mathrm{H}(z) = \tilde S(t),
  \qquad \text{for all } t\in\BB{R}.
\end{equation}
In particular, on $(-r_1,r_1)$ we have
\begin{equation}\label{eq:wefvbiqweuoibf}
    \mathrm{H}(t) = \tilde S(t) = S(t).
\end{equation}

\medskip

\noindent\textbf{Step 2: Decomposition $S = \mathrm{H} + R$ on $D_1^+$ and a gradient bound for $R$.}
Define
\[
  R(z) := S(z) - \mathrm{H}(z), \qquad z\in D_1^+.
\]
Then $R$ is harmonic on $D_1^+$ (as the difference of two harmonic functions, thanks to Assumption~\ref{item;ass-grad-1} and the text above \eqref{eq:eobfeqbfopeq23}),
and it is continuous on $\overline{D^+_1}\setminus\{0\}$ because both $S$ and $\mathrm{H}$ are, thanks to \eqref{eq:eobfeqbfopeq23} and Assumption~\ref{item;ass-grad-1}.
Moreover, on the real segment $(-r_1,r_1)$ we have
\[
  R(t) = S(t) - \mathrm{H}(t) \stackrel{\eqref{eq:wefvbiqweuoibf}}{=} 0.
\]
We now obtain a uniform bound on $|\nabla R|$ in a small neighborhood of the origin by reflecting $R$ across the real axis. Thanks to the Schwarz reflection principle for harmonic functions, we can extend $R$ to the full punctured disk $B_{r_1}(0)\setminus\{0\}$, where
\[
  B_{r_1}(0) := \{z\in\BB{C} : |z|<r_1\},
\]
by setting $R(x+iy):=-R(x-iy)$ when $y<0$, so that $R$ is harmonic on $B_{r_1}(0)\setminus\{0\}$ and continuous on $\overline{B}_{r_1}(0)\setminus\{0\}$. Thanks to Assumptions~\ref{item;ass-grad-3}~and~\ref{item;ass-grad-2}, together with the fact that $\mathrm{H}$ is bounded near zero due to \eqref{eq:eobfeqbfopeq23} and \eqref{eq:extend-boundary}, we have that 
\begin{equation*}
    R(z)=S(z)-\mathrm{H}(z)=o(|z|^{-1}),\quad\text{as $z\in \overline{D_1^+}\setminus\{0\}$ tends to zero}.
\end{equation*}
Since $R(x+iy):=-R(x-iy)$ when $y<0$,
\begin{equation}\label{eq:wefbiefbweopbfq}
    R(z)=o(|z|^{-1}),\quad\text{as $z\in B_{r_1}(0)$ tends to zero}.
\end{equation}
We now claim that the extension of $R$ is harmonic on the entire open disk $B_{r_1}(0)$ and continuous on $\overline{B}_{r_1}(0)$. For this, it is enough to prove that $R$ extends harmonically across zero by setting $R(0)=0$.
Note that, thanks to \eqref{eq:eobfeqbfopeq23}, the latter claim would immediately imply the first part of the proposition statement, i.e.\ the fact that $S(z)=R(z)+\mathrm{H}(z)$ extends continuously to $D^{+}\cup\{0\}$.

Thanks to\cite[Theorem 9.17]{axler2013harmonic}, in any fixed annulus $A_{s,r_1}:=\{re^{i\theta}\in \BB C: s<r<r_1\}$,
\begin{equation}\label{eq:Four-exp-B}
    R(re^{i\theta})
=a_0+b_0\log r
+\sum_{n=1}^{\infty}
\Bigl(r^n(a_n\cos n\theta+b_n\sin n\theta)
+r^{-n}(c_n\cos n\theta+d_n\sin n\theta)\Bigr),
\end{equation}
for some real coefficients $a_0,b_0,a_n,b_n,c_n,d_n$; and the series converges absolutely in the annulus and uniformly on compact subsets. Letting $s\downarrow0$, we can\footnote{For each $s\in(0,r_1)$, the expansion on $s<r<r_1$ is unique by orthogonality, so the coefficients obtained from two different annuli agree on the overlap; hence there is a single family of coefficients valid on all $0<r<r_1$.} assume that \eqref{eq:Four-exp-B} holds for all $0<r<r_1$. The oddness relation $R(x+iy)=-R(x-iy)$ forces $a_0$, $b_0$, all $a_n$, and all $c_n$ to be zero, hence
\[
R(re^{i\theta})
=\sum_{n=1}^{\infty}(b_n r^n+d_n r^{-n})\sin(n\theta).
\]
For each fixed $n\ge1$, the standard orthogonality relations for trigonometric integrals yield
\[
b_n r^n+d_n r^{-n}
=\frac{1}{\pi}\int_{-\pi}^{\pi}R(re^{i\theta})\sin(n\theta)\,d\theta,
\qquad 0<r<r_1.
\]
Therefore, multiplying both sides by $r^n$, we get
\[
|b_n r^{2n}+d_n|
\le \frac{r^n}{\pi}\int_{-\pi}^{\pi}|R(re^{i\theta})|\,d\theta
\le 2r^n\sup_{|z|=r}|R(z)|.
\]
Thanks to \eqref{eq:wefbiefbweopbfq}, we have
\[
\sup_{|z|=r}|R(z)|=o(r^{-1})
\qquad \text{as } r\downarrow0.
\]
So $d_n=0$ for every $n\ge1$.
Consequently,
\[
R(re^{i\theta})=\sum_{n=1}^{\infty}b_n r^n\sin(n\theta), \qquad \left(i.e.\ R(z)=\sum_{n=1}^{\infty}b_n \im(z^n)\right)
\]
which extends harmonically across $0$ by setting $R(0)=0$ (since the series converges locally uniformly on $|z|< r_1$). This concludes the proof of the claim and the first part of the proposition statement.

\smallskip

Now that we have proved the claim, we know that the extension of $R$ is harmonic on $B_{r_1}(0)$ and continuous on $\overline{B}_{r_1}(0)$. Moreover, the boundary values of $R$ are continuous (hence bounded) on the semicircular
part of the boundary $\partial D_1^+$. In particular, 
\begin{equation}\label{eq:iwefvwofoew}
    \sup_{z\in\overline{B}_{r_1}(0)} |R(z)|<\infty
\end{equation}
Fix any $z_0$ with $|z_0|<r_1/2$ now. Since $R$ is harmonic on the disk
$B(z_0,r_1/4)\subseteq B_{r_1}(0)$, by the interior gradient estimate (which follows from Cauchy’s estimates~\cite[Theorem 2.4 and Corollary 2.5]{axler2013harmonic}) we have the following bound:  
\[
  \sup_{B(z_0,r_1/8)} |\nabla R|
  \le \frac{C}{(r_1/4)-(r_1/8)}\, \sup_{B(z_0,r_1/4)} |R| \le \frac{8C}{r_1}\,\sup_{z\in\overline{B}_{r_1}(0)} |R(z)|,
\]
where $C>0$ is an absolute constant.
Because $z_0$ with $|z_0|<r_1/2$ was arbitrary, this implies
\begin{equation}\label{eq:gradB-new}
  |\nabla R(z)| \le C' \sup_{z'\in\overline{B}_{r_1}(0)} |R(z')|
  \qquad\text{for all $z\in B_{r_1}(0)$ with $|z|<r_1/2$}.
\end{equation}
In particular, 
\[
  |\nabla R(iy)| \le C' \sup_{z'\in\overline{B}_{r_1}(0)} |R(z')|\qquad\text{for all $|y|\leq r_1/2$}.
\]
Thus, the contribution of $R$ to the gradient of $S$ along the imaginary axis
is uniformly bounded thanks to \eqref{eq:iwefvwofoew}.

\medskip

\noindent\textbf{Step 3: Estimate for $\nabla \mathrm{H}(iy)$.}
Let $z=x+iy\in D_1^+$. Recall from \eqref{defn:H} that
\begin{equation}\label{eq:Poisson}
  \mathrm{H}(x+iy)
  = \frac{1}{\pi}
    \int_{\BB{R}}
      \frac{y}{(x-t)^2 + y^2}\,\tilde S(t)\,dt.
\end{equation}
The integrand is smooth in $(x,y)$ and $\tilde S$ is bounded, so we may
differentiate under the integral sign to obtain, at $x=0$, the expression
$
  \partial_x \mathrm{H}(iy)
  = \frac{1}{\pi}
    \int_{\BB{R}}
      \frac{2y t}{(t^2+y^2)^2}\,\tilde S(t)\,dt
$.
Using the elementary inequality $2|yt|\le t^2 + y^2$, we obtain
$\left|\partial_x \mathrm{H}(iy)\right|
  \le \frac{1}{\pi}
       \int_{\BB{R}}
         \frac{|\tilde S(t)|}{t^2 + y^2}\,dt.$
Differentiating \eqref{eq:Poisson} with respect to $y$ 
and using $|t^2 - y^2|\le t^2 + y^2$, we obtain, at $x=0$, the expression
$\left|\partial_y \mathrm{H}(iy)\right|
  \le \frac{1}{\pi}
       \int_{\BB{R}}
         \frac{|\tilde S(t)|}{t^2 + y^2}\,dt$.
Hence, there exists a constant $C>0$ such that
\begin{equation}\label{eq:gradH-bound}
  |\nabla \mathrm{H}(iy)|
  \le C \int_{\BB{R}} \frac{|\tilde S(t)|}{t^2 + y^2}\,dt.
\end{equation}
We now estimate the integral on the right-hand side.  
By Assumption~\ref{item;ass-grad-4} we know that
\[
  |\tilde S(t)| = |S(t)| \le C |t|^{\xi}
  \quad\text{for }|t|\le r_1,
\]
and $\tilde S$ is bounded on $\BB{R}$. Then there exists $C_0>0$ such that $|\tilde S(t)|
  \le C_0|t|^{\xi}$ for all $t\in\BB{R}$.
Hence
\[
   \int_{\BB{R}} \frac{|\tilde S(t)|}{t^2 + y^2}\,dt
  \le C_0\int_{\BB{R}}\frac{|t|^{\xi}}{t^2 + y^2}\,dt
  = 2C_0\int_0^{\infty}\frac{t^{\xi}}{t^2 + y^2}\,dt.
\]
With the change of variables $t = ys$, we obtain
\[
   \int_{\BB{R}} \frac{|\tilde S(t)|}{t^2 + y^2}\,dt
  \leq 2C_0\,y^{\xi-1}\int_0^{\infty}\frac{s^{\xi}}{1 + s^2}\,ds.
\]
The integral $\int_0^\infty \frac{s^{\xi}}{1 + s^2}\,ds$ converges since $\xi\in(0,1)$. Thus, there exists (another) $C>0$ such that
\[
   \int_{\BB{R}} \frac{|\tilde S(t)|}{t^2 + y^2}\,dt\le C\,y^{\xi-1},
  \qquad 0<y<r_1.
\]
Inserting this into \eqref{eq:gradH-bound} gives
\[
  |\nabla \mathrm{H}(iy)| \le C\,y^{\xi-1},\qquad 0<y<r_1,
\]
for a (possibly larger) constant $C>0$.

\medskip

\noindent\textbf{Step 4: Gradient bound for $S$.}
Recall that $S = \mathrm{H} + R$ on $D_1^+$, and from Step~2 we already know that
$|\nabla R(z)|$ is uniformly bounded for $|z|<r_1/2$. Hence, for $0<y<r_1/2$,
\[
  |\nabla S(iy)|
  \le |\nabla \mathrm{H}(iy)| + |\nabla R(iy)|
  \le C\,y^{\xi-1},
\]
for some constant $C>0$. This proves \eqref{eq:gradV-gen-11}.
\end{proof}

\begin{proof}[Proof of Proposition~\ref{prop:grad-bound-V1-LDP}]
    We can apply Proposition~\ref{prop:gradV-general}. Indeed, 
    \begin{enumerate}[label=(\roman*),ref=(\roman*)]
        \item The function $V_1(z)$ is harmonic on $D^\circ$ and extends continuously to $D^+$ by the discussion below \eqref{eq:defn-harm-LDP}. 
        \item The function $V_1(t)$ is continuous and bounded on $(-\rad,\rad)$ thanks to \eqref{eq:V-limit-zero-LDP}.
        \item The function $V_1(z)=\im T_1(z)\stackrel{\eqref{eq:defn-T1-LDP}}{=} \arg \ep(z) + \arg \delta(z)-\frac{2\theta}{\pi}\arg(-iz)$ is bounded on $D^\circ$ (since $\arg(\cdot)$ is bounded). Hence it is bounded on  $D^+$ thanks to the previous item.
        \item The bound $|V_1(t)| \le C|t|^{\eta/2}$ for all $t\in (-\rad,\rad)$ holds, as we already proved in \eqref{eq:V-sqrt-LDP} of Lemma~\ref{lem:V-bound-LDP}.
    \end{enumerate}
    This concludes the proof.
\end{proof}

\begin{proof}[Proof of Proposition~\ref{prop:extension-U2-LDP}]
    We can apply the first part of Proposition~\ref{prop:gradV-general}. Indeed, 
    \begin{enumerate}[label=(\roman*),ref=(\roman*)]
        \item The function $U_2(z)$ is harmonic on $D^\circ$ and is continuous on $D^+$ by the discussion below \eqref{eq:defn-harm-LDP}. 
        \item The function $U_2(t)$ is continuous and bounded on $(-\rad,\rad)$ thanks to \eqref{eq:V-limit-zero-LDP}.
        \item The function $U_2(z)=\re T_2(z)\stackrel{\eqref{eq:defn-T2-LDP}}{=}\log (|\ep(z)| / |\delta(z)|) - \log\left(\frac{\sigma_L}{\sigma_R}\right)$ satisfies  
        \[U_2(z)=o(|z|^{-1}) \quad\text{as $z\in D^+$ tends to zero},\]
        thanks to Lemma~\ref{lem:bound-on-log} and the fact that $|\ep(z)|\leq 2$ for all $z$.
    \end{enumerate}
    This concludes the proof.
\end{proof}

\subsubsection{Concluding the argument}

\begin{lem}\label{lem:U-Cauchy-LDP}
There exists a finite constant $c_1\in\BB{R}$ such that
\[
  \lim_{y\downarrow 0} U_1(iy) = c_1 \quad{and}\quad \lim_{y\downarrow 0} U_2(iy) = 0.
\]
\end{lem}

\begin{proof}
Since $T_1=U_1+iV_1$ is holomorphic on $D^\circ$, the Cauchy--Riemann equations imply that $U_1$ and $V_1$ have the same gradient magnitude:
\[
  |\nabla U_1(z)| = |\nabla V_1(z)|,\qquad z\in D^\circ.
\]
In particular, Proposition~\ref{prop:grad-bound-V1-LDP} yields
\[
  |\nabla U_1(iy)| \le C\,y^{\eta/2-1}
  \quad\text{for }y\downarrow 0.
\]
Fix $0<y_1<y_2<r_{0}$. Integrating the derivative of $U_1$ along the vertical segment $\{i y : y_1\le y\le y_2\}\subset D^\circ$, we obtain
\[
  |U_1(iy_2) - U_1(iy_1)|
  \le \int_{y_1}^{y_2} |\partial_y U_1(iy)|\,dy
  \le \int_{y_1}^{y_2} |\nabla U_1(iy)|\,dy
  \le \int_{y_1}^{y_2} C y^{\eta/2-1}\,dy
  = \frac{2C}{\eta}\big(y_2^{\eta/2}-y_1^{\eta/2}\big).
\]
Letting $y_1,y_2\downarrow 0$, we see that the right-hand side tends to $0$. Hence, $\{U_1(iy)\}_{0<y<y_0}$ is Cauchy as $y\downarrow 0$ and therefore converges. 

The fact that $\lim_{y\downarrow 0} U_2(iy) = 0$ immediately follows from Proposition~\ref{prop:extension-U2-LDP} and \eqref{eq:V-limit-zero-LDP}.
\end{proof}

Combining Lemma~\ref{lem:U-Cauchy-LDP} with \eqref{eq:U-on-im-axis-LDP}, we immediately obtain the first-order asymptotics of the Laplace transform $\Psi(y)\stackrel{\eqref{eq:laplace-g-LDP}}{=}1-\eps(iy)$.

\begin{proof}[Proof of Proposition~\ref{prop:main-LDP}]
By \eqref{eq:U-on-im-axis-LDP} and \eqref{eq:U-on-im-axis-2-LDP},
\begin{align}\label{eq:weuifvbweiubf}
  &U_1(iy)
  = \log (|\ep(iy)\delta(iy)|) - \frac{2\theta}{\pi}\log y,\\
  &U_2(iy)
  =
  \log (|\ep(iy)| / |\delta(iy)|)-\log\left(\frac{\sigma_L}{\sigma_R}\right).
\end{align}
Thus, Lemma~\ref{lem:U-Cauchy-LDP} gives us that
\begin{align*}
  &\log (|\ep(iy)\delta(iy)|) - \frac{2\theta}{\pi}\log y \to c_1
  \quad\text{as }y\downarrow 0,\\
 &\log (|\ep(iy)| / |\delta(iy)|)-\log\left(\frac{\sigma_L}{\sigma_R}\right)\to 0
  \quad\text{as }y\downarrow 0.
\end{align*}
Exponentiating these asymptotic relations yields
\begin{align*}
    &|\ep(iy)\delta(iy)|
  = \exp\left(\frac{2\theta}{\pi}\log y  + c_1 + o(1)\right)
  = e^{c_1}\,y^{\frac{2\theta}{\pi}}(1+o(1))\quad\text{as }y\downarrow 0,\\
  &\frac{|\ep(iy)|}{|\delta(iy)|}
  = \frac{\sigma_L}{\sigma_R}(1+o(1))\quad\text{as }y\downarrow 0.
\end{align*}
Since  $\eps(iy)=1-\sum_{k\leq -1}g(k)e^{yk}$ and $\delta(iy)=1-\sum_{k\leq -1}h(k)e^{yk}$ are real and non-negative for $y>0$, we may therefore deduce from the two equations above that, as $y\downarrow 0$,
\begin{align}
    \eps(iy)
  =  \sqrt{\frac{\sigma_L}{\sigma_R}}e^{c_1/2}\,y^{\frac{\theta}{\pi}}(1+o(1)),\\
  \delta(iy)
  =  \sqrt{\frac{\sigma_R}{\sigma_L}}e^{c_1/2}\,y^{\frac{\theta}{\pi}}(1+o(1)).
\end{align}
Recall that $\theta=\arg(\lambda)$, with $\lambda\in\{\lambda_+,\lambda_-\}$, was defined in Proposition~\ref{prop:asympt-ratio-LDP}. Hence
\[\frac{\theta_{\pm}}{\pi}\stackrel{\eqref{eq:fwebeuionfiopeqw}}{=}\pm \frac{1}{\pi} \arccos(\rho)=\pm \frac{1}{\pi} \arccos(-\cos(\gamma^2\pi/4))= \pm (1-\frac{\gamma^2}{4}).\]
Note that if we choose $\frac{\theta_{-}}{\pi}<0$, then $|\eps(iy)|\to+\infty$, which is not possible since the Laplace transform $\Psi(y) = 1 -  \eps(i y)$ is continuous. Therefore the only admissible expansions are the ones claimed in the statement of Proposition~\ref{prop:main-LDP}.
\end{proof}

\subsection{Tail asymptotics}\label{sect:tails-LDP}

This section is devoted to the proof of the estimates in Item~\ref{item-busemann-tail-LDP}~of~Theorem~\ref{thm-busemann-tail}. Recall the statement of Proposition~\ref{prop:main-LDP}.

The estimate in  \eqref{eq:tail-LDP-1} of Theorem~\ref{thm-busemann-tail} then immediately follows from \eqref{eq:power-asymptotic} using the following Tauberian-type result.

\begin{lem}[{\cite[Example (c), Page 447]{feller-book} or~\cite[Corollary 8.1.7]{reg-var-book}}]\label{lem:laplace-to-tail}
Let $Z$ be a non-negative real-valued random variable. 
Let $\nu\in(0,1)$ and suppose that there exists a constant $C>0$ such that
\begin{equation*}
  \mathbb{E}\big[e^{-yZ}\big] =1 -C\,y^\nu + o\big(y^\nu\big)
  \qquad\text{as }y\downarrow 0.
\end{equation*}
Then
\begin{equation*}
  \mathbb{P}(Z>k)
  = \frac{C}{\Gamma(1-\nu)}\,k^{-\nu} + o\big(k^{-\nu}\big),
  \qquad k\to\infty.
\end{equation*}
\end{lem}

\begin{proof}[Proof of \eqref{eq:tail-LDP-1} in Theorem~\ref{thm-busemann-tail}]
	The estimate in \eqref{eq:tail-LDP-1} for the random variable $\mcl X(1) - \mcl X(0)$ follows immediately by applying Lemma~\ref{lem:laplace-to-tail} to $-(\mcl X(1) - \mcl X(0))$ with the estimate in~\eqref{eq:power-asymptotic}. Note that this also gives the relation $c_{\mathrm{L}} = \frac{\cl}{\Gamma(1-\dimL/2)}$ as claimed in Remark~\ref{rmk:rel-cl-CL}.
\end{proof}

Note that in the exact same way we obtain from \eqref{eq:power-asymptotic-2} that as $k\to\infty$,
\begin{equation}\label{eq:tail-LDP-Y-rv}
    \mathbb{P}(\mcl Y(1) - \mcl Y(0)<-k)
  = \frac{\sigma_R}{\sigma_L} c_{\mathrm{L}}\, k^{-\dimL/2}
    + o\big(k^{-\dimL/2}\big).
\end{equation}

\medskip

We now turn to the proof of the estimates in \eqref{eq:tail-LDP-2}-\eqref{eq:tail-LDP-3} in Theorem~\ref{thm-busemann-tail}, which will be a consequence of the estimates we just proved in \eqref{eq:tail-LDP-1} and \eqref{eq:tail-LDP-Y-rv} combined with Corollary~\ref{cor:remaining-equation}.

\begin{proof}[Proof of \eqref{eq:tail-LDP-2}-\eqref{eq:tail-LDP-3} in Theorem~\ref{thm-busemann-tail}] We divide the proof into 4 steps.

\medskip

\noindent\textbf{\emph{Step 1: Introducing notation.}}
	We use the notation in Corollary~\ref{cor:remaining-equation}.
	Set
	\[
	Y_r:=-(\mcl{Y}'(r)-\mcl{Y}'(r-1))\in \mathbb Z_{\geq 1},
	\qquad
	X_r:=-(\mcl{X}'(r)-\mcl{X}'(r-1))\in \mathbb Z_{\geq 1},
	\]
	and write
	\[
	\mathrm{P}_Y(t):=\mathbb P(Y_1>t),\qquad
	\mathrm{P}_X(t):=\mathbb P(X_1>t).
	\]
	Then, thanks to \eqref{eq:tail-LDP-1} and \eqref{eq:tail-LDP-Y-rv}, we know that
	\[
	\mathrm{P}_Y(k)=\frac{\sigma_R}{\sigma_L} c_{\mathrm{L}}k^{-\dimL/2}+o(k^{-\dimL/2}),
	\qquad
	\mathrm{P}_X(k)=c_{\mathrm{L}}k^{-\dimL/2}+o(k^{-\dimL/2}).
	\]
	For $a,b\in\mathbb N_0$, let
	\[
	S_a:=\sum_{r=1}^a Y_r,\qquad T_b:=\sum_{s=1}^b X_s,
	\]
	with $S_0=T_0=0$.

\medskip

\noindent\textbf{\emph{Step 2: Tail asymptotics for the walks $S_a$ and $T_b$.}}
	We claim that for each fixed $a,b\in\mathbb N_0$,
	\begin{equation}\label{eq:fixedsum}
		\mathbb P(S_a>k)= a\,\frac{\sigma_R}{\sigma_L} c_{\mathrm{L}}\,k^{-\dimL/2}+o(k^{-\dimL/2}),
		\qquad
		\mathbb P(T_b>k)= b\,c_{\mathrm{L}}\,k^{-\dimL/2}+o(k^{-\dimL/2}).
	\end{equation}
	Indeed, we prove the first relation; the second is identical. If $a=0$, it is trivial. Assume $a\ge 1$.
	Since $S_a>k$ whenever $\max_{1\le r\le a}Y_r>k$,
	\[
	\mathbb P(S_a>k)\ge 1-(1-\mathrm{P}_Y(k))^a\sim a\,\mathrm{P}_Y(k).
	\]
	Conversely, fix $\varepsilon\in(0,1)$. If $a=1$, then
	$\mathbb P(S_1>k)=\mathrm{P}_Y(k)$. If $a\ge 2$, then on the event
	$\{S_a>k,\ \max_{r\le a}Y_r\le (1-\varepsilon)k\}$ at least two of the $Y_r$'s must exceed
	$\varepsilon k/(a-1)$; hence
	\[
	\mathbb P(S_a>k)
	\le a\,\mathrm{P}_Y((1-\varepsilon)k)
	+\binom{a}{2}\mathrm{P}_Y\left(\frac{\varepsilon k}{a-1}\right)^2.
	\]
	Since $\mathrm{P}_Y(t)=O(t^{-\dimL/2})$, the second term is $O(k^{-2\dimL/2})=o(k^{-\dimL/2})$, so
	\begin{equation}\label{eq:quifbfqobfqpqfw}
	    \limsup_{k\to\infty} k^{\dimL/2} \mathbb P(S_a>k)
	\le a\,\frac{\sigma_R}{\sigma_L} c_{\mathrm{L}}\,(1-\varepsilon)^{-\dimL/2}.
	\end{equation}
	Letting $\varepsilon\downarrow 0$ gives
	$\mathbb P(S_a>k)\sim a\,\frac{\sigma_R}{\sigma_L} c_{\mathrm{L}}\,k^{-\dimL/2}$, proving \eqref{eq:fixedsum}.

    \medskip

    \noindent\textbf{\emph{Step 3: Conditional tail asymptotics for the Busemann increment $\mcl{X}(0)-\mcl{X}(-1)$.}}
	Fix $a,b\in\mathbb Z_{\geq 0}$. Recalling Corollary~\ref{cor:remaining-equation}, we have that
	\begin{equation}\label{eq:qefbuiqegf9hbqwe}
	    (\mcl{X}(0)-\mcl{X}(-1)\mid A=a,B=b ) \stackrel{d}{=}\ S_a-T_b,
	\end{equation}
    where 
    \[
	A=\sum_{i\ge 1,j\ge 0}\sum_{k=1}^{i}(i+1-k)\mathbf 1_{E_{ij}^k},
	\qquad
	B=\sum_{i\ge 1,j\ge 0}\sum_{k=1}^{i}(j+1)\mathbf 1_{E_{ij}^k},
	\]
    and $E_{ij}^k$ is as in \eqref{eq:event-Eijk} with $\BB{P}(E_{ij}^{k})=\frac{\nu(-i,j)}{\nu(1,-1)}$ thanks to Proposition~\ref{prop:main-comp}.
	Hence
	\[
	\mathbb P(\mcl{X}(0)-\mcl{X}(-1)>k\mid A=a,B=b)=\mathbb P(S_a-T_b>k).
	\]
	Because $T_b\ge 0$,
	\[
	\mathbb P(S_a-T_b>k)\le \mathbb P(S_a>k) \sim  a\,\frac{\sigma_R}{\sigma_L} c_{\mathrm{L}}\,k^{-\dimL/2}.
	\]
	Also, for every $\varepsilon\in(0,1)$,
	\[
	\mathbb P(S_a-T_b>k)
	\ge
	\mathbb P\bigl(S_a>(1+\varepsilon)k,\ T_b\le \varepsilon k\bigr)
	=
	\mathbb P(S_a>(1+\varepsilon)k)\,\mathbb P(T_b\le \varepsilon k),
	\]
	by independence of $(Y_r)$ and $(X_s)$.
	Since $T_b<\infty$ a.s., $\mathbb P(T_b\le \varepsilon k)\to 1$, and by \eqref{eq:fixedsum},
	\[
	\liminf_{k\to\infty} k^{\dimL/2} \mathbb P(S_a-T_b>k)
	\ge a\,\frac{\sigma_R}{\sigma_L} c_{\mathrm{L}}\,(1+\varepsilon)^{-\dimL/2}.
	\]
	Letting $\varepsilon\downarrow 0$ yields
	\begin{equation}\label{eq:jbduiqwebdouq3b}
	    \mathbb P(\mcl{X}(0)-\mcl{X}(-1)>k\mid A=a,B=b)\sim a\,\frac{\sigma_R}{\sigma_L} c_{\mathrm{L}}\,k^{-\dimL/2}.
	\end{equation}
	By the same argument, exchanging the roles of $S_a$ and $T_b$,
	\[
	\mathbb P(\mcl{X}(0)-\mcl{X}(-1)<-k\mid A=a,B=b)
	=
	\mathbb P(T_b-S_a>k)
	\sim b\,c_{\mathrm{L}}\,k^{-\dimL/2}.
	\]

	\medskip

    \noindent\textbf{\emph{Step 4: Unconditional tail asymptotics for the Busemann increment $\mcl{X}(0)-\mcl{X}(-1)$.}}
	To remove the conditioning, we first prove that\footnote{Note that this does not immediately follow from \eqref{eq:fixedsum} because the rate of convergence in \eqref{eq:fixedsum} may depend on $a$ and $b$.} there exists a constant $C<\infty$ (independent of $a$ and $b$) such that  for all $k\geq 1$
    \begin{equation}\label{eq:ruiwoqwebnfobqnwe}
        \mathbb P(S_a-T_b>k)\le C a k^{-{\dimL/2}}
        \quad\text{ and }\quad
        \mathbb P(T_b-S_a>k)\le C b k^{-\dimL/2}.
    \end{equation}
    For the first bound, it is immediate when $a=0$, and for $a\ge 1$,
	\[
	\mathbb P(S_a-T_b>k)\le \mathbb P(S_a>k)
    \le
    \mathbb P\left(\max_{1\le r\le a} Y_r>k\right)
    +
    \mathbb P\left(\sum_{r=1}^a Y_r \mathbf 1_{\{Y_r\le k\}}>k\right).
    \]
    Hence, by a union bound and Markov's inequality,
    \[
    \mathbb P(S_a-T_b>k)
    \le
    a\,\mathbb P(Y_1>k)
    +
    \frac{a\mathbb E\left[Y_1\mathbf 1_{\{Y_1\le k\}}\right]}{k}.
    \]
    Because $\mathbb P(Y_1>k)=O(k^{-{\dimL/2}})$ with ${\dimL/2}\in(0,1)$, we have
    \[
    \mathbb E\left[Y_1\mathbf 1_{\{Y_1\le k\}}\right]=O(k^{1-{\dimL/2}}),
    \]
    and therefore the first bound in \eqref{eq:ruiwoqwebnfobqnwe} immediately follows. The proof for the second bound in \eqref{eq:ruiwoqwebnfobqnwe} is similar.

	Therefore, recalling \eqref{eq:qefbuiqegf9hbqwe} and using the bounds in \eqref{eq:ruiwoqwebnfobqnwe}, we obtain that
	\[
	0\le k^{\dimL/2} \mathbb P(\mcl{X}(0)-\mcl{X}(-1)>k\mid A,B)\le C A,
	\]
    \[
	0\le k^{\dimL/2} \mathbb P(\mcl{X}(0)-\mcl{X}(-1)<-k\mid A,B)\le C B,
	\]
	and a direct computation shows that $\mathbb E[A]=\frac{\sigma_L^2}{2\nu(1,-1)}$ and $\mathbb E[B]=-\frac{\rho \sigma_L \sigma_R}{\nu(1,-1)}$. In particular, the dominating random variables are integrable.
	Since for each fixed $(a,b)$,
	\[
	k^{\dimL/2} \mathbb P(\mcl{X}(0)-\mcl{X}(-1)>k\mid A=a,B=b)\to a \frac{\sigma_R}{\sigma_L} c_{\mathrm{L}},
	\]
    \[
	k^{\dimL/2} \mathbb P(\mcl{X}(0)-\mcl{X}(-1)<-k\mid A=a,B=b)\to b c_{\mathrm{L}},
	\]
	dominated convergence gives
	\[
	k^{\dimL/2} \mathbb P(\mcl{X}(0)-\mcl{X}(-1)>k)
	=
	\mathbb E\left[k^{\dimL/2} \mathbb P(\mcl{X}(0)-\mcl{X}(-1)>k\mid A,B)\right]
	\longrightarrow \frac{\sigma_R}{\sigma_L} c_{\mathrm{L}}\,\mathbb E[A],
	\]
	and
	\[
	k^{\dimL/2} \mathbb P(\mcl{X}(0)-\mcl{X}(-1)<-k)
	=
	\mathbb E\left[k^{\dimL/2} \mathbb P(\mcl{X}(0)-\mcl{X}(-1)<-k\mid A,B)\right]
	\longrightarrow c_{\mathrm{L}}\,\mathbb E[B].
	\]
	Recalling that $\mathbb E[A]=\frac{\sigma_L^2}{2\nu(1,-1)}$ and $\mathbb E[B]=-\frac{\rho \sigma_L \sigma_R}{\nu(1,-1)}$, this proves the stated asymptotics.
\end{proof}

\section{From the equation to tail asymptotics: The SDP case}\label{sect-sdp-case}

In this section, we rigorously carry out the strategy described in Section~\ref{sect:proof-tecn-a-b} to solve Problem~\ref{item:probB} in the $\op{SDP}$ case. We invite the reader to review those explanations before reading this section.

Recall that $\nu$ is the probability measure on $\mathcal{I}=\{(-i,j): i,j\in \BB{Z}_{\ge 0}\}\cup\{(1,-1)\}$ defined in \eqref{eq:nu-distrib}.
We defined 
\begin{equation*}
	f(k) := \BB P\left( \mathcal X(0) - \mathcal X(-1) = k \right),
	\qquad
	g(k) := \BB P\left( \mathcal X(1) - \mathcal X(0) = k \right)
    \qquad
    h(k):=\BB{P}(\mcl Y(1)-\mcl Y(0)=k)
\end{equation*}
where $\mcl X$ is the Busemann function in Proposition~\ref{prop-busemann} and $\mcl Y$ is the Busemann function in Proposition~\ref{prop-busem-vert}. In particular, $f$ is a probability distribution on $\mathbb{Z}$, while $g$ and $h$ are probability distributions on $\mathbb{Z}_{\ge -1}$. (Recall that in the LDP case, $g$ and $h$ were probability distributions on $\mathbb{Z}_{\le -1}$ instead of $\mathbb{Z}_{\ge -1}$. This difference will create substantial complications in this section.) 
We introduced the characteristic functions:
\begin{align}
G(s):=\sum_{k\ge -1} g(k)e^{isk}\quad\text{and}\quad
H(t):=\sum_{k\ge -1} h(k)e^{itk}.
\end{align}
(Note that $G$ and $H$ are defined differently from those in the LDP case.)
Set
\begin{equation}\label{eq:defn-eps-deltabar-SDP}
    \ep(t):=1-G(t),
\qquad
\deltabar(t):=1-\overline{H(t)}=1-H(-t).
\end{equation}
Thanks to Propositions~\ref{prop-busemann-property}~and~\ref{prop-busem-vert}, $G$ and $H$ are characteristic functions of random variables whose support is not a singleton; and so, thanks to Lemma~\ref{lem:lattice-compact}, there exists $r>0$ such that
\[
\ep(t)\neq 0,
\qquad
\deltabar(t)\neq 0
\qquad\text{for every } t\in(-r,r)\setminus\{0\}.
\]
Thanks to Proposition~\ref{prop:funct-equations}, we have the equation
\begin{equation*}
    \sum_{(i,j)\in\mcl I}\nu(i,j)G(t)^{j}\overline H(t)^{\,-i}=1.
\end{equation*}
Equivalently,
\begin{equation}\label{eq:main-identity-eps-SDP}
	\BB E\bigl[(1-\ep(t))^{R}(1-\deltabar(t))^{-L}\bigr]=1,\qquad\text{where $(L,R)\sim \nu$.}
\end{equation}

\subsection{Asymptotics for \texorpdfstring{$\ep(t)/\deltabar(t)$}{epsilon(t)/delta-bar(t)}}

The following results are the analogues of Lemma~\ref{lem:asymp-exp-gen-LDP} and Proposition~\ref{prop:asympt-ratio-LDP} for the SDP case. We omit their proofs, since they are very similar to the corresponding proofs in the LDP case.

\begin{lem}\label{lem:asymp-exp-gen-SDP}
The equation in \eqref{eq:main-identity-eps-SDP} implies the asymptotic relation
\begin{equation}
\frac{\sigma_R^2}{2}\ep(t)^2-\rho\sigma_L\sigma_R\ep(t)\deltabar(t)+\frac{\sigma_L^2}{2}\deltabar(t)^2=o\Big((|\ep(t)|+|\deltabar(t)|)^{2+\eta}\Big)
\qquad \text{as }t\to 0,
\label{eq:key-asymptotic-SDP}
\end{equation}
where $\eta>0$ is as in \eqref{eq:moment-assumption}.
\end{lem}

\begin{prop}\label{prop:asympt-ratio-SDP}
Let $\rho\in(-1,0)$ be as in \eqref{eq:defn-corr}. Set
\[
\lambda_\pm:=\frac{\sigma_L}{\sigma_R}\Bigl(\rho\pm i\sqrt{1-\rho^2}\Bigr)=\frac{\sigma_L}{\sigma_R}e^{i\theta_{\pm}},
\]
with $\theta_{\pm}=\pm\arccos(\rho)\in(-\pi,-\pi/2)\cup(\pi/2,\pi)$, i.e.\ $\lambda_\pm$ are the two solutions of
\[
\frac{\sigma_R^2}{2}\lambda^2-\rho\sigma_L\sigma_R\lambda+\frac{\sigma_L^2}{2}=0.
\]
Then there exists $\lambda\in\{\lambda_+,\lambda_-\}$ such that
\begin{equation}\label{eq:asympt-ratio-mistakes-SDP}
\frac{\ep(t)}{\deltabar(t)}=
\begin{cases}
\lambda+o\bigl((|\ep(t)|+|\deltabar(t)|)^\eta\bigr)\quad &\text{as } t\downarrow 0,\\[3pt]
\overline{\lambda}+o\bigl((|\ep(t)|+|\deltabar(t)|)^\eta\bigr)\quad &\text{as } t\uparrow 0.
\end{cases}
\end{equation}
In particular,
\begin{equation}\label{eq:asympt-imratio-mistakes}
\arg\left(\frac{\ep(t)}{\deltabar(t)}\right)=
\begin{cases}
\arg(\lambda)+o\bigl((|\ep(t)|+|\deltabar(t)|)^\eta\bigr)\quad &\text{as } t\downarrow 0,\\[3pt]
-\arg(\lambda)+o\bigl((|\ep(t)|+|\deltabar(t)|)^\eta\bigr)\quad &\text{as } t\uparrow 0,
\end{cases}
\end{equation}
and
\begin{equation}\label{eq:asympt-reratio-mistakes}
\frac{|\ep(t)|}{|\deltabar(t)|}
=
\frac{\sigma_L}{\sigma_R}
+
o\bigl((|\ep(t)|+|\deltabar(t)|)^\eta\bigr)
\qquad \text{as } t\to 0.
\end{equation}
\end{prop}

We also need the following fact.

\begin{lem}\label{lem:exp-and-var}
   It holds that  $\BB{E}[\mcl X(1)-\mcl X(0)]=0$ and $\BB{E}[\mcl Y(1)-\mcl Y(0)]=0$.
\end{lem}
\begin{proof}
    Let $X=\mcl X(1)-\mcl X(0)\sim g$ and $Y=\mcl Y(1)-\mcl Y(0)\sim h$.
    Since $X\geq -1$ and $Y\geq -1$, both expectations are either finite or equal to $+\infty$.
    We first show that $\BB{E}[X]\leq 0$. Indeed, \cite[Propositions 3.3 and 4.1]{bgw-bipolar-busemann} proves that the leftmost directed path $\beta_{0}^{V}$ starting from $x_0$ in $M_{0,\infty}$ has infinitely many vertices in common with the rightmost directed path $\beta_0^R$ starting from $x_1$ in $M_{0,\infty}$ (that is, the part of the  boundary of $M_{0,\infty}$ to the east of $\lambda_0$). If $x_k$ is one such common vertex, then every directed path in $M_{0,\infty}$ from $x_0$ to $\infty$ must pass through $x_{k}$. Hence, $\mcl X(k) < 0$ (recall the description of $\mcl X$ in Proposition~\ref{prop-busemann}). This implies that a.s.\ $\mcl X(k) < 0$ for infinitely many $k$, and so $\mcl X(k)$ cannot go to infinity as $k$ tends to $\infty$. This implies that $\BB{E}[X]\leq 0$. Indeed, if $\BB{E}[X]\in(0,+\infty]$, then the law of large numbers would contradict that $\mcl X(k)$ cannot go to infinity. The same argument shows that $\BB{E}[Y]\leq 0$.

    We now show that $\BB{E}[X]=0$ and $\BB{E}[Y]=0$.  Set
    \[
    a:=\BB{E}[X]
    \qquad\text{and}\qquad
    b:=\BB{E}[Y].
    \]
    Then $G(t)=1+iat+o(t)$ as $t\to 0$
    (see, for instance,~\cite[Theorem~3.3.18]{durrett}). Hence, we have that
    $\eps(t)=1-G(t)=-iat+o(t)$.
    Similarly, we have that $\deltabar(t)=1-H(-t)=ibt+o(t)$.
    
    Suppose first that $a\neq 0$ and $b\neq 0$. Then
    \[
    \frac{\eps(t)}{\deltabar(t)}
    =-\frac{a}{b}+o(1),
    \]
    whose limit $-a/b$ is real, contradicting~\eqref{eq:asympt-ratio-mistakes-SDP},
    since the limiting value $\lambda$ is non-real.
    If $a=0$ and $b\neq 0$, then $\eps(t)=o(t)$ and  $\deltabar(t)=ibt+o(t)$,
    so
    \[
    \frac{\eps(t)}{\deltabar(t)}\longrightarrow 0,
    \]
    again contradicting~\eqref{eq:asympt-ratio-mistakes-SDP}, since
    $\lambda\neq 0$. Finally, if $a\neq 0$ and $b=0$, then $\eps(t)=-iat+o(t)$ and $\deltabar(t)=o(t)$.
    Since $\deltabar(t)\neq 0$ for all sufficiently small $t\neq 0$ thanks to Lemma~\ref{lem:lattice-compact},
    we obtain
    \[
    \left|\frac{\eps(t)}{\deltabar(t)}\right|\longrightarrow\infty,
    \]
    which also contradicts~\eqref{eq:asympt-ratio-mistakes-SDP},
    whose right-hand side converges to the finite value $\lambda$.
    Therefore, the only possibility is $a=b=0$.
\end{proof}

\begin{remark}\label{rmk:valid-lambda}
Combining Lemma~\ref{lem:exp-and-var} with Lemma~\ref{lem:sector-eps}, we get that
\[\arg(\ep(t))\in[0,\pi/2]\qquad \text{and}\qquad \arg(\deltabar(t))\in[-\pi/2,0],\quad\text{for all }t\in(0,\pi),\]
and so
\begin{equation}\label{eq:bound-on-arg}
    \arg\Big(\frac{\ep(t)}{\deltabar(t)}\Big)\in[0,\pi],\quad\text{for all }t\in(0,\pi).
\end{equation}
    Hence, the only admissible solution in Proposition~\ref{prop:asympt-ratio-SDP} is $\lambda=\lambda_+$.
\end{remark}

\subsection{Choice of logarithm and its properties}\label{sect:log-choices}

We now consider the extensions of $G(t)$ and $H(t)$ to the closed upper half-plane $\overline{\BB{H}}^+$:
\[
G(z):=\sum_{k\ge -1} g(k)e^{ikz},
\qquad
H(z):=\sum_{k\ge -1} h(k)e^{ikz},
\qquad z\in \overline{\BB{H}}^+,
\]
and set 
\begin{equation}\label{eq:eps-del-SDP-defn}
    \eps(z):=1-G(z)\qquad\text{and}\qquad \delta(z):=1-H(z).
\end{equation}
Note that, thanks to Lemma~\ref{lem:extension-strip}, $G$ and $H$ are holomorphic on $\BB{H}^+$
and continuous on $\overline{\BB{H}}^+$. Indeed, Lemma~\ref{lem:extension-strip} can be used with any $\xi_0>0$ because the distributions $g$ and $h$ are supported on $\BB Z_{\ge -1}$.
Note that $\delta(t)\stackrel{\eqref{eq:defn-eps-deltabar-SDP}}{=}\overline{\deltabar(t)}$.
We now fix two logarithms for the functions
\[
\zeta_{\mathrm{p}}(z)=\eps(z)\cdot\delta(z) \qquad\text{and}\qquad \zeta_{\mathrm{r}}(z)=\frac{\eps(z)}{\delta(z)}
\]
in a neighborhood of zero in the upper half-plane.
The additional difficulty we have for the $\op{SDP}$ case is that, unlike the $\op{LDP}$ case, we cannot ensure that $\re\eps(z)\geq 0$ or $\re\delta(z)\geq 0$ in a neighborhood of zero in $\overline{\BB H}^+$ (or any similar condition that would ensure that $\eps(z)$ or $\delta(z)$ avoids the branch cut of the complex logarithm as in \eqref{eq:defn-T1-LDP}). The main reason is that now $g$ and $h$ are supported both on positive and negative integer values. We will resolve this issue by working with abstract versions of the logarithms.

Thanks to Lemma~\ref{lem:existence-log}, there exist $\rad>0$ and two holomorphic logarithms $\Logeps$ and $\Logdel$ on the open upper half-disk
\[
 D^\circ:=\{z\in\BB{H}^+:0<|z|<\rad\},
\] 
such that
\[
e^{\Logeps(z)}=\eps(z)
\qquad\text{and}\qquad
e^{\Logdel(z)}=\delta(z)\qquad \text{for all } z\in D^\circ.
\]
We define, for $z\in D^\circ$, the holomorphic logarithms
\begin{align}
    &\Logzeta_{\mathrm{p}}(z):=\Logeps(z)+\Logdel(z),\label{eq:defn-logzetap-SDP}\\
    &\Logzeta_{\mathrm{r}}(z):=\Logeps(z)-\Logdel(z),\label{eq:defn-logzetar-SDP}
\end{align}
so that
\[
e^{\Logzeta_{\mathrm{p}}(z)}=\zeta_{\mathrm{p}}(z)
\quad\text{and}\quad
e^{\Logzeta_{\mathrm{r}}(z)}=\zeta_{\mathrm{r}}(z)
\qquad\text{for all } z\in D^\circ.
\]
Note that in particular $\eps(z)$ and $\delta(z)$ are non-zero on $D^\circ$.

\medskip

We have the following consequence of Proposition~\ref{prop:asympt-ratio-SDP}, which will later be used to control the boundary behavior of the function $T_1$ in~\eqref{eq:defn-T1-SDP}.

\begin{lem}\label{lem:extension-log-SDP}
Possibly shrinking $\rad$, the function $\Logzeta_{\mathrm{p}}$ extends continuously to 
\[
D^+=\{z\in \overline{\BB H}^+:0<|z|<\rad\},
\]
and there exist two integers $n,m\in\BB Z$ such that
\begin{align*}
    \im \Logzeta_{\mathrm{p}}(t)
  &= 
  \begin{cases}
  \theta + 2\pi n +
o\bigl((|\ep(t)|+|\deltabar(t)|)^\eta\bigr)
  &\text{as } t \downarrow 0,\\[3pt]
   -\theta + 2\pi m +
o\bigl((|\ep(t)|+|\deltabar(t)|)^\eta\bigr)
  &\text{as } t \uparrow 0,
  \end{cases}
\end{align*}
where $\theta=\arg(\lambda)$ with $\lambda$ as in Proposition~\ref{prop:asympt-ratio-SDP}.
\end{lem}

\begin{proof}
Thanks to Lemma~\ref{lem:extension-strip}, we have that 
$\zeta_{\mathrm{p}}(z)=\eps(z)\delta(z)$
is continuous on $D^+$. Moreover, we already noted that $\eps(z)$ and $\delta(z)$ are non-zero on $D^\circ$. Hence, after possibly shrinking $\rad$, the function $\zeta_{\mathrm{p}}(z)$ never vanishes on $D^+$, thanks to Lemma~\ref{lem:lattice-compact}.

Note that 
\begin{align*}
    \arg(\zeta_{\mathrm{p}}(t))\equiv \arg(\eps(t)\delta(t))& \equiv \arg(\eps(t))+\arg(\delta(t))
    \equiv \arg(\eps(t))-\arg(\deltabar(t))
    \equiv \arg\Bigl(\frac{\eps(t)}{\deltabar(t)}\Bigr) \mod 2\pi.
\end{align*}
Then by Proposition~\ref{prop:asympt-ratio-SDP}, after possibly shrinking $\rad$ again, $\arg\Bigl(\frac{\eps(t)}{\deltabar(t)}\Bigr)$ stays in a small interval around $\theta=\arg(\lambda)\in(-\pi,-\pi/2)\cup(\pi/2,\pi)$, so the same is true for $\arg(\zeta_{\mathrm{p}}(t))$, and therefore
\begin{align}
\arg(\zeta_{\mathrm{p}}(t))
&=
\theta+o\bigl(a(t)^\eta\bigr),\label{eq:ratio-real-line-SDP}
\end{align}
while for $-\rad<t<0$,
\begin{equation}\label{eq:ratio-real-line-neg-SDP}
\arg(\zeta_{\mathrm{p}}(t))
=
-\theta+o\bigl(a(t)^\eta\bigr),
\end{equation}
where $a(t):=|\eps(t)|+|\deltabar(t)|$.

\medskip

\begin{figure}[ht!]
\begin{center}
\includegraphics[width=0.8\textwidth]{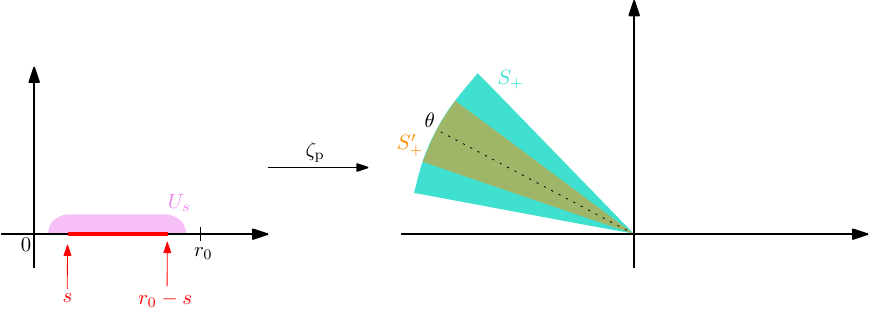}   
\caption{A representation of the domain and co-domain of the function $\zeta_{\mathrm{p}}$; useful for the proof of Lemma~\ref{lem:extension-log-SDP}.  On the left, the interval $[s,\rad-s]$ is shown in red, while the set $U_s$ in \eqref{eq:wejbfduioqwebfqeiophfpqe} is shown in violet.
On the right, the $\theta$-direction is shown by the dotted line (here we consider the case when $\theta\in(\pi/2,\pi)$). The orange sector is $S'_+$, while the blue sector is $S_+$. The  red interval $[s,\rad-s]$ is mapped via $\zeta_{\mathrm{p}}$ inside the orange sector $S'_+$; while the violet set $U_s$ is mapped via $\zeta_{\mathrm{p}}$ inside the blue sector $S_+$.
\label{fig-notation-domain-image}}  
\end{center}
\end{figure}

\noindent
\textbf{Step 1: extension to the positive real axis.} We invite the reader to compare the next explanations with Figure~\ref{fig-notation-domain-image}.
Choose $c>0$ small enough so that
$(\theta-c,\theta+c)\subset(-\pi,\pi)$.
After shrinking $\rad$ once more if necessary, \eqref{eq:ratio-real-line-SDP} implies that
\begin{equation}\label{eq:ewdjbfoiwehbnfpioeqwfjnmwe}
    \bigl|\arg(\zeta_{\mathrm{p}}(t))-\theta\bigr|<\frac c2
\qquad\text{for all } t\in(0,\rad).
\end{equation}
Define the sectors
\[
S'_+:=
\left\{
\varrho e^{i\varphi}:\varrho>0,\ \varphi\in(\theta-c/2,\theta+c/2)
\right\},
\]
and
\[
S_+:=
\left\{
\varrho e^{i\varphi}:\varrho>0,\ \varphi\in(\theta-c,\theta+c)
\right\}.
\]
Then
$S'_+\subset S_+\subset\BB C\setminus(-\infty,0]$.
Fix $0<s<\rad/2$.
Since $\zeta_{\mathrm{p}}([s,\rad-s])\subset S'_+$ thanks to \eqref{eq:ewdjbfoiwehbnfpioeqwfjnmwe} and $[s,\rad-s]$ is compact, continuity of $\zeta_{\mathrm{p}}$ on $D^+$ yields some $\xi\in(0,s/2)$ such that
\begin{equation}\label{eq:wejbfduioqwebfqeiophfpqe}
    U_s:=
\left\{
z\in D^+:\operatorname{dist}(z,[s,\rad-s])< \xi
\right\}
\end{equation}
satisfies
$\zeta_{\mathrm{p}}(U_s)\subset S_+$.
In particular, $U_s^{\circ}:=U_s\cap\BB H^+$ is connected.

Now we consider the function
\[
\Log(\zeta_{\mathrm{p}}(z)),
\qquad z\in U_s^{\circ},
\]
where $\Log(\cdot)$ denotes the principal logarithm (recall our convention from Section~\ref{sect:not}). Since $\zeta_{\mathrm{p}}(U_s)\subset S_+\subset\BB C\setminus(-\infty,0]$, the function $\Log(\zeta_{\mathrm{p}}(z))$ is holomorphic on $U_s^{\circ}$ and satisfies
\[
e^{\Log(\zeta_{\mathrm{p}}(z))}=\zeta_{\mathrm{p}}(z)
\qquad\text{for all } z\in U_s^{\circ}.
\]
On the other hand,
\[
e^{\Logzeta_{\mathrm{p}}(z)}=\zeta_{\mathrm{p}}(z)
\qquad\text{for all } z\in D^\circ.
\]
Hence on $U_s^{\circ}$ the difference
\[
 \Logzeta_{\mathrm{p}}(z)-\Log(\zeta_{\mathrm{p}}(z))
\]
is holomorphic and satisfies $e^{\Logzeta_{\mathrm{p}}(z)-\Log(\zeta_{\mathrm{p}}(z))}\equiv 1$.
Therefore, for all $z\in U_s^{\circ}$,
\[
\Logzeta_{\mathrm{p}}(z)-\Log(\zeta_{\mathrm{p}}(z))\in 2\pi i\,\BB Z.
\]
Since $U_s^{\circ}$ is connected and $2\pi i\,\BB Z$ is discrete, $\Logzeta_{\mathrm{p}}(z)-\Log(\zeta_{\mathrm{p}}(z))$ is constant on $U_s^{\circ}$. Thus, there exists $n_s\in\BB Z$ such that
\begin{equation}\label{eq:Logzeta_p-vs-Log-positive-SDP}
\Logzeta_{\mathrm{p}}(z)=\Log(\zeta_{\mathrm{p}}(z))+2\pi i\,n_s
\qquad\text{for all } z\in U_s^{\circ}.
\end{equation}
Because $\Log(\cdot)$ is continuous on $S_+$ and $\zeta_{\mathrm{p}}$ is continuous on $U_s$, the function extends continuously to $U_s$. Therefore \eqref{eq:Logzeta_p-vs-Log-positive-SDP} shows that $\Logzeta_{\mathrm{p}}$ extends continuously to $U_s$, and for every $t\in [s,\rad-s]$ we have
\begin{align}
\im \Logzeta_{\mathrm{p}}(t)
=
\arg(\zeta_{\mathrm{p}}(t))+2\pi n_s,\label{eq:imag-with-arg-pos-SDP}
\end{align}

Now let $0<s'<s<\rad/2$. Then $[s,\rad-s]\subset [s',\rad-s']$,
so both formulas \eqref{eq:imag-with-arg-pos-SDP} hold on $[s,\rad-s]$. Comparing them shows that $n_{s'}=n_s$.
Hence the integer does not depend on $s$ and we can denote it simply by $n$.
Since $\bigcup_{0<s<\rad/2}[s,\rad-s]=(0,\rad)$,
we conclude that $\Logzeta_{\mathrm{p}}$ extends continuously to $(0,\rad)$, and for every $t\in(0,\rad)$,
\begin{align}
\im \Logzeta_{\mathrm{p}}(t)
&=
\arg(\zeta_{\mathrm{p}}(t))+2\pi n,\label{eq:imag-with-arg-pos-global-SDP}
\end{align}
Combining \eqref{eq:imag-with-arg-pos-global-SDP} with \eqref{eq:ratio-real-line-SDP}, we obtain
\begin{align*}
\im \Logzeta_{\mathrm{p}}(t)
&=
\theta+2\pi n+o\bigl(a(t)^\eta\bigr)
\qquad\text{as } t\downarrow 0,
\end{align*}

\medskip\noindent
\textbf{Step 2: extension to the negative real axis.}
Using \eqref{eq:ratio-real-line-neg-SDP} instead of \eqref{eq:ratio-real-line-SDP}, the same argument applied to the compact intervals $[-\rad+s,-s]$
and to sectors centered at angle $-\theta$, yields an integer $m\in\BB Z$ such that $\Logzeta_{\mathrm{p}}$ extends continuously to $(-\rad,0)$ and
\begin{align}
\im \Logzeta_{\mathrm{p}}(t)
&=
\arg(\zeta_{\mathrm{p}}(t))+2\pi m
\qquad\text{for all } t\in(-\rad,0),\label{eq:imag-with-arg-neg-global-SDP}
\end{align}
Combining \eqref{eq:imag-with-arg-neg-global-SDP}  with \eqref{eq:ratio-real-line-neg-SDP}, we obtain
\begin{align*}
\im \Logzeta_{\mathrm{p}}(t)
&=
-\theta+2\pi m+o\bigl(a(t)^\eta\bigr)
\qquad\text{as } t\uparrow 0,
\end{align*}

Since $D^+=D^\circ\cup(0,\rad)\cup(-\rad,0)$,
the extensions obtained in Steps 1 and 2 provide a continuous extension of $\Logzeta_{\mathrm{p}}$ to all of $D^+$. This proves the lemma.
\end{proof}

We also have the following consequence of Proposition~\ref{prop:asympt-ratio-SDP}, which will later be used to control the boundary behavior of the function $T_2$ in~\eqref{eq:defn-T2-SDP}.

\begin{lem}\label{lem:extension-log-2-SDP}
After possibly shrinking $\rad$, the function $\re \Logzeta_{\mathrm{r}}(\cdot)$ extends continuously to 
\[
D^+=\{z\in \overline{\BB H}^+:0<|z|<\rad\},
\]
and 
\begin{align*}
  \re \Logzeta_{\mathrm{r}}(t)
  &= 
  \log\left(\frac{\sigma_L}{\sigma_R}\right) +
o\bigl((|\ep(t)|+|\deltabar(t)|)^\eta\bigr)
  \qquad\text{as } t \to 0.
\end{align*}
\end{lem}

\begin{proof}
Since $\zeta_{\mathrm{r}}(z)=e^{\Logzeta_{\mathrm{r}}(z)}$ and so $|\zeta_{\mathrm{r}}(z)|=e^{\re\Logzeta_{\mathrm{r}}(z)}$, we have that $\re\Logzeta_{\mathrm{r}}(z)=\log|\zeta_{\mathrm{r}}(z)|$. Since, after possibly shrinking $\rad$, $\zeta_{\mathrm{r}}(z)=\frac{\eps(z)}{\delta(z)}$ extends continuously to the boundary of $D^+$ and is non-zero on $D^+$ (this follows again from Lemma~\ref{lem:extension-strip} and Lemma~\ref{lem:lattice-compact}), we get that $\re\Logzeta_{\mathrm{r}}(z)$ also extends continuously to $D^+$.

Now, thanks to Proposition~\ref{prop:asympt-ratio-SDP}, we have that
\begin{equation*}
\frac{|\ep(t)|}{|\delta(t)|}=\frac{|\ep(t)|}{|\deltabar(t)|}
=
\frac{\sigma_L}{\sigma_R}
+
o\bigl((|\ep(t)|+|\deltabar(t)|)^\eta\bigr)
\qquad \text{as } t\to 0.
\end{equation*}
As the log function is $C^1$ in a neighborhood of $\frac{\sigma_L}{\sigma_R}>0$, we get the estimate in the lemma. 
\end{proof}

We now derive from Lemmas~\ref{lem:extension-log-SDP}~and~\ref{lem:extension-log-2-SDP} the asymptotic expansion of the Laplace transforms 
\[\Psi(y)\stackrel{\eqref{eq:laplace-g-SDP}}{=}G(iy)\stackrel{\eqref{eq:eps-del-SDP-defn}}{=}1-\ep(iy)\quad\text{and}\quad \Phi(y)\stackrel{\eqref{eq:laplace-g-SDP}}{=}H(iy)\stackrel{\eqref{eq:eps-del-SDP-defn}}{=}1-\delta(iy)\]
stated in Proposition~\ref{prop:main-SDP}. 

The argument in this section is similar to the argument for the $\op{LDP}$ case in Section~\ref{sect-main-arg-LDP}: we introduce suitable holomorphic functions $T_1$ and $T_2$ in \eqref{eq:defn-T1-SDP} and \eqref{eq:defn-T2-SDP}, use their boundary behavior on the real axis (Lemmas~\ref{lem:extension-log-SDP}~and~\ref{lem:extension-log-2-SDP}) together with Proposition~\ref{prop:gradV-general} to control their harmonic components in the upper half-plane, and then use the Cauchy--Riemann equations to deduce the desired asymptotics along the imaginary axis (Lemma~\ref{lem:U-Cauchy-SDP}). There are, however, a few important differences. First, as already mentioned in Section~\ref{sect:log-choices}, we need to work with abstract holomorphic logarithms. Second, the boundary estimates are obtained somewhat differently: in the $\op{LDP}$ case, Lemma~\ref{lem:bound-on-eps} yields the bound $|\varepsilon(t)|=O(|t|^{1/2})$, which leads to the exponent $\eta/2$ in Proposition~\ref{prop:grad-bound-V1-LDP}, whereas in the $\op{SDP}$ case Lemma~\ref{lem:exp-and-var} gives finite first moments for the Busemann increments, and Lemma~\ref{lem:V-bound-SDP} consequently yields the bound $|V_1(t)|=O(|t|^\eta)$, leading to the gradient estimate $|\nabla V_1(iy)|=O(y^{\eta-1})$ in Proposition~\ref{prop:grad-bound-V1-SDP}. The verification of the hypothesis \ref{item;ass-grad-3} of Proposition~\ref{prop:gradV-general} for $U_2$ is also slightly different: Proposition~\ref{prop:extension-U2-SDP} uses the logarithmic bounds from Lemma~\ref{lem:existence-log}, in place of the estimate from Lemma~\ref{lem:bound-on-log} used in Proposition~\ref{prop:extension-U2-LDP}. Finally, after obtaining the asymptotic expansion, we still have to determine the integer $m-n$ appearing in its exponent; this is done at the end of the proof of Proposition~\ref{prop:main-SDP} on page~\pageref{eq:wejifbweb} by showing that the only admissible exponent lies in $(1,2)$, which forces $m-n=2$.

\subsubsection{Definition of the auxiliary functions $T_1$ and $T_2$}

After shrinking $r_{0}$ if necessary, assume $\rad\in(0,1)$. Denote by $D^\circ=\{z\in \BB H^+:0<|z|<\rad\}$ the interior of $D^+:=\{z\in \overline{\BB H}^+:0<|z|<\rad\}$. Recall the definitions of the holomorphic logarithms $\Logzeta_{\mathrm{p}}(z)$ and $\Logzeta_{\mathrm{r}}(z)$ on  $D^\circ$ from \eqref{eq:defn-logzetap-SDP} and \eqref{eq:defn-logzetar-SDP}. Define the functions
\begin{align}\label{eq:defn-T1-SDP}
  &T_1(z) := \Logzeta_{\mathrm{p}}(z) - \frac{2((m-n)\pi-\theta)}{\pi}\Log(-iz)-i(m+n)\pi,\quad z\in D^\circ,\\
  &T_2(z) := \Logzeta_{\mathrm{r}}(z) - \log\left(\frac{\sigma_L}{\sigma_R}\right),\quad z\in D^\circ,\label{eq:defn-T2-SDP}
\end{align}
where $\theta=\theta_+=\arg(\lambda_+)$ is as in the statement of Proposition~\ref{prop:asympt-ratio-SDP} and $n,m\in\BB Z$ are as in the statement of Lemma~\ref{lem:extension-log-SDP} .
 Note that $T_1$ and $T_2$ are holomorphic on $D^\circ$. Moreover, $T_1$ extends continuously to $D^+$ thanks to Lemma~\ref{lem:extension-log-SDP} (by possibly shrinking $\rad$) and $\re T_2$ extends continuously to $D^+$ thanks to Lemma~\ref{lem:extension-log-2-SDP}.
Write
\begin{equation}\label{eq:defn-harm-SDP}
 T_1(z) = U_1(z) + iV_1(z)\quad\text{ and }\quad T_2(z) = U_2(z) + iV_2(z),
\end{equation}
where $U_i$ and $V_i$ are real-valued harmonic functions on $D^\circ$ (harmonic conjugates), and $U_1$, $V_1$, and $U_2$  extend continuously to $D^+$.
For $t\in(-\rad,\rad)\setminus\{0\}$, the boundary values of $T_1$ along the real axis are given by
\begin{align*}
    T_1(t) &= \Logzeta_{\mathrm{p}}(t) - \frac{2((m-n)\pi-\theta)}{\pi}\Log(-it)-i(m+n)\pi\\
    &= \left(\re \Logzeta_{\mathrm{p}}(t)-\frac{2((m-n)\pi-\theta)}{\pi} \log|t|\right)+i\Big(\im \Logzeta_{\mathrm{p}}(t)+\frac{2((m-n)\pi-\theta)}{\pi}\sgn(t)\frac{\pi}{2}-(m+n)\pi\Big),
\end{align*}
since $\arg(-it)=-\sgn(t)\frac{\pi}{2}$. 
For $t\in(-\rad,\rad)\setminus\{0\}$, the boundary values of $\re T_2$ along the real axis are given by
\begin{align*}
    \re T_2(t) &= \re\Logzeta_{\mathrm{r}}(t) - \log\left(\frac{\sigma_L}{\sigma_R}\right).
\end{align*}
Hence, for $t\in(-\rad,\rad)\setminus\{0\}$,
\begin{align*}
  V_1(t)
  &= \im \Logzeta_{\mathrm{p}}(t)+((m-n)\pi-\theta)\sgn(t)-(m+n)\pi,\\
  U_2(t)
  &= \re\Logzeta_{\mathrm{r}}(t) - \log\left(\frac{\sigma_L}{\sigma_R}\right).
\end{align*}

\begin{lem}\label{lem:V-bound-SDP}
After possibly shrinking $r_{0}$, there exists a constant $C_{1}>0$ such that
\begin{equation}\label{eq:V-bound-SDP}
  |V_1(t)| \le C_{1}\,(|\eps(t)|+|\deltabar(t)|)^{\eta}\quad\text{and}\quad |U_2(t)| \le C_{1}\,(|\eps(t)|+|\deltabar(t)|)^{\eta}
  \qquad \text{for all $t\in (-\rad,\rad)\setminus\{0\}$}.
\end{equation}
In particular, 
\begin{equation}\label{eq:V-sqrt-SDP}
  |V_1(t)| \le C_{2}|t|^{\eta}\quad\text{and}\quad|U_2(t)| \le C_{2}|t|^{\eta}
  \qquad\text{for all $t\in (-\rad,\rad)\setminus\{0\}$},
\end{equation}
for some constant $C_{2}>0$.
\end{lem}

\begin{proof}
    The bounds in \eqref{eq:V-bound-SDP} immediately follow from Lemma~\ref{lem:extension-log-SDP} and Lemma~\ref{lem:extension-log-2-SDP}.  Then the bound in \eqref{eq:V-sqrt-SDP} immediately follows from  the fact that $g$ and $h$ have finite mean (Lemma~\ref{lem:exp-and-var}). Indeed, setting $X=\mcl X(1)-\mcl X(0)$, for $t\in\mathbb R$ we have that
    \[
    \varepsilon(t)
    =1-G(t)
    =\sum_{k\in\mathbb Z_{\geq -1}} g(k)\bigl(1-e^{itk}\bigr)
    =\mathbb E\left[1-e^{itX}\right].
    \]
    Therefore, by the triangle inequality,  $|\varepsilon(t)| \le \mathbb E\left[\bigl|1-e^{itX}\bigr|\right]$.
    Using the elementary bound $|1-e^{ix}|\le |x|$ for all $x\in\mathbb R$, we obtain
    \[
    |\varepsilon(t)|
    \le \mathbb E\left[|tX|\right]
    =|t|\mathbb E[|X|].
    \]
    The proof for $\delta(t)$ is identical.
\end{proof}

The bounds in \eqref{eq:V-sqrt-SDP} ensure that
\begin{equation}\label{eq:V-limit-zero-SDP}
  \lim_{t\to 0} V_1(t) = 0\quad\text{and}\quad\lim_{t\to 0} U_2(t) = 0,
\end{equation}
and so $V_1(t)$ and $U_2(t)$ extend continuously\footnote{We emphasize that, at this stage, this yields a continuous extension only on the real interval $(-\rad,\rad)$, not to any neighborhood of $0$ in the upper half-plane.} to $(-\rad,\rad)$ by setting $V_1(0)=0$ and $U_2(0)=0$.  In particular, $V_1(t)$ and $U_2(t)$ are bounded continuous functions for $t\in (-\rad,\rad)$. 

On the imaginary axis, for $z=iy$ with $0<y<\rad$, we have 
\begin{align*}
    T_1(iy) &= \Logzeta_{\mathrm{p}}(iy) - \frac{2((m-n)\pi-\theta)}{\pi}\log y-i(m+n)\pi,\\
    &= \left(\re \Logzeta_{\mathrm{p}}(iy) - \frac{2((m-n)\pi-\theta)}{\pi}\log y\right)+i\left(\im\Logzeta_{\mathrm{p}}(iy)-(m+n)\pi\right),\\
    &= \left(\log(|\zeta_{\mathrm{p}}(iy)|) - \frac{2((m-n)\pi-\theta)}{\pi}\log y\right)+i\left(\im\Logzeta_{\mathrm{p}}(iy)-(m+n)\pi\right),
\end{align*}
where  in the last equality we used that $\re\Logzeta_{\mathrm{p}}(iy)=\log|\zeta_{\mathrm{p}}(iy)|$, which follows from the fact that $\zeta_{\mathrm{p}}(z)=e^{\Logzeta_{\mathrm{p}}(z)}$ and so $|\zeta_{\mathrm{p}}(z)|=e^{\re\Logzeta_{\mathrm{p}}(z)}$. 
Therefore
\begin{equation}\label{eq:U-on-im-axis-SDP}
  U_1(iy)
  = \re T_1(iy)
  = \log(|\zeta_{\mathrm{p}}(iy)|) - \frac{2((m-n)\pi-\theta)}{\pi}\log y.
\end{equation}
Moreover,
\begin{equation}\label{eq:U-on-im-axis-2-SDP}
  U_2(iy)
  =
  \re\Logzeta_{\mathrm{r}}(iy) - \log\left(\frac{\sigma_L}{\sigma_R}\right)=\log(|\zeta_{\mathrm{r}}(iy)|) - \log\left(\frac{\sigma_L}{\sigma_R}\right).
\end{equation}
Recalling that $\zeta_{\mathrm{p}}(z)=\eps(z)\cdot\delta(z) $ and $\zeta_{\mathrm{r}}(z)=\frac{\eps(z)}{\delta(z)}$, we therefore observe that the asymptotic behaviors of the Laplace transforms  $\Psi(y)$ and $\Phi(y)$ as $y\downarrow 0$ are encoded by the behavior of the harmonic functions $U_1$ and $U_2$ along the imaginary axis.

\subsubsection{Extensions and gradient estimates for harmonic functions}

The following two results are both consequences of the general result in Proposition~\ref{prop:gradV-general}.

\begin{prop}\label{prop:grad-bound-V1-SDP}
After possibly shrinking $\rad$, the function $V_1(z)=\im T_1(z)$ extends continuously to $D^+\cup\{0\}=\{z\in \overline{\BB H}^+:0\leq|z|<\rad\}$. Moreover, there exists a constant $C>0$  such that
\begin{equation*}
  |\nabla V_1(iy)| \le C\,y^{\eta-1}\quad \text{for all $0<y<\rad$}.
\end{equation*}
\end{prop}

\begin{proof}
    We can apply Proposition~\ref{prop:gradV-general}. Indeed, 
    \begin{enumerate}[label=(\roman*),ref=(\roman*)]
        \item The function $V_1(z)$ is harmonic on $D^\circ$ and is continuous on $D^+$ by the discussion below \eqref{eq:defn-harm-SDP}. 
        \item The function $V_1(t)$ is continuous and bounded on $(-\rad,\rad)$ thanks to \eqref{eq:V-limit-zero-SDP}.
        \item The function \begin{equation*}
        \begin{split}
        V_1(z)=\im T_1(z)&\stackrel{\eqref{eq:defn-T1-SDP}}{=} \im \Logzeta_{\mathrm{p}}(z) - \frac{2((m-n)\pi-\theta)}{\pi}\arg(-iz)-(m+n)\pi\\
        &\stackrel{\eqref{eq:defn-logzetap-SDP}}{=} \im \Logeps(z)+ \im \Logdel(z) - \frac{2((m-n)\pi-\theta)}{\pi}\arg(-iz)-(m+n)\pi
        \end{split}
        \end{equation*}
        is bounded on $D^\circ$ thanks to Lemma~\ref{lem:existence-log}. Hence, it is bounded on  $D^+$ thanks to the previous item.
        \item The bound $|V_1(t)| \le C|t|^{\eta}$ for all $t\in (-\rad,\rad)$ holds, as we already proved in \eqref{eq:V-sqrt-SDP} of Lemma~\ref{lem:V-bound-SDP}.
    \end{enumerate}
    This concludes the proof.
\end{proof}

\begin{prop}\label{prop:extension-U2-SDP}
After possibly shrinking $\rad$, the function $U_2(z)=\re T_2(z)$ extends continuously to $D^+\cup\{0\}=\{z\in \overline{\BB H}^+:0\leq|z|<\rad\}$.
\end{prop}

\begin{proof}
    We can apply the first part of Proposition~\ref{prop:gradV-general}. Indeed, 
    \begin{enumerate}[label=(\roman*),ref=(\roman*)]
        \item The function $U_2(z)$ is harmonic on $D^\circ$ and extends continuously to $D^+$ by the discussion below \eqref{eq:defn-harm-SDP}. 
        \item The function $U_2(t)$ is continuous and bounded on $(-\rad,\rad)$ thanks to \eqref{eq:V-limit-zero-SDP}.
        \item We have $U_2(z)=\re T_2(z)\stackrel{\eqref{eq:defn-T2-SDP}}{=} \re \Logzeta_{\mathrm{r}}(z) - \log\left(\frac{\sigma_L}{\sigma_R}\right)\stackrel{\eqref{eq:defn-logzetar-SDP}}{=} \re \Logeps(z)- \re\Logdel(z) - \log\left(\frac{\sigma_L}{\sigma_R}\right)=O(\log(1/|z|))$ on $D^\circ$ thanks to Lemma~\ref{lem:existence-log}. The same estimate holds on $D^+$ thanks to the previous item.
    \end{enumerate}
    This concludes the proof.
\end{proof}

\subsubsection{Concluding the argument}

\begin{lem}\label{lem:U-Cauchy-SDP}
There exists a finite constant $c_1\in\BB{R}$ such that
\[
  \lim_{y\downarrow 0} U_1(iy) = c_1 \quad{and}\quad \lim_{y\downarrow 0} U_2(iy) = 0.
\]
\end{lem}

\begin{proof}
Since $T_1=U_1+iV_1$ is holomorphic on $D^\circ$, the Cauchy--Riemann equations imply that $U_1$ and $V_1$ have the same gradient magnitude:
\[
  |\nabla U_1(z)| = |\nabla V_1(z)|,\qquad z\in D^\circ.
\]
In particular, Proposition~\ref{prop:grad-bound-V1-SDP} yields
\[
  |\nabla U_1(iy)| \le C\,y^{\eta-1}
  \quad\text{for }y\downarrow 0.
\]

Fix $0<y_1<y_2<r_{0}$. Integrating the derivative of $U_1$ along the vertical segment $\{i y : y_1\le y\le y_2\}\subset D^\circ$, we obtain
\[
  |U_1(iy_2) - U_1(iy_1)|
  \le \int_{y_1}^{y_2} |\partial_y U_1(iy)|\,dy
  \le \int_{y_1}^{y_2} |\nabla U_1(iy)|\,dy
  \le \int_{y_1}^{y_2} C y^{\eta-1}\,dy
  = \frac{C}{\eta}\big(y_2^{\eta}-y_1^{\eta}\big).
\]
Letting $y_1,y_2\downarrow 0$, we see that the right-hand side tends to $0$. Hence, $\{U_1(iy)\}_{0<y<r_0}$ is Cauchy as $y\downarrow 0$ and therefore converges. 

The fact that $\lim_{y\downarrow 0} U_2(iy) = 0$ follows from combining Proposition~\ref{prop:extension-U2-SDP} and \eqref{eq:V-limit-zero-SDP}.
\end{proof}

Combining Lemma~\ref{lem:U-Cauchy-SDP} with \eqref{eq:U-on-im-axis-SDP} and \eqref{eq:U-on-im-axis-2-SDP}, we immediately obtain the first-order asymptotics of the Laplace transforms $\Psi(y)\stackrel{\eqref{eq:laplace-g-SDP}}{=}1-\eps(iy)$ and $\Phi(y)\stackrel{\eqref{eq:laplace-g-SDP}}{=}1-\delta(iy)$.

\begin{proof}[Proof of Proposition~\ref{prop:main-SDP}]
By \eqref{eq:U-on-im-axis-SDP} and \eqref{eq:U-on-im-axis-2-SDP},
\begin{align*}
    &U_1(iy) = \log(|\zeta_{\mathrm{p}}(iy)|) - \frac{2((m-n)\pi-\theta)}{\pi}\log y,\\
    &U_2(iy)
  =
  \log(|\zeta_{\mathrm{r}}(iy)|) - \log\left(\frac{\sigma_L}{\sigma_R}\right).
\end{align*}
Thus, Lemma~\ref{lem:U-Cauchy-SDP} gives us that
\begin{align*}
    &\log(|\zeta_{\mathrm{p}}(iy)|) - \frac{2((m-n)\pi-\theta)}{\pi}\log y \to c_1
  \quad\text{as }y\downarrow 0,\\
 &\log(|\zeta_{\mathrm{r}}(iy)|) - \log\left(\frac{\sigma_L}{\sigma_R}\right)\to 0
  \quad\text{as }y\downarrow 0.
\end{align*}
Exponentiating these asymptotic relations yields
\begin{align}\label{eq:fvhewuibfoewhf}
    &|\zeta_{\mathrm{p}}(iy)|
  = \exp\left(\frac{2((m-n)\pi-\theta)}{\pi}\log y + c_1 + o(1)\right)
  = e^{c_1}\,y^{2(m-n)-\frac{2}{\pi}\theta}(1+o(1))\quad\text{as }y\downarrow 0,\\
  &|\zeta_{\mathrm{r}}(iy)|
  = \frac{\sigma_L}{\sigma_R}(1+o(1))\quad\text{as }y\downarrow 0.\label{eq:fvhewuibfoewhf2}
\end{align}
Recall that $\zeta_{\mathrm{p}}(iy)=\eps(iy)\delta(iy)$ and $\zeta_{\mathrm{r}}(iy)=\frac{\eps(iy)}{\delta(iy)}$ and note that  $\eps(iy)$ and $\delta(iy)$ are real and non-positive (the first inequality is Jensen’s inequality and the last equality follows from Lemma~\ref{lem:exp-and-var}):
\[
    \eps(iy)=1-\BB E[e^{-y(\mcl X(1)-\mcl X(0))}]\leq 1-e^{-y\BB E[\mcl X(1)-\mcl X(0)]}=0,
\]
\[
    \delta(iy)=1-\BB E[e^{-y(\mcl Y(1)-\mcl Y(0))}]\leq 1-e^{-y\BB E[\mcl Y(1)-\mcl Y(0)]}=0.
\]
Therefore, we can conclude from \eqref{eq:fvhewuibfoewhf} and \eqref{eq:fvhewuibfoewhf2} that as $y\downarrow 0$,
\begin{align}
    \eps(iy)
  =  -\sqrt{\frac{\sigma_L}{\sigma_R}}e^{c_1/2}\,y^{(m-n)-\frac{\theta}{\pi}}(1+o(1)),\label{eq:ijebfqebfqwe}\\
  \delta(iy)
  =  -\sqrt{\frac{\sigma_R}{\sigma_L}}e^{c_1/2}\,y^{(m-n)-\frac{\theta}{\pi}}(1+o(1)).
\end{align}

Recall from Proposition~\ref{prop:asympt-ratio-SDP} and Remark~\ref{rmk:valid-lambda} that $\lambda=\lambda_+$ and $\theta=\arg(\lambda)=\arccos(\rho)\in(\pi/2,\pi)$. Since, as we will show below, the only admissible exponent lies in the interval $[1,2]$, we deduce that 
$m-n=2$, so that
\[(m-n)-\frac{\theta}{\pi}=2-\frac{1}{\pi} \arccos(\rho)=2-\frac{1}{\pi} \arccos(-\cos(\gamma^2\pi/4))=1+\frac{\gamma^2}{4}.\]

We now explain why the only admissible exponent must belong to $[1,2]$. Suppose first that $\alpha:=(m-n)-\frac{\theta}{\pi}$ is smaller than $1$. From \eqref{eq:ijebfqebfqwe} we have, for some $c>0$,
\[\ep(iy)=-c y^\alpha+o(y^\alpha),\qquad y\downarrow0,\]
and hence, since $\Psi(y)=1-\ep(iy)=\mathbb E[e^{-y(\mcl X(1)-\mcl X(0))}]$,
\[\mathbb E\left[e^{-y(\mcl X(1)-\mcl X(0)+1)}\right]=e^{-y}\Psi(y)=e^{-y}\bigl(1+c y^\alpha+o(y^\alpha)\bigr).\]
Since $\alpha<1$,
\[e^{-y}\bigl(1+c y^\alpha+o(y^\alpha)\bigr)=1+c y^\alpha-y+o(y^\alpha)>1\]
for all sufficiently small $y>0$. On the other hand, $\mcl X(1)-\mcl X(0)+1\ge0$ almost surely by Proposition~\ref{prop-busemann-property}, so its Laplace transform is at most $1$, a contradiction.

On the other hand, if $(m-n)-\frac{\theta}{\pi}$ is bigger than $2$, then we would get a contradiction with the fact that $\mcl X (1)-\mcl X(0)$ is not identically zero, thanks to the final claim in Proposition~\ref{prop-busemann-property}.
Indeed, assume for the sake of contradiction that
\begin{equation}\label{eq:wejifbweb}
    \eps(iy) = -c y^{\alpha} + o(y^{\alpha})
    \qquad \text{as } y\downarrow 0,
\end{equation}
for some $\alpha>2$. 
By Lemma~\ref{lem:exp-and-var}, we know that $\mathbb E[\mcl X(1)-\mcl X(0)]=0$. Since $F_y(u):=\frac{e^{-yu}-1+yu}{y^2}\geq0$ for every $u\in\mathbb R$ and $y>0$ and $F_y(u)\xrightarrow[]{y\downarrow 0}\frac{u^2}{2}$ for fixed $u\in\mathbb R$, Fatou's lemma gives
\[
\frac12\mathbb E[(\mcl X(1)-\mcl X(0))^2]
\leq
\liminf_{y\downarrow0}
\frac{\mathbb E[e^{-y(\mcl X(1)-\mcl X(0))}]-1+y\mathbb E[\mcl X(1)-\mcl X(0)]}{y^2}
=
\liminf_{y\downarrow0}\frac{-\eps(iy)}{y^2}
=0,
\]
where the last equality follows from \eqref{eq:wejifbweb} and $\alpha>2$. Hence $\mcl X(1)-\mcl X(0)=0$ almost surely, contradicting the final statement of Proposition~\ref{prop-busemann-property}.
\end{proof}

\subsection{Tail asymptotics}\label{sect:tails-sdp}

This section is devoted to the proof of the estimates in Item~\ref{item-busemann-tail-SDP}~of~Theorem~\ref{thm-busemann-tail}. Recall the statement of Proposition~\ref{prop:main-SDP}.

The proof of \eqref{eq:asympt-SDP-1} in Theorem~\ref{thm-busemann-tail} follows from \eqref{eq:power-asymptotic-SDP} using the following Tauberian-type result.

\begin{lem}[{\cite[Theorem 8.1.6]{reg-var-book}}]\label{lem:laplace-to-tail-2}
Let $X$ be a non-negative real-valued random variable. 
Let $\nu\in(0,1)$ and suppose that there exist two constants $\mu_1> 0$ and $C>0$ such that
\begin{equation*}
  \mathbb{E}\big[e^{-yX}\big] = 1 -\mu_1 y+ C\,y^{1+\nu} + o\big(y^{1+\nu}\big)
  \qquad\text{as }y\downarrow 0.
\end{equation*}
Then
\begin{equation*}
  \mathbb{P}(X>R)
  = \frac{C\nu}{\Gamma(1-\nu)}\,R^{-\nu-1} + o\big(R^{-\nu-1}\big),
  \qquad R\to\infty.
\end{equation*}
\end{lem}

\begin{proof}[Proof of \eqref{eq:asympt-SDP-1} in Theorem~\ref{thm-busemann-tail}] 
Set $X=\mcl X(1) - \mcl X(0)$ and apply Lemma~\ref{lem:laplace-to-tail-2} to $X+1$ with the estimate in~\eqref{eq:power-asymptotic-SDP}, noting that $\BB E[e^{-y(X+1)}]=e^{-y}\Psi(y)=(1-y+O(y^2))\Psi(y)$. Note that this also gives the relation $c_{\mathrm{S}} = \cs\,\frac{(\dimS/2-1)}{\Gamma(2-\dimS/2)}$ as claimed in Remark~\ref{rmk:rel-cs-CS}.
\end{proof}

Exactly in the same way, we get from \eqref{eq:power-asymptotic-SDP-2} that as $k\to\infty$,
\begin{equation}\label{eq:tail-SDP-Y-rv}
    \mathbb{P}(\mcl Y(1) - \mcl Y(0)>k)
  = \frac{\sigma_R}{\sigma_L}c_{\mathrm{S}}\,k^{-\dimS/2}
    + o\big(k^{-\dimS/2}\big).
\end{equation}

We now turn to the proof of the estimates in \eqref{eq:asympt-SDP-2}-\eqref{eq:asympt-SDP-3} in Theorem~\ref{thm-busemann-tail}, which will be a consequence of the estimates we just proved in \eqref{eq:asympt-SDP-1} and \eqref{eq:tail-SDP-Y-rv} combined with Corollary~\ref{cor:remaining-equation}.

We need the following preliminary estimate.

\begin{lem}\label{lem:up-low-tail-bnd}
    Let $\alpha\in(1,2)$. Suppose that $(Z_\ell)_{\ell\geq 1}$ are i.i.d.\ random variables
	such that
	\[
	\BB E[Z_1]=0,
	\qquad
	Z_1\geq -1\quad\text{a.s.},
	\qquad
	\BB P(Z_1>t)\leq C_0\,t^{-\alpha},
	\quad \text{for all }t\geq 1.
	\]
	Then there exists $C>0$ such that, for every $m\in\mathbb N$ and
	every $t\geq 1$,
	\begin{equation}\label{eq:centered-sum-bound}
		\BB P\left(
		\left|\sum_{\ell=1}^m Z_\ell\right|>t
		\right)
		\leq Cmt^{-\alpha}.
	\end{equation}
\end{lem}

\begin{proof}
    The case when $Z_{1}=0$ a.s.~is trivial, and we assume that $Z_{1}$ does not support on a singleton. Throughout the proof, $c$ and $C$ denote constants depending only on the law of $Z_1$, which may change from line to line.

    \medskip

    \noindent\emph{\textbf{Step 1: Upper-tail bound.}}  If $\frac{t^\alpha}{m}$ is bounded, the desired estimate follows by increasing $C$, so we may assume that $\frac{t^\alpha}{m}$ is sufficiently large. Fix $\theta\in(0,1/2)$, to be chosen below.
	Then
	\begin{equation}\label{eq:wefbjioweohbfweopjnmfwep}
	    \BB P\left(\sum_{\ell=1}^m Z_\ell>t\right)
	\leq
	m \, \BB P(Z_1>\theta t)
	+
	\BB P\left(
		\sum_{\ell=1}^m
		Z_\ell\mathbf 1_{\{Z_\ell\leq \theta t\}}>t
		\right).
	\end{equation}
	The first term is bounded by
    \begin{equation}\label{eq:fnqeonqwepfjnmopeqwefm}
        C_0\theta^{-\alpha}mt^{-\alpha}
    \end{equation}
    Set
	\[
	W_\ell:=Z_\ell\mathbf 1_{\{Z_\ell\leq \theta t\}}
	\quad\text{and}\quad
	\widehat W_\ell:=W_\ell-\BB E[W_\ell].
	\]
	Since $\BB E[Z_1]=0$,
	\[
	\BB E[W_\ell]
	=
	-\BB E\bigl[Z_\ell\mathbf 1_{\{Z_\ell>\theta t\}}\bigr]
	\leq 0,
	\]
    and so,
    \begin{equation}\label{eq:ebibeowbfnwe}
        \BB P\left(
		\sum_{\ell=1}^m
		Z_\ell\mathbf 1_{\{Z_\ell\leq \theta t\}}>t
		\right)
    \leq 
    \BB P\left(
		\sum_{\ell=1}^m\widehat W_\ell>t
		\right).
    \end{equation}
	Moreover, using $Z_\ell\geq-1$ and the assumed tail bound (note that by increasing the lower bound on $t^\alpha/m$ if necessary, we may also assume that $\theta t\ge1$),
	\[
	\BB E[W_\ell^2]
	\leq
	1+2\int_0^{\theta t} s\BB P(Z_\ell>s)\,ds
	\leq
    1+2\int_0^{1} s\,ds+2\int_1^{\theta t} s\BB P(Z_\ell>s)\,ds
	\leq
	C(\theta t)^{2-\alpha}.
	\]
	Also, $\widehat W_\ell\leq C{\theta t}$ because $W_\ell\leq \theta t$ and $ \BB E [W_\ell]\geq -1$ (since $ W_\ell \geq -1$). Therefore, Bennett's inequality~\cite[Exercise 2.2 in Section 2.6]{dev2001comb} gives
	\[
	\BB P\left(
		\sum_{\ell=1}^m\widehat W_\ell>t
		\right)
	\leq
	\exp\left(
		-\frac{V}{(C\theta t)^2}\,
		h\left(\frac{C\theta t^2}{V}\right)
		\right),
	\]
	where
	\[
	V:=\sum_{\ell=1}^m\BB E[\widehat W_\ell^2]
	\leq Cm(\theta t)^{2-\alpha}
	\quad\text{and}\quad
	h(q):=(1+q)\log(1+q)-q.
	\]
	Sett $q:=C \theta t^2/V$. Then $\frac{h(q)}q\geq c\log(1+q)$ for all $q\geq1$. So when $\frac{t^\alpha}{m}$ is sufficiently large, we have
	\[
	\frac{V}{(C \theta t)^2}\,h\left(\frac{C \theta t^2}{V}\right)
	=
	\frac{1}{{C \theta }}\frac{h(q)}q
	\geq
    \frac{1}{{C \theta }}c\log(1+q)
    =
    \frac{1}{{C \theta }}c\log(1+C \theta t^2/V)
    \geq 
	\frac{c}{C\theta}
	\log\left(1+c\,\theta^{\alpha-1}\frac{t^\alpha}{m}\right).
	\]
	Choosing $\theta>0$ sufficiently small, and then increasing the lower bound on $\frac{t^\alpha}{m}$ if necessary, the right-hand side is at least $\log (\frac{t^\alpha}{m})$. Hence
    \begin{equation}\label{eq:qwobdqwpndpqwiojdqp}
        \BB P\left(
		\sum_{\ell=1}^m\widehat W_\ell>t
		\right)
	\leq
    \left(\frac{t^\alpha}{m}\right)^{-1}=m t^{-\alpha}.
    \end{equation}
    Consequently,
	\[
	\BB P\left(\sum_{\ell=1}^m Z_\ell>t\right)
    \leq
    m \, \BB P(Z_1>\theta t)
	+
	\BB P\left(
		\sum_{\ell=1}^m\widehat W_\ell>t
		\right)
	\leq
    C_0\theta^{-\alpha}mt^{-\alpha}+m t^{-\alpha}
    \leq
	Cmt^{-\alpha},
	\]
    where the first inequality follows from \eqref{eq:wefbjioweohbfweopjnmfwep} and \eqref{eq:ebibeowbfnwe}, and the second inequality follows from \eqref{eq:fnqeonqwepfjnmopeqwefm} and  \eqref{eq:qwobdqwpndpqwiojdqp}.

    \medskip
	
	\noindent\emph{\textbf{Step 2: Lower-tail bound.}} We first claim that, for every
	$\lambda\in(0,1]$,
	\begin{equation}\label{eq:iwefvbubqweofbnweq}
	    \BB E[e^{-\lambda Z_1}]
	\leq
	e^{C\lambda^\alpha}.
	\end{equation}
	We prove the claim. Since $\BB E[Z_1]=0$, we can write 
    \[
    \BB E[e^{-\lambda Z_1}]
    =
    1+\BB E\bigl[e^{-\lambda Z_1}-1+\lambda Z_1\bigr].
    \] 
    We have that on $\{-1\leq Z_1<0\}$, the random variable $e^{-\lambda Z_1}-1+\lambda Z_1$ is upper bounded by $C\lambda^2$, whereas on $\{Z_1\geq0\}$ it is upper bounded by $C\min\bigl\{\lambda^2Z_1^2,\lambda Z_1\bigr\}$. Moreover, splitting $C\min\bigl\{\lambda^2Z_1^2,\lambda Z_1\bigr\}$ at $Z_1=1/\lambda$ we have that
	\[
	\BB E\bigl[\mathbf{1}_{\{Z_1\geq0\}}
		\min\{\lambda^2 Z_1^2,\lambda Z_1\}
		\bigr]
	\leq
	\lambda^2
	\BB E\bigl[Z_1^2
		\mathbf 1_{\{0\leq Z_1\leq1/\lambda\}}\bigr]
	+
	\lambda
	\BB E\bigl[Z_1
		\mathbf 1_{\{Z_1>1/\lambda\}}\bigr].
	\]
    Using the tail bound $\BB P(Z_1>s)\leq C_0 s^{-\alpha}$ for $s\geq 1$, we have
    \[
    \BB E\left[Z_1^2\mathbf 1_{\{0\leq Z_1\leq 1/\lambda\}}\right]
    \leq C+2\int_1^{1/\lambda}s\,\BB P(Z_1>s)\,ds
    \leq C\lambda^{\alpha-2}.
    \]
    and
    \begin{align*}
    \BB E\left[Z_1\mathbf 1_{\{Z_1>1/\lambda\}}\right]&=
    \BB E\left[1/\lambda\mathbf 1_{\{Z_1>1/\lambda\}}\right]+\BB E\left[(Z_1-1/\lambda)\mathbf 1_{\{Z_1>1/\lambda\}}\right]\\
    &\leq 
    1/\lambda \BB P(Z_1>1/\lambda)
    +\int_{1/\lambda}^{\infty}\BB P(Z_1>s)\,ds
    \leq C\lambda^{\alpha-1}.
    \end{align*}
    Therefore, we conclude that $\BB E\bigl[\mathbf{1}_{\{Z_1\geq0\}}\min\{\lambda^2 Z_1^2,\lambda Z_1\}\bigr]\leq C\lambda^\alpha$. Summarizing,
    \[
    \BB E[e^{-\lambda Z_1}]
    =
    1+\BB E\bigl[e^{-\lambda Z_1}-1+\lambda Z_1\bigr]\leq 1+ C \lambda^\alpha \leq e^{C \lambda^\alpha}.
    \] 
    This completes the proof of \eqref{eq:iwefvbubqweofbnweq}.

    By Markov's inequality,
    \[
    \BB P\left(\sum_{\ell=1}^m Z_\ell<-t\right)=\BB P\left(\exp\left(-\lambda\sum_{\ell=1}^m Z_\ell\right)>e^{\lambda t}\right)\stackrel{\eqref{eq:iwefvbubqweofbnweq}}{\leq}
    \exp\bigl(-\lambda t+Cm\lambda^\alpha\bigr).
    \]
    We choose
    \[
    \lambda
    :=
    \min\left\{
        1,
        \left(\frac{t}{2Cm}\right)^{1/(\alpha-1)}
    \right\}.
    \]
    Then $\lambda\in(0,1]$ and $Cm\lambda^\alpha\leq \frac{\lambda t}{2}$ (this is immediate when $\lambda=(t/(2Cm))^{1/(\alpha-1)}$; while when $\lambda=1$, it follows from the requirement that $t\geq 2Cm$). Hence
    \[
    \BB P\left(\sum_{\ell=1}^m Z_\ell<-t\right)
    \leq e^{-\lambda t/2}.
    \]
    It remains to bound the last expression. If $\lambda=1$, then $e^{-\lambda t/2}=e^{-t/2}\leq Ct^{-\alpha}\leq Cmt^{-\alpha}$. Otherwise, $\frac{\lambda t}{2}=c\left(\frac{t^\alpha}{m}\right)^{1/(\alpha-1)}$ and 
    \[
    e^{-\lambda t/2}
    =
    \exp\left(
        -c\left(\frac{t^\alpha}{m}\right)^{1/(\alpha-1)}
    \right)
    \leq
    C\left(\frac{t^\alpha}{m}\right)^{-1}
    =
    Cmt^{-\alpha},
    \]
    where we used that $e^{-c x^{1/(\alpha-1)}}\leq Cx^{-1}$ for $x>0$. This completes the proof of~\eqref{eq:centered-sum-bound}.
\end{proof}

We can now complete the proof of Theorem~\ref{thm-busemann-tail}.

\begin{proof}[Proof of \eqref{eq:asympt-SDP-2}-\eqref{eq:asympt-SDP-3} in Theorem~\ref{thm-busemann-tail}] We divide the proof into 4 steps. Most of the proof is similar to the proof given in Section~\ref{sect:tails-LDP} of the estimates in \eqref{eq:tail-LDP-2}-\eqref{eq:tail-LDP-3}, but the last two steps here are quite different.

\medskip

\noindent\textbf{\emph{Step 1: Introducing notation.}}
	We use the notation in Corollary~\ref{cor:remaining-equation}. Set
	\[
	X_s:=\mcl{X}'(s)-\mcl{X}'(s-1)+1,
	\qquad
	Y_r:=\mcl{Y}'(r)-\mcl{Y}'(r-1)+1,
	\]
	so that $X_s,Y_r\in\mathbb Z_{\geq 0}$ a.s.\ and, thanks to \eqref{eq:asympt-SDP-1} and \eqref{eq:tail-SDP-Y-rv}, as $k\to\infty$,
	\[
	\mathbb P(X_1>k)\sim c_{\mathrm{S}}k^{-\dimS/2}
	\quad\text{and}\quad
	\mathbb P(Y_1>k)\sim
	\frac{\sigma_R}{\sigma_L}c_{\mathrm{S}}k^{-\dimS/2},
	\]
	with
	$
	c_{\mathrm{S}}
	=
	\cs\,\frac{\dimS/2-1}{\Gamma(2-\dimS/2)}
	$
	as in Remark~\ref{rmk:rel-cs-CS}. For $b,a\in\mathbb N_0$, let
	\[
	T_b:=\sum_{s=1}^b X_s,
	\qquad
	S_a:=\sum_{r=1}^a Y_r,
	\]
	with $T_0=S_0=0$. Thanks to Corollary~\ref{cor:remaining-equation}, we have
	\[
	\mcl{X}(0)-\mcl{X}(-1)
	\eqD
	T_B-S_A+A-B,
	\]
	where 
	\[
	A=\sum_{i\ge 1,j\ge 0}\sum_{k=1}^{i}
	(i+1-k)\mathbf 1_{E_{ij}^k},
	\qquad
	B=\sum_{i\ge 1,j\ge 0}\sum_{k=1}^{i}
	(j+1)\mathbf 1_{E_{ij}^k},
	\]
	and $E_{ij}^k$ is as in \eqref{eq:event-Eijk}, with
	\[
	\BB{P}(E_{ij}^{k})
	=
	\frac{\nu(-i,j)}{\nu(1,-1)},
	\]
	thanks to Proposition~\ref{prop:main-comp}.

\medskip

        \noindent\textbf{\emph{Step 2: Conditional tail asymptotics for the Busemann increment $\mcl{X}(0)-\mcl{X}(-1)$.}}
	We first note that for each fixed $m\in\mathbb N_0$ (the proof is identical to the one below \eqref{eq:fixedsum}),
	\begin{equation}\label{eq:fixed}
		\mathbb P(T_m>k)
		\sim
		m\,c_{\mathrm{S}}\,k^{-\dimS/2},
		\qquad
		\mathbb P(S_m>k)
		\sim
		m\,\frac{\sigma_R}{\sigma_L}
		c_{\mathrm{S}}\,k^{-\dimS/2}.
	\end{equation}
	Now fix $a,b\in\mathbb N_0$. Conditional on $\{A=a,B=b\}$,
	\[
	\mcl{X}(0)-\mcl{X}(-1)
	\stackrel d=
	T_b-S_a+a-b.
	\]
	Using the same proof used for \eqref{eq:jbduiqwebdouq3b}, we have
	\[
	\mathbb P\bigl(
	\mcl{X}(0)-\mcl{X}(-1)>k
	\mid A=a,B=b
	\bigr)
	\sim
	b\,c_{\mathrm{S}}\,k^{-\dimS/2},
	\]
	and
	\[
	\mathbb P\bigl(
	\mcl{X}(0)-\mcl{X}(-1)<-k
	\mid A=a,B=b
	\bigr)
	\sim
	a\,\frac{\sigma_R}{\sigma_L}
	c_{\mathrm{S}}\,k^{-\dimS/2}.
	\]
    We emphasize that the rate of convergence in the last two asymptotics may depend on $a$ and $b$.

    \medskip
    
    \noindent\textbf{\emph{Step 3: Unconditional tail asymptotics for the Busemann increment $\mcl{X}(0)-\mcl{X}(-1)$.}}
	We next establish a uniform bound which will allow us to remove the conditioning. Let
	\[
	\alpha:=\frac{\dimS}{2}\in(1,2).
	\]
	We are going to apply Lemma~\ref{lem:up-low-tail-bnd} to the centered variables
	\[
	X_s-1=\mcl X'(s)-\mcl X'(s-1),
	\qquad
	Y_r-1=\mcl Y'(r)-\mcl Y'(r-1).
	\]
	By Lemma~\ref{lem:exp-and-var}, these variables have mean zero, and they are bounded below by $-1$. Define
	\[
	\widetilde T_b:=T_b-b
	=
	\sum_{s=1}^b(X_s-1),
	\qquad
	\widetilde S_a:=S_a-a
	=
	\sum_{r=1}^a(Y_r-1).
	\]
	Conditional on $\{A=a,B=b\}$, we therefore have
	\[
	\mcl X(0)-\mcl X(-1)
	\stackrel d=
	\widetilde T_b-\widetilde S_a.
	\]
	Hence, for every $k\geq2$, thanks to Lemma~\ref{lem:up-low-tail-bnd}, there exists a constant $C>0$ independent of $a$ and $b$ such that
	\begin{equation*}
	\BB P\bigl(
		\mcl X(0)-\mcl X(-1)>k
		\mid A=a,B=b
		\bigr)
	\leq
	\BB P(\widetilde T_b>k/2)
	+
	\BB P(\widetilde S_a<-k/2)
	\leq
	C(a+b)k^{-\dimS/2}.
	\end{equation*}
	and
	\begin{equation*}
	\BB P\bigl(
		\mcl X(0)-\mcl X(-1)<-k
		\mid A=a,B=b
		\bigr)
        \leq
	\BB P(\widetilde T_b<-k/2)
	+
	\BB P(\widetilde S_a>k/2)
	\leq
	C(a+b)k^{-\dimS/2}.
	\end{equation*}
	Consequently,
	\[
	k^{\dimS/2}
	\BB P\bigl(
		\mcl X(0)-\mcl X(-1)>k
		\mid A,B
		\bigr)
	\leq C(A+B),
	\]
	and
	\[
	k^{\dimS/2}
	\BB P\bigl(
		\mcl X(0)-\mcl X(-1)<-k
		\mid A,B
		\bigr)
	\leq C(A+B).
	\]
	A direct computation gives
	\[
	\BB E[A]
	=
	\frac{\sigma_L^2}{2\nu(1,-1)}
	\quad\text{ and }\quad
	\BB E[B]
	=
	-\frac{\rho\sigma_L\sigma_R}{\nu(1,-1)},
	\]
	and so the random variable $A+B$ is integrable. Thus, by dominated convergence,
	\[
	k^{\dimS/2}
	\mathbb P\bigl(
		\mcl{X}(0)-\mcl{X}(-1)>k
		\bigr)
	=
	\mathbb E\left[
		k^{\dimS/2}
		\mathbb P\bigl(
		\mcl{X}(0)-\mcl{X}(-1)>k
		\mid A,B
		\bigr)
		\right]
	\longrightarrow
	c_{\mathrm{S}}\,\mathbb E[B],
	\]
	and
	\[
	k^{\dimS/2}
	\mathbb P\bigl(
		\mcl{X}(0)-\mcl{X}(-1)<-k
		\bigr)
	=
	\mathbb E\left[
		k^{\dimS/2}
		\mathbb P\bigl(
		\mcl{X}(0)-\mcl{X}(-1)<-k
		\mid A,B
		\bigr)
		\right]
	\longrightarrow
	\frac{\sigma_R}{\sigma_L}
	c_{\mathrm{S}}\,\mathbb E[A].
	\]
	Using the preceding formulas for $\mathbb E[A]$ and $\mathbb E[B]$, this proves
	\eqref{eq:asympt-SDP-2}-\eqref{eq:asympt-SDP-3}.

	\medskip
    
    \noindent\textbf{\emph{Step 4: The Busemann increments $\mcl X(0)-\mcl X(-1)$ and $\mcl X(1)-\mcl X(0)$ are centered.}}
	It remains to prove that
	\[
	\BB E[\mcl X(0)-\mcl X(-1)]
	=
	\BB E[\mcl X(1)-\mcl X(0)]
	=
	0.
	\]
	In Lemma~\ref{lem:exp-and-var}, we already proved that $\BB E[\mcl X(1)-\mcl X(0)]=\BB E[\mcl Y(1)-\mcl Y(0)]=0$. Hence, we only need to show that $\mathbb E[\mcl X(0)-\mcl X(-1)]=0$.
	Using once again the distributional identity
	\[
	\mcl X(0)-\mcl X(-1)
	\eqD
	-\mcl Y'(A)+\mcl X'(B)
	\]
	from Corollary~\ref{cor:remaining-equation}, we first note that the random variable on the right-hand side is integrable. Indeed, the increments of $\mcl X'$ and $\mcl Y'$ are integrable, and
	$\BB E[A+B]<\infty$. Therefore,
	\[
	\BB E[\mcl X(0)-\mcl X(-1)]
	=
	\BB E[-\mcl Y'(A)+\mcl X'(B)]=
	\BB E\left[
		\BB E[-\mcl Y'(A)+\mcl X'(B)\mid A,B]
		\right].
	\]
	Since $\mcl X'$ and $\mcl Y'$ are random walks with centered increments, we have
	\[
	\mathbb E[\mcl X'(B)\mid A,B]
	=
	\mathbb E[\mcl Y'(A)\mid A,B]
	=
	0.
	\]
	Therefore, the desired result immediately follows.
\end{proof}

\section{Adaptations for arguments on finite maps}\label{sec:finite}
In this section, we prove Corollaries~\ref{cor-boltzmann-ldp}-\ref{cor-cell-sdp} by adapting the proofs of \cite[Theorems 1.11-1.13]{bg-bipolar-directed} in \cite[Section 7]{bg-bipolar-directed}. The proofs are very similar, and we only explain the necessary non-trivial modifications. (Meanwhile, to help the readers, we record in Table~\ref{tab:replacements} of Appendix~\ref{sec:replacement} the references for the straightforward generalizations of various results in \cite{bg-bipolar-directed} used in \cite[Section 7]{bg-bipolar-directed}.)\\

Throughout, the LDP and SDP exponents $3/4$ and $3/8$ in \cite{bg-bipolar-directed} are replaced by $1/\dimL$ and $1/\dimS$, respectively, and the i.i.d.~step distribution of the encoding walk $\mcl{Z}=(\mcl{L},\mcl{R}):\BB{Z}\to\BB{Z}^{2}$ of $M_{-\infty,\infty}$ is replaced by the more general distribution in~\eqref{eq:nu-distrib}. We also describe the following modification, which is needed throughout the argument.

Following standard conventions in the random walk literature, let $(H,T)=\big((H_{k},T_{k})\big)_{k\geq 0}$ be the strict descending ladder process of $\mcl{L}|_{[0,\infty)}$. That is, $T_{0}=0$, and 
\begin{equation}\label{eq:ascending ladder process}
H_{k}=-\mcl{L}(T_{k}),\quad T_{k+1}=\min\big\{j>T_{k}:\mcl{L}(j)<-H_{k}\big\},\quad\text{for all }k\geq 0.   
\end{equation}
(Note that since $\mcl{L}|_{[0,\infty)}$ has i.i.d.~steps of zero mean and finite variance by \eqref{eq:exp-var-coord} and \eqref{eq:moment-assumption}, the stopping times $T_{k},k\geq 0$, are almost surely all finite.) The random variable $H_{1}$ (resp.\ $T_{1}$) is called the first strict descending ladder height (resp.\ epoch) of $\mcl{L}|_{[0,\infty)}$.
For every $k\in\BB{Z}$, let 
\begin{equation}\label{eq:def of tauk}
\tau_{k}:=\min\big\{n\in\BB{Z}_{\geq 0}: x_{k}\text{ is the initial vertex of }\lambda_{n}\big\}.
\end{equation}
This definition is the counterpart of \cite[(5.2)]{bg-bipolar-directed} and is used in place for the remainder of this section. Furthermore, \cite[Lemma 4.3]{bgw-bipolar-busemann} shows that $\tau_{-k},k\geq 0$ and $\tau_{k},k\geq 0$ are respectively characterized by the strict descending ladder epochs of $\mcl{L}|_{[0,\infty)}$ and $\mcl{R}|_{[0,\infty)}$. That is, for all $k\geq 0$, $\tau_{-k}$ is equal to the time $T_{k}$ in \eqref{eq:ascending ladder process}, and $\tau_{k}$ is equal to $\min\{n\geq 0: \mcl{R}(n)=-k\}$. This characterization is used in place for \cite[(5.3)]{bg-bipolar-directed} in the remainder of this section.

All the estimates of $\tau_{k},k\in\BB{Z}$ used in \cite{bg-bipolar-directed} still hold here. In particular, when $n$ is large, $\tau_{-n}$ and $\tau_{n}$ are both of order $n^{2}$. Indeed, $\tau_{-k}-\tau_{-k+1},k\geq 1$ and $\tau_{k}-\tau_{k-1}, k\geq 1$ are two sequences of i.i.d.~random variables. In addition, there exist $C_{\mcl{L}}$ and $C_{\mcl{R}}$ such that $\BB{P}(\tau_{-1}>x)\sim C_{\mcl{L}}x^{-1/2}$ and $\BB{P}(\tau_{1}>x)\sim C_{\mcl{R}}x^{-1/2}$; see e.g.~\cite[Section XII.7 Theorem 1a and Section XVIII.5 Thereom 1]{feller-book} for a reference.\\

We first prove Corollaries~\ref{cor-cell-ldp} and~\ref{cor-cell-sdp}, and then use these two results to prove Corollary~\ref{cor-boltzmann-ldp}.

\begin{proof}[Proof of Corollary~\ref{cor-cell-ldp}]
The proof is the same as the proof of \cite[Theorem 1.12]{bg-bipolar-directed} in \cite[Section 7.1]{bg-bipolar-directed}. (We remark that one can no longer use Hoeffding's inequality to obtain the exponentially small error in \cite[(7.12)]{bg-bipolar-directed} because the random walks no longer have bounded increments. That said, because the increments of the random walk have finite variance, the error term is still bounded by $CA^{-2\ep}$ uniformly in $n$ for some constant $C>0$, which is already enough.)
\end{proof}

\begin{proof}[Proof of Corollary~\ref{cor-cell-sdp}]
The proof is the same as the proof of \cite[Theorem 1.13]{bg-bipolar-directed} in \cite[Section 7.2]{bg-bipolar-directed}, except that the last paragraph of \cite[proof of Lemma 7.8]{bg-bipolar-directed} is modified as follows. 

Let $\widetilde{M}_{0,n}$ be the map obtained from $M_{0,n}$ by reversing the orientations of the edges. Since $M_{0,n}$ is encoded by $\mcl{Z}|_{[0,n]}$ via the KMSW procedure in Definition~\ref{def-kmsw}, it follows from Definition~\ref{def-kmsw} and an induction that $\widetilde{M}_{0,n}$ is encoded by $\big(\mcl{R}(n-\cdot)-\mcl{R}(n),\mcl{L}(n-\cdot)-\mcl{L}(n)\big)|_{[0,n]}$ via the KMSW procedure. The latter encoding walk is a walk that starts from $(0,0)$ at time $0$ and has $n$ i.i.d.~steps of distribution
\begin{equation*}
\widetilde{\nu}(-x,y)=\nu(-y,x)=
\begin{cases}
    c\cdot\omega_{x+1,y+1}, &\text{if } x,y\geq 0, \\
    c, &\text{if } x=y=-1.
    \end{cases}
\end{equation*}
where
$c=
\left(1+\sum_{a,b\geq 1}
\omega_{a,b}
\right)^{-1}<\infty$. Because the dual set of weights $(\widetilde{\omega}_{a,b})_{a,b\geq 1}=(\omega_{b,a})_{a,b\geq 1}$ satisfies the same assumptions \eqref{eq:ass-weights-1}-\eqref{eq:ass-weights-3} as $(\omega_{a,b})_{a,b\geq 1}$ and is associated with the same universal parameters $\gamma$ and $\rho$, all the results proved for $M_{0,n}$ hold verbatim for $\widetilde{M}_{0,n}$. As a result, the statement for $M_{0,n}$ with the upper and lower boundaries reversed follows from the unreversed statement for $\widetilde{M}_{0,n}$.
\end{proof}

We now come to Corollary~\ref{cor-boltzmann-ldp}. Before giving the proof, we justify that Definition~\ref{def-boltzmann-right} is well-defined, in the sense that $\widetilde{C}_{r}$, the unnormalized total mass, is finite.

Recall that, given a bipolar-oriented map $\frk m$, we denote by $s(\frk m)$ the size of $\frk m$ (i.e., its number of edges), by $f_{a,b}(\frk m)$ the number of non-external faces of type $(a,b)$ in $\frk m$, and by $\ell(\frk m)$ the number of edges on the left boundary of $\frk m$. Then, we have the following description of the KMSW encoding walk for Boltzmann bipolar-oriented maps with a given right boundary length. 

\begin{lem}\label{lem-boltzmann-finite}
Fix any $r\in\BB Z_{\geq 1}$, and recall from Definition~\ref{def-boltzmann-right} that $\mcl{M}_{r}$ is the set of bipolar-oriented planar maps with right boundary length $r$. Let
$\mcl Z=(\mcl L,\mcl R):\BB Z_{\geq 0}\to\BB Z^2$ be a random walk started from
$(0,0)$ with i.i.d.\ increments in $\mcl{I}$ of distribution $\nu$ in \eqref{eq:nu-distrib}. Let $\tau$ be the smallest $n\in\BB Z_{\geq 1}$ for which
$\mcl R(n)=-r$, and let
\eqbn
E:=
\left\{
\mcl L(n)\geq 0,\ \forall n\in[0,\tau]\cap\BB Z
\right\}.
\eqen
Let $M'(r)$ be the map obtained by applying the KMSW procedure to
$\mcl Z|_{[0,\tau-1]}$. Then conditioned on $E$, the conditional law of $M'(r)$ is
\eqb\label{eqn-boltzmann-right}
\BB{P}\big(M'(r) = \frk{m}\mid E\big) = 
\begin{cases}
\dfrac{1}{C'_{r}}c^{s(\frk{m})}\displaystyle\prod_{a,b\geq 1}(\omega_{a,b})^{f_{a,b}(\frk m)},\ &\text{if $\frk m\in\mcl{M}_{r}$,}\\
0,&\text{otherwise},
\end{cases}
\eqe
where $c$ is as in
\eqref{eq:nu-distrib} and $C'_r=\BB{P}(E)\in(0,1)$ is the normalizing constant. In addition,
\eqb\label{eqn-boltzmann-finite}
\BB E\left[\mcl{L}(\tau)+1\mid E\right]<\infty.
\eqe
\end{lem}

In particular, the left-tilted $\Omega$-weighted bipolar-oriented planar map with right boundary length $r$
(Definition~\ref{def-boltzmann-right}) is obtained
from the conditional law of $M'(r)$ given $E$ by weighting by $\ell\big(M'(r)\big)+1$. Indeed, on the event
$\{M'(r)=\frk m\}$, we have $\mcl L(\tau)=\ell(\frk m)$ by the KMSW procedure in Definition~\ref{def-kmsw} (see e.g.~\cite[Lemma 2.7(1)]{bgw-bipolar-busemann}).
The well-definedness therefore follows by comparing
\eqref{eqn-boltzmann-right} and
\eqref{eqn-boltzmann-right-marked}, together with
\eqref{eqn-boltzmann-finite}.

\begin{proof}[Proof of Lemma~\ref{lem-boltzmann-finite}]
The first claim \eqref{eqn-boltzmann-right} is exactly \cite[Lemma 2.18]{bgw-bipolar-busemann}. We then prove the second claim~\eqref{eqn-boltzmann-finite}. To do this, we use a similar strategy as in~\cite[Lemma 3.12]{bg-bipolar-directed}. Let
\[
\sigma:=\min\{n\geq 0:\mcl L(n)<0\}.
\]
Then $E=\{\sigma>\tau\}$. Since $\mcl L$ and $\mcl{R}$ both have i.i.d.~increments of zero mean and finite variance, both $\sigma$ and $\tau$ are almost surely finite. Moreover,
\[
\mcl L(n\wedge\tau\wedge\sigma),\qquad n\in\BB Z_{\geq 1},
\]
is a martingale with respect to the filtration generated by
$\mcl Z|_{[0,n]}$. Hence, by optional stopping at the bounded stopping
time $n\wedge\tau\wedge\sigma$,
\[
\BB E\big[\mcl L(n\wedge\tau\wedge\sigma)\big]
=\BB E[\mcl L(0)]
=0.
\]

Since the increments of $\mcl L$ have finite second moment, the
overshoot at the first strict descending ladder time is integrable; more
precisely, by~\cite[Theorem~8.4.7]{chung2000course},
\[
\BB E\big[|\mcl L(\sigma)|\big]<\infty.
\]
Furthermore,
\[
\mcl L(n\wedge\tau\wedge\sigma)-\mcl L(\sigma)\geq 0.
\]
Indeed, before time $\sigma$, the walk is non-negative, whereas
$\mcl L(\sigma)<0$. Therefore, Fatou's lemma gives
\[
\BB E\big[\mcl L(\tau\wedge\sigma)-\mcl L(\sigma)\big]
\leq
\liminf_{n\to\infty}
\BB E\big[
\mcl L(n\wedge\tau\wedge\sigma)-\mcl L(\sigma)
\big] =
-\BB E[\mcl L(\sigma)]
<\infty.
\]

On the event $E=\{\tau<\sigma\}$, we have
$
\mcl L(\tau)
\leq
\mcl L(\tau)-\mcl L(\sigma),
$
whereas on $E^c$,
$
\mcl L(\tau\wedge\sigma)-\mcl L(\sigma)=0.
$
Consequently,
$
\mcl L(\tau)\BB 1_E
\leq
\mcl L(\tau\wedge\sigma)-\mcl L(\sigma),
$
and hence
\[
\BB E\big[\mcl L(\tau)\BB 1_E\big]<\infty.
\]
Since $\BB P(E)>0$, this implies
$
\BB E[\mcl L(\tau)\mid E]<\infty,
$
which proves~\eqref{eqn-boltzmann-finite}.
\end{proof}
\vspace{0.3cm}

We now turn to the proof of Corollary~\ref{cor-boltzmann-ldp}, which we will deduce from Corollary~\ref{cor-boltzmann-ldp-new} below. The latter concerns a slightly different weighting of finite bipolar-oriented planar maps, defined in terms of the following renewal function.

Recall the strict descending ladder process $(H,T)$ introduced in \eqref{eq:ascending ladder process}. The renewal function associated with $H_{1}$ is
\begin{equation}\label{eq:renewal function}
U(x):=\sum_{k\geq 0}\BB{P}(H_{k}\leq x),\quad x\in\BB{R}_{\geq 0}.
\end{equation}
In particular, $U(0)=1$, and we set $U(x)=0$ for $x<0$.
In the special case of uniform bipolar-oriented triangulations, we have the explicit formula $U(x)=\lfloor x\rfloor+1$ for $x\in\BB{R}_{\geq 0}$; see \cite[(4.1)]{bg-bipolar-directed}. In our more general setting, we do not need an explicit formula for $U$, but only the fact that it grows asymptotically linearly. More precisely, by \cite[Lemma 3.9]{bgw-bipolar-busemann}, there exists a constant $c_U=c_U(\Omega)>0$ such that
\begin{equation}\label{eq:asymptotic linearity}
\frac{U(x)}{x}\to c_U\quad\text{as }x\to\infty.
\end{equation}

Recall that for every $r\in\BB{Z}_{\geq 1}$, $\mcl{M}_{r}$ denotes the set of finite bipolar-oriented planar maps with $r$ right boundary edges. Using the renewal function $U$, we now introduce a variant of Definition~\ref{def-boltzmann-right}.

\begin{defn}\label{def-boltzmann-right-new}
Fix $r\in\mathbb{Z}_{\geq 1}$. The \textbf{$U$-left-tilted random $\Omega$-weighted bipolar-oriented planar map} $M(r)$ (with right boundary length $r$) \textbf{and a marked left boundary vertex $z(r)$} is the random pair $\big(M(r),z(r)\big)$ taking values in the set of pairs $(\frk{m},\frk{z})$ where $\frk{m}\in\mcl{M}_{r}$ and $\frk{z}$ is a marked vertex on the left boundary of $\frk{m}$. For each such pair $(\frk{m},\frk{z})$, if the distance between $\frk{z}$ and the sink of $\frk{m}$ along the left boundary of $\frk{m}$ is $j$ where $0\leq j\leq \ell(\frk{m})$, then
\begin{equation}\label{eqn-boltzmann-right-marked-new}
\BB{P}\big[\big(M(r),z(r)\big) = (\frk{m},\frk{z})] = 
\dfrac{U(j)-U(j-1)}{C_{r}}c^{s(\frk{m})}\displaystyle\prod_{a,b\geq 1}(\omega_{a,b})^{f_{a,b}(\frk m)},
\end{equation}
where $c=\Big(1+\sum_{a,b\geq 1}\omega_{a,b}\Big)^{-1}<\infty$ and $C_{r}>0$ is the normalizing constant\footnote{Again, we are implicitly assuming that the weights are such that $\prod_{a,b\geq 1} (\omega_{a,b})^{f_{a,b}(\frk m)}>0$ for at least one $\frk m\in\mcl{M}_{r}$.}.
\end{defn}

The above definition is well defined, in the sense that $C_{r}$, the unnormalized total mass, is finite. Indeed, consider the marginal law of $M(r)$ in Definition~\ref{def-boltzmann-right-new}. Compared with Definition~\ref{def-boltzmann-right}, we are simply weighting by $U\big(\ell(\frk{m})\big)$ instead of by $\ell(\frk{m})+1$. Meanwhile, $U(\ell)/(\ell+1)$ is uniformly bounded from above for $\ell\in\BB{Z}_{\geq 1}$ thanks to the asymptotic linearity of $U(x)$ in \eqref{eq:asymptotic linearity}. As a result, the well-definedness of Definition~\ref{def-boltzmann-right-new} follows from the well-definedness of Definition~\ref{def-boltzmann-right}.

As we will see soon, changing the weighting from $\ell(\frk{m})+1$ to $U\big(\ell(\frk{m})\big)$ does not affect the result thanks to the asymptotic linearity of $U(x)$ in \eqref{eq:asymptotic linearity}. That said, the current weighting in Definition~\ref{def-boltzmann-right-new} is in some sense more natural than the one in Definition~\ref{def-boltzmann-right}. Indeed, later on, we will prove that the marked random planar maps $\big(M(r),z(r)\big),r\geq 1$ in Definition~\ref{def-boltzmann-right-new} can be identified with natural submaps of $M_{0,\infty}$; see Lemma~\ref{lem:Lemma 7.9 analog}. This is also the main advantage of Definition~\ref{def-boltzmann-right-new} over Definition~\ref{def-boltzmann-right} from the proof perspective.

We also remark that in the uniform-bipolar-oriented-triangulation setting of \cite{bg-bipolar-directed}, $U(x)=\lfloor x\rfloor+1, x\in\BB{R}_{\geq 0}$. In this case, $U(j)-U(j-1)=1$ for all $j\in\BB{Z}_{\geq 0}$, and for every $r\in\BB{Z}_{\geq 1}$, $z(r)$ becomes a uniform vertex on the left boundary of $M(r)$. Then, Definition~\ref{def-boltzmann-right-new} exactly reduces to \cite[second item of Definition 1.10]{bg-bipolar-directed}.\\

The following result is the same as Corollary~\ref{cor-boltzmann-ldp} except that we replace Definition~\ref{def-boltzmann-right} into Definition~\ref{def-boltzmann-right-new}. In addition, Corollary~\ref{cor-boltzmann-ldp} follows immediately from this result.
\begin{cor}\label{cor-boltzmann-ldp-new}
Recall the definitions of $\dimL$ and $\dimS$ from \eqref{eq:alpha-beta-parameters}.
For every $r\in\BB Z_{\geq 1}$, let $\big(M(r),z(r)\big)$ be a $U$-left-tilted $\Omega$-weighted bipolar-oriented planar map with right boundary length $r$ and a marked left boundary vertex (Definition~\ref{def-boltzmann-right-new}). 
Let $\op{Source}(r)$ and $\op{Sink}(r)$ denote the source and sink vertices of $M(r)$. 
For each $\delta \in (0,1)$, there exists $C = C(\delta)  > 1$ such that for each $r\in \BB Z_{\geq 1}$, it holds with probability at least $1-\delta$ that the following is true.  
\begin{itemize}[leftmargin=*]
\item $C^{-1} r^{2/\dimL} \leq  \op{LDP}_{M(r)} \left(  \op{Source}(r)  , \op{Sink}(r)  \right) \leq C r^{2/\dimL}$. 
\item $ \op{SDP}_{M(r)} \left(  \op{Source}(r)  , \op{Sink}(r)  \right) \leq C r^{2/\dimS}$.
\item There exists a vertex $y$ on the right boundary of $M(r)$ such that 
\eqbn
\op{SDP}_{M(r)} \left(  \op{Source}(r)  , y \right) \geq C^{-1} r^{2/\dimS} .
\eqen
\end{itemize}
\end{cor}
\begin{proof}[Proof of Corollary~\ref{cor-boltzmann-ldp} assuming Corollary~\ref{cor-boltzmann-ldp-new}]
The asymptotic linearity of $U(x)$ in \eqref{eq:asymptotic linearity} implies that 
\begin{equation}\label{eq:def of M}
M=\sup_{\ell\in\BB{Z}_{\geq 1}}\frac{\ell+1}{U(\ell)}+\sup_{\ell\in\BB{Z}_{\geq 1}}\frac{U(\ell)}{\ell+1}<\infty.    
\end{equation} 
Denote by $\widetilde{\BB{P}}$ the law in Definition~\ref{def-boltzmann-right}, and denote by $\BB{P}$ the law in Definition~\ref{def-boltzmann-right-new}. Then, comparing~\eqref{eqn-boltzmann-right-marked} to~\eqref{eqn-boltzmann-right-marked-new} yields that $C_{r}/\widetilde{C}_{r}\leq M$, and the Radon-Nikodym derivative $d\widetilde{\BB{P}}/d\BB{P}\leq M^{2}$ for all possible sample $\frk{m}\in\mcl{M}_{r}$. Therefore, Corollary~\ref{cor-boltzmann-ldp} follows from Corollary~\ref{cor-boltzmann-ldp-new} by taking $\widetilde{C}(\delta)=C(\delta/M^{2})$ for every $\delta\in(0,1)$.
\end{proof}

The remainder of this section is devoted to proving Corollary~\ref{cor-boltzmann-ldp-new}, following the proof of \cite[Theorem 1.11]{bg-bipolar-directed} in \cite[Section 7.3]{bg-bipolar-directed}. The key idea is to find a submap $\wh{M}(r)\subseteq M_{0,\infty}$ with a marked left boundary vertex $\wh{z}(r)$ such that $\big(\wh{M}(r),\wh{z}(r)\big)$ has the same law as the above pair $\big(M(r),z(r)\big)$. 

To find the map $\wh{M}(r)$, we let $\wh{M}_{0,\infty}$ be the submap of $M_{0,\infty}$ whose vertex set and edge set are respectively the restrictions of $\mcl{V}(M_{0,\infty})$ and $\mcl{E}(M_{0,\infty})$ to the right of $\beta_{0}^{V}$, including the vertices and edges on $\beta_{0}^{V}$. It is also the submap of $M_{0,\infty}$ induced by the vertices of $M_{0,\infty}$ reachable from $x_{0}$ by a directed path in $M_{0,\infty}$; see \cite[Lemma 4.2]{bgw-bipolar-busemann}. We remark that every time \cite[Section 7.3]{bg-bipolar-directed} refers to the ``UIQBOT'', it is referring to $\wh{M}_{0,\infty}$, which shall always be generalized as above.

The map $\wh{M}_{0,\infty}$ is encoded by a one-sided infinite random walk $\wh{\mcl{Z}}=(\wh{\mcl{L}},\wh{\mcl{R}}):\mathbb{Z}_{\geq 0}\to\mathbb{Z}^{2}$ via the infinite KMSW procedure in Remark~\ref{remark-kmsw-infinite}, where $\wh{\mcl{Z}}$ is obtained from $\mcl{Z}|_{[0,\infty)}$ by conditioning on the event that its first coordinate stays non-negative for all time in the sense of \cite{bd-conditioning}. See \cite[Section 3.1]{bgw-bipolar-busemann} for a detailed explanation of the definition of $\wh{\mcl{Z}}$, and see \cite[Proposition 4.1]{bgw-bipolar-busemann} for a reference for the aforementioned property. 

By \cite[Lemma 4.13]{bgw-bipolar-busemann}, the walks $\wh{\mcl{Z}}$ and $\mcl{Z}$ can be coupled in the following way. For every $m\in\BB{Z}_{\geq 1}$, let $S_{m}\in\BB{Z}_{\geq 0}$ be the smallest number for which 
\begin{equation}\label{eq:choice of m}
m=\#\big\{1\leq n\leq S_{m}:\lambda_{n}\in\wh{M}_{0,\infty}\big\}.
\end{equation}
Then we can take $\wh{\mcl{Z}}(0)=(0,0)$ and 
\begin{equation}\label{eq:coupling between Z and Zhat}
\wh{\mcl{Z}}(m)-\wh{\mcl{Z}}(m-1)=\mcl{Z}(S_{m})-\mcl{Z}(S_{m}-1),\quad\text{for all }m\geq 1,
\end{equation}
under which $\wh{\mcl{Z}}$ is exactly the KMSW encoding walk for $\wh{M}_{0,\infty}$.\\

After the above preliminaries, the proof of \cite[Theorem 1.11]{bg-bipolar-directed} consists of \cite[Lemmas 7.9-7.13]{bg-bipolar-directed}. To help the readers, we record below the analogs of these lemmas. 
\begin{lem}[{Analog of \cite[Lemma 7.9]{bg-bipolar-directed}}]\label{lem:Lemma 7.9 analog}
For $r\geq 1$, let
\begin{equation}\label{eq:def of taurR}
\wh{\tau}_{r}^{R}:=\min\big\{n\in\BB{Z}_{\geq 0}:\wh{\mcl{R}}(n)=-r\big\}.
\end{equation}
Let $\wh{M}(r)$ be the submap of $\wh{M}_{0,\infty}$ obtained by applying the KMSW procedure to $\wh{\mcl{Z}}_{[0,\wh{\tau}_{r}^{R}-1]}$. Also, let $\wh{z}(r)$ be the last (in directed order) vertex on the left boundary of $\wh{M}(r)$ which also lies on the left
boundary of $\wh{M}_{0,\infty}$. Then the law of $\big(\wh{M}(r),\wh{z}(r)$ is the law of $\big(M(r),z(r)\big)$ in \eqref{eqn-boltzmann-right-marked-new}. In particular, $\wh{M}(r)$ is a bipolar-oriented map with no missing edges. Moreover, with probability
tending to one as $A\to\infty$, uniformly in the choice of $r$,
\begin{equation}\label{eq:edge number control}
A^{-1}r^{2}\leq \#\mcl{E}\big(\wh{M}(r)\big)\leq Ar^{2}.
\end{equation}
\end{lem}
\begin{proof}
The proof is the same as \cite[Lemma 7.9]{bg-bipolar-directed}, except for the following modifications due to our general renewal function $U$.

First, in \cite[the first display after (7.35)]{bg-bipolar-directed}, the Radon-Nikodym derivative shall be 
\begin{equation*}
U\big(\mcl{L}(\tau_{r})\big)\mathbbm{1}\Big\{\mcl{L}(j)\geq 0,\ \forall j\in[0,\tau_{r}]\cap\BB{Z}\Big\}.
\end{equation*}
See \cite[Section 3.1]{bgw-bipolar-busemann} for a reference of this property. This change aligns with and is responsible for the marginal law of $M(r)$ in \eqref{eqn-boltzmann-right-marked-new}.

Second, \cite[Lemma 4.10]{bg-bipolar-directed} shall be replaced by \cite[Lemma 3.10]{bgw-bipolar-busemann}. As a result, in \cite[the first display after (7.36)]{bg-bipolar-directed}, the adapted final quantity shall be 
\[
1-\frac{U\big(\wh{\mcl{L}}(\wh{\tau}_{r}^{R})-s-1\big)}{U\big(\wh{\mcl{L}}(\wh{\tau}_{r}^{R})\big)}.
\]
This change aligns with and is responsible for the conditional law of $z(r)$ given $M(r)$ in \eqref{eqn-boltzmann-right-marked-new}.
\end{proof}

As in \cite[Section 7.3]{bg-bipolar-directed}, for every $r\geq 1$, we use $x_{0}$ and $x_{r}$ to respectively denote the source and sink of $\wh{M}(r)$.
\begin{lem}[{Analog of \cite[Lemma 7.10]{bg-bipolar-directed}}]\label{lem:Lemma 7.10 analog}
With probability tending to $1$ as $A\to\infty$, uniformly in the choice of $r$, 
\begin{equation}\label{eq:LDP upper bound}
\op{LDP}_{\wh{M}(r)}(x_{0},x_{r})\leq Ar^{2/\dimL}.
\end{equation}
\end{lem}
\begin{proof}
The proof is the same as \cite[Lemma 7.10]{bg-bipolar-directed}.
\end{proof}

\begin{lem}[{Analog of \cite[Lemma 7.11]{bg-bipolar-directed}}]\label{lem:Lemma 7.11 analog}
With probability tending to $1$ as $A\to\infty$, uniformly in the choice of $r$, 
\begin{equation}\label{eq:LDP lower bound}
\op{LDP}_{\wh{M}(r)}(x_{0},x_{r})\geq A^{-1}r^{2/\dimL}.
\end{equation}
\end{lem}
\begin{proof}
The proof is the same as \cite[Lemma 7.11]{bg-bipolar-directed}, except for the following modifications due to our general renewal function $U$.

First, in \cite[the first display after (7.43)]{bg-bipolar-directed}, the Radon-Nikodym derivative shall be 
\begin{equation*}
U(\ell)^{-1}U\big(\mcl{L}'([r^{2}/C])\big)\mathbbm{1}\Big\{\mcl{L}'(j)\geq 0,\ \forall j\in[0,r^{2}/C]\cap\BB{Z}\Big\}.
\end{equation*}
See \cite[Section 3.1]{bgw-bipolar-busemann} for a reference of this property.

Second, in \cite[Step 2 of proof of Lemma 7.11]{bg-bipolar-directed}, the idea of all the estimates is the same, but the asymptotic linearity of $U(x)$ in \eqref{eq:asymptotic linearity} is needed numerous times in place of the explicit form $U(\ell)=\ell+1,\ell\in\BB{Z}_{\geq 1}$. We do not repeat these arguments for the sake of brevity.
\end{proof}

\begin{lem}[{Analog of \cite[Lemma 7.12]{bg-bipolar-directed}}]\label{lem:Lemma 7.12 analog}
With probability tending to one as $A\to\infty$, uniformly in the choice of $r$, there exists
a vertex $y$ on the right boundary of $\wh{M}(r)$ such that
\begin{equation}\label{eq:SDP lower bound}
\op{SDP}_{\wh{M}(r)}(x_{0},y)\geq A^{-1}r^{2/\dimS}.
\end{equation}
\end{lem}
\begin{proof}
The proof is the same as \cite[Lemma 7.12]{bg-bipolar-directed}.
\end{proof}
\begin{lem}[{Analog of \cite[Lemma 7.13]{bg-bipolar-directed}}]\label{lem:Lemma 7.13 analog}
With probability tending to $1$ as $A\to\infty$, uniformly in the choice of $r$, 
\begin{equation}\label{eq:SDP upper bound}
\op{SDP}_{\wh{M}(r)}(x_{0},x_{r})\leq Ar^{2/\dimS}.
\end{equation}
\end{lem}
\begin{proof}
The proof is the same as \cite[Lemma 7.13]{bg-bipolar-directed}, except for the following modifications due to our general renewal function $U$.

First, \cite[Step 1 of proof of Lemma 7.13]{bg-bipolar-directed} is the same. It implies that with probability tending to $1$ as $A\to\infty$, there exists a vertex $y$ on the left boundary of $\wh{M}(r)$ between $\wh{z}(r)$ and $x_{r}$, including the ending points, such that $\op{SDP}_{\wh{M}(r)}(x_{0},y)\leq Ar^{2/\dimS}$. We fix such $y$ when it exists.

Then, \cite[Step 2 of proof of Lemma 7.13]{bg-bipolar-directed} needs to be modified as follows. Consider the map $\wh{M}(r)$ decorated with another marked vertex $\wh{z}'(r)$, such that the law of $\big(\wh{M}(r),\wh{z}'(r)\big)$ is the same as the one in \eqref{eqn-boltzmann-right-marked-new}, except that $U(j)-U(j-1)$ is replaced by $U\big(\ell(\frk{m})-j\big)-U\big(\ell(\frk{m})-j-1\big)$. In other words, conditioned on $\wh{M}(r)$, for all $0\leq j\leq \ell\big(\wh{M}(r)\big)$, with conditional probability $U(j)-U(j-1)$, the distance between $\wh{z}'(r)$ and the \emph{source} $x_{0}$ of $\wh{M}(r)$ along the left boundary of $\wh{M}(r)$ is $j$.

The reason why we consider $\big(\wh{M}(r),\wh{z}'(r)\big)$ is the following. By \eqref{eqn-boltzmann-right-marked-new}, if we reverse the orientations of all the edges in $\big(\wh{M}(r),\wh{z}'(r)\big)$ and apply an orientation-reversing homeomorphism from $\BB{C}$ to $\BB{C}$, then the image of $\big(\wh{M}(r),\wh{z}'(r)\big)$ has the same law as $\big(\wh{M}(r),\wh{z}(r)\big)$. As a result, applying \cite[Step 1 of proof of Lemma 7.13]{bg-bipolar-directed} to the image of $\big(\wh{M}(r),\wh{z}'(r)\big)$ implies that with probability tending to $1$ as $A\to\infty$, there exists a vertex $y'$ on the left boundary of $\wh{M}(r)$ between $x_{0}$ and $\wh{z}'(r)$, including the ending points, such that $\op{SDP}_{\wh{M}(r)}(y',x_{r})\leq Ar^{2/\dimS}$. We fix such $y'$ when it exists.

We claim that one can couple the law of $\big(\wh{M}(r),\wh{z}(r)\big)$ with the law of $\big(\wh{M}(r),\wh{z}'(r)\big)$ such that under the coupling, almost surely, the two pairs share the same planar map $\wh{M}(r)$, and given $\wh{M}(r)$, the distance between $x_{0}$ and $\wh{z}(r)$ along the left boundary of $\wh{M}(r)$ is always at least the counterpart distance for $\wh{z}'(r)$. 

Fix any $\ell\in\BB{Z}_{\geq 1}$. Since $\mcl{L}$ only takes steps in $\BB{Z}$, it follows from the renewal function definition of $U$ in \eqref{eq:renewal function} that for all $i\in[0,\ell]\cap\BB{Z}$, $U(i)$ (resp.\ $U(\ell)-U(\ell-i-1)$) is equal to the expected number of ladder heights $H_{k}$'s in $[0,i]$ (resp.\ $[\ell-i,\ell]$). Because $H_{k}-H_{k-1},k\geq 1$ are i.i.d.~random variables, $U(\ell)-U(\ell-i-1)\leq U(i)$ for all $i\in[0,\ell]\cap\BB{Z}$. Now, by definition, conditioning on the event that $\ell\big(\wh{M}(r)\big)=\ell$, for all $i\in[0,\ell]\cap\BB{Z}$, with conditional probability $1-U(\ell-i-1)/U(\ell)$ (resp.\ $U(i)/U(\ell)$), the distance between $x_{0}$ and $\wh{z}(r)$ (resp.\ $\wh{z}'(r)$) along the left boundary of $\wh{M}(r)$ is no more than $i$. As we have just proved that $1-U(\ell-i-1)/U(\ell)\leq U(i)/U(\ell)$ for all $i\in[0,\ell]\cap\BB{Z}$, this implies that the coupling in the above paragraph exists. 

Under this coupling, when $y$ and $y'$ (recall the ends of the second and fourth paragraphs in this proof) both exist, the vertices $x_{0},y',\wh{z}'(r),\wh{z}(r),y,x_{r}$ are ordered along the left boundary of $\wh{M}(r)$. It then follows from planarity that any two paths in $\wh{M}(r)$ from $x_{0}$ to $y$ and from $y'$ to $x_{r}$ must have a vertex in common. The remaining proof then follows in the same way as the last paragraph of \cite[Proof of Lemma 7.13]{bg-bipolar-directed}.
\end{proof}
\begin{proof}[Proof of Corollary~\ref{cor-boltzmann-ldp-new}]
Recall from Lemma~\ref{lem:Lemma 7.9 analog} that the map $\wh{M}(r)$ has the same law as the map $M(r)$ in the corollary statement. The corollary therefore follows from Lemmas~\ref{lem:Lemma 7.10 analog}-\ref{lem:Lemma 7.13 analog}.
\end{proof}

\section{Causal maps and the \texorpdfstring{$\gamma = 0$}{gamma = 0} case}
\label{sect:gammazero}

We study here the size-$n$ cell of the infinite $\Omega^{0}$-weighted bipolar-oriented planar map $M^{0}_{-\infty,\infty}$, as introduced in Section~\ref{sec-cell-gammazero-intro}. Our goal is to prove Proposition~\ref{prop:gammazero-cell}. Recall that we denote by $\mcl H$ the set of $h\geq 1$ such that $\omega_{h,h}^{0}>0$.

Let $\mcl Z^{0}=(\mcl L^{0}, \mcl R^{0}) : \BB Z\to\BB Z^2$ be a random walk with i.i.d.\ increments distributed as in \eqref{eq:nu-distrib-deg}. Then $\mcl Z^{0}$ is just a centered random walk and its negative, i.e., $\mcl L^{0}=-\mcl R^{0}$. For all $n\in\BB{Z}_{\geq 0}$, let $M^0_{0,n}$ be the finite map obtained by applying the KMSW procedure to $\mcl Z^{0}|_{[0,n]\cap \BB Z}$.

Recalling Definition~\ref{def-kmsw}, it is simple to see that the corresponding infinite $\Omega$-weighted bipolar-oriented planar map $M^{0}_{-\infty,\infty}$ produced by the KMSW procedure has only $(h,h)$-faces with $h\in\mcl H$ and the following property holds.

\begin{lem}\label{lem:same-dist-all-paths}
    Almost surely, for any pair of vertices $x$ and $y$ of $M^{0}_{-\infty,\infty}$, any two directed paths from $x$ to $y$ have the same length.
\end{lem} 

\begin{proof}
One can easily prove the claim for the finite maps $M^0_{0,n}$ using an inductive argument on $n$. Hence, for every $n\geq 0$, almost surely, any two directed paths in $M^0_{0,n}$ with the same endpoints have the same length.

More generally, for integers $a<b$, let $M^0_{a,b}$ be the map obtained by applying the KMSW procedure to the walk segment $\mcl Z^0|_{[a,b]}$. By the stationarity of the increments of $\mcl Z^0$, we have that $M^0_{a,b}\eqD M^0_{0,b-a}$.
Consequently, almost surely, any two directed paths in $M^0_{a,b}$ with the same endpoints have the same length.

The statement for $M^0_{-\infty,\infty}$ follows by sending $b \to \infty$ and then $a \to -\infty$ (recall Remark~\ref{remark-kmsw-infinite}).
\end{proof}

\begin{lem}\label{lem:diameter value}
For every $n\in\BB{Z}_{\geq 0}$, write
\begin{equation*}
D_{n}:=\max_{t\in[0,n]\cap\BB{Z}}\Big(\mcl{L}^{0}(t)-\min_{u\in[0,t]\cap\BB{Z}}\mcl{L}^{0}(u)\Big).
\end{equation*}
Then almost surely, we have
\begin{equation}\label{eq:diameter value}
\op{diam}_{\rm{L}}(M_{0,n}^{0})=\op{diam}_{\rm{S}}(M_{0,n}^{n})=1+D_{n},\quad\text{for all }n\in\BB{Z}_{\geq 0}.
\end{equation}    
\end{lem}
\begin{proof}
Thanks to Lemma~\ref{lem:same-dist-all-paths}, we only need to prove that \eqref{eq:diameter value} holds for the LDP distance. Recall that for every $n\geq 0$, $\lambda_{n}$ is the edge visited at time $n$ by the KMSW procedure. The case when $n=0$ is trivial since $M_{0,0}^{0}$ only consists of the single edge $\lambda_{0}$ and $D_{0}=0$. Given this, it suffices to prove that $\op{diam}_{\rm{L}}(M_{0,n}^{0}),n\in\BB{Z}_{\geq 0}$ satisfies the same inductive relation as $D_{n},n\in\BB{Z}_{\geq 0}$, that is,
\begin{equation}\label{eq:inductive relation}
\op{diam}_{\rm{L}}(M_{0,n+1}^{0})=\max\Big\{\op{diam}_{\rm{L}}(M_{0,n}^{0})\,,\,1+\mcl{L}^{0}(n+1)-\min_{u\in[0,n+1]\cap\BB{Z}}\mcl{L}^{0}(u)\Big\}.    
\end{equation}  

Fix $n\in\BB{Z}_{\geq 0}$. Denote by $y$ the terminal vertex of $\lambda_{n+1}$. At time $n+1$, the map $M_{0,n+1}^{0}$ has only one more non-missing edge $\lambda_{n+1}$ compared to $M_{0,n}^{0}$. Therefore,
\begin{equation*}
\op{diam}_{\rm{L}}(M_{0,n+1}^{0})=\max\Big\{\op{diam}_{\rm{L}}(M_{0,n}^{0}),\max_{x\in\mcl{V}(M_{0,n+1}^{0})}\op{LDP}(x,y)\Big\}.   \end{equation*}  
Comparing this to \eqref{eq:inductive relation}, we then only need to prove that 
\begin{equation*}
\max_{x\in\mcl{V}(M_{0,n+1}^{0})}\op{LDP}(x,y)=1+\mcl{L}^{0}(n+1)-\min_{u\in[0,n+1]\cap\BB{Z}}\mcl{L}^{0}(u).    
\end{equation*}

Now, it follows from the KMSW procedure in Definition~\ref{def-kmsw} that the length of the upper-left boundary of $M_{0,n+1}^{0}$ is exactly $1+\mcl{L}^{0}(n+1)-\min_{u\in[0,n+1]\cap\BB{Z}}\mcl{L}^{0}(u)$; see also \cite[Lemma 2.7(1)]{bgw-bipolar-busemann}. Since the upper-left boundary of $M_{0,n+1}^{0}$ is a directed path in $M_{0,n+1}^{0}$ by Definition~\ref{defn:bound-edges}, we further only need to prove that there is no directed path in $M_{0,n+1}^{0}$ that is longer than the upper-left boundary of $M_{0,n+1}^{0}$. 

Let $P$ be an arbitrary directed path in $M_{0,n+1}^{0}$ ending at $y$, and denote by $|P|$ the length of $P$. Consider the bipolar-oriented planar map $\overline{M}_{0,n+1}^{0}$ obtained by changing all the missing edges in $M_{0,n+1}^{0}$ into non-missing edges and orienting them from southwest to northeast. Then $\overline{M}_{0,n+1}^{0}$ is a submap of $M_{0,\infty}^{0}$. In addition, let $s$ be the source of $\overline{M}_{0,n+1}^{0}$. Then there is a directed path in $\overline{M}_{0,n+1}^{0}$ from $s$ to $x$ (possibly with length $0$), and concatenating it with $P$ yields a directed path in $M_{-\infty,\infty}^{0}$ from $s$ to $y$ with length at least $|P|$. So $|P|$ is at most $\op{LDP}_{M_{-\infty,\infty}^{0}}(s,y)$. Meanwhile, the upper-left boundary of $M_{0,n+1}^{0}$ is a directed path in $M_{-\infty,\infty}^{0}$ from $s$ to $y$ by Definition~\ref{defn:bound-edges}, so $\op{LDP}_{M_{-\infty,\infty}^{0}}(s,y)$ is equal to the length of this directed path by Lemma~\ref{lem:same-dist-all-paths}. The conclusion thus follows.
\end{proof}

\begin{proof}[Proof of Proposition~\ref{prop:gammazero-cell}]
    By Donsker's invariance principle,
    \[
    \left\{
    \frac{\mcl L^{0}(\lfloor nt\rfloor)}{n^{1/2}}
    \right\}_{t\in[0,1]}
    \xlongrightarrow[]{\mathrm{d}}
    \left\{
    \sigma_{L}^{0} B_t
    \right\}_{t\in[0,1]},
    \]
    where $B$ is a standard Brownian motion. The map
    \[
    f
    \longmapsto
    \sup_{t\in[0,1]}
    \left(f(t)-\inf_{s\in[0,t]}f(s)\right)
    \]
    is continuous at every continuous function with respect to the uniform topology. Hence, the continuous mapping theorem yields
    \[
    \frac{1}{n^{1/2}}
    \max_{t\in[0,n]\cap\BB Z}
    \left(\mcl L^{0}(t)-\min_{u\in[0,t]\cap\BB Z}\mcl L^{0}(u)\right)
    \xlongrightarrow[]{\mathrm{d}}
    \sigma_{L}^{0}
    \sup_{t\in[0,1]}
    \left(B_t-\inf_{s\in[0,t]}B_s\right).
    \]
    The claim in \eqref{eq:scaling-donsk} then follows from Lemma~\ref{lem:diameter value}.
\end{proof}

We conclude this section by noting a connection between the oriented maps with only $(h,h)$-faces studied in this section and the causal maps studied, for instance, in \cite{chn-causal, ambjorn1998non}.

\begin{figure}[t!]
\begin{center}
\includegraphics[width=0.7\textwidth]{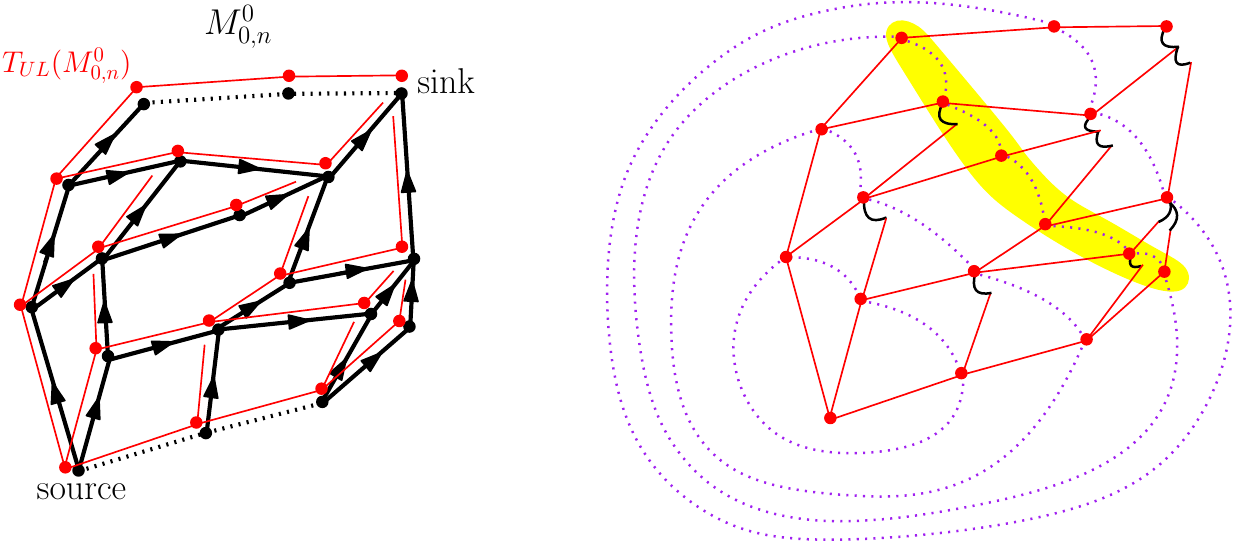}    
\caption{\label{fig-gamma-zero} 
\textbf{Left:} The map $M^{0}_{0,n}$ having only $(h,h)$-faces. In red is shown the tree $T_{UL}(M^{0}_{0,n})$. \textbf{Right:} The tree $T_{UL}(M^{0}_{0,n})$ is shown again in red. The vertices of $T_{UL}(M^{0}_{0,n})$ at height 3 are highlighted in yellow. Gluing the vertices along the black curvy lines gives back the map $M^{0}_{0,n}$ (with no missing edges). The causal map associated with $T_{UL}(M^{0}_{0,n})$ is the map formed by the red, black, and purple edges.}
\end{center}
\end{figure}

\begin{remark}\label{rmk:causal}
    In this remark, we assume that the reader is familiar with the inverse KMSW procedure. See the original KMSW paper~\cite{kmsw-bipolar} or~\cite[Definition 3.7]{bg-bipolar-directed} for further details.

    Let $\frk m$ be an oriented map with one source, one sink, and possibly missing edges on the upper-right and lower-left boundaries. For each vertex $v$ of $\frk m$, we disconnect every incoming edge to $v$ (including the missing ones) except for the leftmost incoming edge to $v$. This turns the map $\frk m$ into a plane tree $T_{UL}(\frk m)$ rooted at the source, which we call the \textbf{upper-left tree} of $\frk m$ (see the left-hand side of Figure~\ref{fig-gamma-zero}). Each branch of $T_{UL}(\frk m)$ that does not involve missing edges is, in particular, a leftmost directed path from the source of $\frk m$.

    Let $\frk m$ be a bipolar-oriented map with only faces of type $(h,h)$ with $h\geq 1$, and for simplicity, assume there are no missing edges.
    Thanks to \cite[Theorem 2.1]{kmsw-bipolar}, the map $\frk m$ can be recovered from $T_{UL}(\frk m)$ as follows. First, note that the vertices of $T_{UL}(\frk m)$ at the same height are naturally ordered from north-west to south-east (see, for instance, all the vertices highlighted in yellow at height 3 in $T_{UL}(\frk m)$ on the right-hand side of Figure~\ref{fig-gamma-zero}). Then, to recover the map $\frk m$, it is enough to glue every leaf of $T_{UL}(\frk m)$, except for the one representing the sink of $\frk{m}$, to the vertex at the same height that lies immediately to its north-west (see the black curvy lines on the right-hand side of Figure~\ref{fig-gamma-zero}).

    This construction is reminiscent of the one for causal maps. Indeed, the causal map associated with $T_{UL}(\frk m)$ is the map obtained as follows: for every vertex $v$ of $T_{UL}(\frk m)$, add an edge from $v$ to the vertex at the same height that lies immediately to its north-west (if the latter does not exist, add an edge from $v$ to the vertex at the same height that is the south-easternmost vertex at that height). See the right-hand side of Figure~\ref{fig-gamma-zero} for an example.
\end{remark}

\appendix

\section{Elementary lemmas for characteristic functions}\label{sect:prel-lem}

\medskip

Let $\ranvar$ be a $\BB Z$-valued random variable with law $q$, i.e.\ $\BB{P}(\ranvar=n)=q(n)$ for all $n\in \BB Z$. Assume that
\[
\exists\, \xi_0>0\ \text{ such that }\ \BB E\bigl(e^{\xi_0 \ranvar^-}\bigr)<\infty,
\]
where $\ranvar^-:=\max\{-\ranvar,0\}$. For $z\in \BB C$ with $0\le \im z<\xi_0$, define
\begin{equation}\label{eq:Q-series}
  Q(z):=\sum_{k\in\BB Z} q(k)e^{izk},
  \qquad
  \epsilon(z):=1-Q(z).
\end{equation}

\begin{lem}\label{lem:extension-strip}
For every $0<\xi<\xi_0$, the series $Q$ in \eqref{eq:Q-series} converges absolutely and uniformly on the closed strip
\[
S_\xi:=\{z\in\BB C:0\le \im z\le \xi\}.
\]
Consequently, $Q$ is holomorphic on the open strip $S_\xi^\circ:=\{z\in\BB C:0<\im z<\xi\}$
and continuous on $S_\xi$.
\end{lem}

\begin{proof}
Write $z=x+iy$ with $0\le y\le \xi$.
If $k\ge 0$, then
$
|e^{izk}|
=e^{-yk}\le 1.
$
If $k<0$, then
$
|e^{izk}|
=e^{y|k|}
\le e^{\xi |k|}.
$
Hence, for fixed $z\in S_\xi$,
$
\sum_{k\in\BB Z}|q(k)e^{izk}|
\le
\sum_{k\ge 0} q(k)
+
\sum_{k<0} q(k)e^{\xi |k|}.
$
Now, $\sum_{k\ge 0} q(k)\le 1$.
Also, since $\xi<\xi_0$, we have $e^{\xi |k|}\le e^{\xi_0 |k|}$ for all $k<0$, so
\[
\sum_{k<0} q(k)e^{\xi |k|}
\le
\sum_{k<0} q(k)e^{\xi_0 |k|}
=
\BB E\left(e^{\xi_0 X^-}\mathbf 1_{\{X<0\}}\right)
\le
\BB E\left(e^{\xi_0 X^-}\right)
<\infty.
\]
Therefore, the series $Q(z)=\sum_{k\in\BB Z} q(k)e^{izk}$
converges absolutely for every $z\in S_\xi$.
Now let $n\ge 0$ and consider the tail
\[
R_n(z):=\sum_{|k|>n} q(k)e^{izk},
\qquad z\in S_\xi.
\]
Using the same estimates as above,
\[
|R_n(z)|
\le
\sum_{k>n} q(k)|e^{izk}|
+
\sum_{k<-n} q(k)|e^{izk}|
\le
\sum_{k>n} q(k)
+
\sum_{k<-n} q(k)e^{\xi |k|}.
\]
The right-hand side does not depend on $z$. Moreover, 
$
\sum_{k>n} q(k)\to 0
$ 
as $n\to\infty$ because $\sum_{k\in\BB Z} q(k)=1$, and
$
\sum_{k<-n} q(k)e^{\xi |k|}
\to 0
$
as $n\to\infty$ because $\sum_{k<0} q(k)e^{\xi |k|}<\infty$. Hence
\[
\sup_{z\in S_\xi}|R_n(z)|
\le
\sum_{k>n} q(k)
+
\sum_{k<-n} q(k)e^{\xi |k|}
\xrightarrow[n\to\infty]{}0.
\]
So the series for $Q$ converges uniformly on $S_\xi$.

Each term $z\mapsto q(k)e^{izk}$ is entire. The series converges uniformly on $S_\xi$, hence locally uniformly on $S_\xi^\circ$. Therefore, by the Weierstrass theorem, $Q$ is holomorphic on $S_\xi^\circ$. Continuity on $S_\xi$ follows from uniform convergence.
\end{proof}

\begin{lem}\label{lem-upper-taub-tail} 
Assume that $\BB P(X\in\BB Z_{\ge -1})=1$. Assume also that there exist $\alpha  \in (0,1)$ and $C > 0$ such that 
\eqb  \label{eqn-upper-taub-tail}
\sum_{k=n}^\infty q(k) \leq C n^{-\alpha} ,\quad\forall n \in \BB Z_{\geq 1} .
\eqe 
Then there exists $C' = C'(C,\alpha) > 0$ such that
\eqb  \label{eqn-upper-taub}
|Q(t) - 1| \leq C' |t|^\alpha, \quad \forall t \in \BB R .
\eqe 
\end{lem}
\begin{proof}
It suffices to prove the lemma for $|t|  < 1/2$. We will give the proof for $t \in (0,1/2)$; the case when $t \in (-1/2,0)$ is treated similarly. 
By hypothesis, 
\eqb  \label{eqn-upper-taub-sum}
S_n := \sum_{k=n}^\infty q(k)  \leq C n^{-\alpha} .
\eqe 
Since $\sum_{k=-1}^\infty q(k) = 1$, we can write 
\eqb \label{eqn-upper-taub-split}
|Q(t) - 1| 
= \left| \sum_{k=-1}^{\lfloor 1/(2t)\rfloor} q(k) (e^{i  k t}-1)+ \sum_{k= \lfloor 1/(2t)\rfloor+1}^\infty q(k) (e^{i  k t }-1) \right| .
\eqe
We have $|e^{i s} - 1| \leq 2 |s|$ for $|s| \leq 1/2$ and trivially $|e^{i s} -1| \leq 2$ for all $s\in \BB R$. Plugging these estimates into~\eqref{eqn-upper-taub-split} gives
\allb \label{eqn-upper-taub-tri}
|Q(t) - 1| 
&\leq 2 t \,q(-1)+ 2 t   \sum_{k=1}^{\lfloor 1/(2t)\rfloor} q(k) 
k    +  2\sum_{k= \lfloor 1/(2t)\rfloor+1}^\infty q(k)   \notag\\ 
&\leq 2 t \,q(-1)+  2 t   \sum_{k=1}^{\lfloor 1/(2t)\rfloor} S_k       +  2 S_{\lfloor 1/(2t) \rfloor + 1} \quad \text{(summation by parts and definition of $S_n$)} \notag  \\
&\leq  2 t \,q(-1)+2 C  t   \sum_{k=1}^{\lfloor 1/(2t)\rfloor}  k^{-\alpha}       +  2^{1+\alpha} C t^\alpha \quad \text{by \eqref{eqn-upper-taub-sum}} \notag  \\
&\leq C'' t^\alpha
\alle
for an appropriate $C'' > 0$.  
\end{proof}

\begin{lem}\label{lem:lattice-compact}
Define the lattice span
\[
  d := \gcd\left\{k-\ell : q(k)>0,\ q(\ell)>0\right\} \in \BB{N}.
\]
Assume that the support of $q$ is not a singleton, so that $d\geq 1$. Then
\[
  \{t\in\BB{R} : \epsilon(t)=0\} \subseteq \frac{2\pi}{d}\,\BB{Z}.
\]
\end{lem}

\begin{proof}
If $\epsilon(t)=0$, i.e.\ $Q(t)=1$, then
\[
  1 = Q(t) = \sum_{k\in\BB Z} q(k)e^{itk}.
\]
Since $|e^{itk}|=1$ for all real $t$ and integers $k$, we have
\[
  \big|Q(t)\big|
  = \left|\sum_{k\in\BB Z} q(k)e^{itk}\right|
  \le \sum_{k\in\BB Z} q(k)|e^{itk}|
  = \sum_{k\in\BB Z} q(k) = 1.
\]
But $|Q(t)|=1$, so equality holds in the triangle inequality. Thus all
$e^{itk}$ with $q(k)>0$ must have the same argument, i.e., there exists
$\theta\in\BB R$ such that
\[
  e^{itk}=e^{i\theta}\qquad\text{whenever } q(k)>0.
\]
Fix some $k_0$ in the support of $q$. Then for every $k$ with $q(k)>0$,
$
  e^{it(k-k_0)}=1,
$
so
$
  t(k-k_0)\in 2\pi\BB Z.
$

Now set
\[
  A:=\{k-k_0:\ q(k)>0\}\subseteq\BB Z.
\]
Then, every element of $A$ is a difference of two points in the support of $q$. Conversely, every difference of two points in the support can be written as the
difference of two elements of $A$. So
\[
  d=\gcd\{k-\ell:\ q(k)>0,\ q(\ell)>0\}=\gcd A.
\]
Equivalently, $d\BB Z$ is the subgroup of $\BB Z$ generated by $A$.
Because $t a\in 2\pi\BB Z$ for every $a\in A$, the same is true for every
integer linear combination of elements of $A$. In particular, since $d\in d\BB Z$
belongs to the subgroup generated by $A$, we get $td\in 2\pi\BB Z$.
This proves the lemma.
\end{proof}

\begin{lem}\label{lem:real-part-eps-real-axis}
For every $t\in\BB R$,
\[
  \re \epsilon(t)\ge 0.
\]
\end{lem}

\begin{proof}
For real $t$, we have
\[
\re \epsilon(t)
=
\re(1-Q(t))
=
1-\re Q(t)
=
1-\sum_{k\in\BB Z} q(k)\cos(kt).
\]
Since $\sum_{k\in\BB Z}q(k)=1$, this can be rewritten as
\[
\re \epsilon(t)
=
\sum_{k\in\BB Z} q(k)\bigl(1-\cos(kt)\bigr).
\]
Each term in the sum is nonnegative, because $q(k)\ge 0$ and
$1-\cos(kt)\ge 0$. Hence $\re \epsilon(t)\ge 0$.
\end{proof}

\begin{lem}\label{lem:positive-real-part-upper-half-plane}
Assume that $\BB P(X\in\BB Z_{\ge 0})=1$ and $q(0)<1$.
Then, for every $z\in\BB C$ with $\im z>0$,
\[
  \re \epsilon(z)>0.
\]
(Note that since $X\geq 0$, the $\xi_{0}$ at the beginning of this section can be any positive real number, and $\epsilon(z)$ is well-defined for every $z\in\BB{C}$ with $\rm{Im}(z)>0$.)
\end{lem}

\begin{proof}
Write $z=x+iy$ with $y>0$. 
Using the triangle inequality, we obtain
\[
\begin{aligned}
  |Q(z)|
  &=
  \left|\sum_{k=0}^{\infty}q(k)e^{izk}\right|  
  \le
  \sum_{k=0}^{\infty}q(k)|e^{izk}|  
  =
  q(0)+\sum_{k=1}^{\infty}q(k)e^{-yk}  \\
  &\le
  q(0)+e^{-y}\sum_{k=1}^{\infty}q(k)  
  <
  q(0)+\sum_{k=1}^{\infty}q(k)
  =
  1,
\end{aligned}
\]
where the strict inequality follows from $y>0$ and
$\sum_{k=1}^{\infty}q(k)=1-q(0)>0$.
Therefore,
\[
  \re \epsilon(z)
  =
  \re(1-Q(z))
  =
  1-\re Q(z)
  \ge
  1-|Q(z)|
  >
  0.
\]
This proves the claim.
\end{proof}

\begin{lem}\label{lem:sector-eps}
Assume that $\BB{E}[\ranvar]=0$ and $\BB{P}(\ranvar\geq-1)=1$.
Then, 
\[
\re \epsilon(t)\ge 0
\quad\text{and}\quad
\im  \epsilon(t)\ge 0 \qquad \text{for all } t\in(0,\pi).
\]
\end{lem}

\begin{proof}
For every $t\in\BB{R}$, we know that $\re \epsilon(t)\ge 0$ thanks to Lemma~\ref{lem:real-part-eps-real-axis}. For the imaginary part, note that
$
0=\BB E[X]
=-q(-1)+\sum_{k\ge 1} k\,q(k),
$
so
$
q(-1)=\sum_{k\ge 1} k\,q(k).
$
Therefore, for $t\in(0,\pi)$,
\begin{align}\label{eq:imag-part-vareps}
\im \epsilon(t)
=-\sum_{k\ge -1} q(k)\sin(kt) 
= q(-1)\sin t-\sum_{k\ge 1} q(k)\sin(kt) 
=\sum_{k\ge 1} q(k)\bigl(k\sin t-\sin(kt)\bigr).
\end{align}
Now, for every integer $k\ge 1$, $\sin(kt)\le k\sin t$
on $(0,\pi)$; this follows, for instance, from standard bounds on Chebyshev polynomials. Hence, every summand on the right-hand side of \eqref{eq:imag-part-vareps} is nonnegative, and so $\im \epsilon(t)\ge 0$ when $0<t<\pi$.
\end{proof}

\begin{lem}\label{lem:bound-on-log}
Assume that $\mathbb P(X\in\mathbb Z_{\ge 0})=1$, $q(0)<1$, and the support of $q$ is not a singleton. Then, there exists $r>0$ such that for all $z\in\{z\in \overline{\mathbb H}^+:0<|z|<r\}$,
\begin{equation}\label{eq:wefbiobweon}
|\epsilon(z)|\ge c\,|z|^2,
\end{equation}
for some $c>0$.
\end{lem}

\begin{proof}
Note that, thanks to Lemmas~\ref{lem:lattice-compact}~and~\ref{lem:positive-real-part-upper-half-plane}, there exists $r>0$ such that $|\epsilon(z)|\neq 0$ for all $z\in\{z\in \overline{\BB H}^+:0<|z|<r\}$. Hence, $\log|\epsilon(z)|$ is well-defined. 

Since $\mathbb P(X\in\mathbb Z_{\ge 0})=1$ and $q(0)<1$, we can define
\[
m:=\min\{k\ge 1:q(k)>0\}.
\]
Write $z=x+iy$ with $y=\im z\ge 0$. Then
$
\epsilon(z)=1-Q(z)=\sum_{k\ge 1} q(k)\bigl(1-e^{izk}\bigr),
$
and therefore
$
\re \epsilon(z)=\sum_{k\ge 1} q(k)\bigl(1-e^{-yk}\cos(xk)\bigr).
$
In particular,
\[
\re \epsilon(z)\ge q(m)\bigl(1-e^{-my}\cos(mx)\bigr).
\]
Now, let $r>0$ be small enough so that we have $my\le 1$ and $|mx|\le 1$ when $|z|<r$ . For such $z$,
\[
1-e^{-my}\cos(mx)
=
\bigl(1-e^{-my}\bigr)+e^{-my}\bigl(1-\cos(mx)\bigr)\ge c_1 y+c_2 x^2,
\]
for some constants $c_1,c_2>0$. 
Hence,
\[
|\epsilon(z)|\ge \re \epsilon(z)\ge c\,(y+x^2),
\]
for some constant $c>0$ and all $|z|<r$.
Since we may take $r<1$, we have $0\le y<1$, so $y\ge y^2$. Thus
$
y+x^2\ge x^2+y^2=|z|^2,
$
and therefore
$
|\epsilon(z)|\ge c\,|z|^2.
$ 
\end{proof}

\begin{lem}\label{lem:existence-log}
Assume that $\ranvar$ is non-constant and $\BB E[\ranvar]=0$. There exist $r>0$ and a holomorphic function $\Logepss$ on the open upper half-disk
\begin{equation}\label{eq:defn-D-circ}
    D^\circ:=\{z\in\BB{H}^+:0<|z|<r\},
\end{equation}
such that $e^{\Logepss(z)}=\epsilon(z)$
for all $z\in D^\circ$.
Moreover, 
\[\im\bigl(\Logepss(z)\bigr) \text{ is bounded on } D^\circ,\]
and there exists a constant $C>0$ such that
\begin{equation}\label{eq:expl-bound-rel-log}
    2\log|z|-C \le \re \Logepss(z)
\le \log|z|+C
\quad\text{for all } z\in D^\circ.
\end{equation}
\end{lem}

\begin{proof}
Write 
\[
\psi(u):=\sum_{k\in\BB Z} q(k) u^k,
\]
so that $Q(z)=\psi(e^{iz})$. Our goal (see \eqref{eq:rel-psi-A-B} below) is to rewrite $1-\psi(u)$ as\footnote{The main reason for factoring out $\frac{(1-u)^2}{u}$ rather than $(1-u)^2$ is that $\frac{(1-u)^2}{u}=u+u^{-1}-2$ is symmetric in $u$ and $u^{-1}$. This is convenient because $\psi(u)$ contains both positive and negative powers of $u$. In any case, $\frac{(1-u)^2}{u}\sim (1-u)^2$ as $u$ tends to one, so both factors capture the same quadratic correction near $u=1$.} $-\frac{(1-u)^2}{u}$ times a correction term $M(u)$ that we will then show to have all the properties we need to conclude the proof. 

Since $\BB E(e^{\xi_0 \ranvar^-})<\infty$, there exists $\rad>1$ such that $\sum_{m\ge 1} q(-m)\rad^m<\infty$. Choose $R\in(1,\rad)$. Then also
\begin{equation}\label{eq:int-sum-bel-R}
    \sum_{m\ge 1} m\,q(-m)R^m<\infty.
\end{equation}
Because $\BB E[\ranvar]=0$ and $\ranvar^-$ is integrable, we have
\begin{equation}\label{eq:finite-exp}
    \mu:=\sum_{n\ge 1} n q(n)=\sum_{m\ge 1} m q(-m)<\infty.
\end{equation}
For $n\ge 1$, define
\[
K_n(u):=\frac n2+\sum_{j=1}^{n-1}(n-j)u^j.
\]
If $|u|=1$, then
\[
2\re K_n(u)
=
n+\sum_{j=1}^{n-1}(n-j)\bigl(u^j+u^{-j}\bigr)
=
\sum_{j=-(n-1)}^{n-1}(n-|j|)u^j\]
Now, note that $\left|\sum_{r=0}^{n-1}u^r\right|^2=\left(\sum_{r=0}^{n-1}u^r\right)\left(\sum_{s=0}^{n-1}u^{-s}\right)=\sum_{r=0}^{n-1}\sum_{s=0}^{n-1}u^{r-s}=\sum_{j=-(n-1)}^{n-1}(n-|j|)u^j$, where the last equality follows from the substitution $j=r-s$, noting that the number of pairs $(r,s)$ such that $r-s=j$ is $n-|j|$. Hence,
\[
2\re K_n(u)=
\left|\sum_{r=0}^{n-1}u^r\right|^2
\ge 0.
\]
Since $\re K_n(\cdot)$ is harmonic on the unit disk, the minimum principle yields
\begin{equation}\label{eq:real-part-k-pos}
    \re K_n(u)\ge 0
\qquad \text{for all } |u|<1.
\end{equation}
Now set
\[
A(u):=\sum_{n\ge 1} q(n) K_n(u),\qquad |u|<1,
\]
and
\[
B(v):=\sum_{m\ge 1} q(-m) K_m(v),\qquad |v|<R.
\]
These series converge absolutely and define holomorphic functions on the indicated domains (for $A$ this follows from~\eqref{eq:finite-exp}, while for $B$ this follows from \eqref{eq:int-sum-bel-R}). Moreover, \eqref{eq:real-part-k-pos} ensures that
\begin{equation}\label{eq:A-bound}
    \re A(u)\ge 0
\qquad \text{for all } |u|<1.
\end{equation}
Also, since $\ranvar$ is non-constant and $\BB E[\ranvar]=0$, we have that $\BB P(\ranvar<0)>0$, and so
\[
B(1)=\sum_{m\ge 1} q(-m)K_m(1)
=\frac12\sum_{m\ge 1} m^2 q(-m)>0.
\]
Therefore, by continuity, there exist $\delta>0$ and $c>0$ such that
\begin{equation}\label{eq:B-bound}
\re B(v)\ge c
\qquad\text{whenever } |v-1|<\delta.
\end{equation}

Next, a direct computation gives, for every $n\ge 1$,
\[
-\frac{(1-u)^2}{u}\,K_n(u)=1-u^n+\frac n2\,(u-u^{-1}),
\]
and
\[
-\frac{(1-u)^2}{u}\,K_n(u^{-1})=1-u^{-n}-\frac n2\,(u-u^{-1}).
\]
Hence, for $|u|<1$ and $|u|>1/R$,
\begin{align}\label{eq:rel-psi-A-B}
1-\psi(u)
&=\sum_{n\ge 1} q(n)(1-u^n)+\sum_{m\ge 1} q(-m)(1-u^{-m}) \\
&= -\frac{(1-u)^2}{u}\,A(u)-\frac{\mu}{2}(u-u^{-1})
   -\frac{(1-u)^2}{u}\,B(u^{-1})+\frac{\mu}{2}(u-u^{-1}) \notag\\
&= -\frac{(1-u)^2}{u}\, M(u),\notag
\end{align}
where
\[
M(u):=A(u)+B(u^{-1}).
\]
Note that $M$ is holomorphic on a neighborhood of $1$ inside the unit disk. Hence, we can fix $\xi>0$ small enough and set
\[
    U:=\left\{u\in\BB{C}:|u|<1,|u-1|<\xi\right\},
\]
so that for every $u\in U$,
\[
|u^{-1}-1|<\delta
\qquad\text{and}\qquad
|u^{-1}|<R,
\]
and $M$ is holomorphic on $U$.
In particular, for $u\in U$, thanks to \eqref{eq:A-bound} and \eqref{eq:B-bound},
\begin{equation}\label{eq:eqwfvbiqeiuvbfqwei9o}
    \re M(u)=\re A(u)+\re B(u^{-1})\ge c>0.
\end{equation}
Thus $M(u)\neq 0$ on $U$, and the (principal) complex logarithm (recall our convention from Section~\ref{sect:not}) gives a holomorphic function $\Log(M(u))$ on $U$
with
\begin{equation}\label{eq:fevifvqew9iofvbqwef}
    |\im \Log(M(u))|\le \frac{\pi}{2}.
\end{equation}

Now choose $r>0$ small enough so that $e^{iz}\in U$ whenever $z\in D^\circ$ (recall that $D^\circ$ is as in \eqref{eq:defn-D-circ}). Then for such $z$,
\[
\epsilon(z)=1-Q(z)=1-\psi(e^{iz})
\stackrel{\eqref{eq:rel-psi-A-B}}{=}-\frac{(1-e^{iz})^2}{e^{iz}}\,M(e^{iz})
=4\sin^2\left(\frac z2\right) M(e^{iz}).
\]
Since $z\neq 0$ and $r$ is small, $\epsilon(z)\neq 0$ on $D^\circ$ (recall that $M(u)\neq 0$ on $U$ thanks to \eqref{eq:eqwfvbiqeiuvbfqwei9o}).
Set
\[
\phi(z):=\frac{4\sin^2(z/2)}{z^2}.
\]
Then $\phi$ is holomorphic near $0$ and $\phi(0)=1$, so after decreasing $r$ if necessary, $\phi$ has a holomorphic logarithm $L_\phi$ on $\{z\in\BB C:|z|<r\}$ (see, for instance,~\cite[Proposition 1.21]{schlag2014course}). 
Define
\begin{equation}\label{eq:wedijuvbfgqweuiovbfw}
    \Logepss(z)
:=
2\,\Log z + L_\phi(z)+\Log(M(e^{iz})),
\qquad z\in D^\circ.
\end{equation}
Then $\Logepss$ is holomorphic on $D^\circ$, and
$e^{\Logepss(z)}
=
z^2\,\phi(z)\,M(e^{iz})
=
4\sin^2\left(\frac z2\right)M(e^{iz})
=
\epsilon(z)$.

\smallskip

It remains to prove the desired bounds.
First, since $\re M(e^{iz})\ge c$ thanks to \eqref{eq:eqwfvbiqeiuvbfqwei9o}, we have $|M(e^{iz})|\ge c$. Since $|\phi(z)|$, on $\{z\in\BB C:|z|<r\}$, is bounded below by some positive constant, there exists $c_1>0$ such that
\begin{equation}\label{eq:est-abs-1}
    |\epsilon(z)|
=
\left|4\sin^2\left(\frac z2\right)\right|\,|M(e^{iz})|
\ge c_1 |z|^2
\qquad \text{for all }z\in D^\circ.
\end{equation}
For the upper bound, shrink $r$ if necessary so that $|e^{-iz}|\le R$ for all $z\in D^\circ$. Then, setting $u=e^{iz}$, we have that $|u|\le 1$, $|u|^{-1}\le R$, and
\[
\begin{aligned}
|1-\psi(u)|
&\le \sum_{n\ge 1} q(n) |1-u^n|+\sum_{m\ge 1} q(-m)|1-u^{-m}| \\
&\le |1-u|\sum_{n\ge 1} n q(n)
   +|1-u|\sum_{m\ge 1} m |u|^{-m}q(-m) \\
&\le |1-u|
\left(
\sum_{n\ge 1} n q(n)+\sum_{m\ge 1} m R^m q(-m)
\right).
\end{aligned}
\]
Therefore, thanks to \eqref{eq:int-sum-bel-R} and \eqref{eq:finite-exp},
\[
|\epsilon(z)|=|1-Q(z)|=|1-\psi(e^{iz})|\le C_1 |1-e^{iz}|,
\]
for some constant $C_1>0$. Since $(1-e^{iz})/z\to -i$ as $z\to 0$, after decreasing $r$ once more we obtain
\begin{equation}\label{eq:est-abs-2}
|\epsilon(z)|\le C_2 |z|
\qquad \text{for all }z\in D^\circ,
\end{equation}
for some constant $C_2>0$.
Combining \eqref{eq:est-abs-1} and \eqref{eq:est-abs-2}, we obtain that
\[
c_1|z|^2 \le |\epsilon(z)|\le C_2|z|
\qquad \text{for all } z\in D^\circ.
\]
Since $\re(\Logepss(z))=\log|\epsilon(z)|$, this yields
\[
2\log|z|+\log c_1
\le
\re\bigl(\Logepss(z)\bigr)
\le
\log|z|+\log C_2.
\]
This gives \eqref{eq:expl-bound-rel-log}.
Finally,
\[
\im\bigl(\Logepss(z)\bigr)
\stackrel{\eqref{eq:wedijuvbfgqweuiovbfw}}{=}
2\arg z+\im L_\phi(z)+\im \Log(M(e^{iz})).
\]
Here $0<\arg z<\pi$, so $0<2\arg z<2\pi$; the function $L_\phi$ is holomorphic on $\{z\in\BB C:|z|<r\}$, hence bounded around $0$; and $|\im \Log(M(e^{iz}))|\le \pi/2$ as shown in \eqref{eq:fevifvqew9iofvbqwef}. Therefore $\im(\Logepss(z))$ is bounded on $D^\circ$ (after possibly decreasing $r$ once more).
\end{proof}

\section{Correspondence with results from the triangulation case}
\label{sec:replacement}

For the reader's convenience, the following table lists the results
used in~\cite[Section 7]{bg-bipolar-directed} and their counterparts
in the present paper or in our companion paper~\cite{bgw-bipolar-busemann}.

\begingroup
\renewcommand{\arraystretch}{1.5}
\setlength{\LTcapwidth}{\textwidth}
\captionsetup[longtable]{position=bottom, skip=0.3cm}

\begin{longtable}{
    >{\centering\arraybackslash}m{7cm} |
    >{\centering\arraybackslash}m{7cm}
}
\hline
Cited results in \cite[Section 7]{bg-bipolar-directed}
    & Counterparts \\
\hline\hline
\cite[Theorem 1.4]{bg-bipolar-directed} & Proposition~\ref{prop-busemann} \\ \hline
\cite[Theorem 1.6]{bg-bipolar-directed} & Theorem~\ref{thm-busemann-conv}\\ \hline
\cite[Theorem 1.7]{bg-bipolar-directed} & Proposition~\ref{prop-busemann-property}\\ \hline
\cite[Theorem 1.8]{bg-bipolar-directed} & Theorem~\ref{thm-busemann-tail}\\ \hline
Second item of \cite[Definition 1.10]{bg-bipolar-directed} & Definition~\ref{def-boltzmann-right-new}\\ \hline
\cite[Theorem 1.11]{bg-bipolar-directed} & Corollary~\ref{cor-boltzmann-ldp-new}\\ \hline
\cite[Theorem 1.12]{bg-bipolar-directed} & Corollary~\ref{cor-cell-ldp} \\ \hline
\cite[Theorem 1.13]{bg-bipolar-directed} & Corollary~\ref{cor-cell-sdp}\\ \hline
\cite[Definition 3.3]{bg-bipolar-directed} & Definition~\ref{def-kmsw}\\ \hline
\cite[Lemma 3.6]{bg-bipolar-directed} & \cite[Lemma 2.7(1)]{bgw-bipolar-busemann}\\ \hline
\cite[Proposition 3.9]{bg-bipolar-directed} & \cite[Proposition 2.11]{bgw-bipolar-busemann}\\ \hline
\cite[Lemma 3.10]{bg-bipolar-directed} & \cite[Lemma 2.13]{bgw-bipolar-busemann}\\ \hline
\cite[Lemma 3.11]{bg-bipolar-directed} & Lemma~\ref{lem-boltzmann-finite} \\ \hline
\cite[Definition 4.1]{bg-bipolar-directed} & \cite[Definition 3.1]{bgw-bipolar-busemann}\\ \hline
\cite[Lemma 4.10]{bg-bipolar-directed} & \cite[Lemma 3.10]{bgw-bipolar-busemann}\\ \hline
\cite[Lemma 4.11]{bg-bipolar-directed} & \cite[Lemma 3.11]{bgw-bipolar-busemann}\\ \hline
\cite[Proposition 5.1]{bg-bipolar-directed} & \cite[Proposition 4.1]{bgw-bipolar-busemann}\\ \hline
\cite[Lemma 5.4]{bg-bipolar-directed} & Leftmost case of \cite[Lemma 4.4]{bgw-bipolar-busemann}\\ \hline
\cite[Lemma 5.13]{bg-bipolar-directed} & \cite[Lemma 4.13]{bgw-bipolar-busemann} \\ \hline 
\caption{Results used in \cite[Section 7]{bg-bipolar-directed} and their counterparts in the general setting.}
\label{tab:replacements}
\end{longtable}
\vspace{-0.5cm}
\endgroup

\bibliography{cibib,cibib2}
\bibliographystyle{hmralphaabbrv}

\end{document}